\documentclass[10pt]{article}
\usepackage[a4paper,margin=1in]{geometry}
\usepackage[english]{babel}
\usepackage{mleftright}
\usepackage{amsmath,amssymb,amsthm}
\usepackage{mathrsfs}
\usepackage{hyperref}

\newcommand{\R}{\mathbb{R}}
\newcommand{\di}{\,d}
\newcommand{\om}{\overline{\Omega}}
\newcommand{\abs}[1]{\left\vert{#1}\right\vert}
\newcommand{\norm}[1]{\left\|#1\right\|}
\DeclareMathOperator{\diver}{div}

\newtheorem{theorem}{Theorem}[section]
\newtheorem{lemma}[theorem]{Lemma}
\newtheorem{proposition}[theorem]{Proposition}
\newtheorem{corollary}[theorem]{Corollary}
\newtheorem{remark}[theorem]{Remark}

\makeatletter
\def\@fnsymbol#1{\ensuremath{\ifcase#1\or *\or \dagger\or \ddagger\or \mathsection\or \mathparagraph\or \|\or **\or \dagger\dagger\or \ddagger\ddagger\else\@ctrerr\fi}}
\makeatother

\allowdisplaybreaks
\everymath{\displaystyle}
\mleftright
\numberwithin{equation}{section}

\begin{document}

\title{Multi-Bubble Solutions for a Double Mean Field Equation with Boundary Concentration}
\author{
Luca Battaglia\footnotemark[2]
\and Francesco Caristo\footnotemark[3]
\and Yeyao Hu\footnotemark[1]
\and Bingqi Wang\footnotemark[1]
}

\makeatletter
\g@addto@macro\@thanks{%
    \footnotetext[1]{School of Mathematics and Statistics,
    HNP-LAMA, Central South University, Changsha, P.~R.~China.
    Emails: \texttt{huyeyao@gmail.com} (Y.~Hu),
    \texttt{wang\_bingqii@163.com} (B.~Wang).}
    \footnotetext[2]{Dipartimento di Matematica e Fisica,
    Universit\`a degli Studi Roma Tre,
    Largo S.~Leonardo Murialdo~1, 00146 Roma, Italy.
    Email: \texttt{luca.battaglia@uniroma3.it}.}
    \footnotetext[3]{Scuola Normale Superiore,
    Piazza dei Cavalieri~7, 56126 Pisa, Italy.
    Email: \texttt{francesco.caristo@sns.it}.}
}
\makeatother
\date{}
\maketitle

\begin{abstract}
We study a double mean field equation on a smooth bounded planar domain, with exponential nonlinearities both in the interior and on the boundary. It arises from the problem of prescribing the Gaussian curvature and the geodesic curvature of the boundary. By a Lyapunov--Schmidt reduction, we construct solutions with \(m\) interior and \(n\) boundary bubbles, concentrating near \(C^1\)-stable critical sets of a suitable Hamiltonian \(F\), under a noncancellation condition involving the curvature of the boundary. The parameters \(\left(\rho,\rho'\right)\) approach a pair \(\left(\rho_0,\rho_0'\right)\) with \(\rho_0+\rho_0'=4\pi m+2\pi n\), and \(\rho_0'\) determines the common profile of the boundary bubbles. Since \(F\) is coercive, such solutions exist for every \(m\ge0\) and \(n\ge1\), provided the noncancellation condition holds on the set of global minimum points of \(F\). Finally, we compute the Leray--Schauder degree for noncritical parameters: it equals \(\binom{N-\chi\left(\Omega\right)}{N}\), with \(N=\left\lfloor\frac{\rho}{4\pi}\right\rfloor\), and it does not depend on \(\rho'\). As a consequence, we recover the existence of solutions for all noncritical parameters when \(\Omega\) is not simply connected, and we obtain a generic multiplicity result when \(\chi\left(\Omega\right)<0\), with a number of solutions growing with \(\rho\).


\end{abstract}

\section{Introduction}
We consider the following double mean field equation on a smooth bounded domain \(\Omega\subset\mathbb{R}^2\):
\begin{align}\label{main}
\left\{
\begin{matrix}
-\Delta u = 2\rho \left( \frac{Ke^u}{\int_\Omega Ke^u} - \frac{1}{\left|\Omega\right|} \right) & \text{in } \Omega, \\
\frac{\partial u}{\partial \nu} = 2\rho' \left( \frac{he^{\frac{u}{2}}}{\int_{\partial\Omega} he^{\frac{u}{2}}} - \frac{1}{\left|\partial\Omega\right|} \right) & \text{on } \partial \Omega,
\end{matrix}
\right.
\end{align}
where \(\rho\) and \(\rho'\) are real parameters, \(K\) and \(h\) are smooth positive functions, \(\left|\Omega\right|\) and \(\left|\partial\Omega\right|\) denote the area of \(\Omega\) and the length of \(\partial\Omega\), respectively, and \(\nu\left(x\right)\) is the outward unit normal at \(x \in \partial \Omega\).

The main geometric motivation comes from the problem of prescribing the curvatures within a conformal class on surfaces with boundary.
Let \(\left(\Omega, \widetilde{g}\right)\) be a compact surface with boundary, with Gaussian curvature \(\widetilde K\) and boundary geodesic curvature \(\widetilde h\). One asks whether there exists a metric \(g\), conformal to \(\widetilde g\), whose Gaussian curvature is \(K\) and whose boundary geodesic curvature is \(h\).
Writing \(g=e^{u}\widetilde{g}\), this problem is equivalent to
\begin{align}\label{double}
    \begin{cases} -\Delta u + 2\widetilde{K} = 2K\left(x\right) e^{u} & \text{in } \Omega, \\ \frac{\partial u}{\partial \nu} + 2\widetilde{h} = 2h\left(x\right) e^{\frac{u}{2}} & \text{on } \partial \Omega, \end{cases}
\end{align}
where \(\Delta=\Delta_{\widetilde{g}}\) is the Laplace--Beltrami operator of \(\left(\Omega, \widetilde{g}\right)\) and \(\nu\) denotes the outward unit normal to \(\partial\Omega\) with respect to \(\widetilde{g}\).
Integrating \eqref{double} and applying the Gauss--Bonnet theorem gives the topological constraint
\[\int_\Omega K e^{u}\, dV_{\widetilde{g}} + \int_{\partial \Omega} h e^{\frac{u}{2}}\, d\sigma_{\widetilde{g}} = 2\pi \chi\left(\Omega\right).\]
Problem \eqref{main} is closely related to \eqref{double}. We refer to \cite{battaglia2020double} for a discussion of this relation.

Problem \eqref{double} has been studied for \(h=0\) in
\cite{chang1988conformal}, for \(K=0\) in
\cite{chang1998perturbation,li2005moser,liu2005prescribing}, and for constant
\(K,h\) in \cite{brendle2002family}. For disks and annuli, see
\cite{hang2006new,jimenez2012liouville,cruz2018prescribing}.
Cherrier \cite{cherrier1984problemes} proved an existence result for nonconstant
curvatures under a geometric smallness condition. L{\'o}pez-Soriano, Malchiodi and Ruiz \cite{lopez2022conformal} obtained solutions on surfaces with negative Euler characteristic and negative Gaussian curvature, by minimization and min-max methods.
For the higher-dimensional analogue, namely the problem of prescribing the scalar curvature and the mean curvature of the boundary,
we refer to \cite{ambrosetti2002yamabe,brendle2014existence,djadli2003prescribing,
escobar1996conformal,escobar1992conformal,felli2003compactness,han1999yamabe,
han2000existence,marques2005existence,mayer2017barycenter}.

It is convenient to remove the constant terms in \eqref{main}. To this aim, let \(\psi\) be the smooth solution, unique up to an additive constant, of the linear Neumann problem
\begin{align*}
\left\{
\begin{matrix}
\Delta  \psi = \frac{2\rho'}{\left|\Omega\right|}  & \text{in } \Omega, \\
\frac{\partial \psi }{\partial \nu} = \frac{ 2\rho'} {\left|\partial\Omega\right|}  & \text{on } \partial \Omega,
\end{matrix}
\right.
\end{align*}
which is solvable because \(\int_\Omega\Delta\psi=\int_{\partial\Omega}\partial_\nu\psi=2\rho'\).
With the change of variables \(v = u + \psi\), problem \eqref{main} becomes
\begin{align}\label{main1}
\left\{
\begin{matrix}
-\Delta v = 2\rho \frac{K_0e^v}{\int_\Omega K_0e^v} - \frac{2\left(\rho+\rho'\right)}{\left|\Omega\right|}  & \text{in } \Omega, \\
\frac{\partial v}{\partial \nu} = 2\rho' \frac{h_0e^{\frac{v}{2}}}{\int_{\partial\Omega} h_0e^{\frac{v}{2}}}  & \text{on } \partial \Omega,
\end{matrix}
\right.
\end{align}
where \(K_0:=Ke^{-\psi}\) and \(h_0:=he^{-\frac{\psi}{2}}\).
Throughout the paper we assume that \(K_0\) and \(h_0\) are positive constants, that is, \(K=K_0e^{\psi}\) and \(h=h_0e^{\frac{\psi}{2}}\).

Since constant factors cancel in the quotients appearing in \eqref{main1}, the values of \(K_0\) and \(h_0\) play no role.
We write \eqref{main1} as \(S_1\left(v\right)=0\) in \(\Omega\), \(S_2\left(v\right)=0\) on \(\partial\Omega\), where
\begin{align*}
S_1\left(v\right):=-\Delta v - 2\rho \frac{K_0e^v}{\int_\Omega K_0e^v} + \frac{2\left(\rho+\rho'\right)}{\left|\Omega\right|} , \qquad
S_2\left(v\right):=\frac{\partial v}{\partial \nu} - 2\rho' \frac{h_0e^{\frac{v}{2}}}{\int_{\partial\Omega} h_0e^{\frac{v}{2}}}.
\end{align*}
Problem \eqref{main1} is invariant under the addition of constants, and its solutions are the critical points of the functional
\begin{align*}
    J\left(u\right)=\frac{1}{2}\int_\Omega\left|\nabla u\right|^2-2\rho\log\left(\int_\Omega K_0e^u\right)+\frac{2\left(\rho+\rho'\right)}{\left|\Omega\right|}\int_\Omega u-4\rho'\log\left(\int_{\partial\Omega}h_0e^{\frac{u}{2}}\right),\qquad u\in H^1\left(\Omega\right),
\end{align*}
which is invariant under the addition of constants as well. Indeed, integrating by parts, for smooth \(u\) and every \(\varphi\in H^1\left(\Omega\right)\),
\begin{equation}\label{eq:Jprime}
J'\left(u\right)\left[\varphi\right]=\int_\Omega S_1\left(u\right)\varphi+\int_{\partial\Omega}S_2\left(u\right)\varphi .
\end{equation}

When \(\rho'=0\), problem \eqref{main1} reduces to the classical mean field
equation with homogeneous Neumann boundary condition. For a priori estimates and compactness we refer to
\cite{brezis1991uniform,li1994blow}, and for degree-theoretic and variational methods to
\cite{chen2002sharp,chen2003topological,struwe1998multivortex,malchiodi2011new}.
For the double mean field equation, Battaglia and L{\'o}pez-Soriano
\cite{battaglia2020double} proved a generalized Moser--Trudinger inequality
and obtained existence results by min-max arguments. Jevnikar et al.\ \cite{jevnikar2023blow} analyzed the blow-up phenomena and classified the
concentration profiles; see also \cite{battaglia2025mean,battaglia2021large}.
In this paper we use a Lyapunov--Schmidt reduction to construct
solutions with prescribed numbers of interior and boundary peaks.

The classification of the finite-mass solutions of the limiting problem
\begin{align*}
    -\Delta u=2e^u \ \text{ in } \mathbb{R}^2,\qquad \int_{\mathbb{R}^2}e^u<\infty,
\end{align*}
goes back to \cite{chen1991classification}: all solutions have the form
\[u\left(x\right)=2\log\frac{2\lambda}{\lambda^2+\left|x-P\right|^2},\qquad P\in\mathbb{R}^2,\ \lambda>0,\]
and satisfy the quantization identity
\(\int_{\mathbb{R}^2}e^u=4\pi\);
see also \cite{li1995uniqueness}.
The nonlinear boundary condition leads to a second limiting problem on the half-plane \(\mathbb R^2_+:=\left\{x_2>0\right\}\), namely
\begin{align}\label{half}
    \left\{
\begin{matrix}
-\Delta u =2 e^u & \text{in } \mathbb{R}^2_+, \\
\frac{\partial u}{\partial \nu} =2c\,e^{\frac{u}{2}} & \text{on } \partial \mathbb{R}^2_+,
\end{matrix}
\right.
\qquad
\int_{\mathbb R^2_+}e^u+\int_{\partial\mathbb R^2_+}e^{\frac{u}{2}}<\infty,
\end{align}
where \(c\in\mathbb R\) and \(\nu=\left(0,-1\right)\). By the classification results in
\cite{galvez2009liouville,li1995uniqueness,zhang2003classification}, its solutions are the functions
\begin{equation}\label{solutionhalf}
u\left(x\right)=2\log\frac{2\lambda}{\lambda^2+\left(x_1-s\right)^2+\left(x_2+c\lambda\right)^2},\qquad s\in\mathbb R,\ \lambda>0,
\end{equation}
and a direct computation gives
\begin{equation}\label{eq:half-masses}
\int_{\mathbb{R}^2_+}e^{u}=2\pi\left(1-\frac{c}{\sqrt{1+c^2}}\right),\qquad
\int_{\partial\mathbb{R}^2_+}e^{\frac{u}{2}}=\frac{2\pi}{\sqrt{1+c^2}},
\qquad\text{so that}\qquad
\int_{\mathbb{R}^2_+}e^{u}+c\int_{\partial\mathbb{R}^2_+}e^{\frac u2}=2\pi .
\end{equation}
For \(c>0\), which is the case relevant here, the center \(\left(s,-c\lambda\right)\) of the profile lies outside \(\mathbb R^2_+\).

Let \(G\) be the Neumann Green function of \(\Omega\), namely the solution of
\[
-\Delta_x G\left(x,y\right)=\delta_y-\frac1{\left|\Omega\right|}\ \text{ in }\Omega,\qquad
\partial_{\nu_x}G\left(x,y\right)=0\ \text{ on }\partial\Omega,\qquad
\int_\Omega G\left(x,y\right)\,dx=0;
\]
\(G\) is symmetric and extends continuously to poles \(y\in\partial\Omega\), away from the diagonal. Its regular part \(R\) is defined by
\(G\left(x,y\right)=\frac1{2\pi}\log\frac1{\left|x-y\right|}+R\left(x,y\right)\).
When the pole approaches the boundary, the singularity of \(G\) doubles. To describe this phenomenon, we use the reflection with respect to \(\partial\Omega\) introduced in \cite{ren2015impact}: for \(x\in\Omega\) sufficiently close to \(\partial\Omega\),
\begin{equation}
\label{grb}
R\left(x, y\right) = \frac{1}{2\pi} \log \frac{1}{\left|\widetilde{x} - y\right|} + R_b\left(x, y\right),
\end{equation}
where \(\widetilde{x}\) denotes the reflection of \(x\) with respect to \(\partial\Omega\), defined in Section~2. With the choice of the reflection made there, \(R_b\) is bounded and of class \(C^4\) in both variables, and it is smooth on \(\partial\Omega\times\partial\Omega\) (Lemma~\ref{lem:smooth-reflection}). Since \(\widetilde x=x\) for \(x\in\partial\Omega\), we have in particular
\begin{equation}\label{eq:G-boundary}
G\left(x,y\right)=\frac1\pi\log\frac1{\left|x-y\right|}+R_b\left(x,y\right),\qquad x,y\in\partial\Omega,\ x\neq y.
\end{equation}

Let \(m\ge0\) and \(n\ge0\) be integers. We set
\(\mathcal N_i:=\left\{1,\ldots,m\right\}\), \(\mathcal N_b:=\left\{m+1,\ldots,m+n\right\}\) and
\(\mathcal N:=\mathcal N_i\cup\mathcal N_b\). The points \(P_j\) with \(j\in\mathcal N_i\) lie in \(\Omega\) (interior bubbles), and those with \(j\in\mathcal N_b\) lie on \(\partial\Omega\) (boundary bubbles).
Suzuki \cite{suzuki2015mean} introduced an \(\left(m,n\right)\)-Hamiltonian for interior and boundary blow-up points. Here we use the function
\begin{align}\label{fp}
F\left(P_1, \ldots, P_{m+n}\right) =& \sum_{j \in \mathcal{N}_i} R\left(P_j, P_j\right) + \frac{1}{4} \sum_{j \in \mathcal{N}_b} R_b\left(P_j, P_j\right)
+ \sum_{j \in \mathcal{N}_i, k \in \mathcal{N}_b} G\left(P_j, P_k\right)\notag\\
&+ \sum_{j, k \in \mathcal{N}_i, j \neq k} G\left(P_j, P_k\right) + \frac{1}{4} \sum_{j, k \in \mathcal{N}_b, j \neq k} G\left(P_j, P_k\right),
\end{align}
where the sums over \(j\ne k\) run over ordered pairs.

The function \(F\) is defined on
\[
\mathcal C:=\left(\Omega^m\setminus\Delta_m\right)\times\left(\left(\partial\Omega\right)^n\setminus\Gamma_n\right),
\]
where \(\Delta_m\) and \(\Gamma_n\) denote the respective collision sets, i.e. the sets of configurations with \(P_j=P_k\) for some \(j\ne k\); derivatives with respect to boundary points are taken along \(\partial\Omega\).
Let \(\mathcal S\subset\mathcal C\) be a compact set of critical points of \(F\). We say that \(\mathcal S\) is a \(C^1\)-stable critical set if the following holds: for every neighborhood \(U\) of \(\mathcal S\) there exists \(\varepsilon>0\) such that \(F+g\) has at least one critical point in \(U\) for every \(g\in C^1\left(U\right)\) with \(\left\|g\right\|_{C^1\left(U\right)}<\varepsilon\). This notion of stability goes back to Y.~Y.~Li \cite{li1997singularly}, and it is commonly used in the construction of concentrating solutions; see, e.g., \cite{esposito2005existence}. In other words, the critical points of \(F\) near \(\mathcal S\) persist under small \(C^1\) perturbations of \(F\), although they may move inside \(U\).

A critical point \(\mathbf Q\) is called \(C^1\)-stable if \(\left\{\mathbf Q\right\}\) is a \(C^1\)-stable critical set. In this case, the critical points of the perturbed functions converge to \(\mathbf Q\) itself as the perturbation tends to zero. For instance, nondegenerate critical points and strict local minimum points are \(C^1\)-stable. A key feature of our problem is that \(F\) always possesses a \(C^1\)-stable critical set, namely the set of its global minimum points; see Theorem~\ref{thm:minimum} below.

From now on we assume \(n\ge1\). We denote by \(\left(\rho_0,\rho_0'\right)\) the limiting values of the parameters, which satisfy
\[
\rho_0+\rho_0'=4\pi m+2\pi n,\qquad 0<\rho_0'<2\pi n,
\]
and we define \(c_0>0\) by
\[
\rho_0'=\frac{2\pi n c_0}{\sqrt{1+c_0^2}},\qquad\text{so that}\qquad
\rho_0=4\pi m+2\pi n\left(1-\frac{c_0}{\sqrt{1+c_0^2}}\right).
\]
By \eqref{eq:half-masses}, \(2\rho_0\) and \(2\rho_0'\) are the total volume mass and the total boundary mass, respectively, of \(m\) interior bubbles and \(n\) half-plane bubbles \eqref{solutionhalf} with \(c=c_0\).
Similarly, for \(\rho'\) close to \(\rho_0'\), we define the common shape parameter \(c=c\left(\rho'\right)>0\) of the boundary bubbles by
\begin{equation}\label{eq:final-common-c}
\rho'=\frac{2\pi n c}{\sqrt{1+c^2}},\qquad\text{that is,}\qquad c=\frac{\rho'}{\sqrt{\left(2\pi n\right)^2-\left(\rho'\right)^2}};
\end{equation}
since \(\frac{d}{dc}\frac{c}{\sqrt{1+c^2}}=\frac{1}{\left(1+c^2\right)^{\frac{3}{2}}}\), a Taylor expansion gives
\begin{equation}\label{eq:final-c-formula}
c=c_0+\frac{\left(1+c_0^2\right)^{\frac{3}{2}}}{2\pi n}\left(\rho'-\rho_0'\right)+O\left(\left(\rho'-\rho_0'\right)^2\right).
\end{equation}
Writing \(\rho=\rho_0+\delta\rho\) and \(\rho'=\rho_0'+\delta\rho'\), we let \(\left(\rho,\rho'\right)\to\left(\rho_0,\rho_0'\right)\) within the cone
\[
\Sigma_{\left(\rho,\rho'\right)}:=\left\{\left(\rho,\rho'\right):\ \left|\delta\rho\right|+\left|\delta\rho'\right|\le C_{\rho\rho'}\left|\delta\rho+\delta\rho'\right|\right\},
\]
where \(C_{\rho\rho'}\ge1\) is a fixed constant; in other words, \(\left(\rho,\rho'\right)\) approaches \(\left(\rho_0,\rho_0'\right)\) non-tangentially to the line \(\left\{\rho+\rho'=4\pi m+2\pi n\right\}\).

We first consider a single boundary bubble, that is, \(m=0\) and \(n=1\). Denoting by \(\kappa\left(P\right)\) the curvature of \(\partial\Omega\) at \(P\), with the convention that \(\kappa>0\) where \(\Omega\) is convex, we set
\[l_0\left(P\right) := -2\pi\left(\sqrt{1+c_0^2}-c_0\right)\kappa\left(P\right) + 2c_0\,\mathcal G_e\left[\partial\Omega,P\right],\qquad P\in\partial\Omega,\]
where
\begin{align}\label{ge}
    \mathcal{G}_e\left[\partial\Omega,P\right]:=\text{p.f.} \int_{\partial\Omega}\exp\left\{2\pi G\left(x,P\right)-2\pi R_b\left(P,P\right)\right\}\,dS_x .
\end{align}
Here and below, p.f.\ denotes the Hadamard finite part: if \(f\) is continuous on \(\partial\Omega\setminus\left\{P_1,\ldots,P_k\right\}\) and, for each \(j\), \(f\left(x\right)=\frac{g_j\left(x\right)}{\left|x-P_j\right|^{2}}\) near \(P_j\), with \(g_j\) of class \(C^2\), then
\begin{equation}\label{eq:pf}
\text{p.f.}\int_{\partial\Omega}f\,dS:=\lim_{\varepsilon\to0^+}\left[\int_{\partial\Omega\setminus\bigcup_jB_\varepsilon\left(P_j\right)}f\,dS-\frac2\varepsilon\sum_{j=1}^kg_j\left(P_j\right)\right].
\end{equation}
By \eqref{eq:G-boundary}, the integrand in \eqref{ge} equals \(\frac{e^{2\pi\left(R_b\left(x,P\right)-R_b\left(P,P\right)\right)}}{\left|x-P\right|^{2}}\), so that \(g\left(P\right)=1\) in this case.

We now state the existence results.
\begin{theorem}\label{single}
Let \(m=0\), \(n=1\), and let \(Q\) be a \(C^1\)-stable critical point of the function \(x\mapsto R_b\left(x,x\right)\) on \(\partial\Omega\) such that \(l_0\left(Q\right)\neq0\).
Then, for every \(\left(\rho,\rho'\right)\in\Sigma_{\left(\rho,\rho'\right)}\) sufficiently close to \(\left(\rho_0,\rho_0'\right)\) such that
\[
\left(\rho+\rho'-2\pi\right)\,l_0\left(Q\right)>0,
\]
there exist \(P\in\partial\Omega\) and \(\lambda>0\) such that \eqref{main1} has a solution \(v\) satisfying
\begin{itemize}
    \item
    uniformly for \(x\in B_r\left(P\right)\cap\Omega\),
\[
v\left(x\right)
    =
    2\log
    \dfrac{2\lambda}
    {\lambda^2+\left|x-P-c\lambda\,\nu\left(P\right)\right|^2}
    +O\left(1\right),
\]
    where \(c=c\left(\rho'\right)\) is defined in \eqref{eq:final-common-c};
    \item
    \(
    v\left(x\right)\to-\infty
    \)
    uniformly for
    \(
    x\in\Omega\setminus B_r\left(P\right),
    \)
\end{itemize}
where \(r>0\) is a fixed small number.
Moreover, \(P\to Q\) and \(\lambda\to0\) as \(\left(\rho,\rho'\right)\to\left(\rho_0,\rho_0'\right)\); more precisely,
\begin{equation}\label{singlee}
\rho+\rho'-2\pi
=
l_0\left(P\right)\lambda
+
O\left(\lambda^{\frac{2}{1+\sigma}}\left|\log\lambda\right|^2\right),
\end{equation}
where \(\sigma\in\left(0,1\right)\) is a fixed small constant, and
\[
c
=
c_0
+
\frac{\left(1+c_0^2\right)^{\frac{3}{2}}}{2\pi}
\left(\rho'-\rho_0'\right)
+
O\left(\left(\rho'-\rho_0'\right)^2\right).
\]
\end{theorem}

\begin{remark}
The assumption \(l_0\left(Q\right)\neq 0\) ensures that the first-order term in the reduced equation for the scale does not vanish. If \(l_0\left(Q\right)=0\), a higher-order expansion would be needed.
\end{remark}

We now turn to the general case. For fixed small constants \(\eta>0\), \(\alpha>0\) and \(\lambda_0>0\), we set
\begin{align*}
    \Pi_\eta:=\left\{\mathbf{P}=\left(P_1,\ldots,P_{m+n}\right)\in\mathcal C:\ \min_{1\le j<k\le m+n}\left|P_j-P_k\right|>\eta,\ \ \min_{j\in\mathcal N_i}d\left(P_j,\partial \Omega\right)>\eta\right\}
\end{align*}
and
\begin{align*}
    \Lambda_\alpha:=\left\{\Lambda=\left(\lambda_1,\ldots,\lambda_{m+n}\right)\in \left(0,\lambda_0\right)^{m+n}:\ \alpha\lambda\le \lambda_j\le \frac{\lambda}{\alpha},\ j=1,\ldots,m+n\right\},\qquad \lambda:=\lambda_{m+1},
\end{align*}
so that \(\lambda\) is the scale of the first boundary bubble.
For \(\mathbf{P}\in\Pi_\eta\) we define
\begin{equation}
G_j\left(\mathbf P\right) :=\left\{
\begin{matrix}
\sum_{k \neq j, k \in\mathcal{N}} \mathfrak m_k G\left(P_j, P_k\right) + \mathfrak m_j R\left(P_j, P_j\right), & \text{if } j \in \mathcal{N}_i, \\
\sum_{k \neq j, k \in \mathcal{N}} \mathfrak m_k G\left(P_j, P_k\right) + \mathfrak m_j R_b\left(P_j, P_j\right), & \text{if } j \in \mathcal{N}_b,
\end{matrix}
\right.
\end{equation}
where \(\mathfrak m_k:=8\pi\) for \(k\in\mathcal{N}_i\) and \(\mathfrak m_k:=4\pi\) for \(k\in\mathcal{N}_b\) are the total masses of interior and boundary bubbles, and
\begin{equation}\label{lq}
l\left(\mathbf P\right):=-2\pi\left(\sqrt{1+c_0^2}-c_0\right)\sum_{j\in\mathcal{N}_b}\kappa\left(P_j\right)e^{\frac{G_j\left(\mathbf P\right)-G_{m+1}\left(\mathbf P\right)}{2}}
+
2c_0\,\mathcal G_{e,m+1}\left[\partial\Omega,\mathbf P\right],
\end{equation}
where, for \(k\in\mathcal N_b\),
\begin{align}\label{gej}
    \mathcal{G}_{e,k}\left[\partial\Omega,\mathbf{P}\right]:=&\,\text{p.f.}\int_{\partial\Omega}\exp\left\{\vphantom{\sum_{j\in\mathcal{N}_b}2\pi G(x,P_j)
   +\sum_{j\in\mathcal{N}_i}4\pi G(x,P_j)-2\pi R_b(P_k,P_k)
\qquad\qquad-2\pi\sum_{j\neq k,j\in\mathcal{N}_b} G(P_k,P_j)
-4\pi\sum_{j\in\mathcal{N}_i}G(P_k,P_j)}\sum_{j\in\mathcal{N}_b}2\pi G\left(x,P_j\right)
   +\sum_{j\in\mathcal{N}_i}4\pi G\left(x,P_j\right)-2\pi R_b\left(P_k,P_k\right)\right.
\notag\\\left.\vphantom{\sum_{j\in\mathcal{N}_b}2\pi G(x,P_j)
   +\sum_{j\in\mathcal{N}_i}4\pi G(x,P_j)-2\pi R_b(P_k,P_k)
\qquad\qquad-2\pi\sum_{j\neq k,j\in\mathcal{N}_b} G(P_k,P_j)
-4\pi\sum_{j\in\mathcal{N}_i}G(P_k,P_j)}
\right.&\left.\vphantom{\sum_{j\in\mathcal{N}_b}2\pi G(x,P_j)
   +\sum_{j\in\mathcal{N}_i}4\pi G(x,P_j)-2\pi R_b(P_k,P_k)
\qquad\qquad-2\pi\sum_{j\neq k,j\in\mathcal{N}_b} G(P_k,P_j)
-4\pi\sum_{j\in\mathcal{N}_i}G(P_k,P_j)}\qquad\qquad-2\pi\sum_{j\neq k,j\in\mathcal{N}_b} G\left(P_k,P_j\right)
-4\pi\sum_{j\in\mathcal{N}_i}G\left(P_k,P_j\right)\right\}\,dS_x
\notag\\
=&\,\text{p.f.}\int_{\partial\Omega}\exp\left\{\frac12\sum_{j\in\mathcal N}\mathfrak m_jG\left(x,P_j\right)-\frac12G_k\left(\mathbf P\right)\right\}\,dS_x .
\end{align}
Near each \(P_j\), \(j\in\mathcal N_b\), the integrand in \eqref{gej} behaves like \(\frac{e^{\frac{G_j\left(\mathbf P\right)-G_k\left(\mathbf P\right)}{2}}}{\left|x-P_j\right|^{2}}\). Hence, by \eqref{eq:pf}, the product \(e^{\frac{G_k\left(\mathbf P\right)}{2}}\mathcal G_{e,k}\left[\partial\Omega,\mathbf P\right]\) does not depend on \(k\in\mathcal N_b\). For \(m=0\), \(n=1\) we have \(\mathcal G_{e,1}\left[\partial\Omega,P\right]=\mathcal G_e\left[\partial\Omega,P\right]\) and \(l=l_0\).

\begin{theorem}\label{thm1}
Let \(m\ge 0\), \(n\ge1\), and let \(\mathcal S\subset\mathcal C\) be a \(C^1\)-stable critical set of \(F\) on which \(l\) has a constant sign, i.e. \(s\,l>0\) on \(\mathcal S\) for some \(s\in\left\{1,-1\right\}\).
Then, for every \(\left(\rho,\rho'\right)\in\Sigma_{\left(\rho,\rho'\right)}\) sufficiently close to \(\left(\rho_0,\rho_0'\right)\) such that
\[
s\left(\rho+\rho'-4\pi m-2\pi n\right)>0,
\]
there exist
\(
\mathbf P\in\Pi_\eta
\)
and
\(
\Lambda\in\Lambda_\alpha
\),
for suitable \(\eta,\alpha>0\), such that \eqref{main1} has a solution \(v\) satisfying
\begin{itemize}
    \item
    uniformly for
    \(x\in B_r\left(P_j\right)\),
    \(j\in\mathcal N_i\),
\[
v\left(x\right)
    =
    2\log
    \dfrac{2\lambda_j}
    {\lambda_j^2+\left|x-P_j\right|^2}
    +O\left(1\right);
\]

    \item
    uniformly for
    \(x\in B_r\left(P_j\right)\cap\Omega\),
    \(j\in\mathcal N_b\),
\[
v\left(x\right)
    =
    2\log
    \dfrac{2\lambda_j}
    {\lambda_j^2+\left|x-P_j-c\lambda_j\,\nu\left(P_j\right)\right|^2}
    +O\left(1\right),
\]
    where \(c=c\left(\rho'\right)\) is defined in \eqref{eq:final-common-c};

    \item
    \(
    v\left(x\right)\to-\infty
    \)
    uniformly for
    \(
    x\in
    \Omega\setminus
    \bigcup_{j=1}^{m+n}B_r\left(P_j\right),
    \)
\end{itemize}
where \(r>0\) is a fixed small number.
Moreover, as \(\left(\rho,\rho'\right)\to\left(\rho_0,\rho_0'\right)\), the following hold.
\begin{enumerate}
\item
\(\operatorname{dist}\left(\mathbf P,\mathcal S\right)\to0\).

\item
\(\lambda=\lambda_{m+1}\to0\),
\begin{equation}\label{vare}
\rho+\rho'-4\pi m-2\pi n
=
l\left(\mathbf P\right)\lambda
+
O\left(\lambda^{\frac{2}{1+\sigma}}\left|\log\lambda\right|^2\right)
\end{equation}
and
\[
\lambda_j
=
e^{\frac{G_j\left(\mathbf P\right)-G_{m+1}\left(\mathbf P\right)}{2}}
\lambda
+
O\left(\lambda^2\left|\log\lambda\right|\right),
\qquad
j\in\mathcal N,
\]
where \(\sigma\in\left(0,1\right)\) is a fixed small constant.

\item
The common shape parameter \(c\) satisfies \eqref{eq:final-c-formula}.
\end{enumerate}
In particular, if \(\mathbf Q=\left(q_1,\ldots,q_{m+n}\right)\) is a \(C^1\)-stable critical point of \(F\) such that \(l\left(\mathbf Q\right)\ne0\), then, for every \(\left(\rho,\rho'\right)\in\Sigma_{\left(\rho,\rho'\right)}\) sufficiently close to \(\left(\rho_0,\rho_0'\right)\) such that \(\left(\rho+\rho'-4\pi m-2\pi n\right)\,l\left(\mathbf Q\right)>0\), the above holds with \(\mathcal S=\left\{\mathbf Q\right\}\). Thus \(P_j\to q_j\) for \(j=1,\ldots,m+n\), and
\[
\frac{\Lambda}{\lambda}
=
\left(
\frac{\lambda_1}{\lambda},
\ldots,
\frac{\lambda_{m+n}}{\lambda}
\right)
\to
\left(
e^{\frac{G_1\left(\mathbf Q\right)-G_{m+1}\left(\mathbf Q\right)}{2}},
\ldots,
e^{\frac{G_{m+n}\left(\mathbf Q\right)-G_{m+1}\left(\mathbf Q\right)}{2}}
\right).
\]
\end{theorem}

\begin{remark}
Theorem~\ref{single} is the special case \(m=0\), \(n=1\), \(\mathcal S=\left\{Q\right\}\) of Theorem~\ref{thm1}: in this case \(F\left(P\right)=\frac14R_b\left(P,P\right)\) and \(l=l_0\). More generally, Theorem~\ref{single} holds with \(Q\) replaced by a \(C^1\)-stable critical set of \(x\mapsto R_b\left(x,x\right)\) on which \(l_0\) has a constant sign, \(P\) approaching this set.
In this paper, \(K_0\) and \(h_0\) in \eqref{main1} are constant, so all boundary bubbles share the same shape parameter \(c\). For nonconstant \(K_0,h_0\), the limiting problem at a boundary point \(P_j\) involves \(K_0\left(P_j\right)\) and \(h_0\left(P_j\right)\), and the shape parameters would in general differ from one bubble to another.
\end{remark}

\begin{remark}\label{rem:hypotheses}
Let us comment on the assumptions. The condition \(c_0>0\) is equivalent to \(0<\rho_0'<2\pi n\), that is, to a positive boundary mass of the limiting profiles. The profiles and the masses \eqref{eq:half-masses} are defined for every \(c_0\in\mathbb R\), but we do not consider the case \(c_0\le0\) here. The assumption \(n\ge1\) is needed because the common shape parameter \(c\) is defined through the boundary bubbles, by \eqref{eq:final-common-c}. If \(n=0\), the boundary term in \eqref{main1} does not concentrate. Finally, the non-tangential approach \(\left(\rho,\rho'\right)\in\Sigma_{\left(\rho,\rho'\right)}\) guarantees that \(\left|\delta\rho\right|+\left|\delta\rho'\right|=O\left(\lambda\right)\), since \(\lambda\) is comparable to \(\left|\delta\rho+\delta\rho'\right|\) by the equation for the common scale. This is used in the error estimates of Lemma~\ref{errorterm}, and it gives \(c-c_0=O\left(\lambda\right)\).
\end{remark}

\medskip
\noindent\textbf{Existence of concentrating solutions for every configuration.}
We now show that, for every number \(m\ge0\) of interior bubbles and every number \(n\ge1\) of boundary bubbles, \(F\) always has a \(C^1\)-stable critical set; together with Theorem~\ref{thm1}, this gives concentrating solutions for every configuration, under the sole assumption that the noncancellation condition holds on this set. This follows from the coercivity of \(F\) on \(\mathcal C\) (Proposition~\ref{prop:coercivity}): \(F\) is bounded from below, and \(F\left(\mathbf P\right)\to\infty\) whenever \(\mathbf P\) approaches the boundary of \(\mathcal C\). This happens when two points of the configuration collide, or when an interior point approaches \(\partial\Omega\). Consequently, the set
\[
\mathcal K:=\left\{\mathbf Q\in\mathcal C:\ F\left(\mathbf Q\right)=\min_{\mathcal C}F\right\}
\]
of global minimum points of \(F\) is nonempty and compact, and every small perturbation of \(F\) still has critical points, in fact local minimum points, in any prescribed neighborhood of \(\mathcal K\) (Proposition~\ref{prop:minimum-stability}).

\begin{theorem}\label{thm:minimum}
Let \(m\ge0\) and \(n\ge1\). Then \(F\) is coercive on \(\mathcal C\), and \(\mathcal K\) is a nonempty compact \(C^1\)-stable critical set of \(F\). Assume that \(l\neq0\) on \(\mathcal K\), and let \(s\in\left\{1,-1\right\}\) be such that
\[
\mathcal K_s:=\left\{\mathbf Q\in\mathcal K:\ s\,l\left(\mathbf Q\right)>0\right\}\neq\emptyset .
\]
Then \(\mathcal K_s\) is a \(C^1\)-stable critical set of \(F\), and the conclusions of Theorem~\ref{thm1} hold with \(\mathcal S=\mathcal K_s\). In particular, for every \(\left(\rho,\rho'\right)\in\Sigma_{\left(\rho,\rho'\right)}\) sufficiently close to \(\left(\rho_0,\rho_0'\right)\) such that \(s\left(\rho+\rho'-4\pi m-2\pi n\right)>0\), problem \eqref{main1} has a solution \(v\) with \(m\) interior and \(n\) boundary bubbles, concentrating at a configuration \(\mathbf P\) such that
\[
\operatorname{dist}\left(\mathbf P,\mathcal K_s\right)\to0,\qquad F\left(\mathbf P\right)\to\min_{\mathcal C}F\qquad\text{as }\left(\rho,\rho'\right)\to\left(\rho_0,\rho_0'\right).
\]
If \(l>0\) on \(\mathcal K\) (respectively, \(l<0\) on \(\mathcal K\)), such solutions exist for all \(\left(\rho,\rho'\right)\in\Sigma_{\left(\rho,\rho'\right)}\) close to \(\left(\rho_0,\rho_0'\right)\) with \(\rho+\rho'>4\pi m+2\pi n\) (respectively, \(\rho+\rho'<4\pi m+2\pi n\)).
\end{theorem}

\begin{remark}\label{rem:stable-points}
(i) The stability of \(\mathcal K\) is a property of the set, not of its single points: the critical points of the perturbed functions persist, but they may move inside \(\mathcal K\). For instance, let \(\Omega\) be a disk, \(m=0\) and \(n=1\), so that \(\mathcal C=\partial\Omega\). Since \(G\) is invariant under rotations and, by \eqref{eq:G-boundary}, \(R_b\left(x,y\right)=G\left(x,y\right)+\frac1\pi\log\left|x-y\right|\) for \(x,y\in\partial\Omega\), the function \(F\left(P\right)=\frac14R_b\left(P,P\right)\) is constant on \(\partial\Omega\), and \(\mathcal K=\partial\Omega\). Given \(P_0\in\partial\Omega\) with polar angle \(\theta_0\), let \(g_\varepsilon\left(P\right):=\varepsilon\sin\left(\theta-\theta_0\right)\), where \(\theta\) is the polar angle of \(P\). Then \(\left\|g_\varepsilon\right\|_{C^1}\to0\) as \(\varepsilon\to0\), and \(F+g_\varepsilon\) still has critical points, as predicted by the \(C^1\)-stability of \(\mathcal K\).

However, they are located at the two points with \(\theta=\theta_0\pm\frac{\pi}{2}\), far from \(P_0\). Thus \(\mathcal K\) is a \(C^1\)-stable critical set, while none of its points is a \(C^1\)-stable critical point. Accordingly, Theorem~\ref{thm:minimum} gives concentration near \(\mathcal K\), not at a prescribed point of \(\mathcal K\). In this example, by rotational invariance, solutions concentrating at any given boundary point are obtained by rotating a single solution.

The noncancellation condition can also be checked explicitly. Let \(\Omega\) be the disk of radius \(\varrho\). The explicit form of its Neumann Green function shows that \(R_b\) is constant on \(\partial\Omega\times\partial\Omega\); for the unit disk, \(R_b\equiv\frac1{8\pi}\) there. Hence the integrand in \eqref{ge} equals \(\frac{1}{\left|x-P\right|^{2}}\), and \(\mathcal G_e\left[\partial\Omega,P\right]=0\) by \eqref{eq:pf}, because
\[
\int_{\partial\Omega\setminus B_\varepsilon\left(P\right)}\frac{1}{\left|x-P\right|^{2}}\,dS=\frac2\varepsilon\sqrt{1-\frac{\varepsilon^2}{4\varrho^2}}.
\]
Therefore \(l_0\equiv-\frac{2\pi\left(\sqrt{1+c_0^2}-c_0\right)}{\varrho}<0\) on \(\partial\Omega\), and Theorem~\ref{thm:minimum} provides solutions concentrating at boundary points as \(\left(\rho,\rho'\right)\to\left(\rho_0,\rho_0'\right)\) within \(\Sigma_{\left(\rho,\rho'\right)}\), with \(\rho+\rho'<2\pi\).

(ii) If \(\mathbf Q\) is an isolated point of \(\mathcal K\), for instance a nondegenerate global minimum point, then \(\mathbf Q\) is a \(C^1\)-stable critical point of \(F\) (Proposition~\ref{prop:minimum-stability}), and Theorem~\ref{thm1} yields solutions concentrating exactly at \(\mathbf Q\). More generally, Theorem~\ref{thm1} applies to every nonempty subset of \(\mathcal K\) which is both open and closed in \(\mathcal K\) and on which \(l\) has a constant sign, since such a subset is a \(C^1\)-stable critical set by Proposition~\ref{prop:minimum-stability}.
\end{remark}

We also compute the Leray--Schauder degree of problem \eqref{main1}. Since \eqref{main1} is invariant under the addition of constants, we normalize its solutions by \(\int_\Omega v\di x=0\). Set
\[
\mathcal H:=\left\{v\in H^1\left(\Omega\right):\int_\Omega v\di x=0\right\},
\qquad \left(v,\varphi\right)_{\mathcal H}:=\int_\Omega\nabla v\cdot\nabla\varphi\di x,
\]
and define \(T_{\rho,\rho'}:\mathcal H\to\mathcal H\) by
\begin{equation}\label{eq:Tweak}
\left(T_{\rho,\rho'}v,\varphi\right)_{\mathcal H}
=2\rho\frac{\int_\Omega e^v\varphi\di x}{\int_\Omega e^v\di x}
+2\rho'\frac{\int_{\partial\Omega}e^{\frac{v}{2}}\varphi\di s}
{\int_{\partial\Omega}e^{\frac{v}{2}}\di s},\qquad\varphi\in\mathcal H,
\end{equation}
where boundary values are understood as traces. In Section~7 we show that \(T_{\rho,\rho'}\) is continuous and compact, and that its fixed points are exactly the solutions of \eqref{main1} in \(\mathcal H\). Let
\begin{equation}\label{eq:Gamma}
\Gamma:=\bigcup_{k\in \mathbb N_+}\left\{\rho=4\pi k\right\}
\ \cup\ \bigcup_{\ell\in \mathbb N_+}\left\{\rho+\rho'=2\pi\ell\right\}\subset\mathbb R^2,\qquad \mathbb N_+:=\left\{1,2,\ldots\right\}.
\end{equation}
A solution \(v\in\mathcal H\) of \eqref{main1} is called
nondegenerate if
\(
\ker_{\mathcal H}
\left(\mathrm{Id}-DT_{\rho,\rho'}\left(v\right)\right)=\left\{0\right\}.
\)

\begin{theorem}\label{thm:main}
For \(\left(\rho,\rho'\right)\notin\Gamma\), the solution set of \eqref{main1} is
compact in \(\mathcal H\). Consequently, for all sufficiently large \(R\), the Leray--Schauder degree
\[
d_\Omega\left(\rho,\rho'\right):=
\deg_{LS}\left(\mathrm{Id}-T_{\rho,\rho'},B_R^\mathcal H,0\right),
\qquad B_R^{\mathcal H}:=\left\{v\in\mathcal H:\norm v_{\mathcal H}<R\right\},
\]
is well defined and independent of \(R\). Let \(N=0\) if \(\rho<4\pi\), and
let \(N\ge1\) satisfy \(4\pi N<\rho<4\pi\left(N+1\right)\) otherwise. Then
\begin{equation}\label{eq:degree}
d_\Omega\left(\rho,\rho'\right)=\frac1{N!}\prod_{j=1}^N\left(j-\chi\left(\Omega\right)\right)
=\binom{N-\chi\left(\Omega\right)}{N},
\end{equation}
where the empty product equals \(1\) and \(\chi\left(\Omega\right)=\chi\left(\om\right)\).
\end{theorem}

Thus the noncritical degree does not depend on \(\rho'\). Moreover, it is constant on each interval of values of \(\rho\) between consecutive positive multiples of \(4\pi\), even across the lines \(\rho+\rho'=2\pi\ell\). When \(\rho\) crosses \(4\pi N\), away from the other critical lines, the degree jumps by \(\left(-1\right)^N\binom{\chi\left(\Omega\right)}{N}\) (value on the right minus value on the left). All these statements concern parameters outside \(\Gamma\). No degree is assigned on \(\Gamma\); indeed, an example on the disk, given at the end of Section~7, shows that the full solution set can be unbounded there.

Theorem~\ref{thm:main} and Theorems~\ref{thm1}--\ref{thm:minimum} are complementary. The latter describe solutions which blow up as \(\left(\rho,\rho'\right)\) approaches a point of the lines \(\left\{\rho+\rho'=4\pi m+2\pi n\right\}\), from the side determined by the sign of the noncancellation coefficient. The former shows that the degree does not change across these lines.

The proof of Theorem~\ref{thm:main} relies on a finite-rank perturbation of \(T_{\rho,\rho'}\) and on the compactness and quantization theorem of \cite{battaglia2020double}. These tools allow us to reduce the computation of the degree to the homogeneous Neumann case. The conclusion then follows from the degree formula in \cite{AHW}.

\medskip
\noindent\textbf{Existence and multiplicity of solutions.}
The degree formula \eqref{eq:degree} has the following consequences.

\begin{corollary}\label{cor:degree}
Let \(\left(\rho,\rho'\right)\notin\Gamma\), and let \(N\) be as in Theorem~\ref{thm:main}.
\begin{itemize}
\item[(i)] If \(\Omega\) is not simply connected, that is, \(\chi\left(\Omega\right)\le0\), then \(d_\Omega\left(\rho,\rho'\right)\ge1\). Hence \eqref{main1} admits at least one solution.
\item[(ii)] If \(\chi\left(\Omega\right)<0\) and all the solutions of \eqref{main1} in \(\mathcal H\) are nondegenerate, then \eqref{main1} admits at least
\[
\binom{N+\left|\chi\left(\Omega\right)\right|}{N}\ge N+1
\]
distinct solutions. In particular, the number of solutions tends to infinity as \(\rho\to\infty\).
\item[(iii)] If \(\Omega\) is simply connected, then \(d_\Omega\left(\rho,\rho'\right)=1\) for \(\rho<4\pi\), and \(d_\Omega\left(\rho,\rho'\right)=0\) for \(\rho>4\pi\).
\end{itemize}
\end{corollary}
\begin{proof}
Assertions (i) and (iii) follow directly from \eqref{eq:degree}. Indeed, \(j-\chi\left(\Omega\right)\ge j\) if \(\chi\left(\Omega\right)\le0\), while the factor with \(j=1\) vanishes if \(\chi\left(\Omega\right)=1\). For (ii), every nondegenerate solution is isolated and has Leray--Schauder index \(\pm1\). By compactness, there are finitely many solutions, and their number is at least \(\left|d_\Omega\left(\rho,\rho'\right)\right|=\binom{N+\left|\chi\left(\Omega\right)\right|}{N}\).
\end{proof}

\begin{remark}\label{rem:degree-table}
Recall that \(\chi\left(\Omega\right)=1-h\) for a planar domain with \(h\) holes. For the first values of \(h\) and \(N\), formula \eqref{eq:degree} gives the following values of \(d_\Omega\left(\rho,\rho'\right)\):
\begin{center}
\begin{tabular}{l|cccccc}
 & \(N=0\) & \(N=1\) & \(N=2\) & \(N=3\) & \(N=4\) & \(N\ge1\)\\
\hline
\(h=0\), \(\chi\left(\Omega\right)=1\) & \(1\) & \(0\) & \(0\) & \(0\) & \(0\) & \(0\)\\
\(h=1\), \(\chi\left(\Omega\right)=0\) & \(1\) & \(1\) & \(1\) & \(1\) & \(1\) & \(1\)\\
\(h=2\), \(\chi\left(\Omega\right)=-1\) & \(1\) & \(2\) & \(3\) & \(4\) & \(5\) & \(N+1\)\\
\(h=3\), \(\chi\left(\Omega\right)=-2\) & \(1\) & \(3\) & \(6\) & \(10\) & \(15\) & \(\frac{\left(N+1\right)\left(N+2\right)}{2}\)
\end{tabular}
\end{center}
Thus existence for all noncritical parameters holds as soon as \(\Omega\) has at least one hole. The multiplicity in Corollary~\ref{cor:degree}(ii) holds as soon as \(\Omega\) has at least two holes.
\end{remark}

\begin{remark}\label{rem:degree-comparison}
We compare Corollary~\ref{cor:degree} with previous results. For \eqref{main1}, existence was proved in \cite{battaglia2020double} by minimization if \(\rho<4\pi\) and \(\rho+\rho'<2\pi\) \cite[Theorem~1.1]{battaglia2020double}, and by min-max methods for every \(\left(\rho,\rho'\right)\notin\Gamma\) if \(\Omega\) is not simply connected \cite[Theorem~1.2]{battaglia2020double}. Thus Corollary~\ref{cor:degree}(i) recovers the latter result by a different method. If \(\Omega\) is simply connected, \cite[Theorem~1.2]{battaglia2020double} gives solutions when \(N<M\), where \(2\pi M<\rho+\rho'<2\pi\left(M+1\right)\), although the degree vanishes for \(N\ge1\); hence the degree does not detect all the solutions. The new information provided by Theorem~\ref{thm:main} is the value of the degree, which yields the multiplicity statement in Corollary~\ref{cor:degree}(ii). Multiplicity results for generic data were also indicated in \cite[Remark~4.2]{battaglia2020double}, via Morse theory.

For \(\rho'=0\), \eqref{main1} reduces to the mean field equation with homogeneous Neumann boundary conditions, whose degree was computed in \cite[Theorem~1.1]{AHW}; see also \cite[Corollary~1.1]{AHW} for the corresponding existence result. Theorem~\ref{thm:main} shows that the boundary nonlinearity does not change the degree. In particular, the degree does not change across the lines \(\left\{\rho+\rho'=2\pi\ell\right\}\), where boundary bubbles appear. Formula \eqref{eq:degree} also has the same structure as the formula of Chen and Lin \cite{chen2003topological} for the mean field equation on closed surfaces, with \(\chi\left(\Omega\right)\) in place of the Euler characteristic of the surface.

Finally, the nondegeneracy of all solutions, assumed in Corollary~\ref{cor:degree}(ii), is expected to hold for generic data, by transversality arguments as in \cite{saut1979generic}. For this reason, statements like Corollary~\ref{cor:degree}(ii) are usually called generic multiplicity results.
\end{remark}

\medskip
\noindent\textbf{Comparison with previous results.}
Problem \eqref{main1} was studied in \cite{battaglia2020double}, where a compactness and quantization result for blowing-up sequences of solutions was proved, together with existence results by minimization and min-max methods. A different mean field type formulation of the prescribed curvature problem was introduced in \cite{battaglia2025mean}. On the unit disk, conformal metrics blowing up at one boundary point were constructed in \cite{battaglia2021large}, for prescribed curvatures \(K_\varepsilon\), \(h_\varepsilon\) converging to \(K\), \(h\). A blow-up analysis on the disk was carried out in \cite{jevnikar2023blow}. The critical case \(\rho+\rho'=2\pi\) has recently been studied by variational methods in \cite{li2026existence}.

In the present paper, the curvatures are constant and concentration is driven by the parameters \(\left(\rho,\rho'\right)\). The domain \(\Omega\) is an arbitrary smooth bounded domain, and any number \(m\ge0\) of interior bubbles and \(n\ge1\) of boundary bubbles is allowed. The locations of the bubbles are determined by the Neumann Green function and its regular part, through the function \(F\). The curvature of \(\partial\Omega\) and the finite part integral \(\mathcal G_e\), instead, enter the equation for the common scale through the noncancellation coefficient. Finally, Theorem~\ref{thm:main} extends to \eqref{main1} the degree formula of \cite{AHW}, and Corollary~\ref{cor:degree} recovers the existence results of \cite{battaglia2020double} for multiply connected domains and adds a generic multiplicity result (see Remark~\ref{rem:degree-comparison}).

Let us comment on the reduction. Besides the locations and a common scale \(\lambda\), the reduced energy depends on the relative scales \(\boldsymbol\zeta\) of the bubbles, and in these directions it is almost degenerate: its Hessian with respect to \(\boldsymbol\zeta\) is of order \(\frac{1}{\left|\log\lambda\right|}\), and it is given by a positive definite matrix which depends only on the numbers of interior and boundary bubbles (Proposition~\ref{prop:final-relative-Hessian}). Moreover, the derivatives of the correction with respect to \(\boldsymbol\zeta\) are not small, so that these derivatives cannot be computed from the energy of the approximate solution. Since the gradient with respect to \(\boldsymbol\zeta\) at \(\boldsymbol\zeta=0\) is of order \(\lambda\) (Lemma~\ref{lem:final-balanced-forcing}), we first solve the equations for the relative scales, obtaining \(\boldsymbol\zeta=O\left(\lambda\left|\log\lambda\right|\right)\), and then the equations for the common scale and the locations, which are governed by \(l\) and \(F\), respectively.

The paper is organized as follows. Section~2 collects some preliminaries on the geometry of the boundary, the reflection and singular boundary integrals, and contains the proofs of the coercivity of \(F\) and of the stability of its minimum set. In Section~3 we construct the approximate solutions and expand their energy; Section~4 is devoted to the linearized operator, and in Section~5 we perform the finite-dimensional reduction. In Section~6 we solve the reduced problem and prove Theorems~\ref{single}, \ref{thm1} and~\ref{thm:minimum}, while Section~7 contains the proof of Theorem~\ref{thm:main}. The explicit computation of the first-order correction of the boundary bubble is postponed to the Appendix.

\medskip\noindent\textit{Notation.} We write \(B_R\left(P\right)\) for the open ball of radius \(R\) centered at \(P\), and \(C\) denotes a positive constant, independent of \(\lambda\), whose value may change from line to line. The dependence of \(\mathbf P\), \(\Lambda\) and \(c\) on \(\left(\rho,\rho'\right)\) is often suppressed.

\section{Preliminaries}
We identify \(\mathbb R^2\) with \(\mathbb C\). Let \(\xi\mapsto\mathbf r\left(\xi\right)\) be a local regular parametrization of \(\partial\Omega\), let \(s\) denote the arclength, and let \(\mathbf t=\frac{\mathbf r'}{\left|\mathbf r'\right|}\) be the unit tangent, oriented so that the unit normal \(\mathbf n=\mathbf i\mathbf t\) points into \(\Omega\). Thus \(\mathbf n=-\nu\) on \(\partial\Omega\). Then
\[
\frac{ds}{d\xi}=\left|\mathbf r'\left(\xi\right)\right|,\qquad
\frac{d\mathbf t}{ds}=\kappa\mathbf n,\qquad
\frac{d\mathbf n}{ds}=-\kappa\mathbf t,
\]
where \(\kappa\) is the curvature of \(\partial\Omega\), which is positive where \(\Omega\) is convex.

For each \(\xi\), the rigid motion
\[
\mathfrak T_\xi\left(p\right):=\mathbf r\left(\xi\right)+p_1\mathbf t\left(\xi\right)+p_2\mathbf n\left(\xi\right),\qquad p=\left(p_1,p_2\right)\in\mathbb R^2,
\]
maps the origin to \(\mathbf r\left(\xi\right)\) and the coordinate axes to the tangent and inner normal lines at \(\mathbf r\left(\xi\right)\). Near \(p=0\), the curve \(\mathfrak T_\xi^{-1}\left(\partial\Omega\right)\) is the graph \(\left\{p_2=f\left(p_1,\xi\right)\right\}\) of a smooth function satisfying
\[
f\left(0,\xi\right)=D_1f\left(0,\xi\right)=0,\qquad D_1^2f\left(0,\xi\right)=\kappa\left(\xi\right),
\]
where \(D_1\) denotes differentiation with respect to the first variable, and \(\mathfrak T_\xi^{-1}\left(\Omega\right)\) lies locally above this graph.
For \(P=\mathbf r\left(\xi\right)\in\partial\Omega\) we write \(\mathfrak T_P:=\mathfrak T_\xi\), \(f_P:=f\left(\cdot,\xi\right)\), \(\kappa\left(P\right):=\kappa\left(\xi\right)\), and we define the boundary-flattening map
\[
\mathcal Q_P\left(w\right):=\mathfrak T_P\left(w_1,w_2+f_P\left(w_1\right)\right),
\]
which has Jacobian determinant one and, near \(w=0\), maps \(\left\{w_2=0\right\}\) into \(\partial\Omega\) and \(\left\{w_2>0\right\}\) into \(\Omega\).

Throughout the paper, for \(P\in\partial\Omega\) and \(\lambda>0\), the expression \(P+\lambda z\) stands for \(\mathfrak T_P\left(\lambda z\right)\), and \(\frac{x-P}{\lambda}\) stands for \(\frac{\mathfrak T_P^{-1}\left(x\right)}{\lambda}\). In other words, we use rigid tangent--normal coordinates centered at \(P\). Accordingly,
\[
\Omega_{P,\lambda}:=\frac{\mathfrak T_P^{-1}\left(\Omega\right)}{\lambda},\qquad
\partial\Omega_{P,\lambda}=\left\{z_2=\frac{f_P\left(\lambda z_1\right)}{\lambda}\right\}\quad\hbox{locally}.
\]
These coordinates do not flatten the boundary; whenever a flat boundary is needed, we use \(\mathcal Q_P\) explicitly. For an interior point \(P\in\Omega\), \(P+\lambda z\) has the usual meaning and \(\Omega_{P,\lambda}:=\frac{\Omega-P}{\lambda}\).

\medskip\noindent\textit{Reflection with respect to the boundary.}
Following \cite{ren2015impact}, we use a reflection \(y\mapsto\widetilde y\), defined for \(y\in\overline\Omega\) close to \(\partial\Omega\), which fixes \(\partial\Omega\) pointwise and agrees up to second order with the conformal reflection across \(\partial\Omega\). For a point \(y=\mathfrak T_\xi\left(0,q_2\right)\) on the inner normal line through \(\mathbf r\left(\xi\right)\), with \(\left|q_2\right|\) small, it has the form
\begin{equation}\label{sigma}
\widetilde y=\mathfrak T_\xi\left(\widetilde p\left(q_2,\xi\right)\right),\qquad
\widetilde p\left(q_2,\xi\right)=
\begin{pmatrix}
O\left(\left|q_2\right|^3\right)\\
-q_2-\kappa\left(\xi\right)q_2^2+O\left(\left|q_2\right|^3\right)
\end{pmatrix},
\end{equation}
for a map \(\widetilde p\) of class \(C^6\) (see Lemma~\ref{lem:smooth-reflection} below).

For a flat boundary this is the mirror reflection, and for the unit circle one can take the inversion \(y\mapsto \frac{y}{\left|y\right|^2}\). For a general point \(y\) close to \(\partial\Omega\), let \(\mathbf r\left(\zeta\right)\) be its nearest boundary point and \(d\) its signed normal distance, so that \(y=\mathfrak T_\zeta\left(0,d\right)\). Then \(\widetilde y=\mathfrak T_\zeta\left(\widetilde p\left(d,\zeta\right)\right)\), and in particular \(\widetilde y=y\) for \(y\in\partial\Omega\). Computing the nearest boundary point of \(x=P+q\) up to second order, one finds, for \(P\in\partial\Omega\) and \(\left|q\right|\) small,
\begin{equation}\label{eq:reflection-expansion}
\widetilde x=P+\widetilde q,\qquad
\widetilde q=\left(q_1+2\kappa\left(P\right)q_1q_2,\
 -q_2+\kappa\left(P\right)\left(q_1^2-q_2^2\right)\right)+O\left(\left|q\right|^3\right).
\end{equation}

To obtain a remainder \(R_b\) in \eqref{grb} which can be expanded up to second order near the diagonal, we fix the terms of order three and higher in \eqref{sigma} by means of conformal coordinates, as follows. Let \(B_r^+:=\left\{w\in\mathbb C:\ \left|w\right|<r,\ \operatorname{Im}w>0\right\}\). Since \(\partial\Omega\) is smooth, there exist \(r_1>0\) and finitely many injective maps \(\Psi_1,\dots,\Psi_M\colon\overline{B_{r_1}^+}\to\overline\Omega\) with the following properties. Each \(\Psi_i\) is holomorphic in \(B_{r_1}^+\) and smooth up to the boundary, with \(\Psi_i'\neq0\) and \(\Psi_i\left(\left[-r_1,r_1\right]\right)\subset\partial\Omega\). Moreover, the arcs \(\Psi_i\left(\left(-\frac{r_1}{4},\frac{r_1}{4}\right)\right)\) cover \(\partial\Omega\).

For instance, given \(P_0\in\partial\Omega\), let \(D\subset\Omega\) be a smooth simply connected domain whose boundary contains a neighborhood of \(P_0\) in \(\partial\Omega\). One can then take a conformal map of the upper half plane onto \(D\) sending \(0\) to \(P_0\). By the Kellogg--Warschawski theorem \cite[Section~3.3]{pommerenke1992boundary}, it is smooth up to the boundary near \(0\), with nonvanishing derivative. For \(w=t+\mathbf is\) with \(\left|w\right|<r_1\) and \(s<0\) we set
\[
\widehat\Psi_i\left(t+\mathbf is\right):=\sum_{j=0}^{6}\frac{\left(\mathbf is\right)^j}{j!}\,\Psi_i^{\left(j\right)}\left(t\right),
\]
and \(\widehat\Psi_i:=\Psi_i\) on \(\overline{B_{r_1}^+}\).

Since \(\left.\partial_s^j\Psi_i\left(t+\mathbf is\right)\right|_{s=0}=\mathbf i^j\Psi_i^{\left(j\right)}\left(t\right)\), the map \(\widehat\Psi_i\) is of class \(C^6\) in \(B_{r_1}\), and a direct computation gives, with \(\partial_{\overline w}:=\frac12\left(\partial_t+\mathbf i\partial_s\right)\),
\begin{equation}\label{eq:almost-analytic}
\partial_{\overline w}\widehat\Psi_i\left(t+\mathbf is\right)=\frac{\left(\mathbf is\right)^6}{2\cdot6!}\,\Psi_i^{\left(7\right)}\left(t\right)\quad\text{if }s<0,
\qquad
\partial_{\overline w}\widehat\Psi_i=0\quad\text{in }B_{r_1}^+.
\end{equation}
For \(y=\Psi_i\left(w\right)\), \(w\in\overline{B_{\frac{r_1}{2}}^+}\), let \(\widetilde y_i:=\widehat\Psi_i\left(\overline w\right)\) be the corresponding local reflection. Finally, let \(\left\{\theta_i\right\}\) be a partition of unity on \(\partial\Omega\) with \(\operatorname{supp}\theta_i\subset\Psi_i\left(\left(-\frac{r_1}{4},\frac{r_1}{4}\right)\right)\), and set
\begin{equation}\label{eq:reflection-def}
\widetilde y:=\sum_{i=1}^M\theta_i\left(\mathbf r\left(\zeta\right)\right)\,\widetilde y_i,\qquad y\in N_{\delta_1}:=\left\{y\in\overline\Omega:\ d\left(y\right)<\delta_1\right\},
\end{equation}
where \(\mathbf r\left(\zeta\right)\) is the nearest boundary point of \(y\) and \(\delta_1>0\) is so small that \(\widetilde y_i\) is defined whenever \(\theta_i\left(\mathbf r\left(\zeta\right)\right)\neq0\).

\begin{lemma}\label{lem:smooth-reflection}
If \(\delta_1>0\) is small, the map \(y\mapsto\widetilde y\) defined in \eqref{eq:reflection-def} is of class \(C^6\) on \(N_{\delta_1}\), fixes \(\partial\Omega\) pointwise, is of the form \eqref{sigma}, satisfies \eqref{eq:reflection-expansion}, and maps \(N_{\delta_1}\setminus\partial\Omega\) into \(\mathbb R^2\setminus\overline\Omega\). Moreover, the function \(R_b\) defined by \eqref{grb} extends to a bounded function of class \(C^4\) on \(N_{\delta_1}\times\overline\Omega\), whose restriction to \(\partial\Omega\times\partial\Omega\) is of class \(C^\infty\).
\end{lemma}
\begin{proof}
\textit{The reflection.} Fix \(i\) and \(P=\Psi_i\left(t_0\right)\) with \(\left|t_0\right|<\frac{r_1}{2}\); replacing \(\Psi_i\) by \(\Psi_i\left(t_0+\cdot\right)\), we may assume \(t_0=0\). We use the complex coordinate centered at \(P\) in which \(\mathbf t\left(P\right)=1\) and \(\mathbf n\left(P\right)=\mathbf i\). Since \(\Psi_i\) maps the real segment into \(\partial\Omega\) and \(B_{r_1}^+\) into \(\Omega\), we have \(\Psi_i\left(w\right)=\mu w+\beta w^2+O\left(\left|w\right|^3\right)\) with \(\mu>0\). Writing \(\partial\Omega\) as a graph over its tangent line, we find \(\kappa\left(P\right)=\frac{2\operatorname{Im}\beta}{\mu^2}\).

For \(y=P+q\) we have \(\Psi_i^{-1}\left(y\right)=\frac{q}{\mu}-\frac{\beta q^2}{\mu^{3}}+O\left(\left|q\right|^3\right)\) and, since \(\widehat\Psi_i\) is of class \(C^3\) with the same Taylor expansion at \(0\) as \(\Psi_i\),
\[
\widetilde y_i=P+\overline q+\frac{\left(\beta-\overline\beta\right)\overline q^{\,2}}{\mu^{2}}+O\left(\left|q\right|^3\right)=P+\overline q+\mathbf i\kappa\left(P\right)\overline q^{\,2}+O\left(\left|q\right|^3\right).
\]
In real coordinates this is \eqref{eq:reflection-expansion}, and for \(q\) on the normal line it gives \eqref{sigma}. Next, if \(y\) belongs to the domains of \(\widetilde y_i\) and \(\widetilde y_k\), then
\begin{equation}\label{eq:refl-diff}
\left|D^j\left(\widetilde y_i-\widetilde y_k\right)\right|\le C\,d\left(y\right)^{6-j},\qquad 0\le j\le6.
\end{equation}
Indeed, \(h:=\Psi_k^{-1}\circ\Psi_i\) is holomorphic and real on the real axis, so it extends holomorphically across it with \(h\left(\overline w\right)=\overline{h\left(w\right)}\), and \(\widetilde y_k=\widehat\Psi_k\left(h\left(\overline w\right)\right)\) for \(y=\Psi_i\left(w\right)\).

The difference \(\widehat\Psi_k\circ h-\widehat\Psi_i\) is of class \(C^6\) and vanishes in the upper half disk. Hence its derivatives up to order \(6\) vanish on the real axis. Since \(d\left(y\right)\) is comparable to \(\operatorname{Im}w\), \eqref{eq:refl-diff} follows from Taylor's formula. By \eqref{eq:refl-diff}, \(\widetilde y-\widetilde y_i\) satisfies the same bounds on the domain of \(\widetilde y_i\). Hence \(\widetilde y\) is of class \(C^6\), fixes \(\partial\Omega\), and satisfies \eqref{sigma} and \eqref{eq:reflection-expansion}. By \eqref{sigma}, \(\widetilde y\notin\overline\Omega\) if \(0<d\left(y\right)<\delta_1\) and \(\delta_1\) is small.

\textit{Regularity of \(R_b\).} By elliptic regularity, \(G\) is smooth on \(\overline\Omega\times\overline\Omega\) away from the diagonal. Hence, for any fixed \(r_2>0\), \(R_b\) is of class \(C^6\) on the set of \(\left(x,y\right)\in N_{\delta_1}\times\overline\Omega\) with \(\left|x-y\right|\ge r_2\), because \(\left|\widetilde x-y\right|\ge \frac{r_2}{2}\) there if \(\delta_1\) is small. If \(\left|x-y\right|<r_2\) and \(r_2\), \(\delta_1\) are small, then \(x=\Psi_i\left(w\right)\) and \(y=\Psi_i\left(w'\right)\) for some \(i\) and some \(w,w'\in\overline{B_{\frac{r_1}{2}}^+}\), and
\begin{equation}\label{eq:Rb-chart}
R_b\left(x,y\right)=K_i\left(w,w'\right)+\frac1{2\pi}\log\left|\frac{\Psi_i\left(w\right)-\Psi_i\left(w'\right)}{w-w'}\right|+\frac1{2\pi}\log\left|\frac{\widetilde x-\Psi_i\left(w'\right)}{\overline w-w'}\right|,
\end{equation}
where
\[
K_i\left(w,w'\right):=G\left(\Psi_i\left(w\right),\Psi_i\left(w'\right)\right)+\frac1{2\pi}\log\left|w-w'\right|+\frac1{2\pi}\log\left|\overline w-w'\right|.
\]
We first show that \(K_i\) is smooth on \(\overline{B_{\frac{r_1}{2}}^+}\times\overline{B_{\frac{r_1}{2}}^+}\).

Fix \(w'\). By the conformal invariance of the Laplacian and of the Neumann condition, we have \(-\Delta_wK_i=-\frac{\left|\Psi_i'\left(w\right)\right|^2}{\left|\Omega\right|}\) in \(B_{r_1}^+\) and \(\partial_sK_i=0\) on \(\left(-r_1,r_1\right)\). Indeed, the logarithmic terms remove the singularity at \(w'\) and are even in \(s\). Fix \(w_0'\in B_{\frac{r_1}{2}}^+\). The function \(H\left(w,w'\right):=K_i\left(w,w'\right)-K_i\left(w,w_0'\right)\) is harmonic in \(w\in B_{r_1}^+\) and has zero normal derivative on the real segment, so that its even reflection is harmonic in \(B_{r_1}\).

Moreover, its values for \(\left|w\right|=\frac{3r_1}{4}\) are smooth functions of \(\left(w,w'\right)\), because \(G\) is smooth away from the diagonal. By the Poisson formula in \(B_{\frac{3r_1}{4}}\), \(H\) is smooth on \(\overline{B_{\frac{r_1}{2}}}\times\overline{B_{\frac{r_1}{2}}^+}\). Since \(K_i\left(\cdot,w_0'\right)\) is smooth up to the real segment, by elliptic regularity for the Neumann problem, the claim follows.
The second term in \eqref{eq:Rb-chart} is smooth, because
\[
\frac{\Psi_i\left(w\right)-\Psi_i\left(w'\right)}{w-w'}=\int_0^1\Psi_i'\left(w'+\tau\left(w-w'\right)\right)\,d\tau
\]
is smooth and does not vanish if \(r_1\) is small.

For the third term, let \(v:=\overline w-w'\) and \(\gamma_\tau:=w'+\tau v\). By \eqref{eq:refl-diff}, \(\widetilde x=\widehat\Psi_i\left(\overline w\right)+e\left(x\right)\) with \(\left|D^je\left(x\right)\right|\le C\,d\left(x\right)^{6-j}\), and
\[
\frac{\widetilde x-\Psi_i\left(w'\right)}{\overline w-w'}
=\int_0^1\partial_w\widehat\Psi_i\left(\gamma_\tau\right)\,d\tau
+\frac{\overline v}{v}\int_0^1\partial_{\overline w}\widehat\Psi_i\left(\gamma_\tau\right)\,d\tau
+\frac{e\left(x\right)}{v}.
\]
The first term on the right is of class \(C^5\). Since \(\partial_{\overline w}\widehat\Psi_i\left(\gamma_\tau\right)=0\) if \(\operatorname{Im}\gamma_\tau\ge0\), and \(\left|\operatorname{Im}\gamma_\tau\right|\le\operatorname{Im}w\le\left|v\right|\) otherwise, \eqref{eq:almost-analytic} shows that the derivatives of order \(j\le5\) of the second term are bounded by \(C\left|v\right|^{6-j}\). Since \(\left|v\right|\ge\operatorname{Im}w\ge \frac{d\left(x\right)}{C}\), the derivatives of order \(j\le5\) of the last term are bounded by \(C\left|v\right|^{5-j}\). Hence the right-hand side is of class \(C^4\), and it equals \(\Psi_i'\left(0\right)+O\left(r_1\right)\neq0\). Therefore \(R_b\) is bounded and of class \(C^4\) on \(N_{\delta_1}\times\overline\Omega\). Finally, if \(x,y\in\partial\Omega\), then \(\widetilde x=x\) and \(w,w'\in\mathbb R\), so that the last two terms in \eqref{eq:Rb-chart} coincide, and
\[
R_b\left(x,y\right)=K_i\left(w,w'\right)+\frac1\pi\log\left|\frac{\Psi_i\left(w\right)-\Psi_i\left(w'\right)}{w-w'}\right|
\]
is smooth.
\end{proof}

The reflection describes the boundary behavior of the Neumann Green function up to first order, as the following lemma shows.
\begin{lemma}\label{rbp}
For every \(P\in\partial \Omega\), the gradients of \(R_b\) with respect to the first and to the second variable at \(\left(P,P\right)\) are given, in the basis \(\left\{\mathbf t\left(P\right),\mathbf n\left(P\right)\right\}\), by
\begin{equation}\label{rb}
\begin{aligned}
    \nabla_1 R_b\left(P,P\right)&=\left(\frac{1}{2}\left.\frac{d}{ds}R_b\left(P\left(s\right),P\left(s\right)\right)\right|_{s=0},\ 0\right),\\
    \nabla_2 R_b\left(P,P\right)&=\left(\frac{1}{2}\left.\frac{d}{ds}R_b\left(P\left(s\right),P\left(s\right)\right)\right|_{s=0},\ -\frac{\kappa\left(P\right)}{2\pi}\right),
\end{aligned}
\end{equation}
where \(P\left(s\right)\) is a local arclength parametrization of
\(\partial\Omega\) with \(P\left(0\right)=P\) and \(P'\left(0\right)=\mathbf t\left(P\right)\).
\end{lemma}
\begin{proof}
We work in the rigid coordinates centered at \(P\), so that \(P=0\), \(\mathbf t\left(P\right)=e_1\) and \(\mathbf n\left(P\right)=e_2\).

By \eqref{eq:reflection-expansion}, \(D_x\widetilde x\left(P\right)=\operatorname{diag}\left(1,-1\right)\). We differentiate
\[
R_b\left(x,y\right)=G\left(x,y\right)+\frac1{2\pi}\log\left|x-y\right|+\frac1{2\pi}\log\left|\widetilde x-y\right|.
\]
Since \(\partial_{\nu_x}G\left(x,y\right)=0\) for \(x\in\partial\Omega\), the first-order expansion of the reflection gives, for \(y\neq P\),
\[
\nabla_1R_b\left(P,y\right)\cdot\mathbf n\left(P\right)
=\frac1{2\pi}\left(-\frac{y_2}{\left|y\right|^2}+\frac{y_2}{\left|y\right|^2}\right)=0.
\]
By the symmetry of \(G\), also \(\partial_{\nu_y}G\left(x,y\right)=0\) for \(y\in\partial\Omega\). Hence the second-order expansion \eqref{eq:reflection-expansion}, together with \(\left|\widetilde q\right|^2=\left|q\right|^2\left(1+2\kappa\left(P\right)q_2\right)+O\left(\left|q\right|^4\right)\), yields, for \(x=P+q\),
\begin{align*}
\nabla_2R_b\left(P+q,P\right)\cdot\mathbf n\left(P\right)
&=-\frac1{2\pi}\left(\frac{q_2}{\left|q\right|^2}
 +\frac{\widetilde q_2}{\left|\widetilde q\right|^2}\right)
=-\frac{\kappa\left(P\right)}{2\pi}+O\left(\left|q\right|\right).
\end{align*}
Letting \(y\to P\) and \(q\to0\) we obtain the normal components in \eqref{rb}.
As for the tangential components, since the reflection fixes the points of \(\partial\Omega\), the restriction of \(R_b\) to \(\partial\Omega\times\partial\Omega\) equals \(G\left(x,y\right)+\frac1\pi\log\left|x-y\right|\) and is therefore symmetric. Hence the tangential components of \(\nabla_1R_b\left(P,P\right)\) and \(\nabla_2R_b\left(P,P\right)\) coincide. Since, by the chain rule,
\[
\left.\frac d{ds}R_b\left(P\left(s\right),P\left(s\right)\right)\right|_{s=0}
=\nabla_1R_b\left(P,P\right)\cdot\mathbf t\left(P\right)
 +\nabla_2R_b\left(P,P\right)\cdot\mathbf t\left(P\right),
\]
each tangential component equals one half of this derivative, which proves \eqref{rb}.
\end{proof}

\medskip\noindent\textit{Singular boundary integrals.}
We next introduce notation for the singular boundary integrals appearing in the expansions below. For \(P\in\partial\Omega\) and \(x\in\overline\Omega\), we set
\[
\mathcal{G}_0\left[\partial\Omega,P\right]:=\text{p.f.}\int_{\partial\Omega}\frac{dS_x}{\left|x-P\right|^2}=\lim_{r\to 0^+}\left[\int_{\partial\Omega\setminus B_r\left(P\right)}\frac{dS_x}{\left|x-P\right|^2}-\frac{2}{r}\right],
\]
\[
\mathcal{R}\left[\partial\Omega,P\right]:=\text{p.f.}\int_{\partial\Omega}\frac{R_b\left(x,P\right)}{\left|x-P\right|^2}\,dS_x,
\]
\[
\mathcal{G}_1\left[\partial\Omega,P\right]:=\text{p.f.}\int_{\partial\Omega}\frac{\log\left|x-P\right|}{\left|x-P\right|^2}\,dS_x,
\qquad
\mathcal{G}\left[\partial\Omega,P\right]\left(x\right):=\text{p.f.}\int_{\partial\Omega}\frac{G\left(x,y\right)}{\left|y-P\right|^2}\,dS_y,
\]
where the finite parts are defined as in \eqref{eq:pf}; for integrands containing the factor \(\frac{g\left(x\right)\log\left|x-P\right|}{\left|x-P\right|^{2}}\) (as in \(\mathcal G_1\), and in \(\mathcal G\left[\partial\Omega,P\right]\left(P\right)\) because of \eqref{eq:G-boundary}), one subtracts \(\frac{2g\left(P\right)\left(\log\varepsilon+1\right)}{\varepsilon}\) instead of \(\frac{2g\left(P\right)}{\varepsilon}\). We abbreviate
\[
\mathcal G\left[\partial\Omega,P\right]:=\mathcal G\left[\partial\Omega,P\right]\left(P\right).
\]
By \eqref{eq:G-boundary}, by the symmetry of \(R_b\) on \(\partial\Omega\times\partial\Omega\) and by the linearity of the finite part,
\begin{equation}\label{eq:G-identity}
\mathcal G\left[\partial\Omega,P\right]=-\frac1\pi\mathcal G_1\left[\partial\Omega,P\right]+\mathcal R\left[\partial\Omega,P\right].
\end{equation}
Thus \(\mathcal G_1\) and \(\mathcal R\) will only appear in an intermediate step of the computations of Section~3, while all the expansions are expressed in terms of \(\mathcal G_0\) and \(\mathcal G\).

We also define the cutoff terms arising in the inner--outer matching.
For \(P\in\partial\Omega\), small \(r>0\), and a function
\(\varphi\) of class \(C^2\) on \(\partial\Omega\) near \(P\), let
\[
H_r\left[\varphi;P\right]
:=\lim_{\varepsilon\to0^+}
\left[
\int_{\partial\Omega\cap\left(B_r\left(P\right)\setminus B_\varepsilon\left(P\right)\right)}
\frac{\varphi\left(x\right)}{\left|x-P\right|^2}\,dS_x
-2\varphi\left(P\right)\left(\frac1\varepsilon-\frac1r\right)
\right].
\]
For a configuration \(\mathbf P\in\Pi_\eta\), we choose \(r\) so small that the balls \(B_r\left(P_j\right)\) are pairwise disjoint, and for \(k\in\mathcal N_b\) we set
\[
H_{e,r,k}
:=
H_r\!\left[
\exp\left\{
2\pi R_b\left(\cdot,P_k\right)
+\frac12\sum_{\substack{j\in \mathcal N\\j\ne k}}\mathfrak m_jG\left(\cdot,P_j\right)
-\frac{G_k\left(\mathbf P\right)}2
\right\};P_k
\right].
\]
In the single-bubble case we omit the index \(k\).

\medskip\noindent\textit{The Hamiltonian \(F\): coercivity and stability of its minimum set.}
We now prove the properties of the function \(F\) defined in \eqref{fp} which were announced in Section~1. We write \(d\left(x\right):=\operatorname{dist}\left(x,\partial\Omega\right)\).

\begin{lemma}\label{lem:G-lower}
There exists \(C>0\), depending only on \(\Omega\), such that
\begin{align}
G\left(x,y\right)&\ge\frac1{2\pi}\log\frac1{\left|x-y\right|}-C\qquad\text{for all }x,y\in\overline\Omega,\ x\ne y,\label{eq:G-lower}\\
R\left(x,x\right)&\ge\frac1{2\pi}\log\frac1{d\left(x\right)}-C\qquad\text{for all }x\in\Omega.\label{eq:R-lower}
\end{align}
Moreover, \(x\mapsto R\left(x,x\right)\) is smooth in \(\Omega\), and \(P\mapsto R_b\left(P,P\right)\) is smooth on \(\partial\Omega\).
\end{lemma}
\begin{proof}
Fix \(\delta_0>0\) so small that, for \(d\left(x\right)<2\delta_0\), the reflection \(\widetilde x\) is defined and \eqref{grb} holds. If \(d\left(x\right)<2\delta_0\), we write \(x=\mathfrak T_\zeta\left(0,d\left(x\right)\right)\), where \(\mathbf r\left(\zeta\right)\) is the boundary point nearest to \(x\). Since \(\mathfrak T_\zeta\) is a rigid motion, \eqref{sigma} gives
\begin{equation}\label{eq:reflection-distance}
\left|\widetilde x-x\right|=\left|\widetilde p\left(d\left(x\right),\zeta\right)-\left(0,d\left(x\right)\right)\right|=2d\left(x\right)+O\left(d\left(x\right)^2\right)\le 3d\left(x\right),
\end{equation}
after decreasing \(\delta_0\) if necessary.

Let first \(d\left(x\right)<2\delta_0\). Since \(\left|\widetilde x-y\right|\le\left|\widetilde x-x\right|+\left|x-y\right|\le 6\delta_0+\operatorname{diam}\Omega\) and \(R_b\) is bounded, \eqref{grb} gives
\[
G\left(x,y\right)=\frac1{2\pi}\log\frac1{\left|x-y\right|}+\frac1{2\pi}\log\frac1{\left|\widetilde x-y\right|}+R_b\left(x,y\right)\ge\frac1{2\pi}\log\frac1{\left|x-y\right|}-C,
\]
and, taking \(y=x\) in \eqref{grb} and using \eqref{eq:reflection-distance},
\[
R\left(x,x\right)=\frac1{2\pi}\log\frac1{\left|\widetilde x-x\right|}+R_b\left(x,x\right)\ge\frac1{2\pi}\log\frac1{d\left(x\right)}-\frac1{2\pi}\log 3-C.
\]
Let now \(x\in K:=\left\{x\in\Omega:d\left(x\right)\ge\delta_0\right\}\). By the symmetry of \(G\), the function \(R\left(x,\cdot\right)=G\left(x,\cdot\right)-\frac1{2\pi}\log\frac1{\left|x-\cdot\right|}\) solves
\[
\begin{cases}
-\Delta_yR\left(x,y\right)=-\frac1{\left|\Omega\right|} & \text{in }\Omega,\\[1mm]
\partial_{\nu_y}R\left(x,y\right)=-\frac1{2\pi}\partial_{\nu_y}\log\frac1{\left|x-y\right|} & \text{on }\partial\Omega,
\end{cases}
\qquad
\int_\Omega R\left(x,y\right)\,dy=-\frac1{2\pi}\int_\Omega\log\frac1{\left|x-y\right|}\,dy .
\]
Since \(\left|x-y\right|\ge\delta_0\) for \(y\in\partial\Omega\), the Neumann datum and the mean are bounded in every \(C^k\) norm, uniformly for \(x\in K\).

By elliptic regularity for the Neumann problem, \(R\) is bounded on \(K\times\overline\Omega\). Hence \eqref{eq:G-lower} holds also for \(x\in K\), and \eqref{eq:R-lower} holds on \(K\) because \(\log\frac1{d\left(x\right)}\le\log\frac1{\delta_0}\) there. By the symmetry and the continuity of \(G\), \eqref{eq:G-lower} extends to \(x\in\partial\Omega\). Finally, \(R\left(x,x\right)\) is smooth in \(\Omega\) because \(R\) is smooth in \(\Omega\times\Omega\), and \(R_b\left(P,P\right)\) is smooth on \(\partial\Omega\) because \(R_b\) is smooth on \(\partial\Omega\times\partial\Omega\), by Lemma~\ref{lem:smooth-reflection}.
\end{proof}

\begin{proposition}\label{prop:coercivity}
For all integers \(m,n\ge0\) with \(m+n\ge1\), the function \(F\) is of class \(C^1\) on \(\mathcal C\), bounded from below, and coercive, in the sense that
\[
F\left(\mathbf P^k\right)\to\infty\quad\text{for every sequence }\left(\mathbf P^k\right)\subset\mathcal C\text{ which has no subsequence converging in }\mathcal C.
\]
Equivalently, every sublevel set \(\left\{\mathbf P\in\mathcal C:F\left(\mathbf P\right)\le t\right\}\), \(t\in\mathbb R\), is compact. Consequently, the set \(\mathcal K\) of global minimum points of \(F\) is nonempty and compact, and it consists of critical points of \(F\).
\end{proposition}
\begin{proof}
The function \(F\) is of class \(C^1\) on \(\mathcal C\) by Lemma~\ref{lem:G-lower}, since \(G\) is smooth outside the diagonal. All the coefficients in \eqref{fp} are positive. By \eqref{eq:G-lower}, \(G\left(x,y\right)\ge-\frac1{2\pi}\log\operatorname{diam}\Omega-C\). By \eqref{eq:R-lower}, \(R\left(x,x\right)\ge-\frac1{2\pi}\log\operatorname{diam}\Omega-C\). Moreover, \(R_b\left(P,P\right)\) is bounded on the compact set \(\partial\Omega\). Hence each term in \eqref{fp} is bounded from below, and so is \(F\).

Let \(\left(\mathbf P^k\right)\subset\mathcal C\) be a sequence which has no subsequence converging in \(\mathcal C\). It is enough to prove that every subsequence has a further subsequence along which \(F\to\infty\). Since \(\overline\Omega^m\times\left(\partial\Omega\right)^n\) is compact, every subsequence has a further subsequence, still denoted by \(\left(\mathbf P^k\right)\), converging to some \(\mathbf P^\infty\in\left(\overline\Omega^m\times\left(\partial\Omega\right)^n\right)\setminus\mathcal C\). By the definition of \(\mathcal C\), one of the following holds:
\begin{enumerate}
\item[(a)] \(P^\infty_j\in\partial\Omega\) for some \(j\in\mathcal N_i\);
\item[(b)] \(P^\infty_j=P^\infty_k\) for some \(j\neq k\), with either \(j,k\in\mathcal N_i\) or \(j,k\in\mathcal N_b\).
\end{enumerate}
A coincidence \(P^\infty_j=P^\infty_k\) with \(j\in\mathcal N_i\) and \(k\in\mathcal N_b\) is included in (a), since \(P^\infty_k\in\partial\Omega\). In case (a), \(d\left(P^k_j\right)\to0\), and \eqref{eq:R-lower} gives \(R\left(P^k_j,P^k_j\right)\to\infty\). In case (b), \(\left|P^k_j-P^k_k\right|\to0\), and \eqref{eq:G-lower} gives \(G\left(P^k_j,P^k_k\right)\to\infty\). Since all the other terms in \eqref{fp} are bounded from below and all the coefficients are positive, \(F\left(\mathbf P^k\right)\to\infty\).

If \(\left(\mathbf P^k\right)\) is a sequence in a sublevel set \(\left\{F\le t\right\}\), then, by what we have just proved, it has a subsequence converging to some \(\mathbf P\in\mathcal C\), and \(F\left(\mathbf P\right)\le t\) by continuity. Hence \(\left\{F\le t\right\}\) is compact. Conversely, if all the sublevel sets are compact, a sequence without subsequences converging in \(\mathcal C\) has only finitely many terms in each sublevel set, so that \(F\) is coercive. Taking a minimizing sequence in the nonempty compact set \(\left\{F\le F\left(\mathbf P_0\right)\right\}\), \(\mathbf P_0\in\mathcal C\), we see that \(F\) attains its minimum. Thus \(\mathcal K\ne\emptyset\), and \(\mathcal K=\left\{F\le\min_{\mathcal C}F\right\}\) is compact. Finally, since \(\mathcal C\) is an open subset of the manifold \(\Omega^m\times\left(\partial\Omega\right)^n\), every point of \(\mathcal K\) is an interior minimum point of the \(C^1\) function \(F\), hence a critical point.
\end{proof}

\begin{proposition}\label{prop:minimum-stability}
Let \(\mathcal K'\subset\mathcal K\) be nonempty, open and closed in \(\mathcal K\) (for instance, \(\mathcal K'=\mathcal K\), or \(\mathcal K'=\left\{\mathbf Q\right\}\) with \(\mathbf Q\) an isolated point of \(\mathcal K\)). Then the following hold.
\begin{enumerate}
\item[(i)] Every neighborhood \(V\subset\mathcal C\) of \(\mathcal K'\) contains an open set \(U\supset\mathcal K'\) such that \(\overline U\subset V\) is compact and \(\overline U\cap\mathcal K=\mathcal K'\).
\item[(ii)] For every such \(U\), the number \(\delta_U:=\min_{\partial U}F-\min_{\mathcal C}F\) is positive, and every function \(\widetilde F\in C^0\left(\overline U\right)\) with \(\varepsilon:=\sup_{\overline U}\left|\widetilde F-F\right|<\frac{\delta_U}{2}\) attains its minimum over \(\overline U\) only at points of \(U\). Every such minimum point \(\mathbf P\) satisfies \(F\left(\mathbf P\right)\le\min_{\mathcal C}F+2\varepsilon\), and it is a critical point of \(\widetilde F\) if \(\widetilde F\) is differentiable in \(U\).
\end{enumerate}
In particular, \(\mathcal K'\) is a \(C^1\)-stable critical set of \(F\) in the sense of Section~1. In fact, a stronger property holds. For every neighborhood \(V\) of \(\mathcal K'\) there exists \(\varepsilon_V>0\) with the following property: for every \(g\in C^1\left(V\right)\) with \(\sup_V\left|g\right|<\varepsilon_V\), the function \(F+g\) has a local minimum point, hence a critical point, in \(V\). Moreover, every isolated point of \(\mathcal K\) is a \(C^1\)-stable critical point of \(F\).
\end{proposition}
\begin{proof}
(i) The sets \(\mathcal K'\) and \(\mathcal K\setminus\mathcal K'\) are compact and disjoint, and \(\mathcal K'\) has positive distance from the compact set \(\left(\overline\Omega^m\times\left(\partial\Omega\right)^n\right)\setminus\mathcal C\).

Hence, if \(r>0\) is smaller than this distance and than half the distance between \(\mathcal K'\) and \(\mathcal K\setminus\mathcal K'\), the open set \(U:=\left\{\mathbf P\in\mathcal C:\operatorname{dist}\left(\mathbf P,\mathcal K'\right)<r\right\}\) has compact closure \(\overline U\subset\mathcal C\) and satisfies \(\overline U\cap\mathcal K=\mathcal K'\). Moreover, \(\overline U\) is contained in any given neighborhood of \(\mathcal K'\) if \(r\) is small enough.

(ii) Since \(\mathcal K'\subset U\) and \(U\cap\partial U=\emptyset\), we have \(\partial U\cap\mathcal K=\partial U\cap\overline U\cap\mathcal K=\partial U\cap\mathcal K'=\emptyset\). Thus \(F>\min_{\mathcal C}F\) on the compact set \(\partial U\), and \(\delta_U>0\). Let \(\mathbf Q\in\mathcal K'\). Then
\[
\widetilde F\left(\mathbf Q\right)\le\min_{\mathcal C}F+\varepsilon<\min_{\mathcal C}F+\delta_U-\varepsilon=\min_{\partial U}F-\varepsilon\le\min_{\partial U}\widetilde F,
\]
so that the minimum of \(\widetilde F\) over the compact set \(\overline U\) is attained only in \(U\). At any minimum point \(\mathbf P\) we have
\[
F\left(\mathbf P\right)\le\widetilde F\left(\mathbf P\right)+\varepsilon\le\widetilde F\left(\mathbf Q\right)+\varepsilon\le\min_{\mathcal C}F+2\varepsilon,
\]
and \(\nabla\widetilde F\left(\mathbf P\right)=0\) if \(\widetilde F\) is differentiable in \(U\), since \(\mathbf P\) is an interior minimum point.

For the last statements, given a neighborhood \(V\) of \(\mathcal K'\), let \(U\) be given by (i), so that \(\overline U\subset V\), and set \(\varepsilon_V:=\frac{\delta_U}{2}\). Let \(\sup_V\left|g\right|<\varepsilon_V\). Then (ii), applied to \(\widetilde F:=F+g\) on \(\overline U\), gives a minimum point of \(F+g\) over \(\overline U\) lying in the open set \(U\). This is a local minimum point, hence a critical point, of \(F+g\) in \(V\). Since \(\left\|g\right\|_{C^0}\le\left\|g\right\|_{C^1}\), this implies that \(\mathcal K'\) is a \(C^1\)-stable critical set. For an isolated point \(\mathbf Q\) of \(\mathcal K\), we apply this with \(\mathcal K'=\left\{\mathbf Q\right\}\).
\end{proof}

\section{Approximate solutions and energy estimates}

In this section we construct the approximate solutions
\[
u_{\mathbf P,\Lambda}
:=
\sum_{j=1}^{m+n}U_{P_j,\lambda_j},
\]
where the projected bubbles \(U_{P_j,\lambda_j}\) are defined below, and we expand their energy. Since \eqref{main1} and \(J\) are invariant under the addition of constants, we fix the constant by requiring each projected bubble to have zero average:
\[
\int_\Omega U_{P_j,\lambda_j}=0,
\qquad
j=1,\ldots,m+n,
\qquad\text{hence}\qquad
\int_\Omega u_{\mathbf P,\Lambda}=0.
\]
This normalization is used throughout the construction and the finite-dimensional reduction. The solutions described in Theorems~\ref{single} and~\ref{thm1} are obtained at the end of Section~6 by adding a suitable constant.

\subsection{A single boundary bubble}
For \(P\in\partial\Omega\) and \(\lambda>0\), let \(U_{P,\lambda}\) be the solution with zero average of
\begin{align}\label{single-bubble-model}
        \left\{
\begin{matrix}
-\Delta U_{P,\lambda} = \frac{8\lambda^2}{\left(\lambda^2+\left|x-P-c\lambda\nu\left(P\right)\right|^2\right)^2}-m_0 & \text{in } \Omega, \\
\frac{\partial U_{P,\lambda}}{\partial \nu} =\frac{4c\lambda}{\lambda^2+\left|x-P-c\lambda\nu\left(P\right)\right|^2} & \text{on } \partial \Omega,
\end{matrix}
\right.
\end{align}
where \(c=c\left(\rho'\right)\) is the common shape parameter defined in \eqref{eq:final-common-c}. In the rigid coordinates \(x=P+\lambda z\) of Section~2 we have \(\left|x-P-c\lambda\nu\left(P\right)\right|^2=\lambda^2\left(z_1^2+\left(z_2+c\right)^2\right)\), so that the right-hand sides are the volume and boundary densities of the half-plane bubble \eqref{solutionhalf} with \(s=0\). In the rescaled variables \(y=P+\lambda\xi\), these densities become \(F_0\,d\xi\) on \(\Omega_{P,\lambda}\) and \(F_1\,dS'\) on \(\partial\Omega_{P,\lambda}\), where \(dS'\) denotes the arclength measure of \(\partial\Omega_{P,\lambda}\), \(a:=\sqrt{1+c^2}\), and
\[
F_0\left(\xi\right):=\frac8{\left(1+\xi_1^2+\left(\xi_2+c\right)^2\right)^2},\qquad
F_1\left(\xi\right):=\frac{4c}{1+\xi_1^2+\left(\xi_2+c\right)^2}.
\]
The following lemma describes the integrals of a regular function against these densities. It will be used repeatedly.
\begin{lemma}\label{lem:bubble-integrals}
Let \(r>0\) be small. There exists \(C>0\), depending only on \(\Omega\), \(r\) and an upper bound for \(c\), such that, for every \(P\in\partial\Omega\), every small \(\lambda>0\), and every \(g\in L^1\left(\Omega\right)\cap L^1\left(\partial\Omega\right)\) of class \(C^2\) on \(\overline\Omega\cap B_r\left(P\right)\),
\begin{align}
&\left|\int_{\Omega_{P,\lambda}}g\left(P+\lambda\xi\right)F_0\left(\xi\right)\,d\xi-\left[4\pi\left(1-\frac ca\right)-\frac{2\pi}a\kappa\left(P\right)\lambda\right]g\left(P\right)-4\pi\left(a-c\right)\lambda\,\partial_{\mathbf n}g\left(P\right)\right|\le C\lambda^2\left|\log\lambda\right|\,\left\|g\right\|_*,\label{eq:bubble-int-vol}\\
&\left|\int_{\partial\Omega_{P,\lambda}}g\left(P+\lambda\xi\right)F_1\left(\xi\right)\,dS'-\left[\frac{4\pi c}a-\frac{2\pi c^2}a\kappa\left(P\right)\lambda\right]g\left(P\right)-4c\lambda\,\mathrm{p.f.}\!\int_{\partial\Omega}\frac{g\left(y\right)\,dS_y}{\left|y-P\right|^2}\right|\le C\lambda^2\left\|g\right\|_*,\label{eq:bubble-int-bd}
\end{align}
where \(\partial_{\mathbf n}g\left(P\right):=\nabla g\left(P\right)\cdot\mathbf n\left(P\right)\) and
\[
\left\|g\right\|_*:=\left\|g\right\|_{L^1\left(\Omega\right)}+\left\|g\right\|_{L^1\left(\partial\Omega\right)}+\left\|g\right\|_{C^2\left(\overline\Omega\cap B_r\left(P\right)\right)}.
\]
\end{lemma}
\begin{proof}
We use the rigid coordinates centered at \(P\), in which \(\partial\Omega\cap B_r\left(P\right)\) is the graph of \(f_P\left(t\right)=\frac12\kappa\left(P\right)t^2+O\left(\left|t\right|^3\right)\), and we write \(\ell:=\left|y-P\right|\); all the constants \(C\) are as in the statement.

\textit{Volume integral.} Since \(F_0\left(\xi\right)\le\frac{8}{\left|\xi\right|^{4}}\), the region \(\left|\xi\right|\ge \frac{r}{\lambda}\) contributes at most \(C\lambda^2\left\|g\right\|_{L^1\left(\Omega\right)}\). In \(B_{\frac{r}{\lambda}}\) we insert
\[
g\left(P+\lambda\xi\right)=g\left(P\right)+\lambda\left(\xi_1\partial_{\mathbf t}g\left(P\right)+\xi_2\partial_{\mathbf n}g\left(P\right)\right)+O\left(\lambda^2\left|\xi\right|^2\right)\left\|g\right\|_*;
\]
the remainder contributes \(O\left(\lambda^2\left|\log\lambda\right|\right)\left\|g\right\|_*\), because \(\int_{B_{\frac{r}{\lambda}}}\left|\xi\right|^2F_0\,d\xi\le C\left|\log\lambda\right|\). Inside \(B_{\frac{r}{\lambda}}\), the set \(\Omega_{P,\lambda}\) differs from \(\mathbb R^2_+\) by the region \(A_\lambda\) between the \(\xi_1\)-axis and the graph of
\[
f_\lambda\left(s\right):=\frac{f_P\left(\lambda s\right)}{\lambda}=\frac12\kappa\left(P\right)\lambda s^2+O\left(\lambda^2\left|s\right|^3\right),
\]
counted with the sign of \(f_\lambda\). Since \(\left|\partial_{\xi_2}F_0\left(\xi\right)\right|\le \frac{C\left(1+\left|\xi_2\right|\right)}{\left(1+\left|\xi\right|\right)^{6}}\), and since the odd part of \(f_\lambda\) does not contribute to the symmetric integral, we obtain
\[
\int_{\Omega_{P,\lambda}\cap B_{\frac{r}{\lambda}}}F_0\,d\xi
=\int_{\mathbb R^2_+}F_0\,d\xi-\int_{\mathbb R}F_0\left(s,0\right)\,\frac{\kappa\left(P\right)\lambda s^2}{2}\,ds+O\left(\lambda^2\right)
=4\pi\left(1-\frac ca\right)-\frac{2\pi}a\kappa\left(P\right)\lambda+O\left(\lambda^2\right),
\]
where we used \eqref{eq:half-masses} and
\[
\int_{\mathbb R}s^2F_0\left(s,0\right)\,ds=8\int_{\mathbb R}\frac{s^2\,ds}{\left(a^2+s^2\right)^2}=\frac{4\pi}a.
\]
In the same way,
\begin{equation}\label{eq:single-source-coordinate-integrals}
\int_{\Omega_{P,\lambda}\cap B_{\frac{r}{\lambda}}}\xi_1F_0\,d\xi=O\left(\lambda\right),\qquad
\int_{\Omega_{P,\lambda}\cap B_{\frac{r}{\lambda}}}\xi_2F_0\,d\xi=4\pi\left(a-c\right)+O\left(\lambda\right),
\end{equation}
because \(\int_{\mathbb R^2_+\cap B_{\frac{r}{\lambda}}}\xi_1F_0\,d\xi=0\), only the odd part of \(f_\lambda\) contributes to the integral of \(\xi_1F_0\) over \(A_\lambda\), \(\left|\xi_2\right|\le C\lambda\xi_1^2\) on \(A_\lambda\), and
\[
\int_{\mathbb R^2_+}\xi_2F_0\,d\xi=4\pi\int_c^\infty\frac{b-c}{\left(1+b^2\right)^{\frac{3}{2}}}\,db=4\pi\left(a-c\right)
\]
(integrate first in \(\xi_1\) and then substitute \(b=\xi_2+c\)). These identities give \eqref{eq:bubble-int-vol}.

\textit{Boundary integral.} In the original variables, the integral in \eqref{eq:bubble-int-bd} is \(\int_{\partial\Omega}g\,k_\lambda\,dS\), where \(k_\lambda\left(y\right):=\frac{4c\lambda}{\lambda^2+\left|y-P-c\lambda\nu\left(P\right)\right|^2}\). Since \(\nu\left(P\right)=-\mathbf n\left(P\right)\), for \(y=\left(y_1,f_P\left(y_1\right)\right)\in\partial\Omega\cap B_r\left(P\right)\) we have
\begin{equation}\label{eq:k-lambda}
\lambda^2+\left|y-P-c\lambda\nu\left(P\right)\right|^2=a^2\lambda^2+\ell^2+2c\lambda f_P\left(y_1\right),
\end{equation}
and therefore
\begin{equation}\label{eq:k-lambda-diff}
\left|k_\lambda-\frac{4c\lambda}{\ell^{2}}\right|\le C\left(\frac{\lambda^3}{\ell^2\left(\lambda^2+\ell^2\right)}+\frac{\lambda^2}{\lambda^2+\ell^2}\right)\ \text{ on }\partial\Omega\cap B_r\left(P\right),\qquad
\left|k_\lambda-\frac{4c\lambda}{\ell^{2}}\right|\le C\lambda^2\ \text{ on }\partial\Omega\setminus B_r\left(P\right).
\end{equation}
We first take \(g\equiv1\). By \eqref{eq:pf},
\[
\int_{\partial\Omega}k_\lambda\,dS-4c\lambda\mathcal G_0\left[\partial\Omega,P\right]=\lim_{\varepsilon\to0^+}\left[\int_{\partial\Omega}k_\lambda\,dS-4c\lambda\int_{\partial\Omega\setminus B_\varepsilon\left(P\right)}\frac{dS}{\ell^2}+\frac{8c\lambda}\varepsilon\right].
\]
By \eqref{eq:k-lambda-diff}, the part of \(\partial\Omega\) outside \(B_r\left(P\right)\) contributes \(O\left(\lambda^2\right)\). Inside \(B_r\left(P\right)\), by \eqref{eq:k-lambda},
\[
k_\lambda=\frac{4c\lambda}{a^2\lambda^2+\ell^2}-\frac{8c^2\lambda^2f_P\left(y_1\right)}{\left(a^2\lambda^2+\ell^2\right)\left(a^2\lambda^2+\ell^2+2c\lambda f_P\left(y_1\right)\right)}.
\]
Since \(dS=\left(1+O\left(y_1^2\right)\right)\,dy_1\), \(\ell^2=y_1^2\left(1+O\left(y_1^2\right)\right)\), and the odd part of \(f_P\) does not contribute to the symmetric integral, the second term contributes
\[
-4c^2\kappa\left(P\right)\lambda^2\int_{\mathbb R}\frac{y_1^2}{\left(a^2\lambda^2+y_1^2\right)^{2}}\,dy_1+O\left(\lambda^2\right)=-\frac{2\pi c^2}a\kappa\left(P\right)\lambda+O\left(\lambda^2\right).
\]
For the first term, we parametrize each of the two arcs of \(\partial\Omega\cap B_r\left(P\right)\setminus\left\{P\right\}\) by \(\ell\in\left(0,r\right)\), so that \(dS=\left(1+O\left(\ell^2\right)\right)\,d\ell\), and we obtain
\[
8c\lambda\left[\int_0^r\frac{d\ell}{a^2\lambda^2+\ell^2}-\int_\varepsilon^r\frac{d\ell}{\ell^2}+\frac1\varepsilon\right]+O\left(\lambda^2\right)
=\frac{8c}a\arctan\frac r{a\lambda}+\frac{8c\lambda}r+O\left(\lambda^2\right)=\frac{4\pi c}a+O\left(\lambda^2\right).
\]
Hence
\begin{equation}\label{eq:m-lambda}
\int_{\partial\Omega}k_\lambda\,dS=\frac{4\pi c}a-\frac{2\pi c^2}a\kappa\left(P\right)\lambda+4c\lambda\mathcal G_0\left[\partial\Omega,P\right]+O\left(\lambda^2\right).
\end{equation}
For a general \(g\), we write \(g\left(y\right)=g\left(P\right)+y_1\partial_{\mathbf t}g\left(P\right)+g_2\left(y\right)\) on \(\partial\Omega\cap B_r\left(P\right)\), with \(\left|g_2\left(y\right)\right|\le C\left\|g\right\|_*\ell^2\), and we split \(\mathrm{p.f.}\int_{\partial\Omega}\frac{g}{\ell^{2}}\,dS\) accordingly, the finite part of the linear term being a principal value.

The constant term is given by \eqref{eq:m-lambda}. By \eqref{eq:k-lambda-diff}, the contributions of \(g_2\) and of \(\partial\Omega\setminus B_r\left(P\right)\) to
\[
\int_{\partial\Omega} g\,k_\lambda\,dS-4c\lambda\,\mathrm{p.f.}\int_{\partial\Omega} \frac{g}{\ell^{2}}\,dS
\]
are \(O\left(\lambda^2\right)\left\|g\right\|_*\). Finally, the function \(y_1\left(k_\lambda-\frac{4c\lambda}{\ell^{2}}\right)\frac{dS}{dy_1}\) is odd in \(y_1\), up to terms coming from the odd part of \(f_P\), whose integral is \(O\left(\lambda^2\right)\). Hence the linear term contributes \(O\left(\lambda^2\right)\left\|g\right\|_*\) as well. This proves \eqref{eq:bubble-int-bd}.
\end{proof}

The constant \(m_0\) is determined by the compatibility condition of the Neumann problem:
\begin{align*}
    m_0\left|\Omega\right|
    =&\int_\Omega \frac{8\lambda^2}{\left(\lambda^2+\left|x-P-c\lambda\nu\left(P\right)\right|^2\right)^2}\,dx
    +\int_{\partial\Omega} \frac{4c\lambda}{\lambda^2+\left|x-P-c\lambda\nu\left(P\right)\right|^2}\,dS\\
    =&4\pi-2\pi\sqrt{1+c^2}\kappa\left(P\right)\lambda+4c\mathcal{G}_0\left[\partial\Omega,P\right]\lambda+O\left(\lambda^2\right),
\end{align*}
where we used the expansions
\begin{equation}\label{eq:single-boundary-source-integral}
\int_{\partial\Omega_{P,\lambda}}\frac{4c}{1+\xi_1^2+\left(\xi_2+c\right)^2}\,dS'=\frac{4\pi c}{\sqrt{1+c^2}}-\frac{2\pi c^2}{\sqrt{1+c^2}}\kappa\left(P\right)\lambda+4c\mathcal{G}_0\left[\partial\Omega,P\right]\lambda+O\left(\lambda^{2}\right)
\end{equation}
and
\begin{equation}\label{eq:single-volume-source-integral}
\int_{\Omega_{P,\lambda}}\frac{8}{\left(1+\xi_1^2+\left(\xi_2+c\right)^2\right)^2}\,d\xi
   =4\pi\left(1-\frac{c}{\sqrt{1+c^2}}\right)
   -\frac{2\pi}{\sqrt{1+c^2}}\kappa\left(P\right)\lambda
   +O\left(\lambda^2\right),
\end{equation}
which are the case \(g\equiv1\) of Lemma~\ref{lem:bubble-integrals}. For \(g\equiv1\) the proof gives the error \(O\left(\lambda^2\right)\), and
\[
\mathrm{p.f.}\int_{\partial\Omega}\frac{1}{\left|y-P\right|^{2}}\,dS_y=\mathcal G_0\left[\partial\Omega,P\right].
\]
The leading terms are twice the masses in \eqref{eq:half-masses}.

We first compute the expansion of \(U_{P,\lambda}\). Let
\[
E_{ren}\left(z\right):=\sqrt{1+c^2}\,\kappa\left(P\right)\log\frac{z_1^2+\left(z_2+\sqrt{1+c^2}\right)^2}{1+c^2}.
\]
\begin{proposition}
\label{prop:single-bubble}
For \(x=P+\lambda z\in\Omega\cap B_r\left(P\right)\) we have
\begin{align}\label{uplambda1}
U_{P,\lambda}\left(P+\lambda z\right)
    =&-4\log\lambda+4\pi R_b\left(P+\lambda z,P\right)
    +2\sqrt{1+c^2}\kappa\left(P\right)\lambda\log\lambda
    -2\pi\sqrt{1+c^2}R_b\left(P,P\right)\kappa\left(P\right)\lambda\notag\\
    &
    +2\left(\sqrt{1+c^2}\log\sqrt{1+c^2}+c\right)\kappa\left(P\right)\lambda
    +4c\,\mathcal{G}\left[\partial\Omega,P\right]\lambda
    -2\log\left(1+z_1^2+\left(z_2+c\right)^2\right)
    \notag \\
    &
    +\lambda E_{ren}\left(z\right)
    -2\kappa\left(P\right)\lambda z_2
    +O_r\left(\lambda^2\left|z\right|^2\right)+O_r\left(\lambda^{2}\left|\log\lambda\right|\right),
\end{align}
while, for \(x\in\Omega\setminus B_r\left(P\right)\),
\begin{align}\label{uplambda2}
    U_{P,\lambda}\left(x\right)=4\pi G\left(x,P\right)-2\pi\sqrt{1+c^2}\kappa\left(P\right)G\left(x,P\right)\lambda+4c\,\mathcal{G}\left[\partial\Omega,P\right]\left(x\right)\lambda+O\left(\lambda^{2}\left|\log\lambda\right|\right).
\end{align}
Moreover, for \(x=P+\lambda z\in\partial\Omega\cap B_r\left(P\right)\) we have
\begin{equation}\label{uplambda-bd}
\begin{split}
U_{P,\lambda}\left(P+\lambda z\right)
={}&-4\log\lambda+4\pi R_b\left(P+\lambda z,P\right)
+2\sqrt{1+c^2}\kappa\left(P\right)\lambda\log\lambda
-2\pi\sqrt{1+c^2}R_b\left(P,P\right)\kappa\left(P\right)\lambda\\
&+2\left(\sqrt{1+c^2}\log\sqrt{1+c^2}+c\right)\kappa\left(P\right)\lambda
+4c\,\mathcal{G}\left[\partial\Omega,P\right]\lambda
-2\log\left(1+z_1^2+\left(z_2+c\right)^2\right)\\
&+\lambda E_{ren}\left(z\right)
+O_r\left(\lambda^{2}\left(1+\left|z\right|\right)\left|\log\lambda\right|\right).
\end{split}
\end{equation}
\end{proposition}
\begin{proof}
Since \(\int_\Omega U_{P,\lambda}=0\) and \(\int_\Omega G\left(x,y\right)\,dy=0\), Green's representation formula gives
\begin{align}\label{singlebubble}
    U_{P,\lambda}\left(x\right)=\int_\Omega G\left(x,y\right)\frac{8\lambda^2\,dy}{\left(\lambda^2+\left|y-P-c\lambda\nu\left(P\right)\right|^2\right)^2}
    +\int_{\partial\Omega}G\left(x,y\right)\frac{4c\lambda\,dS_y}{\lambda^2+\left|y-P-c\lambda\nu\left(P\right)\right|^2},
\end{align}
the constant \(m_0\) giving no contribution.
Put \(x=P+\lambda z\) and \(y=P+\lambda\xi\), so that the two integrals in \eqref{singlebubble} become the integrals of \(G\left(x,P+\lambda\xi\right)\) against \(F_0\,d\xi\) on \(\Omega_{P,\lambda}\) and against \(F_1\,dS'\) on \(\partial\Omega_{P,\lambda}\).

Let \(z'\) be the rescaled reflection of \(x\), defined by \(\widetilde x=P+\lambda z'\). By \eqref{grb},
\[
G\left(x,P+\lambda\xi\right)=G_{ren}\left(z,\xi\right)-\frac1\pi\log\left(\lambda\left|\xi\right|\right)+R_b\left(x,P+\lambda\xi\right),\qquad
G_{ren}\left(z,\xi\right):=\frac1{2\pi}\log\frac{\left|\xi\right|^2}{\left|z-\xi\right|\,\left|z'-\xi\right|},
\]
and accordingly \(U_{P,\lambda}\left(P+\lambda z\right)=I_1+I_2+I_3\), where
\begin{align*}
I_1&:=\int_{\Omega_{P,\lambda}}G_{ren}\left(z,\xi\right)F_0\left(\xi\right)\,d\xi+\int_{\partial\Omega_{P,\lambda}}G_{ren}\left(z,\xi\right)F_1\left(\xi\right)\,dS',\\
I_2&:=-\frac1\pi\left(
 \int_{\Omega_{P,\lambda}}\log\left(\lambda\left|\xi\right|\right)F_0\left(\xi\right)\,d\xi
 +\int_{\partial\Omega_{P,\lambda}}\log\left(\lambda\left|\xi\right|\right)F_1\left(\xi\right)\,dS'\right),\\
I_3&:=\int_{\Omega_{P,\lambda}}R_b\left(x,P+\lambda\xi\right)F_0\left(\xi\right)\,d\xi
 +\int_{\partial\Omega_{P,\lambda}}R_b\left(x,P+\lambda\xi\right)F_1\left(\xi\right)\,dS'.
\end{align*}
For a flat boundary (formally \(\lambda=0\)), \(z'=\left(z_1,-z_2\right)\) and \(I_1\) is the potential of the half-plane bubble, normalized so that it vanishes at \(z=0\). Expanding the boundary graph and the reflected point to first order in \(\lambda\) gives
\begin{align}\label{ez}
    I_1=2\log\frac{1}{1+z_1^2+\left(z_2+c\right)^2}+2\log\left(1+c^2\right)+\lambda E\left(z\right)
    +O_r\left(\lambda^2\left|z\right|^2\right)+O_r\left(\lambda^2\left|\log\lambda\right|\right) \qquad\text{for } \lambda\left|z\right|\le r,
\end{align}
where \(E\left(z\right)=\left.\partial_\lambda I_1\right|_{\lambda=0}=E_{ren}\left(z\right)-2\kappa\left(P\right)z_2\); this explicit expression is proved in Lemma~\ref{lem:E-explicit} in the Appendix.

For the other two terms, an explicit evaluation of the integrals gives
\begin{align*}
I_2={}&-4\log\lambda-2\log a^2
 +2a\kappa\left(P\right)\lambda\log\lambda
 +2a\left(1+\log a\right)\kappa\left(P\right)\lambda\\
&-\frac{4c}{\pi}\mathcal G_1\left[\partial\Omega,P\right]\lambda
 +O\left(\lambda^2\left|\log\lambda\right|\right),\\
I_3={}&4\pi R_b\left(P+\lambda z,P\right)
 -2\pi a\kappa\left(P\right)R_b\left(P,P\right)\lambda
 +4c\lambda\mathcal R\left[\partial\Omega,P\right]\\
&+4\pi\left(a-c\right)\,\partial_{y_2}R_b\left(P,P\right)\lambda
 +O_r\left(\lambda^2\left|z\right|^2\right)+O_r\left(\lambda^2\left|\log\lambda\right|\right),
\end{align*}
where \(\partial_{y_2}R_b\left(P,P\right):=\nabla_2R_b\left(P,P\right)\cdot\mathbf n\left(P\right)\). Let us explain these expansions. Concerning \(I_2\), we use the elementary identities
\begin{equation}\label{eq:log-identities}
\int_{\mathbb R}\frac{\log\left|s\right|}{a^2+s^2}\,ds=\frac\pi a\log a,\qquad
\int_{\mathbb R}\frac{s^2\log\left|s\right|}{\left(a^2+s^2\right)^2}\,ds=\frac{\pi}{2a}\left(1+\log a\right),
\end{equation}
the second of which follows from the first by differentiation with respect to \(a\), and
\begin{equation}\label{eq:log-moment}
\int_{\mathbb R^2_+}\log\left|\xi\right|\,F_0\left(\xi\right)\,d\xi=4\pi\left(1-\frac ca\right)\log a.
\end{equation}
To prove \eqref{eq:log-moment}, let \(w\left(\xi\right):=2\log\frac{2}{1+\xi_1^2+\left(\xi_2+c\right)^2}\), so that \(-\Delta w=F_0\) in \(\mathbb R^2_+\) and \(\partial_\nu w=F_1\) on \(\partial\mathbb R^2_+\). The function \(\log\left|\xi\right|\) is harmonic in \(\mathbb R^2_+\) and has zero normal derivative on \(\partial\mathbb R^2_+\setminus\left\{0\right\}\).

Applying Green's formula to \(w\) and \(\log\left|\xi\right|\) in \(\mathbb R^2_+\cap\left(B_R\setminus\overline{B_\delta}\right)\) and letting \(\delta\to0\) and \(R\to\infty\), we obtain
\[
\int_{\mathbb R^2_+}\log\left|\xi\right|\,F_0\,d\xi+\int_{\mathbb R}\log\left|s\right|\,F_1\left(s,0\right)\,ds=2\pi\log2-\pi w\left(0\right)=4\pi\log a,
\]
where the two terms in the middle come from the half circles of radius \(R\) and \(\delta\), respectively; since \(\int_{\mathbb R}\log\left|s\right|\,F_1\left(s,0\right)\,ds=\frac{4\pi c}a\log a\) by \eqref{eq:log-identities}, \eqref{eq:log-moment} follows. Comparing \(\Omega_{P,\lambda}\) with \(\mathbb R^2_+\) as in the proof of Lemma~\ref{lem:bubble-integrals}, we find
\[
\int_{\Omega_{P,\lambda}}\log\left|\xi\right|\,F_0\,d\xi=4\pi\left(1-\frac ca\right)\log a-\frac{2\pi}a\left(1+\log a\right)\kappa\left(P\right)\lambda+O\left(\lambda^2\left|\log\lambda\right|\right),
\]
the region between \(\partial\Omega_{P,\lambda}\) and the \(\xi_1\)-axis contributing
\[
-4\kappa\left(P\right)\lambda\int_{\mathbb R}\frac{s^2\log\left|s\right|}{\left(a^2+s^2\right)^{2}}\,ds.
\]
The boundary part of \(I_2\) is given by
\begin{equation}\label{eq:single-boundary-log-integral}
\begin{aligned}
\int_{\partial\Omega_{P,\lambda}}\log\left|\xi\right|F_1\left(\xi\right)\,dS'
={}&\frac{4\pi c}a\log a
 -\frac{2\pi c^2}a\left(1+\log a\right)\kappa\left(P\right)\lambda\\
&+4c\lambda\left(\mathcal G_1\left[\partial\Omega,P\right]
 -\mathcal G_0\left[\partial\Omega,P\right]\log\lambda\right)
 +O\left(\lambda^2\left|\log\lambda\right|\right).
\end{aligned}
\end{equation}
which is proved as \eqref{eq:m-lambda}, with the additional weight \(\log\left|\xi\right|\): by \eqref{eq:log-identities}, this weight turns the curvature term into \(-\frac{2\pi c^2}a\left(1+\log a\right)\kappa\left(P\right)\lambda\), and the finite part, now taken with the logarithmic weight, produces \(4c\lambda\left(\mathcal G_1\left[\partial\Omega,P\right]-\mathcal G_0\left[\partial\Omega,P\right]\log\lambda\right)\).

The two terms \(\pm\frac{4c}{\pi}\mathcal G_0\left[\partial\Omega,P\right]\lambda\log\lambda\), coming from \eqref{eq:single-boundary-source-integral} and from \eqref{eq:single-boundary-log-integral}, cancel in \(I_2\).
Finally, we apply Lemma~\ref{lem:bubble-integrals} to \(g:=R_b\left(x,\cdot\right)\), whose norm \(\left\|g\right\|_*\) is bounded uniformly in \(x\in\overline\Omega\cap B_r\left(P\right)\) by Lemma~\ref{lem:smooth-reflection}. In the terms of order \(\lambda\) we may replace \(R_b\left(x,P\right)\) and \(\partial_{y_2}R_b\left(x,P\right)\) by their values at \(x=P\), with an error \(O\left(\lambda^2\left|z\right|\right)\). Moreover, since \(R_b\) is of class \(C^4\) and symmetric on \(\partial\Omega\times\partial\Omega\),
\[
\mathrm{p.f.}\int_{\partial\Omega}\frac{R_b\left(x,y\right)}{\left|y-P\right|^{2}}\,dS_y=\mathcal R\left[\partial\Omega,P\right]+O\left(\lambda\left|z\right|\right).
\]
This gives the expansion of \(I_3\).
Adding \(I_1\), \(I_2\) and \(I_3\), we obtain \eqref{uplambda1}: indeed, \(2\log\left(1+c^2\right)-2\log a^2=0\). By Lemma~\ref{rbp}, \(\partial_{y_2}R_b\left(P,P\right)=-\frac{\kappa\left(P\right)}{2\pi}\), so that \(2a\left(1+\log a\right)-2\left(a-c\right)=2\left(a\log a+c\right)\). Finally, \(-\frac1\pi\mathcal G_1\left[\partial\Omega,P\right]+\mathcal R\left[\partial\Omega,P\right]=\mathcal G\left[\partial\Omega,P\right]\) by \eqref{eq:G-identity}.

For \(x\notin B_r\left(P\right)\), we apply Lemma~\ref{lem:bubble-integrals}, with \(\frac{r}{2}\) in place of \(r\), to \(g:=G\left(x,\cdot\right)\), which is smooth on \(\overline\Omega\cap B_{\frac{r}{2}}\left(P\right)\), uniformly in \(x\), and satisfies \(\partial_{\mathbf n}g\left(P\right)=0\). Therefore
\begin{align*}
\int_{\Omega_{P,\lambda}}G\left(x,P+\lambda\xi\right)F_0\left(\xi\right)\,d\xi
 &=\left[4\pi\left(1-\frac ca\right)-\frac{2\pi}a\kappa\left(P\right)\lambda\right]G\left(x,P\right)
 +O\left(\lambda^2\left|\log\lambda\right|\right),\\
\int_{\partial\Omega_{P,\lambda}}G\left(x,P+\lambda\xi\right)F_1\left(\xi\right)\,dS'
 &=\left[\frac{4\pi c}a-\frac{2\pi c^2}a\kappa\left(P\right)\lambda\right]G\left(x,P\right)
 +4c\lambda\mathcal G\left[\partial\Omega,P\right]\left(x\right)+O\left(\lambda^2\left|\log\lambda\right|\right),
\end{align*}
since
\[
\mathcal G\left[\partial\Omega,P\right]\left(x\right)=\mathrm{p.f.}\int_{\partial\Omega}\frac{G\left(x,y\right)}{\left|y-P\right|^{2}}\,dS_y.
\]
The sum of these two expansions is \eqref{uplambda2}.

It remains to prove \eqref{uplambda-bd}. On \(\partial\Omega\) we have \(z_2=O\left(\lambda\left|z\right|^2\right)\), so that the term \(-2\kappa\left(P\right)\lambda z_2\) in \eqref{uplambda1} is of the same order as the remainder \(O_r\left(\lambda^2\left|z\right|^2\right)\), and \eqref{uplambda1} is not precise enough for the boundary integrals of Proposition~\ref{prop:single-energy}. We therefore argue directly. Consider the function
\[
U_{P,\lambda}\left(y\right)-2\log\frac{2\lambda}{\lambda^2+\left|y-P-c\lambda\nu\left(P\right)\right|^2}-4\pi G\left(y,P\right)-4\log\left|y-P\right|,\qquad y\in\overline\Omega\setminus\left\{P\right\}.
\]
Since \(-\Delta\left(2\log\frac{2\lambda}{\lambda^2+\left|y-P-c\lambda\nu\left(P\right)\right|^2}\right)=\frac{8\lambda^2}{\left(\lambda^2+\left|y-P-c\lambda\nu\left(P\right)\right|^2\right)^2}\), its Laplacian is constant in \(\Omega\). By \eqref{grb},
\[
4\pi G\left(y,P\right)+4\log\left|y-P\right|=2\log\frac{\left|y-P\right|}{\left|\widetilde y-P\right|}+4\pi R_b\left(y,P\right),
\]
which is Lipschitz near \(P\) by \eqref{eq:reflection-expansion}, and which equals \(4\pi R_b\left(y,P\right)\) for \(y\in\partial\Omega\), since \(\widetilde y=y\) there. Moreover, \(\partial_\nu G\left(\cdot,P\right)=0\) on \(\partial\Omega\setminus\left\{P\right\}\), and \(\partial_\nu U_{P,\lambda}\) is given by \eqref{single-bubble-model}. Hence, applying Green's representation formula in \(\Omega\setminus B_\varepsilon\left(P\right)\) and letting \(\varepsilon\to0\), we obtain, for \(x\in\partial\Omega\),
\begin{equation}\label{eq:U-boundary-repr}
\begin{split}
U_{P,\lambda}\left(x\right)={}&2\log\frac{2\lambda}{\lambda^2+\left|x-P-c\lambda\nu\left(P\right)\right|^2}+4\pi R_b\left(x,P\right)+C_\lambda\\
&-\int_{\partial\Omega}G\left(x,y\right)\left[\frac{\partial}{\partial\nu_y}\left(4\log\left|y-P\right|-2\log\left(\lambda^2+\left|y-P-c\lambda\nu\left(P\right)\right|^2\right)\right)\right.\\
&\hspace{55mm}\left.-\frac{4c\lambda}{\lambda^2+\left|y-P-c\lambda\nu\left(P\right)\right|^2}\right]dS_y,
\end{split}
\end{equation}
where \(C_\lambda\) does not depend on \(x\).

We compute the function in square brackets. In the rigid coordinates centered at \(P\), let \(y=P+\left(s,f_P\left(s\right)\right)\) with \(\left|s\right|<r\). Then \(\nu\left(y\right)=\frac{\left(f_P'\left(s\right),-1\right)}{\sqrt{1+f_P'\left(s\right)^2}}\) and \(y-P-c\lambda\nu\left(P\right)=\left(s,f_P\left(s\right)+c\lambda\right)\), and a direct computation shows that the function in square brackets equals
\[
\begin{split}
&\frac{4\left(f_P\left(s\right)-sf_P'\left(s\right)\right)}{\sqrt{1+f_P'\left(s\right)^2}}\left(\frac{1}{\lambda^2+s^2+\left(f_P\left(s\right)+c\lambda\right)^2}-\frac{1}{s^2+f_P\left(s\right)^2}\right)\\
&\qquad+\frac{4c\lambda}{\lambda^2+s^2+\left(f_P\left(s\right)+c\lambda\right)^2}\left(\frac{1}{\sqrt{1+f_P'\left(s\right)^2}}-1\right).
\end{split}
\]
Since \(f_P\left(s\right)-sf_P'\left(s\right)=-\frac12\kappa\left(P\right)s^2+O\left(\left|s\right|^3\right)\) and \(\lambda^2+s^2+\left(f_P\left(s\right)+c\lambda\right)^2=\left(1+c^2\right)\lambda^2+s^2+O\left(\lambda s^2+s^4\right)\), it equals
\begin{equation}\label{eq:bracket-expansion}
\frac{2\left(1+c^2\right)\kappa\left(P\right)\lambda^2}{\left(1+c^2\right)\lambda^2+s^2}+O\left(\lambda\right),
\end{equation}
because all the remaining terms are bounded by \(\frac{C\left(\lambda^3+\lambda^2\left|s\right|+\lambda s^2\right)}{\lambda^2+s^2}\le C\lambda\). On the rest of \(\partial\Omega\) the function in square brackets is \(O\left(\lambda\right)\), because there \(\left|y-P\right|\) is bounded from below, so that the gradient of \(4\log\left|y-P\right|-2\log\left(\lambda^2+\left|y-P-c\lambda\nu\left(P\right)\right|^2\right)\) is \(O\left(\lambda\right)\).

Now let \(x=P+\lambda z\in\partial\Omega\cap B_r\left(P\right)\), and let \(d:=\left|x-P\right|=\lambda\left|z\right|\). By \eqref{eq:G-boundary} and the smoothness of \(R_b\) on \(\partial\Omega\times\partial\Omega\),
\begin{equation}\label{eq:G-difference}
\int_{\partial\Omega}\left|G\left(x,y\right)-G\left(P,y\right)\right|dS_y\le Cd\left(1+\left|\log d\right|\right)\le C\lambda\left(1+\left|z\right|\right)\left|\log\lambda\right|.
\end{equation}
Indeed, on the arc \(\left|y-P\right|<2d\) both logarithms are integrable, with integrals bounded by \(Cd\left(1+\left|\log d\right|\right)\), while for \(\left|y-P\right|\ge2d\) we have \(\left|\log\frac{\left|y-P\right|}{\left|y-x\right|}\right|\le\frac{Cd}{\left|y-P\right|}\). We subtract \eqref{eq:U-boundary-repr} at \(P\) from \eqref{eq:U-boundary-repr} at \(x\). By \eqref{eq:bracket-expansion} and \eqref{eq:G-difference}, the term \(O\left(\lambda\right)\) in \eqref{eq:bracket-expansion} and the function in square brackets on the rest of \(\partial\Omega\) contribute \(O\left(\lambda^2\left(1+\left|z\right|\right)\left|\log\lambda\right|\right)\). Since \(\left|R_b\left(x,y\right)-R_b\left(P,y\right)\right|\le Cd\) and the integral of the leading term in \eqref{eq:bracket-expansion} is \(O\left(\lambda\right)\), the regular part of \(G\) contributes \(O\left(\lambda d\right)=O\left(\lambda^2\left|z\right|\right)\). For the logarithmic part we use the rescaled variables \(y=P+\lambda\left(\sigma,\frac{f_P\left(\lambda\sigma\right)}{\lambda}\right)\). Since \(z_2=\frac{f_P\left(\lambda z_1\right)}{\lambda}\),
\[
\log\frac{\left|y-P\right|}{\left|y-x\right|}=\log\frac{\left|\sigma\right|}{\left|z_1-\sigma\right|}+O\left(\lambda^2\left(\sigma^2+z_1^2\right)\right),\qquad
dS_y=\lambda\left(1+O\left(\lambda^2\sigma^2\right)\right)d\sigma,
\]
because \(\left|f_P\left(\lambda\sigma\right)\right|\le C\lambda^2\sigma^2\) and \(\left|f_P\left(\lambda\sigma\right)-f_P\left(\lambda z_1\right)\right|\le C\lambda^2\left(\left|\sigma\right|+\left|z_1\right|\right)\left|\sigma-z_1\right|\). Using also \(\lambda\left|z_1\right|\le r\), we find that the logarithmic part equals
\[
\begin{split}
&-\frac{2\left(1+c^2\right)\kappa\left(P\right)\lambda}{\pi}\int_{\mathbb R}\log\frac{\left|\sigma\right|}{\left|z_1-\sigma\right|}\,\frac{d\sigma}{1+c^2+\sigma^2}+O\left(\lambda^2\left(1+\left|z\right|\right)\right)\\
&\qquad=\sqrt{1+c^2}\,\kappa\left(P\right)\lambda\log\frac{z_1^2+1+c^2}{1+c^2}+O\left(\lambda^2\left(1+\left|z\right|\right)\right),
\end{split}
\]
where the integral over \(\left|\sigma\right|>\frac r\lambda\) has been added with an error \(O\left(\lambda^2\right)\), and we used
\[
\int_{\mathbb R}\log\left|z_1-\sigma\right|\frac{d\sigma}{1+c^2+\sigma^2}=\frac{\pi}{2\sqrt{1+c^2}}\log\left(z_1^2+1+c^2\right),
\]
which follows from the Poisson formula for the harmonic function \(w\mapsto\log\left|z_1-w\right|\) in the upper half-plane, evaluated at \(w=\mathbf i\sqrt{1+c^2}\). The right-hand side above is \(\lambda E_{ren}\left(z_1,0\right)\), and \(\lambda\left|E_{ren}\left(z\right)-E_{ren}\left(z_1,0\right)\right|\le C\lambda\frac{\left|z_2\right|}{1+\left|z_1\right|}\le C\lambda^2\left|z\right|\). Finally,
\[
2\log\frac{2\lambda}{\lambda^2+\left|x-P-c\lambda\nu\left(P\right)\right|^2}-2\log\frac{2\lambda}{\lambda^2+c^2\lambda^2}=-2\log\frac{1+z_1^2+\left(z_2+c\right)^2}{1+c^2}.
\]
Collecting these estimates, we obtain
\[
\begin{split}
U_{P,\lambda}\left(P+\lambda z\right)-U_{P,\lambda}\left(P\right)
={}&-2\log\frac{1+z_1^2+\left(z_2+c\right)^2}{1+c^2}+4\pi\left(R_b\left(P+\lambda z,P\right)-R_b\left(P,P\right)\right)\\
&+\lambda E_{ren}\left(z\right)+O_r\left(\lambda^2\left(1+\left|z\right|\right)\left|\log\lambda\right|\right).
\end{split}
\]
Since \(E_{ren}\left(0\right)=0\), \eqref{uplambda1} with \(z=0\) gives \(U_{P,\lambda}\left(P\right)\), and \eqref{uplambda-bd} follows.
\end{proof}

The following integral will be used repeatedly in the energy expansions.
\begin{lemma}\label{lem:single-Eren-integral}
    We have
    \begin{align*}
        \int_{\mathbb{R}^2_+}\frac{8E_{ren}\left(z\right)}{\left(1+z_1^2+\left(z_2+c\right)^2\right)^2}\,dz=8\pi \left(\sqrt{1+c^2}-c\right)\kappa\left(P\right)\log2.
    \end{align*}
\end{lemma}
\begin{proof}
Set \(a=\sqrt{1+c^2}\) and
\(w_0:=2\log\left(1+z_1^2+\left(z_2+c\right)^2\right)\), so that \(E_{ren}=a\kappa\left(P\right)\log\left(\frac{z_1^2+\left(z_2+a\right)^2}{a^2}\right)\).
Since \(\Delta w_0=\frac{8}{\left(1+z_1^2+\left(z_2+c\right)^2\right)^2}\) and \(\Delta E_{ren}=0\) in \(\mathbb R^2_+\) (the singularity of \(E_{ren}\) is at \(\left(0,-a\right)\)),
Green's formula on \(B_R^+:=B_R\cap\mathbb R^2_+\) gives
\[
\int_{B_R^+}E_{ren}\Delta w_0
 =\int_{\partial B_R^+}\left(E_{ren}\partial_\nu w_0-w_0\partial_\nu E_{ren}\right).
\]
On \(\left\{z_2=0\right\}\), whose outward normal is \(-e_2\), we have
\[
\partial_\nu w_0=-\frac{4c}{s^2+a^2},\qquad
\partial_\nu E_{ren}=-\frac{2a^2\kappa\left(P\right)}{s^2+a^2}.
\]
Using the substitution \(s=at\) and
\(\int_{\mathbb R}\frac{\log\left(1+t^2\right)}{1+t^2}\,dt=2\pi\log2\), we find
\begin{align*}
\int_{\mathbb R}E_{ren}\partial_\nu w_0\,ds
 &=-4ac\kappa\left(P\right)\int_{\mathbb R}
 \frac{\log\left(\frac{s^2+a^2}{a^2}\right)}{s^2+a^2}\,ds
 =-8\pi c\kappa\left(P\right)\log2,\\
-\int_{\mathbb R}w_0\partial_\nu E_{ren}\,ds
 &=4a^2\kappa\left(P\right)\int_{\mathbb R}\frac{\log\left(s^2+a^2\right)}{s^2+a^2}\,ds
 =8\pi a\kappa\left(P\right)\log\left(2a\right).
\end{align*}
On the semicircle \(\left|z\right|=R\),
\begin{align*}
E_{ren}&=2a\kappa\left(P\right)\log R-2a\kappa\left(P\right)\log a+O\left(\frac{1}{R}\right),
&\partial_rE_{ren}&=\frac{2a\kappa\left(P\right)}R+O\left(\frac{1}{R^{2}}\right),\\
w_0&=4\log R+O\left(\frac{1}{R}\right),
&\partial_rw_0&=\frac4R+O\left(\frac{1}{R^{2}}\right),
\end{align*}
and consequently
\begin{align*}
\int_{\partial B_R\cap\mathbb R^2_+}
\left(E_{ren}\partial_rw_0-w_0\partial_rE_{ren}\right)
&=\pi R\left(-\frac{8a\kappa\left(P\right)\log a}{R}
 +O\left(\frac{\log R}{R^{2}}\right)\right)\\
&=-8\pi a\kappa\left(P\right)\log a+O\left(\frac{\log R}{R}\right).
\end{align*}
Adding these contributions and letting \(R\to\infty\) proves the formula.
\end{proof}

We now expand the energy of a single boundary bubble. Since \(\int_\Omega U_{P,\lambda}=0\), the linear term in \(J\) vanishes; dropping the constant \(-2\rho\log K_0-4\rho'\log h_0\), we may write
\begin{align}\label{Ju}
J\left(U_{P,\lambda}\right)=\frac12\int_\Omega\left|\nabla U_{P,\lambda}\right|^2
-2\rho\log\int_\Omega e^{U_{P,\lambda}}
-4\rho'\log\int_{\partial\Omega}e^{\frac{U_{P,\lambda}}{2}},
\end{align}
and the same convention is used for all the energies below. Set \(a=\sqrt{1+c^2}\) and
\begin{align*}
g\left(c\right)&:=-8\pi\left[1-\frac ca+2\log\left(c+a\right)\right],\\
g_1\left(c\right)
&:=-16\pi\left[\frac12\left(1-\frac ca\right)
 +\log\left(c+a\right)-\frac ca\log\left(2a\right)\right],\\
g_2\left(c\right)&:=\left(1-\frac ca\right)\left[2a\left(1+\log a\right)-2\left(a-c\right)\right]
 +\frac{2\log2+1+2\log a}{a}+2\left(a-c\right)\left(\log2-1\right),\\
 g_3\left(c\right)&:=2c\left(1+\log a\right)-\frac{2c\left(a-c\right)}a
 +\frac{2c^2}a\log\left(2a\right)+2c\log2,\\
 g_4\left(c\right)&:=-\frac{2\pi}a+4\pi g_2\left(c\right)
 -\frac{4\pi}a\left(2\log2+1+2\log a\right),\\
 g_5\left(c\right)&:=\frac{2\pi c}a+4\pi\log\left(2a\right).
\end{align*}
\begin{proposition}\label{prop:single-energy}
For \(P\in\partial\Omega\) and \(\lambda>0\) small, we have
\begin{align}\label{ener}
        J\left(U_{P,\lambda}\right)
    =&-8\pi\log\lambda+\frac{g\left(c\right)}{2}
    +8\pi^2 R_b\left(P,P\right)
    +8\pi\sqrt{1+c^2}\kappa\left(P\right)\lambda\log\lambda
    -8\pi^2\sqrt{1+c^2}R_b\left(P,P\right)\kappa\left(P\right)\lambda\notag\\
    &
    +2\pi \left(g_{2}\left(c\right)+g_{3}\left(c\right)\right)\kappa\left(P\right)\lambda
    +16\pi c \,\mathcal{G}\left[\partial\Omega,P\right]\lambda
    \notag\\
    &-2\rho\left[\vphantom{-2\log\lambda
    +\log\left(\frac{\pi}{2}\left(1-\frac{c}{\sqrt{1+c^2}}\right)\right)
    +4\pi R_b(P,P)
    +2\sqrt{1+c^2}\kappa(P)\lambda\log\lambda
    \qquad\quad
-2\pi\sqrt{1+c^2}R_b(P,P)\kappa(P)\lambda
+\frac{g_{4}(c)}{4\pi}\frac{\sqrt{1+c^2}}{\sqrt{1+c^2}-c}\kappa(P)\lambda
+4c\,\mathcal{G}[\partial\Omega,P]\lambda}-2\log\lambda
    +\log\left(\frac{\pi}{2}\left(1-\frac{c}{\sqrt{1+c^2}}\right)\right)
    +4\pi R_b\left(P,P\right)
    +2\sqrt{1+c^2}\kappa\left(P\right)\lambda\log\lambda\right.
    \notag\\\left.\vphantom{-2\log\lambda
    +\log\left(\frac{\pi}{2}\left(1-\frac{c}{\sqrt{1+c^2}}\right)\right)
    +4\pi R_b(P,P)
    +2\sqrt{1+c^2}\kappa(P)\lambda\log\lambda
    \qquad\quad
-2\pi\sqrt{1+c^2}R_b(P,P)\kappa(P)\lambda
+\frac{g_{4}(c)}{4\pi}\frac{\sqrt{1+c^2}}{\sqrt{1+c^2}-c}\kappa(P)\lambda
+4c\,\mathcal{G}[\partial\Omega,P]\lambda}
\right.&\left.\vphantom{-2\log\lambda
    +\log\left(\frac{\pi}{2}\left(1-\frac{c}{\sqrt{1+c^2}}\right)\right)
    +4\pi R_b(P,P)
    +2\sqrt{1+c^2}\kappa(P)\lambda\log\lambda
    \qquad\quad
-2\pi\sqrt{1+c^2}R_b(P,P)\kappa(P)\lambda
+\frac{g_{4}(c)}{4\pi}\frac{\sqrt{1+c^2}}{\sqrt{1+c^2}-c}\kappa(P)\lambda
+4c\,\mathcal{G}[\partial\Omega,P]\lambda}\qquad\quad
-2\pi\sqrt{1+c^2}R_b\left(P,P\right)\kappa\left(P\right)\lambda
+\frac{g_{4}\left(c\right)}{4\pi}\frac{\sqrt{1+c^2}}{\sqrt{1+c^2}-c}\kappa\left(P\right)\lambda
+4c\,\mathcal{G}\left[\partial\Omega,P\right]\lambda
\right]
    \notag\\
    &-4\rho'\left[\vphantom{-\log\lambda
+\log\frac{\pi}{\sqrt{1+c^2}}
+2\pi R_b(P,P)
+\sqrt{1+c^2}\kappa(P)\lambda\log\lambda-\pi\sqrt{1+c^2} R_b(P,P)\kappa(P)\lambda\qquad\quad+\frac{g_{5}(c)\sqrt{1+c^2}}{4\pi}\kappa(P)\lambda
+2c\,\mathcal{G}[\partial\Omega,P]\lambda+\frac{\sqrt{1+c^2}}{\pi}\mathcal{G}_e[\partial\Omega,P]\lambda}-\log\lambda
+\log\frac{\pi}{\sqrt{1+c^2}}
+2\pi R_b\left(P,P\right)
+\sqrt{1+c^2}\kappa\left(P\right)\lambda\log\lambda-\pi\sqrt{1+c^2} R_b\left(P,P\right)\kappa\left(P\right)\lambda\right.\notag\\\left.\vphantom{-\log\lambda
+\log\frac{\pi}{\sqrt{1+c^2}}
+2\pi R_b(P,P)
+\sqrt{1+c^2}\kappa(P)\lambda\log\lambda-\pi\sqrt{1+c^2} R_b(P,P)\kappa(P)\lambda\qquad\quad+\frac{g_{5}(c)\sqrt{1+c^2}}{4\pi}\kappa(P)\lambda
+2c\,\mathcal{G}[\partial\Omega,P]\lambda+\frac{\sqrt{1+c^2}}{\pi}\mathcal{G}_e[\partial\Omega,P]\lambda}
\right.&\left.\vphantom{-\log\lambda
+\log\frac{\pi}{\sqrt{1+c^2}}
+2\pi R_b(P,P)
+\sqrt{1+c^2}\kappa(P)\lambda\log\lambda-\pi\sqrt{1+c^2} R_b(P,P)\kappa(P)\lambda\qquad\quad+\frac{g_{5}(c)\sqrt{1+c^2}}{4\pi}\kappa(P)\lambda
+2c\,\mathcal{G}[\partial\Omega,P]\lambda+\frac{\sqrt{1+c^2}}{\pi}\mathcal{G}_e[\partial\Omega,P]\lambda}\qquad\quad+\frac{g_{5}\left(c\right)\sqrt{1+c^2}}{4\pi}\kappa\left(P\right)\lambda
+2c\,\mathcal{G}\left[\partial\Omega,P\right]\lambda+\frac{\sqrt{1+c^2}}{\pi}\mathcal{G}_e\left[\partial\Omega,P\right]\lambda\right]
+O\left(\lambda^{2}\left|\log\lambda\right|^2\right).
    \end{align}
\end{proposition}

\begin{proof}
Put \(D\left(z\right):=1+z_1^2+\left(z_2+c\right)^2\).
Since \(\int_\Omega U_{P,\lambda}=0\), the constant \(m_0\) does not contribute, and integrating by parts we get
\begin{align*}
\int_\Omega\left|\nabla U_{P,\lambda}\right|^2
&=\int_\Omega U_{P,\lambda}\left(-\Delta U_{P,\lambda}\right)
 +\int_{\partial\Omega}U_{P,\lambda}\partial_\nu U_{P,\lambda}\\
&=\int_{\Omega_{P,\lambda}}U_{P,\lambda}\left(P+\lambda z\right)\frac8{D\left(z\right)^2}\,dz
 +\int_{\partial\Omega_{P,\lambda}}U_{P,\lambda}\left(P+\lambda z\right)\frac{4c}{D\left(z\right)}\,dS'.
\end{align*}
We insert \eqref{uplambda1} in \(B_r\left(P\right)\) and \eqref{uplambda2} outside. Using \eqref{eq:single-boundary-source-integral}--\eqref{eq:single-source-coordinate-integrals}, Lemma~\ref{lem:single-Eren-integral}, Lemma~\ref{rbp} (by which the normal component of \(\nabla_1R_b\left(P,P\right)\) vanishes, so that \(R_b\left(P+\lambda z,P\right)-R_b\left(P,P\right)\) only contributes at order \(\lambda^2\left|\log\lambda\right|\)), and the identity \(g_1\left(c\right)=-2\int_{\mathbb R^2_+}F_0\log D\,dz\), we obtain
\begin{align*}
&\int_{\Omega_{P,\lambda}}U_{P,\lambda}\left(P+\lambda z\right)\frac8{D\left(z\right)^2}\,dz\\
={}&-16\pi\left(1-\frac ca\right)\log\lambda+g_1\left(c\right)
 +16\pi^2\left(1-\frac ca\right)R_b\left(P,P\right)
+8\pi\left(\frac1a+a-c\right)\kappa\left(P\right)\lambda\log\lambda\\
& -8\pi^2\left(\frac1a+a-c\right)R_b\left(P,P\right)\kappa\left(P\right)\lambda
+4\pi g_2\left(c\right)\kappa\left(P\right)\lambda
 +16\pi\left(c-\frac{c^2}a\right)
 \mathcal G\left[\partial\Omega,P\right]\lambda
 +O\left(\lambda^2\left|\log\lambda\right|\right).
\end{align*}
In \(4\pi g_2\left(c\right)\), the first term comes from the constant \(2\left(a\log a+c\right)\kappa\left(P\right)\lambda\) in \eqref{uplambda1}.

The second one comes from the curvature of \(\partial\Omega_{P,\lambda}\) in the integral of \(-2F_0\log D\), since
\[
\int_{\mathbb R}\frac{8s^2\log\left(a^2+s^2\right)}{\left(a^2+s^2\right)^2}\,ds=\frac{4\pi}a\left(1+2\log\left(2a\right)\right);
\]
the last one comes from \(\lambda E_{ren}-2\kappa\left(P\right)\lambda z_2\), by Lemma~\ref{lem:single-Eren-integral} and \eqref{eq:single-source-coordinate-integrals}.
For the boundary pairing we write
\begin{align*}
U_{P,\lambda}\left(P+\lambda z\right)
={}&U_{P,\lambda}\left(P\right)-2\log\frac{D\left(z\right)}{a^2}
 +4\pi\left(R_b\left(P+\lambda z,P\right)-R_b\left(P,P\right)\right)
 +\lambda E_{ren}\left(z\right)+\mathfrak R_{P,\lambda}\left(P+\lambda z\right),
\end{align*}
where, by \eqref{uplambda-bd}, \(\left|\mathfrak R_{P,\lambda}\left(P+\lambda z\right)\right|\le C_r\lambda^2\left(1+\left|z\right|\right)\left|\log\lambda\right|\) on \(\partial\Omega_{P,\lambda}\cap B_{\frac{r}{\lambda}}\), so that
\[
\int_{\partial\Omega_{P,\lambda}\cap B_{\frac{r}{\lambda}}}
 \frac{\left|\mathfrak R_{P,\lambda}\left(P+\lambda z\right)\right|}{D\left(z\right)}\,dS'
 \le C_r\lambda^2\left|\log\lambda\right|^2.
\]
Combining the local integral with the exterior one, computed by means of \eqref{uplambda2}, and using the identity
\(\int_{\mathbb R}\frac{\log\left(a^2+s^2\right)}{a^2+s^2}\,ds=\frac{2\pi}a\log\left(2a\right)\), we get
\begin{align*}
\int_{\partial\Omega_{P,\lambda}}U_{P,\lambda}\left(P+\lambda z\right)\frac{4c}{D\left(z\right)}\,dS'
={}&-\frac{16\pi c}{a}\log\lambda-\frac{16\pi c}{a}\log\left(2a\right)
 +\frac{16\pi^2c}{a}R_b\left(P,P\right)\\
&+8\pi\left(c+\frac{c^2}a\right)\kappa\left(P\right)\lambda\log\lambda
 -8\pi^2\left(c+\frac{c^2}a\right)R_b\left(P,P\right)\kappa\left(P\right)\lambda\\
&+4\pi g_3\left(c\right)\kappa\left(P\right)\lambda
+16\pi\left(c+\frac{c^2}a\right)\mathcal G\left[\partial\Omega,P\right]\lambda
 +O\left(\lambda^2\left|\log\lambda\right|^2\right).
\end{align*}
Since \(g_1\left(c\right)-\frac{16\pi c}a\log\left(2a\right)=g\left(c\right)\), summing the two pairings we find
\begin{align*}
\int_\Omega\left|\nabla U_{P,\lambda}\right|^2
={}&-16\pi\log\lambda+g\left(c\right)+16\pi^2R_b\left(P,P\right)
 +16\pi a\kappa\left(P\right)\lambda\log\lambda
 -16\pi^2aR_b\left(P,P\right)\kappa\left(P\right)\lambda\\
&+4\pi\left(g_2\left(c\right)+g_3\left(c\right)\right)\kappa\left(P\right)\lambda
 +32\pi c\,\mathcal G\left[\partial\Omega,P\right]\lambda
 +O\left(\lambda^2\left|\log\lambda\right|^2\right).
\end{align*}

For the volume integral we rescale and expand the exponential:
\begin{align*}
\int_\Omega e^{U_{P,\lambda}}
&=\lambda^2\int_{\Omega_{P,\lambda}}e^{U_{P,\lambda}\left(P+\lambda z\right)}\,dz,\\
e^{U_{P,\lambda}\left(P+\lambda z\right)}
&=\frac{e^{4\pi R_b\left(P,P\right)}}{\lambda^4D\left(z\right)^2}
 \left[\vphantom{1+U_{P,\lambda}(P+\lambda z)+4\log\lambda-4\pi R_b(P,P)
       +2\log D(z)\hspace{42mm}+O(\lambda^2|\log\lambda|^2)+O(\lambda^2|z|^2)}1+U_{P,\lambda}\left(P+\lambda z\right)+4\log\lambda-4\pi R_b\left(P,P\right)
       +2\log D\left(z\right)\right.\\\left.\vphantom{1+U_{P,\lambda}(P+\lambda z)+4\log\lambda-4\pi R_b(P,P)
       +2\log D(z)\hspace{42mm}+O(\lambda^2|\log\lambda|^2)+O(\lambda^2|z|^2)}
\right.&\left.\vphantom{1+U_{P,\lambda}(P+\lambda z)+4\log\lambda-4\pi R_b(P,P)
       +2\log D(z)\hspace{42mm}+O(\lambda^2|\log\lambda|^2)+O(\lambda^2|z|^2)}\hspace{42mm}+O\left(\lambda^2\left|\log\lambda\right|^2\right)+O\left(\lambda^2\left|z\right|^2\right)\right],
\end{align*}
where we used that, by \eqref{uplambda1},
\[
U_{P,\lambda}\left(P+\lambda z\right)+4\log\lambda-4\pi R_b\left(P,P\right)+2\log D\left(z\right)=O\left(\lambda\left|\log\lambda\right|\right)+O\left(\lambda\left|z\right|\right)
\]
in \(B_{\frac{r}{\lambda}}\).
Using \eqref{eq:single-volume-source-integral}, \eqref{eq:single-source-coordinate-integrals}, Lemma~\ref{lem:single-Eren-integral}, and the fact that the integral over \(\Omega\setminus B_r\left(P\right)\) is \(O\left(1\right)\), we obtain
\begin{align*}
\int_\Omega e^{U_{P,\lambda}}
={}&\frac{\pi e^{4\pi R_b\left(P,P\right)}}{2\lambda^2}\left(1-\frac ca\right)
 \left[\vphantom{1+2a\kappa(P)\lambda\log\lambda-2\pi aR_b(P,P)\kappa(P)\lambda
+\frac{a\,g_4(c)}{4\pi(a-c)}\kappa(P)\lambda\qquad\qquad\qquad\qquad\quad
 +4c\,\mathcal G[\partial\Omega,P]\lambda
 +O(\lambda^2|\log\lambda|^2)}1+2a\kappa\left(P\right)\lambda\log\lambda-2\pi aR_b\left(P,P\right)\kappa\left(P\right)\lambda
+\frac{a\,g_4\left(c\right)}{4\pi\left(a-c\right)}\kappa\left(P\right)\lambda\right.\\\left.\vphantom{1+2a\kappa(P)\lambda\log\lambda-2\pi aR_b(P,P)\kappa(P)\lambda
+\frac{a\,g_4(c)}{4\pi(a-c)}\kappa(P)\lambda\qquad\qquad\qquad\qquad\quad
 +4c\,\mathcal G[\partial\Omega,P]\lambda
 +O(\lambda^2|\log\lambda|^2)}
\right.&\left.\vphantom{1+2a\kappa(P)\lambda\log\lambda-2\pi aR_b(P,P)\kappa(P)\lambda
+\frac{a\,g_4(c)}{4\pi(a-c)}\kappa(P)\lambda\qquad\qquad\qquad\qquad\quad
 +4c\,\mathcal G[\partial\Omega,P]\lambda
 +O(\lambda^2|\log\lambda|^2)}\qquad\qquad\qquad\qquad\quad
 +4c\,\mathcal G\left[\partial\Omega,P\right]\lambda
 +O\left(\lambda^2\left|\log\lambda\right|^2\right)\right].
\end{align*}
Here
\[
\frac{a\,g_4\left(c\right)}{4\pi\left(a-c\right)}=2a\log\left(2a\right)+2c-2a-\frac1{2\left(a-c\right)}
\]
collects the contributions of the constant \(2\left(a\log a+c\right)\) in \eqref{uplambda1}, of \(\lambda E_{ren}\), of \(-2\kappa\left(P\right)\lambda z_2\), and of the curvature correction in \eqref{eq:single-volume-source-integral}.
For the boundary integral, we use \eqref{uplambda-bd} in \(B_r\left(P\right)\), keeping the smooth factor \(e^{2\pi\left(R_b\left(x,P\right)-R_b\left(P,P\right)\right)}\). Its local finite part \(H_{e,r}\) cancels with the cutoff term of the exterior integral, which, by \eqref{uplambda2}, \eqref{eq:G-boundary} and \eqref{eq:pf}, equals
\[
\int_{\partial\Omega\setminus B_r\left(P\right)}e^{2\pi G\left(x,P\right)}\,dS
 =e^{2\pi R_b\left(P,P\right)}\left(\mathcal G_e\left[\partial\Omega,P\right]+\frac2r-H_{e,r}\right).
\]
We obtain
\begin{align*}
\int_{\partial\Omega}e^{\frac{U_{P,\lambda}}{2}}
={}&\frac{\pi e^{2\pi R_b\left(P,P\right)}}{a\lambda}
 \left[\vphantom{1+a\kappa(P)\lambda\log\lambda-\pi aR_b(P,P)\kappa(P)\lambda
 +\frac{a\,g_5(c)}{4\pi}\kappa(P)\lambda\qquad\qquad\quad+2c\,\mathcal G[\partial\Omega,P]\lambda
 +\frac a\pi\mathcal G_e[\partial\Omega,P]\lambda
 +O(\lambda^2|\log\lambda|^2)}1+a\kappa\left(P\right)\lambda\log\lambda-\pi aR_b\left(P,P\right)\kappa\left(P\right)\lambda
 +\frac{a\,g_5\left(c\right)}{4\pi}\kappa\left(P\right)\lambda\right.\\\left.\vphantom{1+a\kappa(P)\lambda\log\lambda-\pi aR_b(P,P)\kappa(P)\lambda
 +\frac{a\,g_5(c)}{4\pi}\kappa(P)\lambda\qquad\qquad\quad+2c\,\mathcal G[\partial\Omega,P]\lambda
 +\frac a\pi\mathcal G_e[\partial\Omega,P]\lambda
 +O(\lambda^2|\log\lambda|^2)}
\right.&\left.\vphantom{1+a\kappa(P)\lambda\log\lambda-\pi aR_b(P,P)\kappa(P)\lambda
 +\frac{a\,g_5(c)}{4\pi}\kappa(P)\lambda\qquad\qquad\quad+2c\,\mathcal G[\partial\Omega,P]\lambda
 +\frac a\pi\mathcal G_e[\partial\Omega,P]\lambda
 +O(\lambda^2|\log\lambda|^2)}\qquad\qquad\quad+2c\,\mathcal G\left[\partial\Omega,P\right]\lambda
 +\frac a\pi\mathcal G_e\left[\partial\Omega,P\right]\lambda
 +O\left(\lambda^2\left|\log\lambda\right|^2\right)\right],
\end{align*}
where \(\frac{a\,g_5\left(c\right)}{4\pi}=a\log\left(2a\right)+\frac c2\).
Taking logarithms, using \(\log\left(1+t\right)=t+O\left(t^2\right)\), and substituting into \eqref{Ju}, we obtain \eqref{ener}.
\end{proof}

\subsection{Multi-bubble configurations}
For an interior point \(P_j\), \(j\in\mathcal{N}_i\), let \(U_{P_j,\lambda_j}\) be the solution with zero average of
\begin{equation}\label{eq:interior-bubble}
\left\{\begin{matrix}
-\Delta U_{P_j,\lambda_j}=\frac{8\lambda_j^2}{\left(\lambda_j^2+\left|x-P_j\right|^2\right)^2}-m_j & \text{in } \Omega,
\\
\frac{\partial U_{P_j,\lambda_j}}{\partial\nu}=0 & \text{on } \partial\Omega,
\end{matrix}\right.
\end{equation}
where
\[
m_j\left|\Omega\right|
=\int_\Omega\frac{8\lambda_j^2}{\left(\lambda_j^2+\left|y-P_j\right|^2\right)^2}\,dy
=8\pi+O\left(\lambda_j^2\right).
\]
By Green's representation formula,
\begin{align*}
    U_{P_j,\lambda_j}\left(x\right)=\int_\Omega G\left(x,y\right)\frac{8\lambda_j^2}{\left(\lambda_j^2+\left|y-P_j\right|^2\right)^2}\,dy
    =\int_{\Omega_{P_j,\lambda_j}}\frac{8}{\left(1+\left|\xi\right|^2\right)^2}\,G\left(x,P_j+\lambda_j\xi\right)\,d\xi.
\end{align*}
For a boundary point \(P_j\), \(j\in\mathcal N_b\), the function \(U_{P_j,\lambda_j}\) is defined by \eqref{single-bubble-model} with \(\left(P,\lambda\right)=\left(P_j,\lambda_j\right)\). Recall that all boundary bubbles have the same shape parameter \(c=c\left(\rho'\right)\). The expansions of the bubbles near the other concentration points follow from Green's representation formula, from Proposition~\ref{prop:single-bubble} and from a Taylor expansion.
\begin{lemma}\label{lem:interior-bubble-expansion}
Let \(j\in\mathcal{N}_i\), \(k\in\mathcal{N}\), and \(\lambda_k\left|z\right|\leq r\). Then
\begin{align*}
U_{P_j,\lambda_j}\left(P_j+\lambda_j z\right)
&=-4\log\lambda_j+8\pi R\left(P_j,P_j\right)-2\log{\left(1+\left|z\right|^2\right)}
+8\pi \nabla_1R\left(P_j,P_j\right)\cdot\lambda_jz\\
&\quad+O\left(\lambda_j^2\left|\log\lambda_j\right|\right)+O\left(\lambda_j^2\left|z\right|^2\right),
\end{align*}
and, if \(k\neq j\),
\begin{align*}
U_{P_j,\lambda_j}\left(P_k+\lambda_k z\right)&=8\pi G\left(P_k,P_j\right)+8\pi \nabla_1G\left(P_k,P_j\right)\cdot\lambda_kz+O\left(\lambda_k^2\left|z\right|^2\right)+O\left(\lambda_j^2\left|\log\lambda_j\right|\right).
\end{align*}
\end{lemma}
\begin{proof}
It suffices to insert \(G\left(x,y\right)=\frac{1}{2\pi}\log\frac{1}{\left|x-y\right|}+R\left(x,y\right)\) in the representation formula above, and to expand \(R\left(x,P_j+\lambda_j\xi\right)\) and \(G\left(x,P_j+\lambda_j\xi\right)\) around \(P_j\).
\end{proof}
\begin{lemma}\label{lem:boundary-bubble-expansion}
Let \(j\in\mathcal{N}_b\), \(k\in\mathcal{N}\setminus\left\{j\right\}\), and \(\lambda_k\left|z\right|\le r\). Then
\begin{align*}
U_{P_j,\lambda_j}\left(P_k+\lambda_kz\right)
=&\,4\pi G\left(P_k,P_j\right)+4\pi \nabla_1G\left(P_k,P_j\right)\cdot\lambda_kz
-2\pi \sqrt{1+c^2}\,\kappa\left(P_j\right)G\left(P_k,P_j\right)\lambda_j\\
&+4c\lambda_j\mathcal{G}\left[\partial\Omega,P_j\right]\left(P_k\right)
+O\left(\lambda_j\lambda_k\left|z\right|\right)
+O\left(\lambda_j^{2}\left|\log\lambda_j\right|\right)
+O\left(\lambda_k^2\left|z\right|^2\right).
\end{align*}
\end{lemma}
\begin{proof}
It suffices to evaluate \eqref{uplambda2} at \(x=P_k+\lambda_kz\) and to expand \(G\left(\cdot,P_j\right)\) and \(\mathcal G\left[\partial\Omega,P_j\right]\) around \(P_k\).
\end{proof}

We now compute the energy of \(u_{\mathbf P,\Lambda}\). Recall the definitions of \(G_k\left(\mathbf P\right)\), \(\mathfrak m_k\) and \(\mathcal G_{e,k}\) from Section~1, write \(G_k=G_k\left(\mathbf P\right)\), and set \(a:=\sqrt{1+c^2}\). We define
\begin{align}\label{m1}
    M_1:=\sum_{k\in\mathcal{N}_i}
   \frac{e^{G_k}}{8\lambda_k^2}\,
   8\pi
   +\sum_{k\in\mathcal{N}_b}  \frac{e^{G_k}}{8\lambda_k^2}\,
    4\pi\left(1-\frac{c}{a}\right),
\qquad M_2:=\sum_{k\in\mathcal{N}_b}
   \frac{e^{\frac{G_k}{2}}}{4\lambda_k}\,
    \frac{4\pi}{a},
\end{align}
\begin{align}\label{e1}
    E_1:=&\sum_{k\in\mathcal{N}_i}
   \frac{e^{G_k}}{8\lambda_k^2M_1}
   \sum_{j\in\mathcal{N}_b}\left[
-16\pi^2 a\,\kappa\left(P_j\right)G\left(P_k,P_j\right)\lambda_j
+32\pi c\,\mathcal{G}\left[\partial\Omega,P_j\right]\left(P_k\right)\lambda_j
   \right]\notag\\
   &+\sum_{k\in\mathcal{N}_b}  \frac{e^{G_k}}{8\lambda_k^2M_1}
    \left[\vphantom{8\pi(a-c)\kappa(P_k)\lambda_k\log\lambda_k
    +g_4(c)\kappa(P_k)\lambda_k\qquad
    +16\pi c\left(1-\frac{c}{a}\right)\left(\mathcal{G}[\partial\Omega,P_k]\lambda_k+\sum_{j\in\mathcal{N}_b,j\neq k}\mathcal{G}[\partial\Omega,P_j](P_k)\lambda_j\right)    \qquad
    -8\pi^2 (a-c)\left(R_b(P_k,P_k)\kappa(P_k)\lambda_k+\sum_{j\in\mathcal{N}_b,j\neq k}
    G(P_k,P_j)\kappa(P_j)\lambda_j\right)}
    8\pi\left(a-c\right)\kappa\left(P_k\right)\lambda_k\log\lambda_k
    +g_4\left(c\right)\kappa\left(P_k\right)\lambda_k\right.\notag\\\left.\vphantom{8\pi(a-c)\kappa(P_k)\lambda_k\log\lambda_k
    +g_4(c)\kappa(P_k)\lambda_k\qquad
    +16\pi c\left(1-\frac{c}{a}\right)\left(\mathcal{G}[\partial\Omega,P_k]\lambda_k+\sum_{j\in\mathcal{N}_b,j\neq k}\mathcal{G}[\partial\Omega,P_j](P_k)\lambda_j\right)    \qquad
    -8\pi^2 (a-c)\left(R_b(P_k,P_k)\kappa(P_k)\lambda_k+\sum_{j\in\mathcal{N}_b,j\neq k}
    G(P_k,P_j)\kappa(P_j)\lambda_j\right)}
    \right.&\left.\vphantom{8\pi(a-c)\kappa(P_k)\lambda_k\log\lambda_k
    +g_4(c)\kappa(P_k)\lambda_k\qquad
    +16\pi c\left(1-\frac{c}{a}\right)\left(\mathcal{G}[\partial\Omega,P_k]\lambda_k+\sum_{j\in\mathcal{N}_b,j\neq k}\mathcal{G}[\partial\Omega,P_j](P_k)\lambda_j\right)    \qquad
    -8\pi^2 (a-c)\left(R_b(P_k,P_k)\kappa(P_k)\lambda_k+\sum_{j\in\mathcal{N}_b,j\neq k}
    G(P_k,P_j)\kappa(P_j)\lambda_j\right)}\qquad
    +16\pi c\left(1-\frac{c}{a}\right)\left(\mathcal{G}\left[\partial\Omega,P_k\right]\lambda_k+\sum_{j\in\mathcal{N}_b,j\neq k}\mathcal{G}\left[\partial\Omega,P_j\right]\left(P_k\right)\lambda_j\right)\right.    \notag\\\left.\vphantom{8\pi(a-c)\kappa(P_k)\lambda_k\log\lambda_k
    +g_4(c)\kappa(P_k)\lambda_k\qquad
    +16\pi c\left(1-\frac{c}{a}\right)\left(\mathcal{G}[\partial\Omega,P_k]\lambda_k+\sum_{j\in\mathcal{N}_b,j\neq k}\mathcal{G}[\partial\Omega,P_j](P_k)\lambda_j\right)    \qquad
    -8\pi^2 (a-c)\left(R_b(P_k,P_k)\kappa(P_k)\lambda_k+\sum_{j\in\mathcal{N}_b,j\neq k}
    G(P_k,P_j)\kappa(P_j)\lambda_j\right)}
    \right.&\left.\vphantom{8\pi(a-c)\kappa(P_k)\lambda_k\log\lambda_k
    +g_4(c)\kappa(P_k)\lambda_k\qquad
    +16\pi c\left(1-\frac{c}{a}\right)\left(\mathcal{G}[\partial\Omega,P_k]\lambda_k+\sum_{j\in\mathcal{N}_b,j\neq k}\mathcal{G}[\partial\Omega,P_j](P_k)\lambda_j\right)    \qquad
    -8\pi^2 (a-c)\left(R_b(P_k,P_k)\kappa(P_k)\lambda_k+\sum_{j\in\mathcal{N}_b,j\neq k}
    G(P_k,P_j)\kappa(P_j)\lambda_j\right)}\qquad
    -8\pi^2 \left(a-c\right)\left(R_b\left(P_k,P_k\right)\kappa\left(P_k\right)\lambda_k+\sum_{j\in\mathcal{N}_b,j\neq k}
    G\left(P_k,P_j\right)\kappa\left(P_j\right)\lambda_j\right)\right]
\end{align}
and
\begin{align}\label{e2}
    E_2:=&\sum_{k\in\mathcal{N}_b}
   \frac{e^{\frac{G_k}{2}}}{4\lambda_kM_2}\left[\vphantom{4\pi\kappa(P_k)\lambda_k\log\lambda_k
    -4\pi^2R_b(P_k,P_k)\kappa(P_k)\lambda_k
    -4\pi^2\sum_{j\in\mathcal{N}_b,j\neq k}G(P_k,P_j)\kappa(P_j)\lambda_j\qquad
    +g_5(c)\kappa(P_k)\lambda_k
    +\frac{8\pi c}{a}\left(\mathcal{G}[\partial\Omega,P_k]\lambda_k
    +\sum_{j\in\mathcal{N}_b,j\neq k}\mathcal{G}[\partial\Omega,P_j](P_k)\lambda_j\right)
    +\frac{4\lambda_k}{n}\mathcal{G}_{e,k}[\partial\Omega,\mathbf{P}]}4\pi\kappa\left(P_k\right)\lambda_k\log\lambda_k
    -4\pi^2R_b\left(P_k,P_k\right)\kappa\left(P_k\right)\lambda_k
    -4\pi^2\sum_{j\in\mathcal{N}_b,j\neq k}G\left(P_k,P_j\right)\kappa\left(P_j\right)\lambda_j\right.\notag\\\left.\vphantom{4\pi\kappa(P_k)\lambda_k\log\lambda_k
    -4\pi^2R_b(P_k,P_k)\kappa(P_k)\lambda_k
    -4\pi^2\sum_{j\in\mathcal{N}_b,j\neq k}G(P_k,P_j)\kappa(P_j)\lambda_j\qquad
    +g_5(c)\kappa(P_k)\lambda_k
    +\frac{8\pi c}{a}\left(\mathcal{G}[\partial\Omega,P_k]\lambda_k
    +\sum_{j\in\mathcal{N}_b,j\neq k}\mathcal{G}[\partial\Omega,P_j](P_k)\lambda_j\right)
    +\frac{4\lambda_k}{n}\mathcal{G}_{e,k}[\partial\Omega,\mathbf{P}]}
    \right.&\left.\vphantom{4\pi\kappa(P_k)\lambda_k\log\lambda_k
    -4\pi^2R_b(P_k,P_k)\kappa(P_k)\lambda_k
    -4\pi^2\sum_{j\in\mathcal{N}_b,j\neq k}G(P_k,P_j)\kappa(P_j)\lambda_j\qquad
    +g_5(c)\kappa(P_k)\lambda_k
    +\frac{8\pi c}{a}\left(\mathcal{G}[\partial\Omega,P_k]\lambda_k
    +\sum_{j\in\mathcal{N}_b,j\neq k}\mathcal{G}[\partial\Omega,P_j](P_k)\lambda_j\right)
    +\frac{4\lambda_k}{n}\mathcal{G}_{e,k}[\partial\Omega,\mathbf{P}]}\qquad
    +g_5\left(c\right)\kappa\left(P_k\right)\lambda_k
    +\frac{8\pi c}{a}\left(\mathcal{G}\left[\partial\Omega,P_k\right]\lambda_k
    +\sum_{j\in\mathcal{N}_b,j\neq k}\mathcal{G}\left[\partial\Omega,P_j\right]\left(P_k\right)\lambda_j\right)
    +\frac{4\lambda_k}{n}\mathcal{G}_{e,k}\left[\partial\Omega,\mathbf{P}\right]\right].
\end{align}
The quantities \(M_1\) and \(M_2\) are the leading parts of \(\int_\Omega e^{u_{\mathbf P,\Lambda}}\) and \(\int_{\partial\Omega}e^{\frac{u_{\mathbf P,\Lambda}}{2}}\), while \(E_1,E_2=O\left(\lambda\left|\log\lambda\right|\right)\) are their relative first-order corrections.
\begin{proposition}\label{common}
     For \(\mathbf P\in\Pi_\eta\) and \(\Lambda\in\Lambda_\alpha\), we have
\begin{align}\label{energyapp}
    J\left(u_{\mathbf P,\Lambda}\right)
    =&\sum_{j\in\mathcal{N}_i}\left[-16\pi\log\lambda_j+32\pi^2 R\left(P_j,P_j\right)-8\pi\right]\notag\\
    &+\sum_{j\in\mathcal{N}_b}\left[\vphantom{-8\pi\log\lambda_j+\frac{g(c)}{2}
    +8\pi^2 R_b(P_j,P_j)
    +8\pi a\,\kappa(P_j)\lambda_j\log\lambda_j
    -8\pi^2a\,R_b(P_j,P_j)\kappa(P_j)\lambda_j\qquad\qquad
    +2\pi (g_{2}(c)+g_{3}(c))\kappa(P_j)\lambda_j
    +16\pi c\,\mathcal{G}[\partial\Omega,P_j]\lambda_j}-8\pi\log\lambda_j+\frac{g\left(c\right)}{2}
    +8\pi^2 R_b\left(P_j,P_j\right)
    +8\pi a\,\kappa\left(P_j\right)\lambda_j\log\lambda_j
    -8\pi^2a\,R_b\left(P_j,P_j\right)\kappa\left(P_j\right)\lambda_j\right.\notag\\\left.\vphantom{-8\pi\log\lambda_j+\frac{g(c)}{2}
    +8\pi^2 R_b(P_j,P_j)
    +8\pi a\,\kappa(P_j)\lambda_j\log\lambda_j
    -8\pi^2a\,R_b(P_j,P_j)\kappa(P_j)\lambda_j\qquad\qquad
    +2\pi (g_{2}(c)+g_{3}(c))\kappa(P_j)\lambda_j
    +16\pi c\,\mathcal{G}[\partial\Omega,P_j]\lambda_j}
    \right.&\left.\vphantom{-8\pi\log\lambda_j+\frac{g(c)}{2}
    +8\pi^2 R_b(P_j,P_j)
    +8\pi a\,\kappa(P_j)\lambda_j\log\lambda_j
    -8\pi^2a\,R_b(P_j,P_j)\kappa(P_j)\lambda_j\qquad\qquad
    +2\pi (g_{2}(c)+g_{3}(c))\kappa(P_j)\lambda_j
    +16\pi c\,\mathcal{G}[\partial\Omega,P_j]\lambda_j}\qquad\qquad
    +2\pi \left(g_{2}\left(c\right)+g_{3}\left(c\right)\right)\kappa\left(P_j\right)\lambda_j
    +16\pi c\,\mathcal{G}\left[\partial\Omega,P_j\right]\lambda_j
    \right]
    +\sum_{j\neq k,\ j,k\in\mathcal{N}_i}32\pi^2G\left(P_j,P_k\right)
    \notag\\
    &+\sum_{j\neq k,\ j,k\in\mathcal{N}_b}\left[\vphantom{8\pi^2G(P_k,P_j)
    -4\pi^2a\,G(P_k,P_j)\left(\kappa(P_j)\lambda_j+\kappa(P_k)\lambda_k\right)\qquad\qquad\qquad\quad
    +8\pi c\left(\mathcal{G}[\partial\Omega,P_j](P_k)\lambda_j
    +\mathcal{G}[\partial\Omega,P_k](P_j)\lambda_k\right)}8\pi^2G\left(P_k,P_j\right)
    -4\pi^2a\,G\left(P_k,P_j\right)\left(\kappa\left(P_j\right)\lambda_j+\kappa\left(P_k\right)\lambda_k\right)\right.\notag\\\left.\vphantom{8\pi^2G(P_k,P_j)
    -4\pi^2a\,G(P_k,P_j)\left(\kappa(P_j)\lambda_j+\kappa(P_k)\lambda_k\right)\qquad\qquad\qquad\quad
    +8\pi c\left(\mathcal{G}[\partial\Omega,P_j](P_k)\lambda_j
    +\mathcal{G}[\partial\Omega,P_k](P_j)\lambda_k\right)}
    \right.&\left.\vphantom{8\pi^2G(P_k,P_j)
    -4\pi^2a\,G(P_k,P_j)\left(\kappa(P_j)\lambda_j+\kappa(P_k)\lambda_k\right)\qquad\qquad\qquad\quad
    +8\pi c\left(\mathcal{G}[\partial\Omega,P_j](P_k)\lambda_j
    +\mathcal{G}[\partial\Omega,P_k](P_j)\lambda_k\right)}\qquad\qquad\qquad\quad
    +8\pi c\left(\mathcal{G}\left[\partial\Omega,P_j\right]\left(P_k\right)\lambda_j
    +\mathcal{G}\left[\partial\Omega,P_k\right]\left(P_j\right)\lambda_k\right)\right]
\notag\\
    &+\sum_{j\in\mathcal{N}_b,\ k\in\mathcal{N}_i}\left[\vphantom{32\pi^2G(P_k,P_j)-16\pi^2a\,G(P_k,P_j)\kappa(P_j)\lambda_j\qquad\qquad\qquad\quad
    +32\pi c\,\mathcal{G}[\partial\Omega,P_j](P_k)\lambda_j}32\pi^2G\left(P_k,P_j\right)-16\pi^2a\,G\left(P_k,P_j\right)\kappa\left(P_j\right)\lambda_j\right.\notag\\\left.\vphantom{32\pi^2G(P_k,P_j)-16\pi^2a\,G(P_k,P_j)\kappa(P_j)\lambda_j\qquad\qquad\qquad\quad
    +32\pi c\,\mathcal{G}[\partial\Omega,P_j](P_k)\lambda_j}
    \right.&\left.\vphantom{32\pi^2G(P_k,P_j)-16\pi^2a\,G(P_k,P_j)\kappa(P_j)\lambda_j\qquad\qquad\qquad\quad
    +32\pi c\,\mathcal{G}[\partial\Omega,P_j](P_k)\lambda_j}\qquad\qquad\qquad\quad
    +32\pi c\,\mathcal{G}\left[\partial\Omega,P_j\right]\left(P_k\right)\lambda_j
    \right]\notag\\
    &-2\rho\left(\log M_1
    +E_1\right)
    -4\rho'\left(\log M_2+E_2\right)
    +O\left(\lambda^{2}\left|\log\lambda\right|^2\right),
\end{align}
where \(a=\sqrt{1+c^2}\), the sums over \(j\neq k\) run over ordered pairs, and \(M_1\), \(M_2\), \(E_1\), \(E_2\) are defined in \eqref{m1}--\eqref{e2}.
\end{proposition}

\begin{proof}
Write \(U_j=U_{P_j,\lambda_j}\). Integrating by parts as in the proof of Proposition~\ref{prop:single-energy},
\begin{equation}\label{gradterm}
\int_\Omega\left|\nabla u_{\mathbf P,\Lambda}\right|^2
=\sum_{j,k\in\mathcal N}\mathcal I_{jk},\qquad
\mathcal I_{jk}:=\int_\Omega\nabla U_j\cdot\nabla U_k=\int_\Omega U_j\left(-\Delta U_k\right)
+\int_{\partial\Omega}U_j\partial_\nu U_k .
\end{equation}
The diagonal terms with \(j\in\mathcal N_b\) were computed in the proof of Proposition~\ref{prop:single-energy}. For an interior bubble, Lemma~\ref{lem:interior-bubble-expansion} and \(\int_{\mathbb R^2}\frac{8\log\left(1+\left|z\right|^2\right)}{\left(1+\left|z\right|^2\right)^2}\,dz=8\pi\) give
\[
\mathcal I_{jj}
=-32\pi\log\lambda_j+64\pi^2R\left(P_j,P_j\right)-16\pi
 +O\left(\lambda^2\left|\log\lambda\right|\right).
\]
For \(j\ne k\), we integrate \(U_j\) against the sources of \(U_k\). The constant \(m_k\) does not contribute since \(\int_\Omega U_j=0\). If \(k\in\mathcal N_i\), we expand \(U_j\) around \(P_k\) and use that the volume source of \(U_k\) is radial around \(P_k\), with total mass \(8\pi+O\left(\lambda^2\right)\).

If \(k\in\mathcal N_b\), we apply Lemma~\ref{lem:bubble-integrals} at \(P_k\), with \(\lambda_k\) in place of \(\lambda\), to \(g:=U_j\). The norm \(\left\|g\right\|_*\) is bounded independently of \(\lambda\), and \(\partial_{\mathbf n}U_j=O\left(\lambda\right)\) near \(P_k\), by the boundary condition satisfied by \(U_j\). This gives
\begin{align*}
\mathcal I_{jk}&=8\pi U_j\left(P_k\right)+O\left(\lambda^2\left|\log\lambda\right|\right),
 &&k\in\mathcal N_i,\\
\mathcal I_{jk}&=\left(4\pi-2\pi a\kappa\left(P_k\right)\lambda_k\right)U_j\left(P_k\right)
 +4c\lambda_k\,\mathrm{p.f.}\!\int_{\partial\Omega}
 \frac{U_j\left(x\right)}{\left|x-P_k\right|^2}\,dS+O\left(\lambda^2\left|\log\lambda\right|\right),
 &&k\in\mathcal N_b,
\end{align*}

Inserting Lemmas~\ref{lem:interior-bubble-expansion}--\ref{lem:boundary-bubble-expansion}, and using \(\mathcal I_{jk}=\mathcal I_{kj}\), we obtain
\begin{align*}
\mathcal I_{jk}&=64\pi^2G\left(P_k,P_j\right)+O\left(\lambda^2\left|\log\lambda\right|\right),
 &&j,k\in\mathcal N_i,\\
\mathcal I_{jk}&=32\pi^2G\left(P_k,P_j\right)-16\pi^2a\,\kappa\left(P_j\right)G\left(P_k,P_j\right)\lambda_j\\
&\quad+32\pi c\,\mathcal G\left[\partial\Omega,P_j\right]\left(P_k\right)\lambda_j
 +O\left(\lambda^2\left|\log\lambda\right|\right),
 &&j\in\mathcal N_b,\ k\in\mathcal N_i,\\
\mathcal I_{jk}&=16\pi^2G\left(P_k,P_j\right)
 -8\pi^2a\,G\left(P_k,P_j\right)\left(\kappa\left(P_j\right)\lambda_j+\kappa\left(P_k\right)\lambda_k\right)\\
&\quad+16\pi c\,\mathcal G\left[\partial\Omega,P_j\right]\left(P_k\right)\lambda_j
 +16\pi c\,\mathcal G\left[\partial\Omega,P_k\right]\left(P_j\right)\lambda_k
 +O\left(\lambda^2\left|\log\lambda\right|\right),
 &&j,k\in\mathcal N_b.
\end{align*}
Summing the diagonal and the off-diagonal terms gives the gradient part of \eqref{energyapp}.

Next we compute the logarithmic terms. By Lemmas~\ref{lem:interior-bubble-expansion}--\ref{lem:boundary-bubble-expansion} and Proposition~\ref{prop:single-bubble}, for \(k\in\mathcal N_i\) we have
\begin{align}
\label{uplambda-ni}
\sum_{j\in\mathcal{N}}U_{P_j,\lambda_j}\left(P_k+\lambda_k z\right)
=&-4\log\lambda_k
+G_k\left(\mathbf P\right)
-2\log{\left(1+\left|z\right|^2\right)}\notag\\
&+\sum_{j\in\mathcal{N}_b}
\left[-2\pi a\,\kappa\left(P_j\right)G\left(P_k,P_j\right)\lambda_j
+4c\lambda_j\mathcal{G}\left[\partial\Omega,P_j\right]\left(P_k\right)\right]
\notag\\
&+8\pi \nabla_1R\left(P_k,P_k\right)\cdot\lambda_kz
+\sum_{j\in\mathcal{N}_b}4\pi \nabla_1G\left(P_k,P_j\right)\cdot\lambda_kz
\notag\\
&+\sum_{j\neq k,j\in\mathcal{N}_i}8\pi \nabla_1G\left(P_k,P_j\right)\cdot\lambda_kz
+O\left(\lambda^2\left|\log\lambda\right|\right)
+O\left(\lambda^2\left|z\right|^2\right),
\end{align}
and, for \(k\in\mathcal N_b\),
\begin{align}
\label{uplambda-nb}
&\sum_{j\in\mathcal{N}}U_{P_j,\lambda_j}\left(P_k+\lambda_k z\right)\notag\\
&\quad=-4\log\lambda_k
+G_k\left(\mathbf P\right)
-2\log{\left(1+z_1^2+\left(z_2+c\right)^2\right)}
+2a\,\kappa\left(P_k\right)\lambda_k\log\lambda_k
-2\pi a\,\kappa\left(P_k\right)R_b\left(P_k,P_k\right)\lambda_k\notag\\
&\qquad+2\left(c+a\log a\right)\kappa\left(P_k\right)\lambda_k
+4c\lambda_k\mathcal{G}\left[\partial\Omega,P_k\right]
+\lambda_k E_{ren}\left(z\right)
-2\kappa\left(P_k\right)\lambda_kz_2\notag\\
&\qquad+\sum_{j\neq k,j\in\mathcal{N}_b}
\left[
-2\pi a\,\kappa\left(P_j\right)G\left(P_k,P_j\right)\lambda_j
+4c\lambda_j\mathcal{G}\left[\partial\Omega,P_j\right]\left(P_k\right)
\right]\notag\\
&\qquad+4\pi \nabla_1 R_b\left(P_k,P_k\right)\cdot \lambda_k z
+\sum_{j\neq k,j\in\mathcal{N}_b}4\pi \nabla_1G\left(P_k,P_j\right)\cdot\lambda_kz
+\sum_{j\in\mathcal{N}_i}8\pi \nabla_1G\left(P_k,P_j\right)\cdot\lambda_kz\notag\\
&\qquad+O\left(\lambda^2\left|z\right|^2\right)
+O\left(\lambda^{2}\left|\log\lambda\right|\right),
\end{align}
where \(E_{ren}\) is computed at \(P=P_k\). On \(\partial\Omega\cap B_r\left(P_k\right)\), \(k\in\mathcal N_b\), we use instead the expansion
\begin{equation}\label{uplambda-nb-bd}
\begin{split}
\sum_{j\in\mathcal{N}}U_{P_j,\lambda_j}\left(P_k+\lambda_k z\right)
={}&-4\log\lambda_k
+4\pi R_b\left(P_k+\lambda_kz,P_k\right)
+\sum_{j\neq k,j\in\mathcal N}\mathfrak m_jG\left(P_k+\lambda_kz,P_j\right)\\
&-2\log{\left(1+z_1^2+\left(z_2+c\right)^2\right)}
+2a\,\kappa\left(P_k\right)\lambda_k\log\lambda_k
-2\pi a\,\kappa\left(P_k\right)R_b\left(P_k,P_k\right)\lambda_k\\
&+2\left(c+a\log a\right)\kappa\left(P_k\right)\lambda_k
+4c\lambda_k\mathcal{G}\left[\partial\Omega,P_k\right]
+\lambda_k E_{ren}\left(z\right)\\
&+\sum_{j\neq k,j\in\mathcal{N}_b}
\left[
-2\pi a\,\kappa\left(P_j\right)G\left(P_k,P_j\right)\lambda_j
+4c\lambda_j\mathcal{G}\left[\partial\Omega,P_j\right]\left(P_k\right)
\right]\\
&+O\left(\lambda^{2}\left(1+\left|z\right|\right)\left|\log\lambda\right|\right),
\end{split}
\end{equation}
valid for \(P_k+\lambda_kz\in\partial\Omega\). It follows from \eqref{uplambda-bd} for \(j=k\), from \eqref{uplambda2} for \(j\in\mathcal N_b\setminus\left\{k\right\}\), where the terms of order \(\lambda_j\) are evaluated at \(P_k\) with an error \(O\left(\lambda_j\lambda_k\left|z\right|\right)\), and, for \(j\in\mathcal N_i\), from the identity \(U_{P_j,\lambda_j}\left(x\right)=8\pi G\left(x,P_j\right)+O\left(\lambda_j^2\left|\log\lambda_j\right|\right)\), which holds uniformly for \(x\in\overline\Omega\setminus B_r\left(P_j\right)\) by the representation formula for \(U_{P_j,\lambda_j}\), since the first-order term in the expansion of \(G\left(x,P_j+\lambda_j\xi\right)\) around \(P_j\) integrates to zero by radial symmetry. We exponentiate these expansions and integrate them, using \eqref{eq:single-volume-source-integral}, \eqref{eq:single-source-coordinate-integrals} and Lemma~\ref{lem:single-Eren-integral} with \(\left(P,\lambda\right)=\left(P_k,\lambda_k\right)\), as in the proof of Proposition~\ref{prop:single-energy}. The terms that are odd in the tangential variable integrate to zero.

The normal components of the gradient terms vanish, by Lemma~\ref{rbp} and since \(\partial_\nu G\left(\cdot,P_j\right)=0\) on \(\partial\Omega\). The quadratic remainders have relative size \(O\left(\lambda^2\left|\log\lambda\right|^2\right)\). Moreover, the integral over \(\Omega\setminus\bigcup_kB_r\left(P_k\right)\) is \(O\left(1\right)\). Since \(E_1=O\left(\lambda\left|\log\lambda\right|\right)\), we obtain
\begin{align}\label{log1}
\int_\Omega e^{u_{\mathbf P,\Lambda}}=M_1\left(1+E_1+O\left(\lambda^2\left|\log\lambda\right|^2\right)\right),\qquad
    \log\int_{\Omega}e^{u_{\mathbf P,\Lambda}}
    =\log M_1+E_1+O\left(\lambda^2\left|\log\lambda\right|^2\right).
\end{align}
For the boundary integral we use \eqref{uplambda-nb-bd} in \(B_r\left(P_k\right)\), \(k\in\mathcal N_b\). The smooth factor appearing there is the function
\[
\exp\left\{2\pi R_b\left(x,P_k\right)+\frac12\sum_{j\ne k}\mathfrak m_jG\left(x,P_j\right)-\frac{G_k}{2}\right\}
\]
which appears in the definition of \(H_{e,r,k}\). It equals \(1\) at \(x=P_k\), so that its local finite part is \(H_{e,r,k}\).

By \eqref{eq:pf}, the exterior integral satisfies, for every \(l\in\mathcal N_b\),
\[
\int_{\partial\Omega\setminus \bigcup_{k\in\mathcal{N}_b} B_r\left(P_k\right)}e^{\frac12\sum_{j\in\mathcal{N}}\mathfrak m_jG\left(x,P_j\right)}\,dS
=e^{\frac{G_l}{2}}\mathcal G_{e,l}\left[\partial\Omega,\mathbf P\right]
+\sum_{k\in\mathcal N_b}
e^{\frac{G_k}{2}}\left(\frac{2}{r}-H_{e,r,k}\right).
\]
As observed in Section~1, \(e^{\frac{G_l}{2}}\mathcal G_{e,l}\left[\partial\Omega,\mathbf P\right]\) does not depend on \(l\). In \eqref{e2} this common value has been distributed equally among the \(n\) boundary bubbles, which explains the factor \(\frac{1}{n}\). The cutoff terms cancel as in the single-bubble case, and all mixed and quadratic terms have relative order \(O\left(\lambda^2\left|\log\lambda\right|^2\right)\). Hence
\begin{align}\label{bound}
\int_{\partial\Omega}e^{\frac{u_{\mathbf P,\Lambda}}{2}}=M_2\left(1+E_2+O\left(\lambda^2\left|\log\lambda\right|^2\right)\right),\qquad
   \log\int_{\partial\Omega}e^{\frac{u_{\mathbf P,\Lambda}}{2}}
   =\log M_2+E_2+O\left(\lambda^2\left|\log\lambda\right|^2\right).
\end{align}
Inserting \eqref{gradterm}, \eqref{log1} and \eqref{bound} into the definition of \(J\) proves \eqref{energyapp}.
\end{proof}

\section{The linearized operator}

In this section we develop a solvability theory for the linearized operator under suitable orthogonality conditions.

For interior bubbles, the space of bounded solutions of \(-\Delta\psi -2 e^{U_0}\psi=0\) in \(\mathbb R^2\), where \(U_0\left(z\right):=2\log\frac{2}{1+\left|z\right|^2}\), is spanned by the derivatives of the bubble with respect to horizontal translations, vertical translations and dilations (see \cite{baraket1998construction,del05singular,esposito2005existence,del2012nondegeneracy}):
\[\psi_0\left(z\right):=-\frac{\partial U_0}{\partial z_1}=\frac{4z_1}{1+\left|z\right|^2},\qquad \psi_1\left(z\right):=-\frac{\partial U_0}{\partial z_2}=\frac{4z_2}{1+\left|z\right|^2},\qquad
\psi_2\left(z\right):=z\cdot \nabla U_0+2=2\,\frac{1-\left|z\right|^2}{1+\left|z\right|^2}.\]
For boundary bubbles, rescaling around a boundary point leads to the limiting problem \eqref{half} with \(c=c_0\). Its solution \eqref{solutionhalf} with \(s=0\) and \(\lambda=1\) is
\[
U_{c_0}\left(z\right):=2\log\frac{2}{1+z_1^2+\left(z_2+c_0\right)^2}.
\]
Because of the boundary condition, the linearized problem on the half-plane differs from the one on the whole plane. Jevnikar et al.\ \cite{jevnikar2023blow} treated the case of the disk, and related half-plane results can be found in \cite{davila2005concentrating, davila2006singular}. The next lemma provides the nondegeneracy of \(U_{c_0}\).
\begin{lemma}\label{41}
The bounded solutions \(\gamma\in L^{\infty}\left(\mathbb{R}^2_+\right)\) of the linearized problem
    \begin{align}\label{lin}
    \left\{
\begin{matrix}
-\Delta \gamma =2 e^{U_{c_0}}\gamma & \text{in } \mathbb{R}^2_+, \\
\frac{\partial \gamma}{\partial \nu} =c_0 e^{\frac{U_{c_0}}{2}}\gamma & \text{on } \partial \mathbb{R}^2_+,
\end{matrix}
\right.
\end{align}
where \(\nu=\left(0,-1\right)\) is the outward unit normal, form the two-dimensional space spanned by
\[\gamma_0\left(z\right):=\frac{4z_1}{1+z_1^2+\left(z_2+{c_0}\right)^2},\qquad  \gamma_1\left(z\right):=2\,\frac{1+{c_0}^2-\left|z\right|^2}{1+z_1^2+\left(z_2+{c_0}\right)^2}.
\]
\end{lemma}

\begin{proof}
The functions \(\gamma_0=-\partial_{z_1}U_{c_0}\) and \(\gamma_1\), which is minus the derivative of \eqref{solutionhalf} with respect to \(\lambda\) at \(\lambda=1\), \(s=0\), are generated by tangential translations and dilations of the half-plane bubble. They are bounded and linearly independent solutions of \eqref{lin}, so that the kernel has dimension at least two.
To prove the reverse inequality, set \(a=\sqrt{1+c_0^2}\), \(d=a+c_0>0\), and consider the M\"obius transformation
\[
w=\Upsilon\left(z\right):=\frac{\mathbf ia-z}{\mathbf ia+z},\qquad
\Upsilon^{-1}\left(w\right)=\mathbf ia\,\frac{1-w}{1+w},
\]
which maps \(\mathbb R^2_+\) onto the unit disk \(\mathbb D\) and \(\infty\) to \(-1\).

The transformed conformal factor is
\begin{equation}\label{eq:def-U-tilde}
V_{c_0}\left(w\right)
:=U_{c_0}\left(\Upsilon^{-1}\left(w\right)\right)+2\log\left|\left(\Upsilon^{-1}\right)'\left(w\right)\right|
=2\log\frac{2d}{d^2+\left|w\right|^2},
\end{equation}
which is smooth on \(\overline{\mathbb D}\). In the last identity we used \(2ad=1+d^2\).
If \(\gamma\) is a bounded solution of \eqref{lin}, the conformal invariance of the Laplacian implies that \(\widetilde\gamma:=\gamma\circ\Upsilon^{-1}\) satisfies
\[
-\Delta_w\widetilde\gamma=2e^{V_{c_0}}\widetilde\gamma
\quad\hbox{in }\mathbb D,\qquad
\partial_\nu\widetilde\gamma=c_0e^{\frac{V_{c_0}}{2}}\widetilde\gamma
\quad\hbox{on }\partial\mathbb D\setminus\left\{-1\right\}.
\]
Since \(\widetilde\gamma\) is bounded, \(-1\) is a removable singularity. Lemma~2.3 of \cite{jevnikar2023blow}, applied with \(K_0=1\), \(h_0=c_0\) and \(\phi_0=d\) in the notation of that paper, shows that the space of such solutions on the disk is two-dimensional. Since the map \(\gamma\mapsto\widetilde\gamma\) is injective, the space of bounded solutions of \eqref{lin} is exactly
\(\operatorname{span}\left\{\gamma_0,\gamma_1\right\}\).
\end{proof}

From now on we use the common scale \(\lambda:=\lambda_{m+1}\) to rescale, and we set
\[
\Omega_\lambda:=\frac{\Omega}{\lambda},\qquad P_j':=\frac{P_j}{\lambda},\qquad \mu_j:=\frac{\lambda_j}{\lambda}\in\left[\alpha,\frac{1}{\alpha}\right].
\]
We define the rescaled kernel elements
\[
\psi_{i,j}\left(y\right):=\psi_i\left(\frac{y-P'_j}{\mu_j}\right),\quad i=0,1,2,\ j\in\mathcal N_i,\qquad
\gamma_{i,j}\left(y\right):=\gamma_i\left(\frac{1}{\lambda_j}\mathcal Q_{P_j}^{-1}\left(\lambda y\right)\right),\quad i=0,1,\ j\in\mathcal N_b,
\]
where \(\mathcal Q_{P_j}\) is the boundary-flattening map of Section~2; the functions \(\gamma_{i,j}\) are only defined near \(P_j'\), which is enough, since they always appear multiplied by cutoff functions.
Let \(\chi\in C_c^\infty\left(\left[0,\infty\right)\right)\) satisfy
\[0\le \chi\le1,\qquad \chi\left(s\right)=1 \ \text{ for } s\le1,\qquad \chi\left(s\right)=0 \ \text{ for } s\ge2,\]
set \(\chi_R\left(z\right):=\chi\left(\frac{\left|z\right|}{R}\right)\) for \(z\in\mathbb R^2\), so that \(\left|\nabla\chi_R\right|\le \frac{C}{R}\) and \(\left|\Delta\chi_R\right|\le \frac{C}{R^2}\), and
\[
\chi_{R,j}\left(y\right):=\chi_R\left(\frac{y-P'_j}{\mu_j}\right)\ \ \left(j\in\mathcal{N}_i\right),\qquad \chi_{R,j}\left(y\right):=\chi_R\left(\frac{1}{\lambda_j}\mathcal Q_{P_j}^{-1}\left(\lambda y\right)\right)\ \ \left(j\in\mathcal{N}_b\right).
\]

Throughout Sections~4 and~5 we write the scales as
\begin{equation}\label{eq:final-relative-scales}
\lambda_j=d_j\left(\mathbf P\right)\lambda e^{\zeta_j},
\qquad
d_j\left(\mathbf P\right)
:=
\exp\left\{
\frac{G_j\left(\mathbf P\right)-G_{m+1}\left(\mathbf P\right)}2
\right\},
\qquad
\zeta_{m+1}=0,
\end{equation}
so that \(d_{m+1}\left(\mathbf P\right)=1\), and we work in the parameter set
\begin{equation}\label{eq:final-zeta-tube}
\left\|\boldsymbol\zeta\right\|\leq C\lambda \left|\log\lambda\right|, \qquad \left(\rho,\rho'\right)\in \Sigma_{\left(\rho,\rho'\right)},
\end{equation}
assuming that there exist two constants \(C_1,C_2>0\) such that
\begin{equation}\label{eq:final-scale-wedge}
C_1\left|\delta\rho+\delta\rho'\right|
\leq\lambda
\leq
C_2\left|\delta\rho+\delta\rho'\right|.
\end{equation}
Since \(\left(\rho,\rho'\right)\in\Sigma_{\left(\rho,\rho'\right)}\), this implies \(\left|\delta\rho\right|+\left|\delta\rho'\right|= O\left(\lambda\right)\). For \(\boldsymbol\zeta=0\), the choice of the relative scales \(d_j\left(\mathbf P\right)\) makes the quantities \(\frac{e^{G_j\left(\mathbf P\right)}}{\lambda_j^2}\), \(j\in\mathcal N\), all equal.
The finite-dimensional analysis in Section~6 will show that the parameters obtained there satisfy
\eqref{eq:final-zeta-tube}--\eqref{eq:final-scale-wedge}.

For a function \(\Phi\) defined on \(\overline\Omega\) we write \(\phi\left(y\right):=\Phi\left(\lambda y\right)\), \(y\in\overline{\Omega_\lambda}\), and we define
\[
L_0\phi:=-\Delta_y\phi-W_{0,\lambda}\phi,\qquad
L_1\phi:=\partial_{\nu_y}\phi-W_{1,\lambda}\phi,
\]
where
\[
W_{0,\lambda}\left(y\right):=2\rho
\frac{e^{u_{\mathbf P,\Lambda}\left(\lambda y\right)}}
{\int_{\Omega_\lambda}e^{u_{\mathbf P,\Lambda}\left(\lambda y\right)}\,dy},\qquad
W_{1,\lambda}\left(y\right):=\rho'
\frac{e^{\frac{u_{\mathbf P,\Lambda}\left(\lambda y\right)}{2}}}
{\int_{\partial\Omega_\lambda}e^{\frac{u_{\mathbf P,\Lambda}\left(\lambda y\right)}{2}}\,dS_y}.
\]
If \(\widetilde L_0\Phi:=-\Delta\Phi-2\rho\frac{e^{u_{\mathbf P,\Lambda}}}{\int_\Omega e^{u_{\mathbf P,\Lambda}}}\Phi\) and \(\widetilde L_1\Phi:=\partial_\nu\Phi-\rho'\frac{e^{\frac{u_{\mathbf P,\Lambda}}{2}}}{\int_{\partial\Omega} e^{\frac{u_{\mathbf P,\Lambda}}{2}}}\Phi\) denote the corresponding operators in the original variables, then
\(L_0\phi\left(y\right)=\lambda^2\widetilde L_0\Phi\left(\lambda y\right)\) and
\(L_1\phi\left(y\right)=\lambda\widetilde L_1\Phi\left(\lambda y\right)\).

Fix a small number \(\sigma\in\left(0,1\right)\). We introduce the weighted norms
\[\Vert u\Vert_{*,\Omega_\lambda}:=\sup_{y\in \Omega_\lambda}\frac{\left|u\left(y\right)\right|}{\sum_{j=1}^{m+n}\frac{1}{\left(1+\left|y-P_j'\right|\right)^{2+\sigma}}+\lambda^2},\qquad
\Vert u\Vert_{*,\partial\Omega_\lambda}:=\sup_{y\in \partial\Omega_\lambda}\frac{\left|u\left(y\right)\right|}{\sum_{j=m+1}^{m+n}\frac{1}{\left(1+\left|y-P_j'\right|\right)^{1+\sigma}}+\lambda}\]
and the corresponding spaces
\begin{align*}
L^*\left(\Omega_\lambda\right)&:=\left\{u\in L^\infty\left(\Omega_\lambda\right):\left\|u\right\|_{*,\Omega_\lambda}<\infty\right\},\qquad
L^*\left(\partial\Omega_\lambda\right):=\left\{u\in L^\infty\left(\partial\Omega_\lambda\right):\left\|u\right\|_{*,\partial\Omega_\lambda}<\infty\right\}.
\end{align*}
We also define
\begin{equation}\label{eq:final-volume-average}
t_{0,\lambda}\left(\phi\right)
:=
\frac{\int_{\Omega_\lambda}e^{u_{\mathbf P,\Lambda}\left(\lambda y\right)}\phi\left(y\right)\, dy}
{\int_{\Omega_\lambda}e^{u_{\mathbf P,\Lambda}\left(\lambda y\right)}\,dy},\qquad t_{1,\lambda}\left(\phi\right)
:=
\frac{\int_{\partial\Omega_\lambda}
e^{\frac{u_{\mathbf P,\Lambda}\left(\lambda y\right)}{2}}\phi\left(y\right)\,dS_y}{\int_{\partial\Omega_\lambda}
e^{\frac{u_{\mathbf P,\Lambda}\left(\lambda y\right)}{2}}\,dS_y}
\end{equation}
and
\begin{equation}\label{eq:final-full-linearization}
K_{0,\lambda}\left(\phi\right):=t_{0,\lambda}\left(\phi\right)W_{0,\lambda},\qquad K_{1,\lambda}\left(\phi\right):=t_{1,\lambda}\left(\phi\right)W_{1,\lambda}.
\end{equation}
Then \(L_0+K_{0,\lambda}\) and \(L_1+K_{1,\lambda}\) are the linearizations of \(S_1\) and \(S_2\) at \(u_{\mathbf P,\Lambda}\), written in the variable \(y\) and multiplied by \(\lambda^2\) and \(\lambda\), respectively. Since \(t_{0,\lambda}\left(1\right)=t_{1,\lambda}\left(1\right)=1\), the constants belong to the kernel of this pair. Moreover, since \(\int_{\Omega_\lambda}W_{0,\lambda}=2\rho\), \(\int_{\partial\Omega_\lambda}W_{1,\lambda}=\rho'\), \(t_{0,\lambda}\left(\phi\right)\int_{\Omega_\lambda}W_{0,\lambda}=\int_{\Omega_\lambda}W_{0,\lambda}\phi\) and \(t_{1,\lambda}\left(\phi\right)\int_{\partial\Omega_\lambda}W_{1,\lambda}=\int_{\partial\Omega_\lambda}W_{1,\lambda}\phi\), the divergence theorem gives
\begin{equation}\label{eq:zero-total-integral}
\int_{\Omega_\lambda}\left(L_0\phi+K_{0,\lambda}\left(\phi\right)\right)+\int_{\partial\Omega_\lambda}\left(L_1\phi+K_{1,\lambda}\left(\phi\right)\right)=0
\qquad\text{for every }\phi\in C^2\left(\overline{\Omega_\lambda}\right).
\end{equation}
Hence the range of the linearized operator consists of pairs with zero total integral.

We first establish an outer estimate. For \(R_0>1\), we introduce the inner norm
\begin{align*}
    \Vert\phi\Vert_{i,R_0}:=\sup_{\Omega_\lambda\cap\bigcup_{j=1}^{m+n}B\left(P'_{j},\mu_jR_0\right)}\left|\phi\right|,
\end{align*}
the half-balls and half-circles
\[B^+\left(P_{j}',\mu_jR_0\right):=B\left(P_{j}',\mu_jR_0\right)\cap \Omega_{\lambda},\qquad \partial^+B\left(P'_{j},\mu_jR_0\right):=\partial  B\left(P'_{j},\mu_jR_0\right)\cap \Omega_{\lambda},\]
and the outer region together with its inner and outer boundaries:
\[\Omega_{\lambda}^{R_0}:=\Omega_{\lambda}\setminus\left[\bigcup_{j\in\mathcal N_i}B\left(P'_{j},\mu_jR_0\right)\cup \bigcup_{j\in\mathcal N_b}B^+\left(P_{j}',\mu_jR_0\right)\right],\]
\[\Sigma_{\lambda}^{R_0}:=\bigcup_{j\in\mathcal N_i}\partial B\left(P_{j}',\mu_jR_0\right)\cup \bigcup_{j\in\mathcal N_b}\partial^+ B\left(P_{j}',\mu_jR_0\right),
\qquad
\Gamma_{\lambda}^{R_0}:=\partial\Omega_{\lambda}\setminus \bigcup_{j\in\mathcal N_b}B\left(P_{j}',\mu_jR_0\right).
\]
\begin{lemma}\label{prioriest}
For \(R_0\) sufficiently large there exists \(C>0\) such that, for \(\lambda\) sufficiently small, if \(\phi\in C^2\left(\overline{\Omega_\lambda}\right)\) satisfies
\begin{equation}\label{sslinear}
\begin{cases}
L_0\phi=f_0
&\text{in }\Omega_{\lambda}^{R_0},\\
L_1\phi+K_{1,\lambda}\left(\phi\right)=f_1
&\text{on }\Gamma_{\lambda}^{R_0},
\end{cases}
\end{equation}
then
\begin{align}
    \Vert\phi\Vert_{L^\infty\left(\Omega^{R_0}_\lambda\right)}\leq C\left[\Vert\phi\Vert_{i,R_0}
    +\left|\log\lambda\right|\left(\Vert f_0\Vert_{*,\Omega_{\lambda}}
    +\Vert f_1\Vert_{*,\partial\Omega_{\lambda}}\right)\right].
\end{align}
\end{lemma}
\begin{proof}
We first construct a positive supersolution for \(\left(L_0,L_1\right)\) in
\(\Omega_\lambda^{R_0}\). Put \(r_j:=\frac{\left|y-P_j'\right|}{\mu_j}\) and, for a small parameter \(\theta>0\) to be chosen,
\[
\mathfrak Z_{j}^1:=\frac{\theta^2r_j^2-1}{\theta^2r_j^2+1}.
\]
For \(R_0>\frac{4}{\theta}\), the function \(\mathfrak Z_{j}^1\) lies between \(\frac{1}{2}\) and \(1\) in \(\Omega_\lambda^{R_0}\), and a direct computation gives
\begin{equation}\label{z1}
-\Delta\mathfrak Z_{j}^1\ge\frac1{2\theta^2\mu_j^2r_j^4},\qquad
\left|\partial_\nu\mathfrak Z_{j}^1\right|\le\frac{C\lambda}{\theta^2\mu_jr_j^2};
\end{equation}
the second estimate holds because \(\partial\Omega_\lambda\) has curvature of order \(\lambda\), so that the normal derivative of a radial function centered at a boundary point gains a factor \(\lambda\left|y-P_j'\right|\), and because \(r_j\ge \frac{C}{\lambda}\) on \(\partial\Omega_\lambda\) if \(j\in\mathcal N_i\).

For a boundary center, let \(\mathcal P_j\) be the Poisson kernel of \(\Omega_\lambda\) with pole at \(P_j'\), namely minus the normal derivative of the Dirichlet Green function of \(\Omega_\lambda\) with respect to the pole. Thus \(\mathcal P_j\) is harmonic and positive in \(\Omega_\lambda\) and vanishes on \(\partial\Omega_\lambda\setminus\left\{P_j'\right\}\). The boundary estimates for the Poisson kernel give \(\mathcal P_j\le \frac{C_{\mathcal P}\operatorname{dist}\left(y,\partial\Omega_\lambda\right)}{\left|y-P_j'\right|^{2}}\), and \(-\partial_\nu\mathcal P_j\ge \frac{c_{\mathcal P}}{\left|y-P_j'\right|^{2}}\) on \(\Gamma_\lambda^{R_0}\). Hence, for \(C'_{\mathcal P}>C_{\mathcal P}+1\),
\begin{equation}\label{z2}
\mathfrak Z_{j}^2:=\frac{C'_{\mathcal P}}{R_0}-\mu_j\mathcal P_j
\quad\text{satisfies}\quad 0\le\mathfrak Z_{j}^2\le\frac{C'_{\mathcal P}}{R_0},\qquad
\Delta\mathfrak Z_{j}^2=0,\qquad
\partial_\nu\mathfrak Z_{j}^2\ge\frac{c_{\mathcal P}}{\mu_jr_j^2}.
\end{equation}
Set \(\mathfrak Z:=\frac{1}{R_0}\sum_{j\in\mathcal N}\mathfrak Z_{j}^1
+\sum_{j\in\mathcal N_b}\mathfrak Z_{j}^2\).

By \eqref{uplambda1}, \eqref{uplambda-ni} and \eqref{uplambda-nb}, we have
\(W_{0,\lambda}\le\widetilde C\sum_j\frac{1}{\mu_j^{2}r_j^{4}}\) and
\(W_{1,\lambda}\le\widetilde C\sum_{j\in\mathcal N_b}\frac{1}{\mu_jr_j^{2}}\) in the outer region.
Choosing first \(\theta\) small, then \(R_0\) large, and finally \(\lambda\) small, we deduce from \eqref{z1}--\eqref{z2} that
\[
L_0\mathfrak Z\ge\frac1{4\theta^2R_0}\sum_j\frac1{\mu_j^2r_j^4}>0,
\qquad L_1\mathfrak Z\ge\frac{c_{\mathcal P}}2
\sum_{j\in\mathcal N_b}\frac1{\mu_jr_j^2}>0.
\]
Moreover, \(\frac{1}{CR_0}\le\mathfrak Z\le \frac{C}{R_0}\). Dividing by \(\mathfrak Z\), we obtain the following maximum principle: if \(u\) satisfies \(L_0 u\ge 0\) in \(\Omega_\lambda^{R_0}\), \(L_1 u\ge 0\) on \(\Gamma_\lambda^{R_0}\) and \(u\ge 0\) on \(\Sigma_\lambda^{R_0}\), then \(u\ge 0\) in \(\Omega_\lambda^{R_0}\).

For each $j\in\mathcal N$ we set
$$V_j\left(y\right):=A+\int_{\partial\Omega}G\left(\lambda y,x'\right)dS_{x'}+\left(\left|\Omega\right|+\left|\partial\Omega\right|\right)\left(\frac{\left|\log\lambda\right|}{\pi}-G\left(\lambda y,P_j\right)\right),$$
where $A>0$ is a large constant independent of $\lambda$, and we define
$$g_{0,j}\left(y\right):=\frac{2}{\sigma^2}\left(1-\frac{1}{\left|y-P_j'\right|^{\sigma}}\right)+A\,V_j\left(y\right),\qquad j\in\mathcal N,$$
$$g_{1,j}\left(y\right):=4\left(1+\frac{\left(y-P_j'\right)\cdot\nu\left(P_j\right)}{\left|y-P_j'\right|^{1+\sigma}}\right)+A\,g_{0,j}\left(y\right),\qquad j\in\mathcal N_b.$$
These functions are smooth in $\overline{\Omega_\lambda}\setminus\left\{P_j'\right\}$, and we claim that
\begin{equation}\label{eq:g0-super}
-\Delta g_{0,j}\ge\frac{2}{\left|y-P_j'\right|^{2+\sigma}}+2\lambda^2\quad\text{in }\Omega_\lambda^{R_0},\qquad
\partial_\nu g_{0,j}\ge\lambda\quad\text{on }\Gamma_\lambda^{R_0},
\end{equation}
\begin{equation}\label{eq:g1-super}
-\Delta g_{1,j}\ge0\quad\text{in }\Omega_\lambda^{R_0},\qquad
\partial_\nu g_{1,j}\ge\frac{2}{\left|y-P_j'\right|^{1+\sigma}}+2\lambda\quad\text{on }\Gamma_\lambda^{R_0},
\end{equation}
\begin{equation}\label{eq:g-bounds}
0\le g_{0,j},\,g_{1,j}\le C\left|\log\lambda\right|\quad\text{in }\Omega_\lambda^{R_0}.
\end{equation}

We first show that
\begin{equation}\label{eq:Vj}
-\Delta V_j=\lambda^2\quad\text{in }\Omega_\lambda^{R_0},\qquad
\partial_\nu V_j=\lambda\quad\text{on }\Gamma_\lambda^{R_0},\qquad
0\le V_j\le C\left|\log\lambda\right|\quad\text{in }\Omega_\lambda^{R_0}.
\end{equation}
By Green's representation formula and since $\int_\Omega G\left(x,z\right)dz=0$, the function $x\mapsto\int_{\partial\Omega}G\left(x,x'\right)dS_{x'}$ is the solution with zero mean of
$$\begin{cases}
-\Delta w=-\frac{\left|\partial\Omega\right|}{\left|\Omega\right|}&\text{in }\Omega,\\[3mm]
\partial_{\nu}w=1&\text{on }\partial\Omega;
\end{cases}$$
in particular, it is smooth and bounded on $\overline\Omega$. Moreover, since $G$ is smooth away from the diagonal, $-\Delta_xG\left(x,P_j\right)=-\frac{1}{\left|\Omega\right|}$ in $\Omega\setminus\{P_j\}$ and $\partial_{\nu_x}G\left(x,P_j\right)=0$ on $\partial\Omega\setminus\left\{P_j\right\}$, also for $j\in\mathcal N_b$. Scaling these identities gives the first two relations in \eqref{eq:Vj}. As for the bounds, we have
$$G\left(x,P_j\right)\le\frac1\pi\log\frac{1}{\left|x-P_j\right|}+C,\qquad x\in\overline\Omega\setminus\left\{P_j\right\}:$$
for $j\in\mathcal N_b$ this follows from \eqref{grb}, \eqref{eq:reflection-expansion} and the boundedness of $R_b$, and for $j\in\mathcal N_i$ from the boundedness of $R\left(\cdot,P_j\right)$, since $d\left(P_j\right)>\eta$. Since $\left|y-P_j'\right|\ge1$ in $\Omega_\lambda^{R_0}$, this gives $\frac{\left|\log\lambda\right|}{\pi}-G\left(\lambda y,P_j\right)\ge-C$ there, while \eqref{eq:G-lower} gives $\frac{\left|\log\lambda\right|}{\pi}-G\left(\lambda y,P_j\right)\le\frac{\left|\log\lambda\right|}{\pi}+C$. Hence $0\le V_j\le C\left|\log\lambda\right|$ in $\Omega_\lambda^{R_0}$ if $A$ is large, and \eqref{eq:Vj} is proved.

We also use that, since $\partial\Omega$ is of class $C^2$, for $j\in\mathcal N_b$
\begin{equation}\label{eq:boundary-geometry}
\left|\nu\left(\lambda y\right)\cdot\left(y-P_j'\right)\right|\le C\lambda\left|y-P_j'\right|^2,\qquad
\left|\nu\left(\lambda y\right)-\nu\left(P_j\right)\right|\le C\lambda\left|y-P_j'\right|,\qquad y\in\partial\Omega_\lambda,
\end{equation}
where $\nu\left(\lambda y\right)$ is the outer unit normal to $\partial\Omega_\lambda$ at $y$, while $\left|y-P_j'\right|\ge\frac{\eta}{\lambda}$ on $\partial\Omega_\lambda$ for $j\in\mathcal N_i$.

We now prove \eqref{eq:g0-super}. Since $-\Delta\left(1-\left|y-P_j'\right|^{-\sigma}\right)=\sigma^2\left|y-P_j'\right|^{-2-\sigma}$, \eqref{eq:Vj} gives
$$-\Delta g_{0,j}=\frac{2}{\left|y-P_j'\right|^{2+\sigma}}+A\lambda^2\quad\text{in }\Omega_\lambda^{R_0}.$$ On $\Gamma_\lambda^{R_0}$, by \eqref{eq:boundary-geometry} for $j\in\mathcal N_b$ and by $\left|y-P_j'\right|\ge\frac\eta\lambda$ for $j\in\mathcal N_i$,
$$\left|\partial_\nu\left(1-\frac{1}{\left|y-P_j'\right|^{\sigma}}\right)\right|=\frac{\sigma\left|\nu\left(\lambda y\right)\cdot\left(y-P_j'\right)\right|}{\left|y-P_j'\right|^{2+\sigma}}\le C\lambda,$$
so that $\partial_\nu g_{0,j}\ge\left(A-C\right)\lambda$. Hence \eqref{eq:g0-super} holds for $A$ large.

We now prove \eqref{eq:g1-super}. A direct computation gives $\left|\Delta\frac{\left(y-P_j'\right)\cdot\nu\left(P_j\right)}{\left|y-P_j'\right|^{1+\sigma}}\right|\le\frac{1}{\left|y-P_j'\right|^{2+\sigma}}$, so that the first inequality follows from \eqref{eq:g0-super} for $A\ge2$. Moreover,
$$\partial_\nu\frac{\left(y-P_j'\right)\cdot\nu\left(P_j\right)}{\left|y-P_j'\right|^{1+\sigma}}=\frac{\nu\left(\lambda y\right)\cdot\nu\left(P_j\right)}{\left|y-P_j'\right|^{1+\sigma}}-\left(1+\sigma\right)\frac{\left(\left(y-P_j'\right)\cdot\nu\left(P_j\right)\right)\left(\left(y-P_j'\right)\cdot\nu\left(\lambda y\right)\right)}{\left|y-P_j'\right|^{3+\sigma}}.$$
By \eqref{eq:boundary-geometry}, the right-hand side is at least $\frac{1}{2\left|y-P_j'\right|^{1+\sigma}}$ if $\left|y-P_j'\right|\le\frac c\lambda$, with $c>0$ small depending only on $\Omega$, while both the right-hand side and $\left|y-P_j'\right|^{-1-\sigma}$ are $O\left(\lambda^{1+\sigma}\right)$ if $\left|y-P_j'\right|>\frac c\lambda$. Hence, for $\lambda$ small,
$$4\,\partial_\nu\frac{\left(y-P_j'\right)\cdot\nu\left(P_j\right)}{\left|y-P_j'\right|^{1+\sigma}}\ge\frac{2}{\left|y-P_j'\right|^{1+\sigma}}-\lambda\quad\text{on }\Gamma_\lambda^{R_0},$$
and, by \eqref{eq:g0-super}, $\partial_\nu g_{1,j}\ge\frac{2}{\left|y-P_j'\right|^{1+\sigma}}+\left(A-1\right)\lambda$, which gives the second inequality for $A\ge3$.

Finally, \eqref{eq:g-bounds} follows from \eqref{eq:Vj}, since $0\le1-\left|y-P_j'\right|^{-\sigma}\le1$ and $0\le1+\frac{\left(y-P_j'\right)\cdot\nu\left(P_j\right)}{\left|y-P_j'\right|^{1+\sigma}}\le2$ in $\Omega_\lambda^{R_0}$, where $\left|y-P_j'\right|\ge1$.

For a sufficiently large constant \(C\), the functions \(\widehat g_{k,j}:=g_{k,j}+C\left\|g_{k,j}\right\|_{L^\infty\left(\Omega_\lambda^{R_0}\right)}R_0\mathfrak Z\), \(k=0,1\), satisfy
\[
L_0\widehat g_{0,j}\ge \frac{2}{\left|y-P_j'\right|^{2+\sigma}}+2\lambda^2,\qquad L_1\widehat g_{0,j}\ge0,\qquad
L_0\widehat g_{1,j}\ge0,\qquad L_1\widehat g_{1,j}\ge \frac{2}{\left|y-P_j'\right|^{1+\sigma}}+2\lambda,
\]
because the terms \(W_{0,\lambda}g_{k,j}\) and \(W_{1,\lambda}g_{k,j}\) are absorbed, respectively, by the terms \(C\left\|g_{k,j}\right\|_{L^\infty\left(\Omega_\lambda^{R_0}\right)}R_0L_0\mathfrak Z\) and \(C\left\|g_{k,j}\right\|_{L^\infty\left(\Omega_\lambda^{R_0}\right)}R_0L_1\mathfrak Z\).
Consider now the barrier
\[
\widetilde\phi:=\left(A_1R_0\left\|\phi\right\|_{i,R_0}+A_2\left|t_{1,\lambda}\left(\phi\right)\right|\right)\mathfrak Z
+\left\|f_0\right\|_{*,\Omega_\lambda}\sum_{j\in\mathcal N}\widehat g_{0,j}
+\left\|f_1\right\|_{*,\partial\Omega_\lambda}\sum_{j\in\mathcal N_b}\widehat g_{1,j},
\]
where \(A_1\) is chosen so that \(\widetilde\phi\ge\left|\phi\right|\) on \(\Sigma_\lambda^{R_0}\), and \(A_2\) so that \(A_2L_1\mathfrak Z\ge W_{1,\lambda}\) on \(\Gamma^{R_0}_\lambda\). Since \(L_1\phi=f_1-t_{1,\lambda}\left(\phi\right)W_{1,\lambda}\) on \(\Gamma_\lambda^{R_0}\), and \(\left|y-P_j'\right|\ge \mu_jR_0>1\) in the outer region, we get \(L_0\left(\widetilde\phi\pm\phi\right)\ge0\) in \(\Omega_\lambda^{R_0}\) and \(L_1\left(\widetilde\phi\pm\phi\right)\ge0\) on \(\Gamma_\lambda^{R_0}\).

The maximum principle then gives
\[
\left\|\phi\right\|_{L^\infty\left(\Omega_\lambda^{R_0}\right)}
\le C\left[\left\|\phi\right\|_{i,R_0}
+\left|\log\lambda\right|\left(\left\|f_0\right\|_{*,\Omega_\lambda}+\left\|f_1\right\|_{*,\partial\Omega_\lambda}\right)+\frac{\left|t_{1,\lambda}\left(\phi\right)\right|}{R_0}\right],
\]
with \(C\) independent of \(R_0\). Finally, \(\left|t_{1,\lambda}\left(\phi\right)\right|\le\max\left\{\left\|\phi\right\|_{i,R_0},\left\|\phi\right\|_{L^\infty\left(\Omega_\lambda^{R_0}\right)}\right\}\), so that, for \(R_0\) large, the last term can be absorbed into the left-hand side, which proves the estimate.
\end{proof}
For \(j\in\mathcal{N}_i\) and \(i=0,1,2\), let
\(Z_{i,j}^0:=W_{0,\lambda}\chi_{R,j}\psi_{i,j}\) and \(Z^1_{i,j}:=0\). For \(j\in\mathcal{N}_b\) and \(i=0,1\), let
\(Z_{i,j}^0:=W_{0,\lambda}\chi_{R,j}\gamma_{i,j}\) and \(Z_{i,j}^1:=W_{1,\lambda}\chi_{R,j}\gamma_{i,j}\). The indices \(\left(i,j\right)\) just described are called admissible.

\begin{lemma}\label{est}
For \(R\) sufficiently large and \(\lambda\) sufficiently small, and for every admissible \(\left(i,j\right)\),
    \[  \left|\int_{\Omega_\lambda}Z_{i,j}^0\right|\le \frac{C}{R^2},
    \qquad
    \left|\int_{\Omega_\lambda}Z_{i,j}^0
        +\int_{\partial\Omega_\lambda}Z_{i,j}^1
        \right|\le \frac{C}{R}.
\]
\end{lemma}
\begin{proof}
The kernel elements of the limiting problems satisfy
\[
\int_{\mathbb R^2}e^{U_0}\psi_i=0\quad\left(i=0,1,2\right),\qquad
\int_{\mathbb R^2_+}e^{U_{c_0}}\gamma_i
=\int_{\mathbb R}e^{\frac{U_{c_0}}{2}}\gamma_i=0\quad\left(i=0,1\right):
\]
for translations this follows from parity, and for dilations it follows by differentiating with respect to \(\lambda\) the masses of the bubbles, which do not depend on \(\lambda\) by \eqref{eq:half-masses}.
The limiting weights decay like \(\frac{1}{\left(1+\left|z\right|\right)^{4}}\) in the volume and like
\(\frac{1}{\left(1+\left|z_1\right|\right)^{2}}\) on the boundary, while \(\psi_i\) and \(\gamma_i\) are bounded. Hence cutting off at radius \(R\) produces errors of order
\(\frac{1}{R^{2}}\) and \(\frac{1}{R}\), respectively.

For fixed \(R\), the rescaled potentials converge in \(L^1\) to \(2e^{U_0}\) or \(2e^{U_{c_0}}\) in the volume, and to
\(c_0e^{\frac{U_{c_0}}{2}}\) on the boundary. Thus
\[
\left|\int_{\Omega_\lambda}Z_{i,j}^0\right|
\le \frac{C}{R^{2}}+o_{\lambda}\left(1\right),\qquad
\left|\int_{\Omega_\lambda}Z_{i,j}^0+
\int_{\partial\Omega_\lambda}Z_{i,j}^1\right|
\le \frac{C}{R}+o_{\lambda}\left(1\right),
\]
where \(o_\lambda\left(1\right)\to0\) as \(\lambda\to0\) for fixed \(R\). Fixing \(R\) large and then taking \(\lambda\) small proves the result.
\end{proof}

By Lemma~\ref{est}, the pairs \(\left(Z^0_{i,j},Z^1_{i,j}\right)\) have a small but in general nonzero total integral, so by \eqref{eq:zero-total-integral} they do not belong to the range of the linearized operator. We therefore correct them as follows.
Fix a nonnegative function
\(\vartheta\in C_c^\infty\left(B_1\left(0\right)\cap\mathbb R^2_+\right)\)
with \(\int_{\mathbb R^2}\vartheta=1\), extended by zero outside
its support, and set
\[
\vartheta_{j,\lambda}\left(y\right):=
\begin{cases}
\frac{\vartheta\!\left(\frac{y-P_j'}{\mu_j}\right)}{\mu_j^{2}},
&j\in\mathcal N_i,\\[2mm]
\frac{\vartheta\!\left(
\frac{1}{\lambda_j}\mathcal Q_{P_j}^{-1}\left(\lambda y\right)
\right)}{\mu_j^{2}},
&j\in\mathcal N_b,
\end{cases}
\]
where the second expression is extended by zero outside the
coordinate neighborhood.

By the change of variables $y=P_j'+\mu_jz$, respectively $y=\frac{1}{\lambda}\mathcal Q_{P_j}\left(\lambda_jz\right)$, we get
\begin{equation}\label{eq:final-vartheta-normalization}
\vartheta_{j,\lambda}\ge0,
\qquad
\int_{\Omega_\lambda}\vartheta_{j,\lambda}=1.
\end{equation}
For every admissible \(\left(i,j\right)\) we set
\begin{equation}\label{eq:final-range-mass}
\overline m_{i,j}
:=
\int_{\Omega_\lambda}Z_{i,j}^0
+
\int_{\partial\Omega_\lambda}Z_{i,j}^1
\end{equation}
and replace \(Z_{i,j}^0\), \(Z_{i,j}^1\) by
\begin{equation}\label{eq:final-centered-pairs}
\widehat Z_{i,j}^0
:=Z_{i,j}^0-\overline m_{i,j}\vartheta_{j,\lambda},
\qquad
\widehat Z_{i,j}^1:=Z_{i,j}^1,
\end{equation}
so that
\begin{equation}\label{eq:final-centered-mass}
\int_{\Omega_\lambda}\widehat Z_{i,j}^0
+
\int_{\partial\Omega_\lambda}\widehat Z_{i,j}^1=0.
\end{equation}
We impose the orthogonality conditions
\begin{equation}\label{eq:final-centered-orthogonality}
\int_{\Omega_\lambda}\widehat Z_{i,j}^0\phi
+
\int_{\partial\Omega_\lambda}\widehat Z_{i,j}^1\phi=0
\quad\text{for every admissible }\left(i,j\right),
\end{equation}
and, since constants belong to the kernel of the linearized operator, we fix the additive constant by
\begin{equation}\label{eq:final-compact-gauge}
\int_{\Omega_\lambda}\vartheta_{m+1,\lambda}\phi=0.
\end{equation}
By \eqref{eq:final-centered-mass}, the conditions \eqref{eq:final-centered-orthogonality} are not affected by the addition of constants. We denote by \(\mathcal{C}_{\mathbf P,\Lambda}\) the space of functions \(\phi\in C^{2,\alpha}\left(\overline{\Omega_\lambda}\right)\) satisfying \eqref{eq:final-centered-orthogonality}
and
\eqref{eq:final-compact-gauge}.

\begin{proposition}\label{prop:final-centered-inverse}
Assume \eqref{eq:final-zeta-tube}--\eqref{eq:final-scale-wedge}, and fix the
cutoff radius \(R\) sufficiently large. Let
\(f_0\in C^{0,\alpha}\left(\overline{\Omega_\lambda}\right)\cap L^*\left(\Omega_\lambda\right)\) and
\(f_1\in C^{1,\alpha}\left(\partial\Omega_\lambda\right)\cap L^*\left(\partial\Omega_\lambda\right)\) satisfy
\begin{equation}\label{eq:final-data-compatibility}
\int_{\Omega_\lambda}f_0
+
\int_{\partial\Omega_\lambda}f_1=0.
\end{equation}
Then, for \(\lambda\) sufficiently small, there is a unique pair \(\left(\phi,\mathbf b\right)\in \mathcal{C}_{\mathbf P,\Lambda}\times \mathbb{R}^{3m+2n}\) such that
\begin{equation}\label{eq:final-centered-linear-problem}
\left\{
\begin{aligned}
L_0\left(\phi\right)+K_{0,\lambda}\left(\phi\right)
&=f_0
+
\sum_{j\in\mathcal N_i}\sum_{i=0}^2
b_{i,j}\widehat Z_{i,j}^0
+
\sum_{j\in\mathcal N_b}\sum_{i=0}^1
b_{i,j}\widehat Z_{i,j}^0,
&&\text{in }\Omega_\lambda,
\\
L_1\left(\phi\right)+K_{1,\lambda}\left(\phi\right)
&=f_1
+
\sum_{j\in\mathcal N_b}\sum_{i=0}^1
b_{i,j}\widehat Z_{i,j}^1,
&&\text{on }\partial\Omega_\lambda.
\end{aligned}
\right.
\end{equation}
Moreover,
\begin{align}
\left\|\phi\right\|_\infty
&\leq
C \left|\log\lambda\right|
\left(
\left\|f_0\right\|_{*,\Omega_\lambda}
+
\left\|f_1\right\|_{*,\partial\Omega_\lambda}
\right),
\label{eq:final-centered-inverse-est}
\\
\left|\mathbf b\right|
&\leq
C
\left(
\left\|f_0\right\|_{*,\Omega_\lambda}
+
\left\|f_1\right\|_{*,\partial\Omega_\lambda}
\right).
\label{eq:final-centered-b-est}
\end{align}
\end{proposition}

\begin{proof}
We first estimate the coefficients \(b_{i,j}\). For the translations we use the test functions \(\widetilde{\psi}_{i,j}:=\chi_{\log^2\lambda,j}\psi_{i,j}\), \(i=0,1\), \(j\in\mathcal N_i\), and
\(\widetilde{\gamma}_{0,j}:=\chi_{\log^2\lambda,j}\gamma_{0,j}\), \(j\in\mathcal N_b\), that is, the kernel elements cut off at radius \(\log^2\lambda\). We claim that
\begin{equation}\label{eq:final-centered-translation-test-int}
\int_{\Omega_\lambda}\left|L_0\left(\widetilde{\psi}_{i,j}\right)\right|+\left|\int_{\Omega_\lambda}W_{0,\lambda}\widetilde{\psi}_{i,j}\right|\leq\frac{C}{\log^2\lambda},\qquad i=0,1,
\end{equation}
\begin{equation}\label{eq:final-centered-translation-test-bdry}
\int_{\Omega_\lambda}\left|L_0\left(\widetilde{\gamma}_{0,j}\right)\right|+\int_{\partial\Omega_\lambda}\left|L_1\left(\widetilde{\gamma}_{0,j}\right)\right|+\left|\int_{\Omega_\lambda}W_{0,\lambda}\widetilde{\gamma}_{0,j}\right|+\left|\int_{\partial\Omega_\lambda}W_{1,\lambda}\widetilde{\gamma}_{0,j}\right|\leq\frac{C}{\log^2\lambda}.
\end{equation}
Since \(-\Delta\psi_{i,j}=\frac{8\mu_j^2}{\left(\mu_j^2+\left|y-P_j'\right|^2\right)^2}\psi_{i,j}\) in \(\mathbb R^2\), we have
$$L_0\left(\widetilde\psi_{i,j}\right)=-\psi_{i,j}\Delta\chi_{\log^2\lambda,j}-2\nabla\chi_{\log^2\lambda,j}\cdot\nabla\psi_{i,j}+\chi_{\log^2\lambda,j}\left[\frac{8\mu_j^2}{\left(\mu_j^2+\left|y-P_j'\right|^2\right)^2}-W_{0,\lambda}\right]\psi_{i,j}.$$
Setting \(y=P_j'+\mu_jz\) and using \(\left|\psi_i\left(z\right)\right|\le\frac{C}{1+\left|z\right|}\), \(\left|\nabla\psi_i\left(z\right)\right|\le\frac{C}{\left(1+\left|z\right|\right)^2}\), \(\left|\nabla\chi_{\log^2\lambda}\right|\le\frac{C}{\log^2\lambda}\) and \(\left|\Delta\chi_{\log^2\lambda}\right|\le\frac{C}{\log^4\lambda}\), we get
$$\int_{\Omega_\lambda}\left|\psi_{i,j}\Delta\chi_{\log^2\lambda,j}+2\nabla\chi_{\log^2\lambda,j}\cdot\nabla\psi_{i,j}\right|\le C\int_{\left\{\log^2\lambda\le\left|z\right|\le2\log^2\lambda\right\}}\left(\frac{1}{\left|z\right|\log^4\lambda}+\frac{1}{\left|z\right|^2\log^2\lambda}\right)dz\le\frac{C}{\log^2\lambda}.$$
By \eqref{uplambda-ni}, \eqref{eq:final-relative-scales} and \eqref{eq:final-zeta-tube}, for \(\left|z\right|\le2\log^2\lambda\) we have
$$\left|\frac{8}{\left(1+\left|z\right|^2\right)^2}-\mu_j^2W_{0,\lambda}\left(P_j'+\mu_jz\right)\right|\le C\,\frac{\lambda\left|\log\lambda\right|+\lambda\left|z\right|}{\left(1+\left|z\right|\right)^4},$$
hence
$$\int_{\Omega_\lambda}\chi_{\log^2\lambda,j}\left|\frac{8\mu_j^2}{\left(\mu_j^2+\left|y-P_j'\right|^2\right)^2}-W_{0,\lambda}\right|\left|\psi_{i,j}\right|dy\le C\int_{B_{2\log^2\lambda}}\frac{\lambda\left|\log\lambda\right|+\lambda\left|z\right|}{\left(1+\left|z\right|\right)^{5}}\,dz\le C\lambda\left|\log\lambda\right|.$$
In the same way,
$$\int_{\Omega_\lambda}W_{0,\lambda}\widetilde{\psi}_{i,j}=\int_{\mathbb R^2}\chi_{\log^2\lambda}\left(z\right)\frac{8}{\left(1+\left|z\right|^2\right)^2}\psi_{i}\left(z\right)dz+O\left(\lambda\left|\log\lambda\right|\right)=O\left(\lambda\left|\log\lambda\right|\right),$$
because \(\chi_{\log^2\lambda}\) is radial and \(\psi_i\) is odd in \(z_{i+1}\). This proves \eqref{eq:final-centered-translation-test-int}. The proof of \eqref{eq:final-centered-translation-test-bdry} is the same, in the variable \(z=\frac{1}{\lambda_j}\mathcal Q_{P_j}^{-1}\left(\lambda y\right)\) and using \eqref{uplambda-nb}.

For the dilations we need test functions with a logarithmic cutoff, since \(\psi_2\) and \(\gamma_1\) do not decay at infinity. Fix \(R'>2R+2\) and \(R'':=\frac{1}{\lambda^{\frac{1}{2}}}\). For an interior bubble, we connect \(\psi_{2,j}\) to zero by means of the radial solution of the linearized equation which equals \(\psi_2\) at \(r=R'\) and vanishes at \(r=R''\). By reduction of order, it is given by
\[
\widehat\psi_{2,j}\left(y\right)
:=
\psi_2\left(r\right)
\left[
1-
\frac{\displaystyle\int_{R'}^r
\frac{ds}{s\psi_2^2\left(s\right)}}
{\displaystyle\int_{R'}^{R''}
\frac{ds}{s\psi_2^2\left(s\right)}}
\right],
\qquad
r=\frac{\left|y-P_j'\right|}{\mu_j},
\quad j\in\mathcal N_i
\]
(note that \(\psi_2\) does not vanish for \(r\ge R'>1\)). Choose radial cutoffs \(\overline\chi_1,\overline\chi_2\) with
\[
\overline\chi_1=\begin{cases}1,&r\le R',\\0,&r\ge R'+1,\end{cases}
\qquad
\overline\chi_2=\begin{cases}1,&r\le \frac{3R''}{4},\\0,&r\ge R'',\end{cases}
\]
\(\left|\overline\chi_1'\right|+\left|\overline\chi_1''\right|\le C\),
\(\left|\overline\chi_2'\right|\le \frac{C}{R''}\) and \(\left|\overline\chi_2''\right|\le \frac{C}{\left(R''\right)^2}\), and
write \(\overline\chi_{k,j}\left(y\right):=\overline\chi_k\left(r\right)\), where \(r=\frac{\left|y-P_j'\right|}{\mu_j}\) for $j\in\mathcal N_i$ and
\(r=\frac{\left|\mathcal Q_{P_j}^{-1}\left(\lambda y\right)\right|}{\lambda_j}\) for $j\in\mathcal N_b$.

The test functions for the dilations are
\begin{align*}
\widetilde\psi_{2,j}
&:=\overline\chi_{1,j}\psi_{2,j}
 +\left(1-\overline\chi_{1,j}\right)\overline\chi_{2,j}\widehat\psi_{2,j},\\
\widetilde\gamma_{1,j}
&:=\left[\overline\chi_{1,j}
 +\left(1-\overline\chi_{1,j}\right)\overline\chi_{2,j}
 \frac{\log\left(\frac{R''}{r}\right)}{\log\left(\frac{R''}{R'}\right)}\right]\gamma_{1,j}.
\end{align*}
The terms containing \(1-\overline\chi_{1,j}\) only act in the region \(R'<r<R''\). The \(L^1\) norms of \(L_0\left(\widetilde\psi_{2,j}\right)\), \(L_0\left(\widetilde\gamma_{1,j}\right)\) and \(L_1\left(\widetilde\gamma_{1,j}\right)\), as well as the integrals \(\left|\int_{\Omega_\lambda}W_{0,\lambda}\widetilde{\psi}_{2,j}\right|\), \(\left|\int_{\Omega_\lambda}W_{0,\lambda}\widetilde{\gamma}_{1,j}\right|\) and \(\left|\int_{\partial\Omega_\lambda}W_{1,\lambda}\widetilde{\gamma}_{1,j}\right|\), are \(O\left(\frac{1}{\left|\log\lambda\right|}\right)\). 
We give the details for the last integral. Since \(\int_{\mathbb R}c_0e^{\frac{U_{c_0}}{2}}\gamma_1=0\), in the variable \(z=\frac{1}{\lambda_j}\mathcal Q_{P_j}^{-1}\left(\lambda y\right)\) we have
$$\int_{\partial\Omega_\lambda}W_{1,\lambda}\widetilde{\gamma}_{1,j}=-\int_{\mathbb R}c_0e^{\frac{U_{c_0}}{2}}\left(1-\overline\chi_1\right)\left(1-\overline\chi_2\frac{\log\left(\frac{R''}{r}\right)}{\log\left(\frac{R''}{R'}\right)}\right)\gamma_1\,dz_1+O\left(\lambda\left|\log\lambda\right|\right),\qquad r=\left|z_1\right|,$$
where the error comes from the approximation of \(W_{1,\lambda}\) by its limit, by \eqref{uplambda-nb}, and from the change of variables \(\mathcal Q_{P_j}\). The product of the two factors in brackets vanishes for \(r\le R'\), is at most \(\frac{\log\left(\frac{r}{R'}\right)}{\log\left(\frac{R''}{R'}\right)}\) for \(r\le\frac{3R''}{4}\) and at most \(1\) for \(r\ge\frac{3R''}{4}\). Since \(c_0e^{\frac{U_{c_0}}{2}}\left|\gamma_1\right|\le\frac{C}{1+r^2}\) and \(\log\left(\frac{R''}{R'}\right)\ge\frac12\left|\log\lambda\right|-C\), we get
$$\left|\int_{\partial\Omega_\lambda}W_{1,\lambda}\widetilde{\gamma}_{1,j}\right|\le\frac{C}{\left|\log\lambda\right|}\int_{R'}^{\infty}\frac{\log\left(\frac{r}{R'}\right)}{r^2}\,dr+C\int_{\frac{3R''}{4}}^{\infty}\frac{dr}{r^2}+C\lambda\left|\log\lambda\right|\le\frac{C}{\left|\log\lambda\right|}.$$

We now test \eqref{eq:final-centered-linear-problem} with the functions just constructed. For a boundary bubble, an integration by parts gives, for \(i=0,1\),
$$\int_{\Omega_\lambda}\phi\,L_0\left(\widetilde\gamma_{i,j}\right)+\int_{\partial\Omega_\lambda}\phi\,L_1\left(\widetilde\gamma_{i,j}\right)+t_{0,\lambda}\left(\phi\right)\int_{\Omega_\lambda}W_{0,\lambda}\widetilde\gamma_{i,j}+t_{1,\lambda}\left(\phi\right)\int_{\partial\Omega_\lambda}W_{1,\lambda}\widetilde\gamma_{i,j}$$
$$=\int_{\Omega_\lambda}f_0\widetilde\gamma_{i,j}+\int_{\partial\Omega_\lambda}f_1\widetilde\gamma_{i,j}+\sum_{l=0}^{1}b_{l,j}\left(\int_{\Omega_\lambda}\widehat Z_{l,j}^0\widetilde\gamma_{i,j}+\int_{\partial\Omega_\lambda}\widehat Z_{l,j}^1\widetilde\gamma_{i,j}\right),$$
which is a \(2\times2\) linear system for \(\left(b_{0,j},b_{1,j}\right)\). For an interior bubble, the test functions \(\widetilde\psi_{0,j},\widetilde\psi_{1,j},\widetilde\psi_{2,j}\) are supported away from \(\partial\Omega_\lambda\), and the same identity without the boundary integrals gives a \(3\times3\) linear system for \(\left(b_{0,j},b_{1,j},b_{2,j}\right)\). The integrals of \(f_0\) and \(f_1\) against the test functions are bounded by \(C\left(\left\|f_0\right\|_{*,\Omega_\lambda}+\left\|f_1\right\|_{*,\partial\Omega_\lambda}\right)\), since the test functions are bounded and supported in a region of diameter \(O\left(\frac{1}{\lambda^{\frac{1}{2}}}\right)\). By the estimates above, and since \(\left|t_{0,\lambda}\left(\phi\right)\right|+\left|t_{1,\lambda}\left(\phi\right)\right|\le2\left\|\phi\right\|_\infty\), the terms on the left-hand side are bounded by \(\frac{C\left\|\phi\right\|_\infty}{\log^2\lambda}\) for the test functions \(\widetilde\psi_{0,j},\widetilde\psi_{1,j},\widetilde\gamma_{0,j}\), and by \(\frac{C\left\|\phi\right\|_\infty}{\left|\log\lambda\right|}\) for \(\widetilde\psi_{2,j},\widetilde\gamma_{1,j}\).

The matrices of these systems are
\begin{equation}\label{eq:local-coefficient-matrices}
M_{\lambda,j}:=
\begin{cases}
\left[\displaystyle\int_{\Omega_\lambda}\widehat Z_{l,j}^0\psi_{i,j}\right]_{i,l=0}^2,&j\in\mathcal N_i,\\[3mm]
\left[\displaystyle\int_{\Omega_\lambda}\widehat Z_{l,j}^0\gamma_{i,j}+\displaystyle\int_{\partial\Omega_\lambda}\widehat Z_{l,j}^1\gamma_{i,j}\right]_{i,l=0}^1,&j\in\mathcal N_b,
\end{cases}
\end{equation}
since the test functions coincide with \(\psi_{i,j}\) or \(\gamma_{i,j}\) on the supports of \(\widehat Z^0_{l,j}\) and \(\widehat Z^1_{l,j}\). By Lemma~\ref{est}, \(\left|\overline m_{l,j}\right|\le\frac{C}{R}\), hence the correction \(\overline m_{l,j}\vartheta_{j,\lambda}\) in \eqref{eq:final-centered-pairs} changes \(M_{\lambda,j}\) by \(O\left(\frac{1}{R}\right)\). If \(\widehat Z_{l,j}^0\) is replaced by \(Z_{l,j}^0\) in \eqref{eq:local-coefficient-matrices}, the resulting matrices converge, after rescaling, to
\begin{equation}\label{eq:local-model-integral-matrices}
\left[\int_{\mathbb R^2}2e^{U_0}\chi_R\psi_i\psi_l\right]_{i,l=0}^2
\quad\hbox{or}\quad
\left[\int_{\mathbb R^2_+}2e^{U_{c_0}}\chi_R\gamma_i\gamma_l+\int_{\mathbb R}c_0e^{\frac{U_{c_0}\left(z_1,0\right)}{2}}\chi_R\gamma_i\gamma_l\right]_{i,l=0}^1,
\end{equation}
which are diagonal with positive diagonal entries. Indeed, \(\psi_0\) and \(\gamma_0\) are odd in \(z_1\), \(\psi_1\) is odd in \(z_2\), \(\psi_2\) is radial and \(\gamma_1\) is even in \(z_1\), while \(\chi_R\) and the weights are even in \(z_1\), and radial in the interior case, so that the off-diagonal entries vanish; the diagonal entries are positive since \(c_0>0\). Fixing \(R\) sufficiently large and then letting \(\lambda\) be sufficiently small, all the matrices \(M_{\lambda,j}\), as well as their limits \(M_j\left(R\right):=\lim_{\lambda\to0}M_{\lambda,j}\), are therefore uniformly invertible, and we conclude that
\begin{equation}
\left|\mathbf b\right|\leq C\left(\left\|f_0\right\|_{*,\Omega_\lambda}+\left\|f_1\right\|_{*,\partial\Omega_\lambda}+\frac{\left\|\phi\right\|_\infty}{\left|\log\lambda\right|}\right).
\label{eq:final-centered-coeff-prelim-new}
\end{equation}

We now prove \eqref{eq:final-centered-inverse-est} by contradiction. If it fails, there exist \(\lambda_k\to0\) and solutions \(\left(\phi_k,\mathbf b_k\right)\) of \eqref{eq:final-centered-linear-problem}, with data \(\left(f_0^k,f_1^k\right)\), such that, after normalization,
\begin{equation}\label{eq:final-centered-contradiction-data}
\left\|\phi_k\right\|_\infty=1,\qquad \left|\log\lambda_k\right|\left(\left\|f_0^k\right\|_{*,\Omega_{\lambda_k}}+\left\|f_1^k\right\|_{*,\partial\Omega_{\lambda_k}}\right)\to0.
\end{equation}
By \eqref{eq:final-centered-coeff-prelim-new}, \(\mathbf b_k\to0\). Up to a subsequence, the two averages defined in \eqref{eq:final-volume-average} converge:
\(t_{0,\lambda_k}\left(\phi_k\right)\to t_{0,0}\) and \(t_{1,\lambda_k}\left(\phi_k\right)\to t_{1,0}\).
By elliptic estimates, around each concentration point the rescaled functions converge locally uniformly to bounded solutions of the limiting equations.
At an interior bubble, the limit solves \(-\Delta\phi=2e^{U_0}\left(\phi -t_{0,0}\right)\) in \(\mathbb R^2\), hence \(\phi=t_{0,0}+\sum_{i=0}^2\varpi_i\psi_i\).
By \eqref{eq:final-centered-mass}, the constant \(t_{0,0}\) does not contribute to \eqref{eq:final-centered-orthogonality}; passing to the limit in \eqref{eq:final-centered-orthogonality} we obtain
\(M_j\left(R\right)^{\mathsf T}\left(\varpi_0,\varpi_1,\varpi_2\right)^{\mathsf T}=0\), and the invertibility of \(M_j\left(R\right)\) gives \(\varpi_i=0\).
At a boundary bubble, the limit solves \(-\Delta\phi=2e^{U_{c_0}}\left(\phi-t_{0,0}\right)\) in \(\mathbb R^2_+\) and \(\partial_\nu\phi=c_0e^{\frac{U_{c_0}}{2}}\left(\phi-t_{1,0}\right)\) on \(\partial\mathbb R^2_+\). The function
\[
\overline\gamma\left(z\right):=\frac{2c_0\left(z_2+c_0\right)}{1+z_1^2+\left(z_2+c_0\right)^2},
\]
which equals \(-\frac{c_0}2\) times the derivative of \(U_c\) with respect to \(c\) at \(c=c_0\), satisfies \(-\Delta\overline\gamma=2e^{U_{c_0}}\overline\gamma\) in \(\mathbb R^2_+\) and \(\partial_\nu\overline\gamma=c_0e^{\frac{U_{c_0}}{2}}\left(\overline\gamma-1\right)\) on \(\partial\mathbb R^2_+\). Therefore Lemma~\ref{41} gives
\begin{equation}\label{eq:final-centered-boundary-limit}
\phi=t_{0,0}+\left(t_{1,0}-t_{0,0}\right)\overline\gamma
+\varpi_0\gamma_0+\varpi_1\gamma_1.
\end{equation}
We claim that \(t_{1,0}=t_{0,0}\). Indeed, the measures \(\frac{1}{\rho'}W_{1,\lambda_k}dS\) concentrate at the boundary bubbles: for every \(\widehat R>0\), their mass outside the balls \(B\left(P_j',\mu_j\widehat R\right)\) is \(O\left(\frac{1}{\widehat R}\right)+o\left(1\right)\), and near each boundary bubble they converge, after rescaling, to the probability measure
\[
d\nu_{c_0}\left(s\right)=\frac{\sqrt{1+c_0^2}}{\pi\left(1+s^2+c_0^2\right)}\,ds,
\qquad\text{for which}\qquad \int\gamma_0\,d\nu_{c_0}=\int\gamma_1\,d\nu_{c_0}=0,
\qquad \int\overline\gamma\,d\nu_{c_0}=\frac{c_0^2}{1+c_0^2}.
\]
Letting first \(k\to\infty\) and then \(\widehat R\to\infty\), we obtain
\(t_{1,0}=t_{0,0}+\left(t_{1,0}-t_{0,0}\right)\frac{c_0^2}{1+c_0^2}\), that is, \(t_{1,0}=t_{0,0}\). Thus \(\phi=t_{0,0}+\varpi_0\gamma_0+\varpi_1\gamma_1\), and the orthogonality conditions give \(\varpi_0=\varpi_1=0\) as before.

Now let \(\widetilde\phi_k:=\phi_k-t_{0,\lambda_k}\left(\phi_k\right)\). Since constants lie in the kernel, \(\widetilde\phi_k\) satisfies the same equations as \(\phi_k\), and moreover \(K_{0,\lambda_k}\left(\widetilde\phi_k\right)=0\). Choose the radius \(R_0\) so large that the supports of all the pairs \(\left(\widehat Z_{i,j}^0, \widehat Z_{i,j}^1\right)\) are contained in the inner balls. Then \(\widetilde\phi_k\) satisfies \eqref{sslinear} with data \(\left(f_0^k,f_1^k\right)\). By the local convergence just proved, \(\left\|\widetilde\phi_k\right\|_{i,R_0}\to0\), and Lemma~\ref{prioriest} gives
\(\left\|\widetilde\phi_k\right\|_\infty\to0\).
Finally, \eqref{eq:final-compact-gauge} and \eqref{eq:final-vartheta-normalization} give
\[
t_{0,\lambda_k}\left(\phi_k\right)=-\int_{\Omega_{\lambda_k}}\vartheta_{m+1,\lambda_k}\widetilde\phi_k\to0.
\]
Hence \(\left\|\phi_k\right\|_\infty\to0\), which contradicts
\eqref{eq:final-centered-contradiction-data}.
This proves \eqref{eq:final-centered-inverse-est}, and
\eqref{eq:final-centered-b-est} follows from \eqref{eq:final-centered-coeff-prelim-new}.

It remains to prove existence and uniqueness. Let \(\mathcal Y_\lambda\) be the
space of pairs in
\(C^{0,\alpha}\left(\overline{\Omega_\lambda}\right)\times
C^{1,\alpha}\left(\partial\Omega_\lambda\right)\)
satisfying \eqref{eq:final-data-compatibility}, and consider the operator
\[
\mathcal T_\lambda:
\mathcal C_{\mathbf P,\Lambda}\times\mathbb R^{3m+2n}
\longrightarrow
\mathcal Y_\lambda,
\qquad
\mathcal T_\lambda\left(\phi,\mathbf b\right)
:=
\left(
\begin{aligned}
&L_0\phi+K_{0,\lambda}\left(\phi\right)
-\sum_{i=0}^2\sum_{j=1}^m
 b_{i,j}\widehat Z_{i,j}^0
-\sum_{i=0}^1\sum_{j=m+1}^{m+n}
 b_{i,j}\widehat Z_{i,j}^0
\\
&L_1\phi+K_{1,\lambda}\left(\phi\right)
-\sum_{i=0}^1\sum_{j=m+1}^{m+n}
 b_{i,j}\widehat Z_{i,j}^1
\end{aligned}
\right),
\]
which takes values in \(\mathcal Y_\lambda\) by \eqref{eq:zero-total-integral} and \eqref{eq:final-centered-mass}.
By the Schauder theory for the Neumann problem, the operator
\(\phi\mapsto\left(-\Delta\phi,\partial_\nu\phi\right)\) is an
isomorphism from the subspace of
\(C^{2,\alpha}\left(\overline{\Omega_\lambda}\right)\) defined by
\eqref{eq:final-compact-gauge} onto \(\mathcal Y_\lambda\).
By the invertibility of the matrices in
\eqref{eq:local-coefficient-matrices}, the conditions
\eqref{eq:final-centered-orthogonality} are \(3m+2n\)
linearly independent conditions on this subspace. Hence the restriction of this operator to \(\mathcal C_{\mathbf P,\Lambda}\) is a Fredholm operator of index \(-\left(3m+2n\right)\), and the operator \(\left(\phi,\mathbf b\right)\mapsto\left(-\Delta\phi,\partial_\nu\phi\right)\), defined on \(\mathcal C_{\mathbf P,\Lambda}\times\mathbb R^{3m+2n}\), is a Fredholm operator of index zero.

For fixed \(\lambda\), the multiplications by \(W_{0,\lambda}\) and \(W_{1,\lambda}\), the rank-one operators \(K_{0,\lambda}\), \(K_{1,\lambda}\) and the terms
containing the coefficients \(b_{i,j}\) form a compact perturbation with values in
\(\mathcal Y_\lambda\).
Thus \(\mathcal T_\lambda\) is a Fredholm operator of index zero.
If \(\mathcal T_\lambda\left(\phi,\mathbf b\right)=0\), the a priori estimate gives
\(\phi=0\), and then
\eqref{eq:final-centered-b-est} gives \(\mathbf b=0\). Hence \(\mathcal T_\lambda\) is injective, and
by the Fredholm alternative it is onto. Therefore
\eqref{eq:final-centered-linear-problem} has a unique solution.
\end{proof}

\section{Reduction to a finite-dimensional problem}

In this section we look for solutions of \eqref{main1} of the form \(u_{\mathbf P,\Lambda}+\Phi\), and we reduce the problem
\begin{equation*}
    \begin{cases}
        S_1\left(u_{\mathbf P,\Lambda}+\Phi\right)=0&\text{in } \Omega,\\
        S_2\left(u_{\mathbf P,\Lambda}+\Phi\right)=0&\text{on } \partial\Omega,
    \end{cases}
\end{equation*}
to a finite-dimensional one. We expand
\begin{align*}
S_1\left(u_{\mathbf P,\Lambda}+\Phi\right)&=S_1\left(u_{\mathbf P,\Lambda}\right)+\widetilde{L}_0\left(\Phi-\frac{\int_\Omega  e^{u_{\mathbf P,\Lambda}}\Phi}{\int_\Omega e^{u_{\mathbf P,\Lambda}}}\right)+N_1\left[\Phi\right],\\
S_2\left(u_{\mathbf P,\Lambda}+\Phi\right)&=S_2\left(u_{\mathbf P,\Lambda}\right)+\widetilde{L}_1\left(\Phi-\frac{\int_{\partial\Omega}  e^{\frac{u_{\mathbf P,\Lambda}}{2}}\Phi}{\int_{\partial\Omega} e^{\frac{u_{\mathbf P,\Lambda}}{2}}}\right)+N_2\left[\Phi\right],
\end{align*}
where \(\widetilde L_0\) and \(\widetilde L_1\) are defined in Section~4, and the nonlinear terms
\begin{align}\label{N1}
    N_1\left[\Phi\right]:=2\rho \left( \frac{e^{u_{\mathbf P,\Lambda}}}{\int_\Omega e^{u_{\mathbf P,\Lambda}}} \left(\Phi - \frac{\int_\Omega  e^{u_{\mathbf P,\Lambda}}\Phi}{\int_\Omega e^{u_{\mathbf P,\Lambda}}}\right) -\frac{e^{u_{\mathbf P,\Lambda}+\Phi}}{\int_\Omega e^{u_{\mathbf P,\Lambda}+\Phi}} + \frac{e^{u_{\mathbf P,\Lambda}}}{\int_\Omega e^{u_{\mathbf P,\Lambda}}} \right),
\end{align}
\begin{align}\label{N2}
    N_2\left[\Phi\right]:= 2\rho' \left( \frac{1}{2}\frac{e^{\frac{u_{\mathbf P,\Lambda}}{2}}}{\int_{\partial\Omega} e^{\frac{u_{\mathbf P,\Lambda}}{2}}} \left(\Phi - \frac{\int_{\partial\Omega}  e^{\frac{u_{\mathbf P,\Lambda}}{2}}\Phi}{\int_{\partial\Omega} e^{\frac{u_{\mathbf P,\Lambda}}{2}}}\right) - \frac{e^{\frac{u_{\mathbf P,\Lambda}+\Phi}{2}}}{\int_{\partial\Omega} e^{\frac{u_{\mathbf P,\Lambda}+\Phi}{2}}} + \frac{e^{\frac{u_{\mathbf P,\Lambda}}{2}}}{\int_{\partial\Omega} e^{\frac{u_{\mathbf P,\Lambda}}{2}}} \right)
\end{align}
are quadratic in \(\Phi\). In the rescaled variables we write \(N_i\left[\phi\right]\left(y\right):=N_i\left[\Phi\right]\left(\lambda y\right)\), \(i=1,2\), where \(\phi\left(y\right)=\Phi\left(\lambda y\right)\).

We first solve the projected problem
\begin{equation}
\label{linear}
\left\{
\begin{aligned}
{}&L_0\left(\phi\right)+K_{0,\lambda}\left(\phi\right)=-\lambda^2\left[S_1\left(u_{\mathbf P,\Lambda}\right)\left(\lambda y\right)+N_1\left[\phi\right]\right]+\sum_{i=0}^{2}\sum_{j=1}^{m}b_{i,j} \widehat{Z}_{i,j}^0
+\sum_{i=0}^{1}\sum_{j=m+1}^{m+n} b_{i,j} \widehat{Z}_{i,j}^0,
&& \text{in } \Omega_\lambda,
\\[1mm]
{}&
L_1\left(\phi\right)+K_{1,\lambda}\left(\phi\right)=-\lambda \left[S_2\left(u_{\mathbf P,\Lambda}\right)\left(\lambda y\right)+N_2\left[\phi\right]\right]
        +\sum_{i=0}^{1}\sum_{j=m+1}^{m+n} b_{i,j} \widehat{Z}_{i,j}^1,
&& \text{on } \partial\Omega_\lambda,
\end{aligned}
\right.
\end{equation}
together with \eqref{eq:final-centered-orthogonality} and
\eqref{eq:final-compact-gauge}.
The right-hand side of \eqref{linear} satisfies the compatibility condition \eqref{eq:final-data-compatibility}. Indeed, for every smooth function \(v\), the divergence theorem gives
\[
\int_\Omega S_1\left(v\right)+\int_{\partial\Omega}S_2\left(v\right)=-\int_\Omega\Delta v+\int_{\partial\Omega}\partial_\nu v-2\rho+2\left(\rho+\rho'\right)-2\rho'=0;
\]
the same holds for the linearized operator by \eqref{eq:zero-total-integral}, and hence for \(N_1,N_2\), which are the differences between these quantities. Since the change of variables \(x=\lambda y\) turns \(\int_\Omega S_1\,dx\) into \(\int_{\Omega_\lambda}\lambda^2S_1\left(\lambda y\right)\,dy\) and \(\int_{\partial\Omega}S_2\,dS\) into \(\int_{\partial\Omega_\lambda}\lambda S_2\left(\lambda y\right)\,dS_y\), the claim follows.

Before carrying out the reduction, we estimate the error \(\left(S_1\left(u_{\mathbf P,\Lambda}\right),S_2\left(u_{\mathbf P,\Lambda}\right)\right)\) in the weighted norms.

\begin{lemma}\label{errorterm}
Let \(\mathbf P\in\Pi_\eta\) and \(\Lambda\in\Lambda_\alpha\), assume \eqref{eq:final-zeta-tube}--\eqref{eq:final-scale-wedge}, and let \(r>0\) be small. Then, for \(j\in\mathcal N\) and \(\left|z\right|\leq \frac{r}{\lambda_j}\),
$$\left|S_1\left(u_{\mathbf P,\Lambda}\right)\left(P_j+\lambda_j z\right)\right|\le C\,\frac{\left|\log\lambda\right|+\left|z\right|}{\lambda\left(1+\left|z\right|^2\right)^2}+C\,\frac{\left|z\right|^2}{\left(1+\left|z\right|^2\right)^2}+C\lambda,$$
and, for \(j\in\mathcal N_b\) and \(\left|z\right|\leq \frac{r}{\lambda_j}\),
$$\left|S_2\left(u_{\mathbf P,\Lambda}\right)\left(P_j+\lambda_j z\right)\right|\le C\,\frac{\left|\log\lambda\right|+\left|z\right|+\lambda\left|z\right|^2}{1+\left|z\right|^2}+C\lambda.$$
Moreover, \(\left|S_1\left(u_{\mathbf P,\Lambda}\right)\right|\leq C\lambda\) in \(\Omega\setminus\bigcup_{j\in\mathcal{N}}B_r\left(P_j\right)\) and \(\left|S_2\left(u_{\mathbf P,\Lambda}\right)\right|\leq C\lambda\) on \(\partial\Omega\setminus\bigcup_{j\in\mathcal{N}_b}B_r\left(P_j\right)\).
\end{lemma}
    
\begin{proof}
By \eqref{eq:interior-bubble} and \eqref{single-bubble-model}, \(S_1\left(u_{\mathbf P,\Lambda}\right)=S_{11}-S_{12}\), where
\[
S_{11}:=\frac{2\left(\rho+\rho'\right)}{\left|\Omega\right|}-\sum_{j\in\mathcal N}m_j,
\]
\[
S_{12}:=\frac{2\rho e^{u_{\mathbf P,\Lambda}}}{\int_\Omega e^{u_{\mathbf P,\Lambda}}}-\sum_{j\in\mathcal N_i}\frac{8\lambda_j^2}{\left(\lambda_j^2+\left|x-P_j\right|^2\right)^2}-\sum_{j\in\mathcal N_b}\frac{8\lambda_j^2}{\left(\lambda_j^2+\left|x-P_j-c\lambda_j\nu\left(P_j\right)\right|^2\right)^2},
\]
and, for \(j\in\mathcal N_b\), \(m_j\) denotes the constant \(m_0\) in \eqref{single-bubble-model} with \(\left(P,\lambda\right)=\left(P_j,\lambda_j\right)\).

By the expansions of \(m_j\) in Section~3 and since \(2\rho_0+2\rho_0'=8\pi m+4\pi n\), we have
\[
S_{11}=O\left(\left|\delta\rho\right|+\left|\delta\rho'\right|+\lambda\right)=O\left(\lambda\right).
\]
By \eqref{eq:final-relative-scales} and \eqref{eq:final-zeta-tube},
\[
\frac{e^{G_j}}{\lambda_j^2}
=\frac{e^{G_{m+1}}}{\lambda^2}\left(1+O\left(\lambda\left|\log\lambda\right|\right)\right),\qquad
\frac{e^{\frac{G_j}{2}}}{\lambda_j}
=\frac{e^{\frac{G_{m+1}}{2}}}{\lambda}\left(1+O\left(\lambda\left|\log\lambda\right|\right)\right).
\]
We write \(S_{12}\left(P_j+\lambda_jz\right)\) by means of \eqref{uplambda-ni}--\eqref{uplambda-nb}, \eqref{m1}, \eqref{log1} and these identities. Since \(2\rho_0=8\pi m+4\pi n\left(1-\frac{c_0}{\sqrt{1+c_0^2}}\right)\) is the leading part of \(\frac{8\lambda^2}{e^{G_{m+1}}}M_1\), the leading terms cancel, and for \(\left|z\right|\le \frac{r}{\lambda_j}\) we obtain
\[
S_{12}\left(P_j+\lambda_jz\right)
=\frac{O\left(\left|\delta\rho\right|+\lambda\left|\log\lambda\right|+\lambda\left|z\right|+\lambda^2\left|z\right|^2\right)}
{\lambda_j^2\left(1+\left|z\right|^2\right)^2}+O\left(\lambda^2\right),
\]
where, for a boundary bubble, we used that \(1+z_1^2+\left(z_2+c_0\right)^2\) is comparable to \(1+\left|z\right|^2\) for \(\left|z\right|\le\frac{r}{\lambda_j}\), since \(z_2\ge-C\lambda_jz_1^2\) there. Similarly, using \eqref{m1}, \eqref{bound}, the boundary condition in \eqref{single-bubble-model} and \(2\rho_0'=\frac{4\pi nc_0}{\sqrt{1+c_0^2}}\), we get
\[
S_2\left(u_{\mathbf P,\Lambda}\right)\left(P_j+\lambda_jz\right)
=\frac{O\left(\left|\delta\rho'\right|+\lambda\left|\log\lambda\right|+\lambda\left|z\right|+\lambda^2\left|z\right|^2\right)}
{\lambda_j\left(1+\left|z\right|^2\right)}+O\left(\lambda\right),\qquad j\in\mathcal N_b.
\]
Outside the balls \(B_r\left(P_j\right)\), \(S_{12}=O\left(\lambda^2\right)\) and \(S_2=O\left(\lambda\right)\).
Since \(\left|\delta\rho\right|+\left|\delta\rho'\right|=O\left(\lambda\right)\) and \(\lambda_j\in\left[\alpha\lambda,\frac{\lambda}{\alpha}\right]\),
these estimates give the stated bounds.
\end{proof}

\begin{lemma}\label{lem:final-residual}
Under the assumptions of Lemma~\ref{errorterm},
\begin{equation}\label{eq:final-residual-est}
\lambda^2
\left\|S_1\left(u_{\mathbf P,\Lambda}\right)\left(\lambda\cdot\right)\right\|_{*,\Omega_\lambda}
+
\lambda
\left\|S_2\left(u_{\mathbf P,\Lambda}\right)\left(\lambda\cdot\right)\right\|_{*,\partial\Omega_\lambda}
\leq
C\lambda^{\frac1{1+\sigma}}.
\end{equation}
\end{lemma}
\begin{proof}
This follows from Lemma~\ref{errorterm} by comparing each term with the weights in the norms. The largest contribution comes from the term \(C\frac{\left|z\right|}{1+\left|z\right|^2}\) in the estimate of \(S_2\), which gives at most \(\frac{C\lambda}{1+\left|z\right|}\) in \(\lambda S_2\left(u_{\mathbf P,\Lambda}\right)\left(\lambda\cdot\right)\). Distinguishing the cases \(\frac{1}{\left(1+\left|z\right|\right)^{1+\sigma}}\ge\lambda\) and \(\frac{1}{\left(1+\left|z\right|\right)^{1+\sigma}}<\lambda\), we get
\[
\frac{\lambda}{1+\left|z\right|}\le\lambda^{\frac1{1+\sigma}}\left[\frac{1}{\left(1+\left|z\right|\right)^{1+\sigma}}+\lambda\right].
\]
The other terms give smaller contributions.
\end{proof}

\begin{proposition}\label{existence}
Assume \eqref{eq:final-zeta-tube}--\eqref{eq:final-scale-wedge}. Then, for \(\lambda_0\) sufficiently small, for every \(\mathbf P\in\Pi_\eta\) and \(\Lambda\in\Lambda_\alpha\)
the projected nonlinear problem \eqref{linear} has a unique
solution
\(
\left(\phi_{\mathbf P,\Lambda},\mathbf b_{\mathbf P,\Lambda}\right)
\)
satisfying
\eqref{eq:final-centered-orthogonality},
\eqref{eq:final-compact-gauge} and
\begin{equation}
\label{eq:final-phi-est}
\left\|\phi_{\mathbf P,\Lambda}\right\|_{\infty}
\leq
C\lambda^{\frac{1}{1+\sigma}}\left|\log\lambda\right|.
\end{equation}
Moreover,
\begin{equation}
\label{eq:final-b-est}
\left|\mathbf b_{\mathbf P,\Lambda}\right|
\leq
C\lambda^{\frac{1}{1+\sigma}}.
\end{equation}
\end{proposition}

\begin{proof}
Let \(\mathcal T\) denote
the solution operator of Proposition~\ref{prop:final-centered-inverse}, which maps the data \(\left(f_0,f_1\right)\) to \(\phi\).
Problem \eqref{linear} is equivalent to the fixed-point problem
\[
\phi=\mathcal A\left(\phi\right)
:=\mathcal T\left(-\lambda^2\left[S_1\left(u_{\mathbf P,\Lambda}\right)\left(\lambda\cdot\right)+N_1\left[\phi\right]\right],
-\lambda\left[S_2\left(u_{\mathbf P,\Lambda}\right)\left(\lambda\cdot\right)+N_2\left[\phi\right]\right]\right).
\]
A Taylor expansion in \eqref{N1}--\eqref{N2} gives, for \(\left\|\phi\right\|_\infty,\left\|\phi_1\right\|_\infty,\left\|\phi_2\right\|_\infty\le1\),
$$\lambda^2\left\|N_1\left[\phi\right]\right\|_{*,\Omega_\lambda}+\lambda\left\|N_2\left[\phi\right]\right\|_{*,\partial\Omega_\lambda}
\le C\left\|\phi\right\|_\infty^2,$$
$$\lambda^2\left\|N_1\left[\phi_1\right]-N_1\left[\phi_2\right]\right\|_{*,\Omega_\lambda}+\lambda\left\|N_2\left[\phi_1\right]-N_2\left[\phi_2\right]\right\|_{*,\partial\Omega_\lambda}
\le C\left(\left\|\phi_1\right\|_\infty+\left\|\phi_2\right\|_\infty\right)\left\|\phi_1-\phi_2\right\|_\infty.$$
On the ball \(B_\Lambda:=\left\{\phi\in\mathcal C_{\mathbf P,\Lambda}:
\left\|\phi\right\|_\infty\le C_*\lambda^{\frac{1}{1+\sigma}} \left|\log\lambda\right|\right\}\), the estimate \eqref{eq:final-centered-inverse-est} and Lemma~\ref{lem:final-residual} yield
\[
\left\|\mathcal A\left(\phi\right)\right\|_\infty\le C\left|\log\lambda\right|\left(\lambda^\frac{1}{1+\sigma}+C_*^2\lambda^{\frac{2}{1+\sigma}}\left|\log\lambda\right|^2\right),\qquad
\left\|\mathcal A\left(\phi_1\right)-\mathcal A\left(\phi_2\right)\right\|_\infty
\le CC_*\lambda^{\frac{1}{1+\sigma}} \left|\log\lambda\right|^2\left\|\phi_1-\phi_2\right\|_\infty.
\]
Choosing first \(C_*\) large and then \(\lambda\) small, \(\mathcal A\) maps \(B_\Lambda\) into itself and is a contraction there, so the contraction mapping
principle gives a unique fixed point in \(B_\Lambda\).
Finally, \eqref{eq:final-centered-b-est} gives
\(\left|\mathbf b\right|\le C\left(\lambda^\frac{1}{1+\sigma}+\left\|\phi\right\|_\infty^2\right)\le C\lambda^\frac{1}{1+\sigma}\).
\end{proof}

In the original variables we set \(\Phi_{\mathbf P,\Lambda}\left(x\right):=\phi_{\mathbf P,\Lambda}\left(\frac{x}{\lambda}\right)\) and
\[
\widetilde Z_{i,j}^0\left(x\right):=\frac{\widehat Z_{i,j}^0\left(\frac{x}{\lambda}\right)}{\lambda^{2}},
\qquad
\widetilde Z_{i,j}^1\left(x\right):=\frac{\widehat Z_{i,j}^1\left(\frac{x}{\lambda}\right)}{\lambda},
\qquad
\left\langle \widetilde Z_{i,j},v\right\rangle 
:=\int_\Omega\widetilde Z_{i,j}^0v\,dx
+\int_{\partial\Omega}\widetilde Z_{i,j}^1v\,dS,
\]
so that \(\left\langle \widetilde Z_{i,j},1\right\rangle =0\) by \eqref{eq:final-centered-mass}.
We now show that \(\left(\Phi_{\mathbf P,\Lambda},\mathbf b_{\mathbf P,\Lambda}\right)\) depends smoothly on the parameters, with bounds on its derivatives which are needed in Section~6.
All the sums over \(\left(i,j\right)\) below run over the admissible pairs.

\begin{lemma}\label{lem:final-zeta-regularity}
Let the assumptions of Proposition~\ref{existence} hold, and let
\(\left(\Phi_{\mathbf P,\Lambda},\mathbf b_{\mathbf P,\Lambda}\right)\)
be as above. Then this pair is of class \(C^\infty\) with respect to
\(\left(\mathbf P,\lambda,\boldsymbol\zeta\right)\).
Moreover, let \(\left(\rho,\rho'\right)\) be fixed and let
\(
D_\lambda:=\lambda\partial_\lambda
\).
For every integer \(N\ge1\) there are constants \(C_N>0\)
and integers \(M_N\ge0\) such that, for \(r,k\ge0\) with \(1\le r+k\le N\) and uniformly in the admissible
parameters,
\begin{equation}
\left\|D_\lambda^rD_{\boldsymbol\zeta}^k
\Phi_{\mathbf P,\Lambda}\right\|_{L^\infty\left(\Omega\right)}
+
\left\|\nabla D_\lambda^rD_{\boldsymbol\zeta}^k
\Phi_{\mathbf P,\Lambda}\right\|_{L^2\left(\Omega\right)}
+
\left|D_\lambda^rD_{\boldsymbol\zeta}^k
\mathbf b_{\mathbf P,\Lambda}\right|
\le C_N\left|\log\lambda\right|^{M_N}.
\label{eq:final-zeta-regularity-est}
\end{equation}
Furthermore, with \(\boldsymbol\zeta\) fixed,
\begin{equation}\label{eq:final-lambda-regularity-est}
\left\|D_\varrho\Phi_{\mathbf P,\Lambda}\right\|_{L^\infty\left(\Omega\right)}
\le C\lambda^{\frac1{1+\sigma}}\left|\log\lambda\right|^2
\end{equation}
for every \(D_\varrho\in\left\{D_\lambda\right\}\cup\left\{\lambda_j\partial_{P_{j,\ell}}:j\in\mathcal N_i,\ \ell=1,2\right\}\cup\left\{\lambda_j\partial_{s_j}:j\in\mathcal N_b\right\}\), where \(P_{j,\ell}\) are the components of \(P_j\) and \(s_j\) is the arclength coordinate of \(P_j\) on \(\partial\Omega\). Here the derivatives of \(\Phi_{\mathbf P,\Lambda}\) are taken at fixed \(x\in\overline\Omega\).
\end{lemma}

\begin{proof}
Write \(u=u_{\mathbf P,\Lambda}\) and \(\Phi=\Phi_{\mathbf P,\Lambda}\), and let \(S'\left(u\right):=\left(L_0+K_{0,\lambda}, L_1+K_{1,\lambda}\right)\) denote the linearized operator in the rescaled variables.
We first need a version of Proposition~\ref{prop:final-centered-inverse} without the conditions \eqref{eq:final-centered-orthogonality} and \eqref{eq:final-compact-gauge}. Let \(v\) solve the linear problem of Proposition~\ref{prop:final-centered-inverse} with data \(\left(f_0,f_1\right)\), and set
$$w:=v-\sum_{j\in\mathcal N_i}\sum_{l=0}^2a_{l,j}\chi_{2R,j}\psi_{l,j}-\sum_{j\in\mathcal N_b}\sum_{l=0}^1a_{l,j}\chi_{2R,j}\gamma_{l,j}-a.$$
Since \(\chi_{2R,j}=1\) on the supports of \(\widehat Z^0_{i,j}\) and \(\widehat Z^1_{i,j}\), and constants satisfy \eqref{eq:final-centered-orthogonality} by \eqref{eq:final-centered-mass}, \(w\) satisfies \eqref{eq:final-centered-orthogonality} if \(\left(a_{l,j}\right)_l\) solves a linear system whose matrix is the transpose of \(M_{\lambda,j}\), and then \eqref{eq:final-compact-gauge} for a suitable \(a\in\mathbb R\). Hence
$$\left|a_{l,j}\right|\le C\sum_{i,j}\left|\int_{\Omega_\lambda}\widehat Z_{i,j}^{0}v+\int_{\partial\Omega_\lambda}\widehat Z_{i,j}^{1}v\right|,\qquad \left|a\right|\le\left|\int_{\Omega_\lambda}\vartheta_{m+1,\lambda}v\right|+C\sum_{l,j}\left|a_{l,j}\right|.$$
Since \(S'\left(u\right)\left[\chi_{2R,j}\psi_{l,j}\right]\) and \(S'\left(u\right)\left[\chi_{2R,j}\gamma_{l,j}\right]\) are bounded in the weighted norms and \(S'\left(u\right)\left[1\right]=0\), applying Proposition~\ref{prop:final-centered-inverse} to \(w\) we get
\begin{equation}\label{eq:lem55-nonhomogeneous-constraints}
\left\|v\right\|_\infty\le C\left|\log\lambda\right|\left(\left\|f_0\right\|_{*,\Omega_\lambda}+\left\|f_1\right\|_{*,\partial\Omega_\lambda}+\sum_{i,j}\left|\int_{\Omega_\lambda}\widehat Z_{i,j}^{0}v+\int_{\partial\Omega_\lambda}\widehat Z_{i,j}^{1}v\right|\right)+C\left|\int_{\Omega_\lambda}\vartheta_{m+1,\lambda}v\right|.
\end{equation}
Moreover, \(\left(S'\left(u+\Phi\right)-S'\left(u\right)\right)\left[v\right]\) is bounded in the weighted norms by \(C\left\|\Phi\right\|_\infty\left\|v\right\|_\infty\), and \(\left|\log\lambda\right|\left\|\Phi\right\|_\infty=O\left(\lambda^{\frac{1}{1+\sigma}}\left|\log\lambda\right|^2\right)=o\left(1\right)\). Hence \eqref{eq:lem55-nonhomogeneous-constraints} holds also with \(S'\left(u+\Phi\right)\) in place of \(S'\left(u\right)\).

We now prove the regularity. Consider the map
\[
\mathcal F\left(\Psi,\boldsymbol b;
\mathbf P,\lambda,\boldsymbol\zeta\right)
:=
\left(
\begin{array}{c}
\displaystyle
S_1\left(u_{\mathbf P,\Lambda}+\Psi\right)
-\sum_{i,j}b_{i,j}\widetilde Z_{i,j}^0
\\[1mm]
\displaystyle
S_2\left(u_{\mathbf P,\Lambda}+\Psi\right)
-\sum_{i,j}b_{i,j}\widetilde Z_{i,j}^1
\\[1mm]
\displaystyle
\left(
\left\langle \widetilde Z_{i,j},\Psi\right\rangle 
\right)_{i,j}
\\[1mm]
\displaystyle
\int_\Omega
\frac{\vartheta_{m+1,\lambda}\left(\frac{x}{\lambda}\right)
\Psi\left(x\right)}{\lambda^{2}}\,dx
\end{array}
\right),
\qquad \Psi\in C^{2,\alpha}\left(\overline\Omega\right),\ \boldsymbol b\in\mathbb R^{3m+2n},
\]
whose first two components have zero total integral, as in Proposition~\ref{prop:final-centered-inverse}. It vanishes at \(\left(\Phi_{\mathbf P,\Lambda},\mathbf b_{\mathbf P,\Lambda}\right)\). With \(S_i'\left(u+\Phi\right)\) replaced by \(S_i'\left(u\right)\), its differential with respect to \(\left(\Psi,\boldsymbol b\right)\) is an isomorphism by Proposition~\ref{prop:final-centered-inverse} and \eqref{eq:lem55-nonhomogeneous-constraints}. Since \(S'\left(u+\Phi\right)-S'\left(u\right)\) is compact, and the differential at \(\left(\Phi_{\mathbf P,\Lambda},\mathbf b_{\mathbf P,\Lambda}\right)\) is injective by \eqref{eq:lem55-nonhomogeneous-constraints} with \(S'\left(u+\Phi\right)\), it is an isomorphism. The projected bubbles solve linear Neumann problems whose data depend smoothly on \(\left(P_j,\lambda_j\right)\), the maps \(\mathcal Q_{P_j}\) depend smoothly on \(P_j\), and \(d_j\left(\mathbf P\right)\) is smooth on \(\Pi_\eta\), since \(R_b\) is smooth on \(\partial\Omega\times\partial\Omega\) by Lemma~\ref{lem:smooth-reflection}. Hence \(\mathcal F\) is of class \(C^\infty\), and the implicit function theorem gives the asserted regularity of \(\left(\Phi_{\mathbf P,\Lambda},\mathbf b_{\mathbf P,\Lambda}\right)\).

Next we estimate the derivatives of \(u\), \(W_{0,\lambda}\), \(W_{1,\lambda}\) and \(S_i\left(u\right)\). For \(j\ne m+1\) we have \(\partial_{\zeta_j}=\lambda_j\partial_{\lambda_j}\). Differentiating the right-hand sides of \eqref{eq:interior-bubble} and \eqref{single-bubble-model} and using the Green representation formula, we get \(\left\|D_\lambda^rD_{\boldsymbol\zeta}^ku\right\|_\infty\le C_{r,k}\left|\log\lambda\right|\) for \(r+k\ge1\). Since, for a derivative \(D\) with respect to the parameters,
$$D\left(\frac{e^u}{\int_\Omega e^u}\right)=\frac{e^u}{\int_\Omega e^u}\left(Du-\frac{\int_\Omega e^uDu}{\int_\Omega e^u}\right),\qquad
D\left(\frac{e^{\frac{u}{2}}}{\int_{\partial\Omega}e^{\frac{u}{2}}}\right)=\frac{e^{\frac{u}{2}}}{2\int_{\partial\Omega}e^{\frac{u}{2}}}\left(Du-\frac{\int_{\partial\Omega}e^{\frac{u}{2}}Du}{\int_{\partial\Omega}e^{\frac{u}{2}}}\right),$$
the derivatives of any fixed order of \(W_{0,\lambda}\), \(W_{1,\lambda}\), \(\lambda^2S_1\left(u\right)\left(\lambda\cdot\right)\) and \(\lambda S_2\left(u\right)\left(\lambda\cdot\right)\) are bounded by fixed powers of \(\left|\log\lambda\right|\) in the weighted norms. For \(D_\varrho\) we have \(\left\|D_\varrho u\right\|_\infty\le C\) and, moreover,
\begin{equation}\label{eq:Drho-residual}
\lambda^2\left\|\left(D_\varrho S_1\left(u\right)\right)\left(\lambda\cdot\right)\right\|_{*,\Omega_\lambda}
+\lambda\left\|\left(D_\varrho S_2\left(u\right)\right)\left(\lambda\cdot\right)\right\|_{*,\partial\Omega_\lambda}
\le C\lambda^{\frac{1}{1+\sigma}}.
\end{equation}
Indeed, let \(D_\varrho^\Lambda\) denote \(\lambda_j\partial_{P_{j,\ell}}\), or \(\lambda_j\partial_{s_j}\), at fixed \(\Lambda\). We differentiate the explicit expressions of \(S_1\left(u\right)\) and \(S_2\left(u\right)\) with respect to \(\lambda\) or \(P_j\) and then expand them as in the proof of Lemma~\ref{errorterm}, using \(D_\varrho^\Lambda z=-e_\ell\) and \(D_\lambda z=-z\) for \(z=\frac{x-P_j}{\lambda_j}\). We find that \(D_\varrho^\Lambda S_i\left(u\right)\) and \(D_\lambda S_i\left(u\right)\) satisfy the bounds of Lemma~\ref{errorterm}, and hence \eqref{eq:Drho-residual}, as in the proof of Lemma~\ref{lem:final-residual}. At fixed \(\left(\lambda,\boldsymbol\zeta\right)\) we have
\[
\lambda_j\partial_{P_{j,\ell}}=D_\varrho^\Lambda+
\lambda_j\sum_{k\ne m+1}\left(\partial_{P_{j,\ell}}\log d_k\right)\partial_{\zeta_k},
\]
and similarly for \(\lambda_j\partial_{s_j}\). The coefficients \(\partial_{P_{j,\ell}}\log d_k\) are bounded, so, by the bounds on the \(\boldsymbol\zeta\)-derivatives above, the last term is \(O\left(\lambda\left|\log\lambda\right|^M\right)=o\left(\lambda^{\frac{1}{1+\sigma}}\right)\) in the weighted norms, which gives \eqref{eq:Drho-residual}.

We now prove the estimates. Let \(D\) be a first-order derivative with respect to the parameters, taken at fixed \(x\in\overline\Omega\). Differentiating \(\mathcal F\left(\Phi_{\mathbf P,\Lambda},\mathbf b_{\mathbf P,\Lambda};\mathbf P,\lambda,\boldsymbol\zeta\right)=0\) gives
$$S_1'\left(u+\Phi\right)\left[D\Phi\right]=-D\left(S_1\left(u\right)\right)-\left(S_1'\left(u+\Phi\right)-S_1'\left(u\right)\right)\left[Du\right]+\sum_{i,j}\left(Db_{i,j}\right)\widetilde Z_{i,j}^0+\sum_{i,j}b_{i,j}D\widetilde Z_{i,j}^0,$$
$$S_2'\left(u+\Phi\right)\left[D\Phi\right]=-D\left(S_2\left(u\right)\right)-\left(S_2'\left(u+\Phi\right)-S_2'\left(u\right)\right)\left[Du\right]+\sum_{i,j}\left(Db_{i,j}\right)\widetilde Z_{i,j}^1+\sum_{i,j}b_{i,j}D\widetilde Z_{i,j}^1,$$
together with \(\left\langle \widetilde Z_{i,j},D\Phi\right\rangle=-\left\langle D\widetilde Z_{i,j},\Phi\right\rangle\) and
\[
\int_{\Omega_\lambda}\vartheta_{m+1,\lambda}\left(y\right)\left(D\Phi\right)\left(\lambda y\right)\,dy
=-\int_\Omega D\left[\frac{\vartheta_{m+1,\lambda}\left(\frac{x}{\lambda}\right)}{\lambda^{2}}\right]\Phi\left(x\right)\,dx.
\]
For \(D=D_\varrho\), by \eqref{eq:Drho-residual}, \eqref{eq:final-phi-est} and \eqref{eq:final-b-est}, the right-hand sides of these identities are bounded, in the weighted norms and in absolute value respectively, by \(C\left(\lambda^{\frac{1}{1+\sigma}}+\left\|\Phi\right\|_\infty+\left|\mathbf b\right|\right)\le C\lambda^{\frac{1}{1+\sigma}}\left|\log\lambda\right|\). Then \eqref{eq:lem55-nonhomogeneous-constraints} gives \eqref{eq:final-lambda-regularity-est}.

For the derivatives \(D_\lambda^rD_{\boldsymbol\zeta}^k\) we argue by induction on \(N=r+k\). Applying \(D_\lambda^rD_{\boldsymbol\zeta}^k\) to the equations and to the constraints and using the product and chain rules, we see that \(\left(D_\lambda^rD_{\boldsymbol\zeta}^k\Phi,D_\lambda^rD_{\boldsymbol\zeta}^k\mathbf b\right)\) solves the same linear problem with \(S'\left(u+\Phi\right)\). Its data are sums of products of derivatives of order at most \(N\) of \(u\), \(W_{0,\lambda}\), \(W_{1,\lambda}\), \(\widetilde Z_{i,j}\), \(S_i\left(u\right)\), which are bounded by powers of \(\left|\log\lambda\right|\), and of derivatives of order less than \(N\) of \(\Phi\) and \(\mathbf b\), which are bounded by the induction hypothesis. Therefore \eqref{eq:lem55-nonhomogeneous-constraints} and \eqref{eq:final-centered-b-est} give
\[
\left\|D_\lambda^rD_{\boldsymbol\zeta}^k\Phi\right\|_\infty
+
\left|D_\lambda^rD_{\boldsymbol\zeta}^k\mathbf b\right|
\le C_N\left|\log\lambda\right|^{M_N}.
\]
Multiplying the differentiated equations by \(D_\lambda^rD_{\boldsymbol\zeta}^k\Phi\) and integrating by parts, since \(W_{0,\lambda}\), \(W_{1,\lambda}\) and the data are bounded in \(L^1\), we get
\[
\left\|\nabla D_\lambda^rD_{\boldsymbol\zeta}^k\Phi\right\|_2^2
\le
C\left\|D_\lambda^rD_{\boldsymbol\zeta}^k\Phi\right\|_\infty^2
+
C_N\left|\log\lambda\right|^{M_N}
\left\|D_\lambda^rD_{\boldsymbol\zeta}^k\Phi\right\|_\infty,
\]
and, increasing \(M_N\) if necessary, \eqref{eq:final-zeta-regularity-est} follows.
\end{proof}

\section{Solving the reduced problem}

Let \(\Phi_{\mathbf P,\Lambda}\) and \(\mathbf b_{\mathbf P,\Lambda}=\left(b_{i,j}\right)\) be given by Proposition~\ref{existence}, where \(\Lambda\) and \(\left(\lambda,\boldsymbol\zeta\right)\) are related by \eqref{eq:final-relative-scales}, and set
\[
\mathcal U_{\mathbf P,\lambda,\boldsymbol\zeta}
:=u_{\mathbf P,\Lambda}+\Phi_{\mathbf P,\Lambda},
\qquad
I\left(\mathbf P,\lambda,\boldsymbol\zeta\right)
:=J\left(\mathcal U_{\mathbf P,\lambda,\boldsymbol\zeta}\right).
\]
By construction, \(\mathcal U_{\mathbf P,\lambda,\boldsymbol\zeta}\) solves the projected equation
\begin{equation}\label{eq:final-projected-physical}
\left\{
\begin{aligned}
\lambda^2S_1\left(\mathcal U_{\mathbf P,\lambda,\boldsymbol\zeta}\right)\left(\lambda y\right)
&=
\sum_{i=0}^2\sum_{j=1}^m
b_{i,j}\widehat Z_{i,j}^0
+
\sum_{i=0}^1\sum_{j=m+1}^{m+n}
b_{i,j}\widehat Z_{i,j}^0,
&&y\in\Omega_\lambda,
\\
\lambda S_2\left(\mathcal U_{\mathbf P,\lambda,\boldsymbol\zeta}\right)\left(\lambda y\right)
&=
\sum_{i=0}^1\sum_{j=m+1}^{m+n}
b_{i,j}\widehat Z_{i,j}^1,
&&y\in\partial\Omega_\lambda.
\end{aligned}
\right.
\end{equation}
We consider the derivatives with respect to \(\left(\mathbf P,\Lambda\right)\)
$$D_{0,j}:=\lambda_j\partial_{P_{j,1}},\quad
D_{1,j}:=\lambda_j\partial_{P_{j,2}},\quad
D_{2,j}:=-\lambda_j\partial_{\lambda_j},\qquad j\in\mathcal N_i,$$
and \(D_{0,j}:=\lambda_j\partial_{s_j}\), \(D_{1,j}:=-\lambda_j\partial_{\lambda_j}\) for \(j\in\mathcal N_b\), and we set \(Y_{i,j}:=D_{i,j}\mathcal U_{\mathbf P,\lambda,\boldsymbol\zeta}\).
\begin{proposition}\label{prop:final-tangent-range}
Under the assumptions of Proposition~\ref{existence}, for every admissible \(\left(a,k\right)\),
\begin{equation}\label{eq:final-tangent-range}
D_{a,k}I=\sum_{i,j}\left\langle\widetilde Z_{i,j},Y_{a,k}\right\rangle b_{i,j}.
\end{equation}
Moreover, as \(\lambda\to0\), the matrix \(\mathbb M_\lambda:=\left(\left\langle\widetilde Z_{i,j},Y_{a,k}\right\rangle\right)_{\left(a,k\right),\left(i,j\right)}\) converges, uniformly in the admissible parameters, to the block diagonal matrix with diagonal blocks \(M_j\left(R\right)\), \(j\in\mathcal N\). Consequently, for \(\lambda\) sufficiently small, \(\nabla_{\mathbf P,\lambda,\boldsymbol\zeta}I=0\) if and only if \(\mathbf b=0\).
\end{proposition}

\begin{proof}
By \eqref{eq:Jprime} and \eqref{eq:final-projected-physical}, with the change of variables \(x=\lambda y\),
$$D_{a,k}I=\int_\Omega S_1\left(\mathcal U_{\mathbf P,\lambda,\boldsymbol\zeta}\right)Y_{a,k}+\int_{\partial\Omega}S_2\left(\mathcal U_{\mathbf P,\lambda,\boldsymbol\zeta}\right)Y_{a,k}=\sum_{i,j}b_{i,j}\left\langle\widetilde Z_{i,j},Y_{a,k}\right\rangle,$$
which is \eqref{eq:final-tangent-range}. Differentiating \eqref{eq:final-centered-orthogonality} we get
$$\left\langle \widetilde Z_{i,j},D_{a,k}\Phi_{\mathbf P,\Lambda}\right\rangle=-\left\langle D_{a,k}\widetilde Z_{i,j},\Phi_{\mathbf P,\Lambda}\right\rangle=o\left(1\right),$$
since \(\left\|\Phi_{\mathbf P,\Lambda}\right\|_\infty=o\left(1\right)\) and \(D_{a,k}\widetilde Z^0_{i,j}\), \(D_{a,k}\widetilde Z^1_{i,j}\) are bounded in \(L^1\left(\Omega\right)\) and \(L^1\left(\partial\Omega\right)\). Hence \(\left\langle\widetilde Z_{i,j},Y_{a,k}\right\rangle=\left\langle\widetilde Z_{i,j},D_{a,k}u_{\mathbf P,\Lambda}\right\rangle+o\left(1\right)\). For \(x=P_j+\lambda_jz\), locally uniformly in \(z\),
$$D_{0,j}u_{\mathbf P,\Lambda}\to\psi_0,\qquad D_{1,j}u_{\mathbf P,\Lambda}\to\psi_1,\qquad D_{2,j}u_{\mathbf P,\Lambda}\to2+\psi_2,\qquad j\in\mathcal N_i,$$
$$D_{0,j}u_{\mathbf P,\Lambda}\to\gamma_0,\qquad D_{1,j}u_{\mathbf P,\Lambda}\to2+\gamma_1,\qquad j\in\mathcal N_b,$$
while, for \(k\ne j\), \(D_{a,k}u_{\mathbf P,\Lambda}=o\left(1\right)\) on the support of \(\left(\widetilde Z^0_{i,j},\widetilde Z^1_{i,j}\right)\), because near \(P_j\) the projected bubble \(U_{P_k,\lambda_k}\) is smooth and \(D_{a,k}\) contains the factor \(\lambda_k\). Since \(\left\langle\widetilde Z_{i,j},1\right\rangle=0\), the constant \(2\) gives no contribution, and, changing variables back to \(y\), we obtain
$$\left\langle\widetilde Z_{i,j},Y_{a,k}\right\rangle\to0\quad\text{for }k\ne j,\qquad\left\langle\widetilde Z_{i,j},Y_{a,j}\right\rangle\to\left(M_j\left(R\right)\right)_{a,i}.$$
Since the matrices \(M_j\left(R\right)\) are invertible, \(\mathbb M_\lambda\) is invertible for \(\lambda\) small, so that, by \eqref{eq:final-tangent-range}, \(D_{a,k}I=0\) for every \(\left(a,k\right)\) if and only if \(\mathbf b=0\). This is equivalent to \(\nabla_{\mathbf P,\lambda,\boldsymbol\zeta}I=0\), since the operators \(D_{a,k}\) are, up to the factors \(\pm\lambda_k\), the partial derivatives with respect to \(\left(\mathbf P,\Lambda\right)\), and \(\left(\mathbf P,\Lambda\right)\mapsto\left(\mathbf P,\lambda,\boldsymbol\zeta\right)\) is a diffeomorphism by \eqref{eq:final-relative-scales}.
\end{proof}

By Proposition~\ref{prop:final-tangent-range}, it suffices to find a critical point of \(I\). By Taylor's formula, Lemma~\ref{lem:final-residual} and \eqref{eq:final-phi-est},
$$I\left(\mathbf P,\lambda,\boldsymbol\zeta\right)=J\left(u_{\mathbf P,\Lambda}\right)+O\left(\lambda^{\frac{2}{1+\sigma}}\log^2\lambda\right),$$
and we shall see that the same bound holds for the derivatives with respect to the points and the common scale, which therefore can be computed from \(J\left(u_{\mathbf P,\Lambda}\right)\). This is not the case for the derivatives with respect to \(\boldsymbol\zeta\), since Lemma~\ref{lem:final-zeta-regularity} only bounds \(D_{\boldsymbol\zeta}\Phi_{\mathbf P,\Lambda}\) by powers of \(\left|\log\lambda\right|\). Therefore we first solve \(\nabla_{\boldsymbol\zeta}I=0\), and then the remaining equations.

\subsection{The relative-scale directions}

We start with the equations for the relative scales.
\begin{proposition}\label{prop:final-relative-equation}
For every
\(\mathbf P\in\Pi_\eta\) and every sufficiently small
admissible \(\lambda\), the equation
\[\nabla_{\boldsymbol\zeta}I\left(\mathbf P,\lambda,\boldsymbol\zeta\right)=0\]
has a unique solution \(\boldsymbol\zeta=\boldsymbol\zeta\left(\mathbf P,\lambda\right)\) such that
\begin{equation}\label{eq:final-zeta-est}
\left\|\boldsymbol\zeta\left(\mathbf P,\lambda\right)\right\|
\leq C\lambda \left|\log\lambda\right|.
\end{equation}
Moreover, \(\boldsymbol\zeta\left(\mathbf P,\lambda\right)\) is of class \(C^\infty\) with respect to \(\left(\mathbf P,\lambda\right)\).
\end{proposition}
We prove Proposition~\ref{prop:final-relative-equation} at the end of this subsection.

For \(j\in\mathcal N_i\) we put \(X_j\left(z\right):=P_j+\lambda_jz\), and for \(j\in\mathcal N_b\) we put \(X_j\left(z\right):=\mathcal Q_{P_j}\left(\lambda_jz\right)\), \(z_2\ge0\). Throughout this subsection, \(\boldsymbol\eta=\left(\eta_1,\ldots,\eta_{m+n}\right)\in\mathbb R^{m+n}\) with \(\eta_{m+1}=0\) denotes a direction in the variables \(\boldsymbol\zeta\), and we set
$$\overline\eta:=\frac{1}{2\rho_0}\left[8\pi\sum_{k\in\mathcal N_i}\eta_k+4\pi\left(1-\frac{c_0}{\sqrt{1+c_0^2}}\right)\sum_{k\in\mathcal N_b}\eta_k\right],\qquad\overline\eta_b:=\frac1n\sum_{k\in\mathcal N_b}\eta_k.$$
We also set
$$\mathfrak M_1\left(c,\boldsymbol\zeta\right):=8\pi\sum_{k\in\mathcal N_i}e^{-2\zeta_k}+4\pi\left(1-\frac{c}{\sqrt{1+c^2}}\right)\sum_{k\in\mathcal N_b}e^{-2\zeta_k},\qquad
\mathfrak M_2\left(c,\boldsymbol\zeta\right):=\frac{4\pi}{\sqrt{1+c^2}}\sum_{k\in\mathcal N_b}e^{-\zeta_k},$$
$$A_j\left(\boldsymbol\zeta\right):=\frac{2\rho e^{-2\zeta_j}}{\mathfrak M_1\left(c,\boldsymbol\zeta\right)},\quad j\in\mathcal N,\qquad
C_j\left(\boldsymbol\zeta\right):=\frac{2\rho'e^{-\zeta_j}}{\mathfrak M_2\left(c,\boldsymbol\zeta\right)},\quad j\in\mathcal N_b,$$
and
$$W_j^0\left(z\right):=\frac8{\left(1+\left|z\right|^2\right)^2},\quad j\in\mathcal N_i,\qquad
W_j^0\left(z\right):=\frac8{\left(1+z_1^2+\left(z_2+c_0\right)^2\right)^2},\quad j\in\mathcal N_b,$$
and \(W_j^1\left(z_1\right):=\frac{2c_0}{1+z_1^2+c_0^2}\) for \(j\in\mathcal N_b\).

We first compute the leading term of the error near each bubble and of its derivative with respect to \(\boldsymbol\zeta\). Here and below, \(O_R\left(\cdot\right)\) denotes a quantity bounded by a constant depending on \(R\) times the quantity in brackets.
\begin{lemma}\label{lem:final-signed-scaled-residual}
For every fixed \(R>0\), uniformly for \(\left|z\right|\leq R\),
\begin{equation}\label{eq:final-local-S1}
\lambda_j^2S_1\left(u_{\mathbf P,\Lambda}\right)\left(X_j\left(z\right)\right)
=
\left[1-A_j\left(\boldsymbol\zeta\right)\right]W_j^0\left(z\right)
+\mathfrak R_{j,\lambda}^0\left(z\right),
\end{equation}
where
\begin{equation}\label{eq:final-local-S1-rem}
\left|\mathfrak R_{j,\lambda}^0\right|
+\left|\nabla_z\mathfrak R_{j,\lambda}^0\right|
+
\left|D_{\boldsymbol\zeta}\mathfrak R_{j,\lambda}^0\right|
\leq C_R\lambda \left|\log\lambda\right|,
\end{equation}
and, for a boundary bubble,
\begin{equation}\label{eq:final-local-S2}
\lambda_jS_2\left(u_{\mathbf P,\Lambda}\right)\left(X_j\left(z\right)\right)
=
\frac{4\left[c-C_j\left(\boldsymbol\zeta\right)\right]}{1+z_1^2+c^2}
+\mathfrak R_{j,\lambda}^1\left(z_1\right),
\end{equation}
with
\begin{equation}\label{eq:final-local-S2-rem}
\left|\mathfrak R_{j,\lambda}^1\right|
+
\left|\partial_{z_1}\mathfrak R_{j,\lambda}^1\right|
+
\left|D_{\boldsymbol\zeta}\mathfrak R_{j,\lambda}^1\right|
\leq C_R\lambda \left|\log\lambda\right|.
\end{equation}
Moreover, at \(\boldsymbol\zeta=0\),
\begin{equation}\label{eq:final-local-S1-derivative}
D_{\boldsymbol\zeta}
\left[
\lambda_j^2S_1\left(u_{\mathbf P,\Lambda}\right)\left(X_j\left(z\right)\right)
\right]\left[\boldsymbol\eta\right]
=
2\left(\eta_j-\overline\eta\right)W_j^0\left(z\right)
+O_R\left(\lambda \left|\log\lambda\right|\right)\left|\boldsymbol\eta\right|,
\end{equation}
and, for a boundary bubble,
\begin{equation}\label{eq:final-local-S2-derivative}
D_{\boldsymbol\zeta}
\left[
\lambda_jS_2\left(u_{\mathbf P,\Lambda}\right)\left(X_j\left(z\right)\right)
\right]\left[\boldsymbol\eta\right]
=
2\left(\eta_j-\overline\eta_b\right)W_j^1\left(z_1\right)
+O_R\left(\lambda \left|\log\lambda\right|\right)\left|\boldsymbol\eta\right|.
\end{equation}
The same holds for the derivatives taken at \(x\).
\end{lemma}
\begin{proof}
By \eqref{uplambda-ni}--\eqref{uplambda-nb} and since \(c-c_0=O\left(\lambda\right)\),
$$u_{\mathbf P,\Lambda}\left(X_j\left(z\right)\right)=-4\log\lambda_j+G_j\left(\mathbf P\right)+\log\frac{W_j^0\left(z\right)}{8}+O_R\left(\lambda\left|\log\lambda\right|\right),$$
and the same holds for the first derivatives with respect to \(z\) and \(\boldsymbol\zeta\). Moreover, \eqref{m1}, \eqref{log1} and \eqref{bound} give, since \(\frac{e^{G_k}\lambda^2}{e^{G_{m+1}}\lambda_k^2}=e^{-2\zeta_k}\) by \eqref{eq:final-relative-scales},
$$\int_\Omega e^{u_{\mathbf P,\Lambda}}=\frac{e^{G_{m+1}}}{8\lambda^2}\mathfrak M_1\left(c,\boldsymbol\zeta\right)\left[1+O\left(\lambda\left|\log\lambda\right|\right)\right],\qquad
\int_{\partial\Omega}e^{\frac{u_{\mathbf P,\Lambda}}{2}}=\frac{e^{\frac{G_{m+1}}{2}}}{4\lambda}\mathfrak M_2\left(c,\boldsymbol\zeta\right)\left[1+O\left(\lambda\left|\log\lambda\right|\right)\right],$$
again with the same bound for the first derivatives with respect to \(\boldsymbol\zeta\). Hence
$$\lambda_j^2\frac{2\rho e^{u_{\mathbf P,\Lambda}}}{\int_\Omega e^{u_{\mathbf P,\Lambda}}}\left(X_j\left(z\right)\right)=A_j\left(\boldsymbol\zeta\right)W_j^0\left(z\right)+O_R\left(\lambda\left|\log\lambda\right|\right),$$
$$\lambda_j\frac{2\rho'e^{\frac{u_{\mathbf P,\Lambda}}{2}}}{\int_{\partial\Omega}e^{\frac{u_{\mathbf P,\Lambda}}{2}}}\left(X_j\left(z_1,0\right)\right)=\frac{4C_j\left(\boldsymbol\zeta\right)}{1+z_1^2+c^2}+O_R\left(\lambda\left|\log\lambda\right|\right).$$
On the other hand, by \eqref{eq:interior-bubble} and \eqref{single-bubble-model},
$$\lambda_j^2\left[-\Delta u_{\mathbf P,\Lambda}+\frac{2\left(\rho+\rho'\right)}{\left|\Omega\right|}\right]\left(X_j\left(z\right)\right)=W_j^0\left(z\right)+O_R\left(\lambda\right),\qquad
\lambda_j\partial_\nu u_{\mathbf P,\Lambda}\left(X_j\left(z_1,0\right)\right)=\frac{4c}{1+z_1^2+c^2}+O_R\left(\lambda\right).$$
This proves \eqref{eq:final-local-S1}--\eqref{eq:final-local-S2-rem}. At \(\boldsymbol\zeta=0\) we have \(\mathfrak M_1\left(c,0\right)=2\rho_0+O\left(\lambda\right)\), \(A_j\left(0\right)=1+O\left(\lambda\right)\) and, by \eqref{eq:final-common-c}, \(C_j\left(0\right)=c\). Differentiating the definitions of \(A_j\) and \(C_j\), we get
$$D_{\boldsymbol\zeta}A_j\left(0\right)\left[\boldsymbol\eta\right]=-2\left(\eta_j-\overline\eta\right)+O\left(\lambda\right)\left|\boldsymbol\eta\right|,$$
$$D_{\boldsymbol\zeta}C_j\left(0\right)\left[\boldsymbol\eta\right]=-c\left(\eta_j-\overline\eta_b\right),$$
and \eqref{eq:final-local-S1-derivative}--\eqref{eq:final-local-S2-derivative} follow from \eqref{eq:final-local-S1}--\eqref{eq:final-local-S2-rem}, since \(\frac{2c}{1+z_1^2+c^2}=W_j^1\left(z_1\right)+O_R\left(\lambda\right)\).

Finally, since \(D_{\boldsymbol\zeta}\lambda_j\left[\boldsymbol\eta\right]=\eta_j\lambda_j\), we have \(D_{\boldsymbol\zeta}X_j\left(z\right)\left[\boldsymbol\eta\right]=\eta_jD_zX_j\left(z\right)z\), and the chain rule gives
$$D_{\boldsymbol\zeta}\left[\lambda_j^2S_1\left(u_{\mathbf P,\Lambda}\right)\left(X_j\left(z\right)\right)\right]\left[\boldsymbol\eta\right]=\lambda_j^2\left(D_{\boldsymbol\zeta}S_1\left(u_{\mathbf P,\Lambda}\right)\left[\boldsymbol\eta\right]\right)\left(X_j\left(z\right)\right)+\eta_j\left(2+z\cdot\nabla_z\right)\left[\lambda_j^2S_1\left(u_{\mathbf P,\Lambda}\right)\left(X_j\left(z\right)\right)\right],$$
and the same identity at the boundary, with \(\lambda_j\), \(S_2\) and \(1+z_1\partial_{z_1}\). Since \(A_j\left(0\right)=1+O\left(\lambda\right)\) and \(C_j\left(0\right)=c\), by \eqref{eq:final-local-S1}--\eqref{eq:final-local-S2-rem} the functions in square brackets are \(O_R\left(\lambda\left|\log\lambda\right|\right)\) at \(\boldsymbol\zeta=0\), together with their first derivatives in \(z\). Hence the last terms are \(O_R\left(\lambda\left|\log\lambda\right|\right)\left|\boldsymbol\eta\right|\), and the formulas at fixed \(x\) have the same leading terms.
\end{proof}

We now study the derivatives of \(\Phi_{\mathbf P,\Lambda}\) and \(\mathcal U_{\mathbf P,\lambda,\boldsymbol\zeta}\) with respect to \(\boldsymbol\zeta\) at \(\boldsymbol\zeta=0\). We set
$$\Psi_{\boldsymbol\eta}:=\left.D_{\boldsymbol\zeta}\Phi_{\mathbf P,\Lambda}\right|_{\boldsymbol\zeta=0}\left[\boldsymbol\eta\right],\qquad
T_{\boldsymbol\eta}:=\left.D_{\boldsymbol\zeta}\mathcal U_{\mathbf P,\lambda,\boldsymbol\zeta}\right|_{\boldsymbol\zeta=0}\left[\boldsymbol\eta\right],\qquad
\dot{\mathbf b}^{\boldsymbol\eta}:=\left.D_{\boldsymbol\zeta}\mathbf b_{\mathbf P,\Lambda}\right|_{\boldsymbol\zeta=0}\left[\boldsymbol\eta\right],$$
\(\widehat\Psi_{\boldsymbol\eta,j}:=\Psi_{\boldsymbol\eta}\circ X_j\) and \(\widehat T_{\boldsymbol\eta,j}:=T_{\boldsymbol\eta}\circ X_j\), \(j\in\mathcal N\). We also write
$$V_{0,\lambda}:=2\rho\frac{e^{\mathcal U_{\mathbf P,\lambda,\boldsymbol\zeta}}}{\int_\Omega e^{\mathcal U_{\mathbf P,\lambda,\boldsymbol\zeta}}},\qquad
V_{1,\lambda}:=\rho'\frac{e^{\frac{\mathcal U_{\mathbf P,\lambda,\boldsymbol\zeta}}{2}}}{\int_{\partial\Omega}e^{\frac{\mathcal U_{\mathbf P,\lambda,\boldsymbol\zeta}}{2}}},\qquad
\widetilde t_{0,\lambda}\left(v\right):=\frac{\int_\Omega e^{\mathcal U_{\mathbf P,\lambda,\boldsymbol\zeta}}v}{\int_\Omega e^{\mathcal U_{\mathbf P,\lambda,\boldsymbol\zeta}}},\qquad
\widetilde t_{1,\lambda}\left(v\right):=\frac{\int_{\partial\Omega}e^{\frac{\mathcal U_{\mathbf P,\lambda,\boldsymbol\zeta}}{2}}v}{\int_{\partial\Omega}e^{\frac{\mathcal U_{\mathbf P,\lambda,\boldsymbol\zeta}}{2}}}.$$

\begin{lemma}\label{lem:final-local-platform}
For every \(\boldsymbol\eta\),
\begin{equation}\label{6.21}
\left\|T_{\boldsymbol\eta}\right\|_{L^\infty\left(\Omega\right)}+\left|\dot{\mathbf b}^{\boldsymbol\eta}\right|\le C\left|\boldsymbol\eta\right|,
\end{equation}
and \(\left|\widetilde t_{0,\lambda}\left(T_{\boldsymbol\eta}\right)\right|+\left|\widetilde t_{1,\lambda}\left(T_{\boldsymbol\eta}\right)\right|=o\left(1\right)\left|\boldsymbol\eta\right|\). Moreover, locally in \(C^2\),
\begin{equation}\label{eq:final-Psi-platform}
\widehat \Psi_{\boldsymbol\eta,j}=2\eta_j+o\left(1\right)\left|\boldsymbol\eta\right|,
\end{equation}
\begin{equation}\label{eq:final-T-local}
\widehat T_{\boldsymbol\eta,j}=-\eta_j\mathcal J_j+o\left(1\right)\left|\boldsymbol\eta\right|,
\end{equation}
where \(\mathcal J_j:=\psi_2\) for \(j\in\mathcal N_i\) and \(\mathcal J_j:=\gamma_1\) for \(j\in\mathcal N_b\).
\end{lemma}

\begin{proof}
Write \(\mathcal U=\mathcal U_{\mathbf P,\lambda,\boldsymbol\zeta}\), \(u=u_{\mathbf P,\Lambda}\) and \(\Phi=\Phi_{\mathbf P,\Lambda}\). In the variable \(x\), \eqref{eq:final-projected-physical} reads \(S_1\left(\mathcal U\right)=\sum_{i,j}b_{i,j}\widetilde Z_{i,j}^0\) in \(\Omega\) and \(S_2\left(\mathcal U\right)=\sum_{i,j}b_{i,j}\widetilde Z_{i,j}^1\) on \(\partial\Omega\). Differentiating with respect to \(\boldsymbol\zeta\) at \(\boldsymbol\zeta=0\), in the direction \(\boldsymbol\eta\), we get
\begin{equation}\label{6.18}
\begin{cases}
-\Delta T_{\boldsymbol\eta}-V_{0,\lambda}\left(T_{\boldsymbol\eta}-\widetilde t_{0,\lambda}\left(T_{\boldsymbol\eta}\right)\right)=\displaystyle\sum_{i,j}\dot b_{i,j}^{\boldsymbol\eta}\widetilde Z_{i,j}^0+\sum_{i,j}b_{i,j}D_{\boldsymbol\zeta}\widetilde Z_{i,j}^0\left[\boldsymbol\eta\right],&\text{in }\Omega,\\[2mm]
\partial_\nu T_{\boldsymbol\eta}-V_{1,\lambda}\left(T_{\boldsymbol\eta}-\widetilde t_{1,\lambda}\left(T_{\boldsymbol\eta}\right)\right)=\displaystyle\sum_{i,j}\dot b_{i,j}^{\boldsymbol\eta}\widetilde Z_{i,j}^1+\sum_{i,j}b_{i,j}D_{\boldsymbol\zeta}\widetilde Z_{i,j}^1\left[\boldsymbol\eta\right],&\text{on }\partial\Omega.
\end{cases}
\end{equation}
Since \(T_{\boldsymbol\eta}=D_{\boldsymbol\zeta}u\left[\boldsymbol\eta\right]+\Psi_{\boldsymbol\eta}\) and \(\vartheta_{m+1,\lambda}\) does not depend on \(\boldsymbol\zeta\), differentiating \eqref{eq:final-centered-orthogonality} and \eqref{eq:final-compact-gauge} gives
\begin{equation}\label{eq:T-constraints}
\left\langle\widetilde Z_{i,j},T_{\boldsymbol\eta}\right\rangle=\left\langle\widetilde Z_{i,j},D_{\boldsymbol\zeta}u\left[\boldsymbol\eta\right]\right\rangle-\left\langle D_{\boldsymbol\zeta}\widetilde Z_{i,j}\left[\boldsymbol\eta\right],\Phi\right\rangle,\qquad
\int_\Omega\frac{\vartheta_{m+1,\lambda}\left(\frac{x}{\lambda}\right)}{\lambda^2}T_{\boldsymbol\eta}=\int_\Omega\frac{\vartheta_{m+1,\lambda}\left(\frac{x}{\lambda}\right)}{\lambda^2}D_{\boldsymbol\zeta}u\left[\boldsymbol\eta\right].
\end{equation}
As in the proof of Proposition~\ref{prop:final-tangent-range}, for \(z\) in a compact set,
\begin{equation}\label{eq:Dzeta-u-local}
D_{\boldsymbol\zeta}u\left[\boldsymbol\eta\right]\left(X_j\left(z\right)\right)=-\eta_j\left(2+\mathcal J_j\left(z\right)\right)+o\left(1\right)\left|\boldsymbol\eta\right|.
\end{equation}
In particular, since \(\left\|\Phi\right\|_\infty=o\left(1\right)\), the right-hand sides of \eqref{eq:T-constraints} are bounded by \(C\left|\boldsymbol\eta\right|\).

We now estimate \(\dot{\mathbf b}^{\boldsymbol\eta}\). The proof of \eqref{eq:final-centered-coeff-prelim-new} uses only the equation, and not the conditions \eqref{eq:final-centered-orthogonality} and \eqref{eq:final-compact-gauge}. Hence it applies to \(T_{\boldsymbol\eta}\left(\lambda\cdot\right)\), which does not satisfy them. By \eqref{6.18}, \(T_{\boldsymbol\eta}\left(\lambda\cdot\right)\) solves the linear problem of Proposition~\ref{prop:final-centered-inverse} with coefficients \(\dot{\mathbf b}^{\boldsymbol\eta}\) and with data \(\left(f_0,f_1\right)\) given by the terms containing \(b_{i,j}D_{\boldsymbol\zeta}\widetilde Z_{i,j}\left[\boldsymbol\eta\right]\) and by the differences between \(V_{0,\lambda}\), \(V_{1,\lambda}\), \(\widetilde t_{0,\lambda}\), \(\widetilde t_{1,\lambda}\) and the corresponding quantities for \(u\). Therefore
$$\left\|f_0\right\|_{*,\Omega_\lambda}+\left\|f_1\right\|_{*,\partial\Omega_\lambda}\le C\left|\mathbf b\right|\left|\boldsymbol\eta\right|+C\left\|\Phi\right\|_\infty\left\|T_{\boldsymbol\eta}\right\|_\infty,$$
and \eqref{eq:final-centered-coeff-prelim-new} gives
$$\left|\dot{\mathbf b}^{\boldsymbol\eta}\right|\le C\left|\mathbf b\right|\left|\boldsymbol\eta\right|+C\left(\left\|\Phi\right\|_\infty+\frac{1}{\left|\log\lambda\right|}\right)\left\|T_{\boldsymbol\eta}\right\|_\infty.$$
Since \(\left\|\Phi\right\|_\infty+\frac{1}{\left|\log\lambda\right|}=o\left(1\right)\), we obtain
\begin{equation}\label{6.20}
\left|\dot{\mathbf b}^{\boldsymbol\eta}\right|\le o\left(1\right)\left\|T_{\boldsymbol\eta}\right\|_\infty+C\left|\mathbf b\right|\left|\boldsymbol\eta\right|.
\end{equation}

We now prove \eqref{6.21}. By \eqref{6.20} and \eqref{eq:final-b-est}, it is enough to bound \(T_{\boldsymbol\eta}\). Assume by contradiction that there exist \(\lambda_k\to0\) and \(\boldsymbol\eta_k\) such that
$$\frac{\left\|T_{\boldsymbol\eta_k}\right\|_\infty}{\left|\boldsymbol\eta_k\right|}\to\infty,\qquad\text{and set}\qquad v_k:=\frac{T_{\boldsymbol\eta_k}}{\left\|T_{\boldsymbol\eta_k}\right\|_\infty}.$$
By \eqref{6.20} and \eqref{eq:final-b-est}, the right-hand sides of \eqref{6.18}, divided by \(\left\|T_{\boldsymbol\eta_k}\right\|_\infty\), tend to zero in the weighted norms, and, by \eqref{eq:T-constraints},
$$\left\langle\widetilde Z_{i,j},v_k\right\rangle\to0,\qquad\int_\Omega\frac{\vartheta_{m+1,\lambda_k}\left(\frac{x}{\lambda_k}\right)}{\lambda_k^2}v_k\to0.$$
Up to a subsequence, \(\widetilde t_{0,\lambda_k}\left(v_k\right)\to\tau_0\) and \(\widetilde t_{1,\lambda_k}\left(v_k\right)\to\tau_1\), and \(v_k\circ X_j\) converges locally uniformly to a bounded solution of the limiting problem in the proof of Proposition~\ref{prop:final-centered-inverse}, with \(t_{0,0}\), \(t_{1,0}\) replaced by \(\tau_0\), \(\tau_1\). Exactly as there, \(\tau_1=\tau_0\), and the first condition above gives
$$v_k\circ X_j\to\tau_0\qquad\text{locally uniformly, for every }j\in\mathcal N.$$
Since \(\int_{\Omega_\lambda}\vartheta_{m+1,\lambda}=1\), the second condition gives \(\tau_0=0\). Then, as in the proof of Proposition~\ref{prop:final-centered-inverse}, Lemma~\ref{prioriest} applied to \(v_k-\widetilde t_{0,\lambda_k}\left(v_k\right)\) gives \(\left\|v_k\right\|_\infty\to0\), which is a contradiction.

Now let \(\left|\boldsymbol\eta\right|=1\). By \eqref{6.21} and the Schauder estimates applied to \eqref{6.18}, up to a subsequence,
$$\widetilde t_{0,\lambda}\left(T_{\boldsymbol\eta}\right)\to\tau_0,\qquad\widetilde t_{1,\lambda}\left(T_{\boldsymbol\eta}\right)\to\tau_1,\qquad\widehat T_{\boldsymbol\eta,j}\to T_j\quad\text{locally in }C^2,$$
where \(T_j\) is a bounded solution of the same limiting problem. As before, \(\tau_1=\tau_0\), so that \(T_j+\eta_j\mathcal J_j\) is \(\tau_0\) plus a combination of the kernel elements, with coefficients \(\boldsymbol\varpi\). Passing to the limit in the first identity of \eqref{eq:T-constraints}, and using \eqref{eq:Dzeta-u-local} and \(\left\langle\widetilde Z_{i,j},1\right\rangle=0\), we get \(M_j\left(R\right)^T\boldsymbol\varpi=0\), that is, \(\boldsymbol\varpi=0\). Passing to the limit in the second identity, and using \eqref{eq:Dzeta-u-local} with \(j=m+1\) and \(\eta_{m+1}=0\), we get \(\tau_0=0\). Therefore
$$T_j=-\eta_j\mathcal J_j,\qquad\tau_0=\tau_1=0.$$
Since these limits do not depend on the subsequence, this proves \eqref{eq:final-T-local} and \(\widetilde t_{i,\lambda}\left(T_{\boldsymbol\eta}\right)=o\left(1\right)\left|\boldsymbol\eta\right|\). Finally, \(\widehat\Psi_{\boldsymbol\eta,j}=\widehat T_{\boldsymbol\eta,j}-D_{\boldsymbol\zeta}u\left[\boldsymbol\eta\right]\circ X_j\), and \eqref{eq:Dzeta-u-local} gives \eqref{eq:final-Psi-platform}.
\end{proof}

Next we study \(T_{\boldsymbol\eta}\) away from the bubbles. We set
\begin{equation}\label{eq:final-intermediate-radius}
\widetilde R_\lambda:=\log^2\lambda,
\qquad
\varepsilon_{j,\lambda}:=\lambda_j\widetilde R_\lambda,
\end{equation}
and we let \(D_{j,\lambda}\) be the disk \(B_{\varepsilon_{j,\lambda}}\left(P_j\right)\) for \(j\in\mathcal N_i\) and the half-disk \(B_{\varepsilon_{j,\lambda}}\left(P_j\right)\cap\Omega\) for \(j\in\mathcal N_b\), and
$$\Omega^{\rm out}:=\Omega\setminus\bigcup_{j=1}^{m+n}\overline{D_{j,\lambda}}.$$
We set \(\varkappa_j:=2\pi\) for \(j\in\mathcal N_i\), \(\varkappa_j:=\pi\) for \(j\in\mathcal N_b\), \(\boldsymbol\varkappa:=\left(\varkappa_1,\ldots,\varkappa_{m+n}\right)^T\), \(\varkappa_*:=\sum_{j=1}^{m+n}\varkappa_j\),
$$\mathbb X^0:=\operatorname{diag}\left(\varkappa_1,\ldots,\varkappa_{m+n}\right)-\frac{\boldsymbol\varkappa\boldsymbol\varkappa^T}{\varkappa_*},\qquad\mathbb X_{\rm rel}:=E_{m+1}^T\mathbb X^0E_{m+1},$$
where \(E_{m+1}:\mathbb R^{m+n-1}\to\mathbb R^{m+n}\) inserts a zero as the \(\left(m+1\right)\)-st component. Since
$$\mathbf x^T\mathbb X^0\mathbf x=\sum_{j=1}^{m+n}\varkappa_j\left(x_j-\frac{\boldsymbol\varkappa^T\mathbf x}{\varkappa_*}\right)^2,$$
the kernel of \(\mathbb X^0\) consists of the constant vectors, and therefore \(\mathbb X_{\rm rel}\) is positive definite. Finally, we set
$$q_{j,\lambda}^{\boldsymbol{\eta}}:=-\int_{\partial D_{j,\lambda}\cap\Omega}\partial_{\nu_j}T_{\boldsymbol\eta}\,dS,\qquad\mathbf q_\lambda^{\boldsymbol{\eta}}:=\left(q_{1,\lambda}^{\boldsymbol{\eta}},\ldots,q_{m+n,\lambda}^{\boldsymbol{\eta}}\right)^T,$$
where \(\nu_j\) is the unit normal to \(\partial D_{j,\lambda}\) pointing into \(\Omega^{\rm out}\). Thus \(q_{j,\lambda}^{\boldsymbol\eta}\) is the flux of \(T_{\boldsymbol\eta}\) through \(\partial D_{j,\lambda}\cap\Omega\). The following lemma computes these fluxes.

\begin{lemma}\label{lem:final-annular-matching}
Let \(\boldsymbol\eta\in\mathbb R^{m+n}\) with \(\eta_{m+1}=0\). Then
\begin{equation}\label{eq:final-flux-asymptotic}
\mathbf q_\lambda^{\boldsymbol{\eta}}
=\frac{2}{\left|\log\lambda\right|}\mathbb X^0\boldsymbol\eta
+o\left(\frac{1}{\left|\log\lambda\right|}\right)\left|\boldsymbol\eta\right|.
\end{equation}
\end{lemma}
\begin{proof}
Write \(R=\widetilde R_\lambda\) and \(q_j=q_{j,\lambda}^{\boldsymbol\eta}\). For a function \(f\) defined near \(P_j\) we denote by
$$\left\langle f\right\rangle_j:=\frac{1}{\varkappa_j}\int_0^{\varkappa_j}f\left(X_j\left(R\cos\theta,R\sin\theta\right)\right)d\theta$$
the mean of \(f\circ X_j\) on the circle, or half-circle, \(\left|z\right|=R\), and we set \(\overline T_{\boldsymbol\eta}:=\frac{1}{\left|\Omega\right|}\int_\Omega T_{\boldsymbol\eta}\). We compute \(\left\langle T_{\boldsymbol\eta}\right\rangle_j\) in two ways, first from the equation near \(P_j\) and then from Green's representation formula in \(\Omega\). We shall prove that, for every \(j\in\mathcal N\),
\begin{equation}\label{eq:annular-inner-mean}
\left\langle T_{\boldsymbol\eta}\right\rangle_j
=2\eta_j-\frac{q_j}{\varkappa_j}\log R
+O\left(\left|\mathbf q_\lambda^{\boldsymbol\eta}\right|\right)+o\left(1\right)\left|\boldsymbol\eta\right|,
\end{equation}
\begin{equation}\label{eq:annular-outer-mean}
\left\langle T_{\boldsymbol\eta}\right\rangle_j
=\overline T_{\boldsymbol\eta}+\frac{q_j}{\varkappa_j}\left(\left|\log\lambda\right|-\log R\right)
+O\left(\left|\mathbf q_\lambda^{\boldsymbol\eta}\right|\right)+o\left(1\right)\left|\boldsymbol\eta\right|,
\end{equation}
and
\begin{equation}\label{eq:annular-flux-sum}
\left|\sum_{j=1}^{m+n}q_j\right|\le\frac{C\left|\boldsymbol\eta\right|}{R}.
\end{equation}

We first show that \eqref{eq:annular-inner-mean}--\eqref{eq:annular-flux-sum} imply \eqref{eq:final-flux-asymptotic}. Subtracting \eqref{eq:annular-outer-mean} from \eqref{eq:annular-inner-mean} we get
\begin{equation}\label{eq:annular-flux-system}
\frac{\left|\log\lambda\right|}{\varkappa_j}q_j=2\eta_j-\overline T_{\boldsymbol\eta}
+O\left(\left|\mathbf q_\lambda^{\boldsymbol\eta}\right|\right)+o\left(1\right)\left|\boldsymbol\eta\right|,\qquad j\in\mathcal N.
\end{equation}
Since \(\left|\overline T_{\boldsymbol\eta}\right|\le C\left|\boldsymbol\eta\right|\) by \eqref{6.21}, this gives \(\left|\mathbf q_\lambda^{\boldsymbol\eta}\right|\le\frac{C\left|\boldsymbol\eta\right|}{\left|\log\lambda\right|}\), so that the term \(O\left(\left|\mathbf q_\lambda^{\boldsymbol\eta}\right|\right)\) in \eqref{eq:annular-flux-system} is \(o\left(1\right)\left|\boldsymbol\eta\right|\). We multiply \eqref{eq:annular-flux-system} by \(\varkappa_j\) and sum over \(j\). Since \(R=\log^2\lambda\), by \eqref{eq:annular-flux-sum} the left-hand side becomes \(o\left(1\right)\left|\boldsymbol\eta\right|\), and we get
$$\overline T_{\boldsymbol\eta}=\frac{2\boldsymbol\varkappa^T\boldsymbol\eta}{\varkappa_*}+o\left(1\right)\left|\boldsymbol\eta\right|.$$
Inserting this into \eqref{eq:annular-flux-system} gives \eqref{eq:final-flux-asymptotic}.

We now prove \eqref{eq:annular-inner-mean}. Fix \(\widetilde R_0>1\) such that \(\widetilde Z_{i,j}^0\circ X_j\), \(\widetilde Z_{i,j}^1\circ X_j\) and their derivatives with respect to \(\boldsymbol\zeta\) are supported in \(\left|z\right|<\widetilde R_0\). Then the right-hand sides of \eqref{6.18} reduce, at the points \(X_j\left(z\right)\) with \(\widetilde R_0<\left|z\right|<2R\), to the terms containing \(V_{0,\lambda}\) and \(V_{1,\lambda}\). Let
$$v_j:=\widehat T_{\boldsymbol\eta,j}-\widetilde t_{0,\lambda}\left(T_{\boldsymbol\eta}\right)+\eta_j\mathcal J_j,$$
with \(\mathcal J_j\) as in Lemma~\ref{lem:final-local-platform}. By \eqref{6.21} and the elliptic estimates in the annuli \(\left\{s<\left|z\right|<2s\right\}\),
\begin{equation}\label{eq:annular-v-bounds}
\left|v_j\right|+\left|z\right|\left|\nabla v_j\right|+\left|z\right|^2\left|\nabla^2v_j\right|\le C\left|\boldsymbol\eta\right|,\qquad 2\widetilde R_0<\left|z\right|<R,
\end{equation}
while, by Lemma~\ref{lem:final-local-platform}, \(\sup_{2\widetilde R_0<\left|z\right|<S}\left|v_j\right|=o\left(1\right)\left|\boldsymbol\eta\right|\) for every fixed \(S\).

By \eqref{uplambda-ni}--\eqref{uplambda-nb}, \eqref{m1}, \eqref{log1}, \eqref{bound} and \eqref{eq:final-phi-est}, for \(\left|z\right|<2R\) the relative errors of these expansions are bounded by \(C\left(\lambda^{\frac{1}{1+\sigma}}\left|\log\lambda\right|+\lambda R\right)\le C\lambda^{\frac{1}{1+\sigma}}\left|\log\lambda\right|\), so that
\begin{equation}\label{eq:annular-potentials}
\left|\lambda_j^2V_{0,\lambda}\left(X_j\left(z\right)\right)-W_j^0\left(z\right)\right|\le\frac{C\lambda^{\frac{1}{1+\sigma}}\left|\log\lambda\right|}{\left(1+\left|z\right|\right)^4},\qquad
\left|\lambda_jV_{1,\lambda}\left(X_j\left(z_1,0\right)\right)-W_j^1\left(z_1\right)\right|\le\frac{C\lambda^{\frac{1}{1+\sigma}}\left|\log\lambda\right|}{1+z_1^2}.
\end{equation}
For \(j\in\mathcal N_i\), since \(-\Delta\psi_2=W_j^0\psi_2\), \eqref{6.18} gives \(-\Delta v_j-W_j^0v_j=\left(\lambda_j^2V_{0,\lambda}\left(X_j\right)-W_j^0\right)\left(\widehat T_{\boldsymbol\eta,j}-\widetilde t_{0,\lambda}\left(T_{\boldsymbol\eta}\right)\right)\). For \(j\in\mathcal N_b\) we argue in the same way, using \(-\Delta\gamma_1=W_j^0\gamma_1\) in \(\mathbb R^2_+\) and \(-\partial_{z_2}\gamma_1=W_j^1\gamma_1\) on \(\left\{z_2=0\right\}\). In this case we also use that the boundary condition in \eqref{6.18} contains \(\widetilde t_{1,\lambda}\left(T_{\boldsymbol\eta}\right)\) instead of \(\widetilde t_{0,\lambda}\left(T_{\boldsymbol\eta}\right)\), and that, since \(f_{P_j}\left(w_1\right)=O\left(w_1^2\right)\), in the variable \(z\) the Laplacian is \(\Delta_z\) up to an operator whose second-order and first-order coefficients are bounded by \(C\lambda_j\left|z\right|\) and \(C\lambda_j\), and the normal derivative is \(-\partial_{z_2}\) up to an operator of first order with coefficients bounded by \(C\lambda_j\left|z_1\right|\). Since \(\left|\widetilde t_{0,\lambda}\left(T_{\boldsymbol\eta}\right)\right|+\left|\widetilde t_{1,\lambda}\left(T_{\boldsymbol\eta}\right)\right|=o\left(1\right)\left|\boldsymbol\eta\right|\), by \eqref{eq:annular-v-bounds} we obtain in both cases
\begin{equation}\label{eq:annular-local-equation}
\left|\Delta v_j+W_j^0v_j\right|\le o\left(1\right)\frac{\left|\boldsymbol\eta\right|}{\left|z\right|^4}+C\lambda_j\frac{\left|\boldsymbol\eta\right|}{\left|z\right|},
\qquad
\left|\partial_{z_2}v_j+W_j^1v_j\right|\le o\left(1\right)\frac{\left|\boldsymbol\eta\right|}{z_1^2}+C\lambda_j\left|\boldsymbol\eta\right|,
\end{equation}
the first estimate for \(2\widetilde R_0<\left|z\right|<R\), and the second one, for \(j\in\mathcal N_b\), on \(\left\{z_2=0,\ 2\widetilde R_0<\left|z_1\right|<R\right\}\).

Let \(\overline v_j\left(s\right)\) be the mean of \(v_j\) on \(\left|z\right|=s\). Integrating \(\Delta v_j\) in \(\theta\), and using \(\partial_\theta v_j=s\partial_{z_2}v_j\) at \(\theta=0\) and \(\partial_\theta v_j=-s\partial_{z_2}v_j\) at \(\theta=\pi\) in the boundary case, we get
$$\left(s\overline v_j'\right)'\left(s\right)=\frac{s}{\varkappa_j}\int_0^{\varkappa_j}\Delta v_j\left(s\cos\theta,s\sin\theta\right)d\theta
+\begin{cases}0,&j\in\mathcal N_i,\\[1mm]
\displaystyle\frac{1}{\pi}\left[\partial_{z_2}v_j\left(s,0\right)+\partial_{z_2}v_j\left(-s,0\right)\right],&j\in\mathcal N_b.\end{cases}$$
Since \(W_j^0\le\frac{C}{\left|z\right|^4}\) and \(W_j^1\le\frac{C}{z_1^2}\), \eqref{eq:annular-local-equation} gives
\begin{equation}\label{eq:annular-mean-ode}
\left|\left(s\overline v_j'\right)'\left(s\right)\right|\le\frac{C}{s^2}\left(\sup_{\left|z\right|=s}\left|v_j\right|+o\left(1\right)\left|\boldsymbol\eta\right|\right)+C\lambda_j\left|\boldsymbol\eta\right|,\qquad 2\widetilde R_0<s<R.
\end{equation}
Integrating twice,
$$\overline v_j\left(R\right)=\overline v_j\left(2\widetilde R_0\right)+R\,\overline v_j'\left(R\right)\log\frac{R}{2\widetilde R_0}-\int_{2\widetilde R_0}^R\left(t\overline v_j'\right)'\left(t\right)\log\frac{t}{2\widetilde R_0}\,dt.$$
For every fixed \(S>2\widetilde R_0\), by \eqref{eq:annular-mean-ode} and \eqref{eq:annular-v-bounds} the last integral is bounded by
$$C\sup_{2\widetilde R_0<\left|z\right|<S}\left|v_j\right|+C\frac{1+\log S}{S}\left|\boldsymbol\eta\right|+o\left(1\right)\left|\boldsymbol\eta\right|+C\lambda_jR\log R\left|\boldsymbol\eta\right|.$$
Letting first \(\lambda\to0\) and then \(S\to\infty\), we see that this integral is \(o\left(1\right)\left|\boldsymbol\eta\right|\). Moreover, \(\overline v_j\left(2\widetilde R_0\right)=o\left(1\right)\left|\boldsymbol\eta\right|\).

It remains to compute \(R\,\overline v_j'\left(R\right)\). We have
$$\varkappa_jR\,\overline v_j'\left(R\right)=\int_{\left\{\left|z\right|=R\right\}}\partial_r\widehat T_{\boldsymbol\eta,j}\,dS_z+\eta_j\int_{\left\{\left|z\right|=R\right\}}\partial_r\mathcal J_j\,dS_z,$$
where the integrals are taken on the circle, or on the half-circle \(z_2>0\), and \(\left|\partial_r\mathcal J_j\right|\le\frac{C}{\left|z\right|^2}\). For \(j\in\mathcal N_i\), the change of variables \(x=P_j+\lambda_jz\) gives \(\int_{\left\{\left|z\right|=R\right\}}\partial_r\widehat T_{\boldsymbol\eta,j}\,dS_z=-q_j\). For \(j\in\mathcal N_b\), \(X_j\) maps the half-circle onto a curve at distance at most \(C\varepsilon_{j,\lambda}^2\) from \(\partial D_{j,\lambda}\cap\Omega\), and \(\frac{1}{\lambda_j}D_zX_j\) is a rotation up to \(O\left(\varepsilon_{j,\lambda}\right)\). We apply the divergence theorem in the region between these two curves, where \(\left|\Delta T_{\boldsymbol\eta}\right|\le\frac{C\left|\boldsymbol\eta\right|}{\lambda_j^2R^4}\) and, on \(\partial\Omega\), \(\left|\partial_\nu T_{\boldsymbol\eta}\right|\le\frac{C\left|\boldsymbol\eta\right|}{\lambda_jR^2}\). Together with \eqref{eq:annular-v-bounds}, this gives \(\int_{\left\{\left|z\right|=R\right\}}\partial_r\widehat T_{\boldsymbol\eta,j}\,dS_z=-q_j+O\left(\lambda R\right)\left|\boldsymbol\eta\right|\). Therefore
$$\varkappa_jR\,\overline v_j'\left(R\right)=-q_j+O\left(\frac1R+\lambda R\right)\left|\boldsymbol\eta\right|,
\qquad\text{and}\qquad
\overline v_j\left(R\right)=-\frac{q_j}{\varkappa_j}\log R+O\left(\left|q_j\right|\right)+o\left(1\right)\left|\boldsymbol\eta\right|.$$
Finally, \(\left\langle T_{\boldsymbol\eta}\right\rangle_j\) is the mean of \(v_j+\widetilde t_{0,\lambda}\left(T_{\boldsymbol\eta}\right)-\eta_j\mathcal J_j\) on \(\left|z\right|=R\), and \(\mathcal J_j=-2+O\left(\frac{1}{\left|z\right|}\right)\). This proves \eqref{eq:annular-inner-mean}.

We now prove \eqref{eq:annular-flux-sum} and \eqref{eq:annular-outer-mean}. Consider the measure \(\mu_{\boldsymbol\eta}:=\left(-\Delta T_{\boldsymbol\eta}\right)dx+\left(\partial_\nu T_{\boldsymbol\eta}\right)dS\) on \(\overline\Omega\). By the divergence theorem,
$$\mu_{\boldsymbol\eta}\left(\overline\Omega\right)=0,\qquad\mu_{\boldsymbol\eta}\left(\overline{D_{k,\lambda}}\right)=q_k,\quad k\in\mathcal N.$$
By \eqref{6.18}, \eqref{6.21} and \eqref{eq:final-b-est}, since \(\int_\Omega V_{0,\lambda}=2\rho\), \(\int_{\partial\Omega}V_{1,\lambda}=\rho'\), and \(\widetilde Z_{i,j}\) and \(D_{\boldsymbol\zeta}\widetilde Z_{i,j}\) are bounded in \(L^1\), we have \(\left|\mu_{\boldsymbol\eta}\right|\left(\overline\Omega\right)\le C\left|\boldsymbol\eta\right|\). Outside \(\bigcup_k\overline{D_{k,\lambda}}\) only the terms containing \(V_{0,\lambda}\) and \(V_{1,\lambda}\) remain in \eqref{6.18}, and \eqref{uplambda1}, \eqref{uplambda-ni}, \eqref{uplambda-nb} and \eqref{eq:final-phi-est} give
\begin{equation}\label{eq:final-exterior-masses}
\int_{\Omega^{\rm out}}V_{0,\lambda}\le\frac{C}{R^2},\qquad
\int_{\partial\Omega\cap\partial\Omega^{\rm out}}V_{1,\lambda}\le\frac{C}{R}.
\end{equation}
Hence \(\left|\mu_{\boldsymbol\eta}\right|\left(\overline\Omega\setminus\bigcup_k\overline{D_{k,\lambda}}\right)\le\frac{C\left|\boldsymbol\eta\right|}{R}\), and \eqref{eq:annular-flux-sum} follows from \(\sum_kq_k=-\mu_{\boldsymbol\eta}\left(\overline\Omega\setminus\bigcup_k\overline{D_{k,\lambda}}\right)\).

By Green's representation formula,
$$T_{\boldsymbol\eta}\left(x\right)=\overline T_{\boldsymbol\eta}+\int_{\overline\Omega}G\left(x,y\right)d\mu_{\boldsymbol\eta}\left(y\right),
\qquad\text{so that}\qquad
\left\langle T_{\boldsymbol\eta}\right\rangle_j=\overline T_{\boldsymbol\eta}+\int_{\overline\Omega}\left\langle G\left(\cdot,y\right)\right\rangle_jd\mu_{\boldsymbol\eta}\left(y\right).$$
We claim that, uniformly for \(y\in\overline{D_{j,\lambda}}\),
\begin{equation}\label{eq:annular-green-mean}
\left\langle G\left(\cdot,y\right)\right\rangle_j=\frac{1}{\varkappa_j}\log\frac{1}{\varepsilon_{j,\lambda}}+O\left(1\right),\qquad
\left\langle G\left(\cdot,y\right)\right\rangle_j-\left\langle G\left(\cdot,P_j\right)\right\rangle_j=O\left(\varepsilon_{j,\lambda}\left|\log\lambda\right|\right).
\end{equation}
Near \(\left(P_j,P_j\right)\), the functions
$$G\left(x,y\right)-\frac{1}{2\pi}\log\frac{1}{\left|x-y\right|}\quad\left(j\in\mathcal N_i\right),\qquad
G\left(x,y\right)-\frac{1}{2\pi}\left(\log\frac{1}{\left|x-y\right|}+\log\frac{1}{\left|\widetilde x-y\right|}\right)\quad\left(j\in\mathcal N_b\right)$$
are of class \(C^1\), by \eqref{grb}. For \(j\in\mathcal N_i\), the mean of \(\log\frac{1}{\left|x-y\right|}\) on the circle \(\left|x-P_j\right|=\varepsilon_{j,\lambda}\) equals \(\log\frac{1}{\varepsilon_{j,\lambda}}\) for \(\left|y-P_j\right|\le\varepsilon_{j,\lambda}\). For \(j\in\mathcal N_b\), in the rigid coordinates centered at \(P_j\), let \(w=\lambda_jz\) and \(w^*=\left(w_1,-w_2\right)\). By the definition of \(\mathcal Q_{P_j}\) and \eqref{eq:reflection-expansion}, \(x=X_j\left(z\right)\) and \(\widetilde x\) differ from \(P_j+w\) and \(P_j+w^*\) by \(O\left(\varepsilon_{j,\lambda}^2\right)\) for \(\left|z\right|=R\). As \(\theta\) ranges in \(\left(0,\pi\right)\), \(w\) and \(w^*\) describe together the whole circle \(\left|w\right|=\varepsilon_{j,\lambda}\), so that the mean of \(\log\frac{1}{\left|P_j+w-y\right|}+\log\frac{1}{\left|P_j+w^*-y\right|}\) over \(\theta\in\left(0,\pi\right)\) equals \(2\log\frac{1}{\varepsilon_{j,\lambda}}\) for \(\left|y-P_j\right|\le\varepsilon_{j,\lambda}\). Since the logarithm is integrable along these curves, replacing \(P_j+w\) and \(P_j+w^*\) by \(x\) and \(\widetilde x\) changes this mean by \(O\left(\varepsilon_{j,\lambda}\left|\log\lambda\right|\right)\), uniformly in \(y\). In both cases \eqref{eq:annular-green-mean} follows.

Moreover, \(\left\langle G\left(\cdot,y\right)\right\rangle_j=G\left(P_j,P_k\right)+O\left(\lambda R\right)\) for \(y\in\overline{D_{k,\lambda}}\), \(k\ne j\), and \(\left|\left\langle G\left(\cdot,y\right)\right\rangle_j\right|\le C\left|\log\lambda\right|\) for every \(y\in\overline\Omega\). Splitting the integral over \(\overline{D_{j,\lambda}}\), over \(\overline{D_{k,\lambda}}\), \(k\neq j\), and over the remaining set, and using the bounds on \(\mu_{\boldsymbol\eta}\), we get
$$\left\langle T_{\boldsymbol\eta}\right\rangle_j=\overline T_{\boldsymbol\eta}+\left\langle G\left(\cdot,P_j\right)\right\rangle_jq_j+\sum_{k\ne j}G\left(P_j,P_k\right)q_k+O\left(\lambda R\left|\log\lambda\right|+\frac{\left|\log\lambda\right|}{R}\right)\left|\boldsymbol\eta\right|.$$
Since \(R=\log^2\lambda\) and \(\log\frac{1}{\varepsilon_{j,\lambda}}=\left|\log\lambda\right|-\log R-\log\frac{\lambda_j}{\lambda}\), where \(\log\frac{\lambda_j}{\lambda}=O\left(1\right)\) by \eqref{eq:final-relative-scales}, this proves \eqref{eq:annular-outer-mean}.
\end{proof}

\begin{lemma}
\label{lem:final-balanced-forcing}
Uniformly for \(\mathbf P\in\Pi_\eta\) and for every \(\boldsymbol\eta\in\mathbb R^{m+n}\) with \(\eta_{m+1}=0\),
\begin{equation}\label{eq:final-balanced-forcing}
\left|D_{\boldsymbol\zeta}I\left(\mathbf P,\lambda,0\right)\left[\boldsymbol\eta\right]\right|\le C\lambda\left|\boldsymbol\eta\right|.
\end{equation}
\end{lemma}
\begin{proof}
All quantities are evaluated at \(\boldsymbol\zeta=0\). Write \(u=u_{\mathbf P,\Lambda}\), \(\Phi=\Phi_{\mathbf P,\Lambda}\) and \(\mathcal U=u+\Phi\). Differentiating \eqref{eq:Jprime}, for \(f,g\in H^1\left(\Omega\right)\) we have
\begin{equation}\label{eq:final-J-second}
J''\left(\mathcal U\right)\left[f,g\right]=\int_\Omega\nabla f\cdot\nabla g-\int_\Omega V_{0,\lambda}\left(f-\widetilde t_{0,\lambda}\left(f\right)\right)g-\int_{\partial\Omega}V_{1,\lambda}\left(f-\widetilde t_{1,\lambda}\left(f\right)\right)g,
\end{equation}
so that \eqref{6.18}, tested by \(g\in H^1\left(\Omega\right)\), reads
\begin{equation}\label{eq:final-T-weak}
J''\left(\mathcal U\right)\left[T_{\boldsymbol\eta},g\right]=\sum_{i,j}\dot b_{i,j}^{\boldsymbol\eta}\left\langle\widetilde Z_{i,j},g\right\rangle+\sum_{i,j}b_{i,j}\left\langle D_{\boldsymbol\zeta}\widetilde Z_{i,j}\left[\boldsymbol\eta\right],g\right\rangle.
\end{equation}
Since \(I\left(\mathbf P,\lambda,\boldsymbol\zeta\right)=J\left(\mathcal U_{\mathbf P,\lambda,\boldsymbol\zeta}\right)\), we have \(D_{\boldsymbol\zeta}I\left(\mathbf P,\lambda,0\right)\left[\boldsymbol\eta\right]=J'\left(\mathcal U\right)\left[T_{\boldsymbol\eta}\right]\), and by Taylor's formula
$$J'\left(\mathcal U\right)\left[T_{\boldsymbol\eta}\right]=J'\left(u\right)\left[T_{\boldsymbol\eta}\right]+J''\left(\mathcal U\right)\left[\Phi,T_{\boldsymbol\eta}\right]+O\left(\left\|\Phi\right\|_\infty^2\left\|T_{\boldsymbol\eta}\right\|_\infty\right).$$
By \eqref{eq:final-T-weak} with \(g=\Phi\) and \eqref{eq:final-centered-orthogonality}, \(J''\left(\mathcal U\right)\left[\Phi,T_{\boldsymbol\eta}\right]=\sum_{i,j}b_{i,j}\left\langle D_{\boldsymbol\zeta}\widetilde Z_{i,j}\left[\boldsymbol\eta\right],\Phi\right\rangle\). Hence, by \eqref{eq:Jprime}, \eqref{6.21}, \eqref{eq:final-phi-est} and \eqref{eq:final-b-est},
\begin{equation}\label{eq:l67c-residual-pairing}
D_{\boldsymbol\zeta}I\left(\mathbf P,\lambda,0\right)\left[\boldsymbol\eta\right]
=\int_\Omega S_1\left(u\right)T_{\boldsymbol\eta}+\int_{\partial\Omega}S_2\left(u\right)T_{\boldsymbol\eta}
+O\left(\lambda^{\frac{2}{1+\sigma}}\log^2\lambda\right)\left|\boldsymbol\eta\right|.
\end{equation}

Since \(\left\|S_1\left(u\right)\right\|_{L^1\left(\Omega\right)}+\left\|S_2\left(u\right)\right\|_{L^1\left(\partial\Omega\right)}\) is only of order \(\lambda\left|\log\lambda\right|\), we need a more precise expansion of \(S_1\left(u\right)\) and \(S_2\left(u\right)\). Fix \(r_0>0\) so small that, uniformly for \(\mathbf P\in\Pi_\eta\), the balls \(B_{2r_0}\left(P_j\right)\) are pairwise disjoint and, for \(j\in\mathcal N_b\), \(\Omega\cap B_{2r_0}\left(P_j\right)=\left\{y>f_{P_j}\left(t\right)\right\}\) in the coordinates \(x=\mathfrak T_{P_j}\left(t,y\right)\). Choose smooth cutoffs \(\theta_j\) supported in \(B_{r_0}\left(P_j\right)\), equal to one near \(P_j\), and set \(\chi_j\left(t\right):=\theta_j\left(\mathcal Q_{P_j}\left(t,0\right)\right)\) for \(j\in\mathcal N_b\). Let
$$d_{j,\lambda}^{\log}:=0,\quad j\in\mathcal N_i,\qquad
d_{j,\lambda}^{\log}:=2\sqrt{1+c^2}\,\kappa\left(P_j\right)\lambda_j\log\lambda_j,\quad j\in\mathcal N_b,\qquad
h_\lambda:=\sum_{j=1}^{m+n}d_{j,\lambda}^{\log}\theta_j,$$
so that \(\left\|h_\lambda\right\|_\infty\le C\lambda\left|\log\lambda\right|\), and, for \(j\in\mathcal N_b\), let
$$\mathfrak b_j:=4\pi\,\mathbf t\left(P_j\right)\cdot\nabla_1R_b\left(P_j,P_j\right)+4\pi\sum_{k\in\mathcal N_b,\,k\ne j}\mathbf t\left(P_j\right)\cdot\nabla_1G\left(P_j,P_k\right)+8\pi\sum_{k\in\mathcal N_i}\mathbf t\left(P_j\right)\cdot\nabla_1G\left(P_j,P_k\right)$$
be the coefficient of the tangential linear term in \eqref{uplambda-nb}. We claim that
\begin{equation}\label{eq:l67c-signed-residual}
S_1\left(u\right)=-V_{0,\lambda}\left(h_\lambda-\widetilde t_{0,\lambda}\left(h_\lambda\right)\right)+\mathcal R_\lambda^0,\qquad
S_2\left(u\right)=-V_{1,\lambda}\left(h_\lambda-\widetilde t_{1,\lambda}\left(h_\lambda\right)\right)+\sum_{j\in\mathcal N_b}\mathcal O_{j,\lambda}+\mathcal R_\lambda^1,
\end{equation}
where \(\mathcal O_{j,\lambda}\) vanishes outside \(B_{r_0}\left(P_j\right)\) and
\begin{equation}\label{eq:l67c-odd-density}
\mathcal O_{j,\lambda}\left(\mathcal Q_{P_j}\left(t,0\right)\right)dS_x=-2c\,\mathfrak b_j\frac{\lambda_j\chi_j\left(t\right)t}{t^2+\left(1+c^2\right)\lambda_j^2}\,dt,\qquad
\left\|\mathcal R_\lambda^0\right\|_{L^1\left(\Omega\right)}+\left\|\mathcal R_\lambda^1\right\|_{L^1\left(\partial\Omega\right)}\le C\lambda.
\end{equation}
Here \(d_{j,\lambda}^{\log}\) is the constant of order \(\lambda_j\left|\log\lambda_j\right|\) in \eqref{uplambda-nb}, and \(\left\|\mathcal O_{j,\lambda}\right\|_{L^1\left(\partial\Omega\right)}\) is of order \(\lambda\left|\log\lambda\right|\). These are the terms that have to be treated separately.

We prove \eqref{eq:l67c-signed-residual}--\eqref{eq:l67c-odd-density} for \(j\in\mathcal N_b\); for \(j\in\mathcal N_i\) the argument is the same, with \(c\) replaced by \(0\) and without boundary terms. We write \(x=P_j+\lambda_jz\) as in Section~2, so that \(t=\lambda_jz_1\). By \eqref{eq:interior-bubble}, \eqref{single-bubble-model} and \eqref{eq:final-scale-wedge}, in \(B_{r_0}\left(P_j\right)\),
$$-\Delta u+\frac{2\left(\rho+\rho'\right)}{\left|\Omega\right|}=\frac{1}{\lambda_j^2}\frac{8}{\left(1+z_1^2+\left(z_2+c\right)^2\right)^2}+O\left(\lambda\right),\qquad\partial_\nu u=\frac{1}{\lambda_j}\frac{4c}{\left(1+z_1^2+\left(z_2+c\right)^2\right)}+O\left(\lambda\right).$$
By \eqref{uplambda-nb} and \eqref{eq:final-relative-scales}, which gives \(\frac{e^{G_j\left(\mathbf P\right)}}{\lambda_j^2}=\frac{e^{G_{m+1}\left(\mathbf P\right)}}{\lambda^2}\),
$$u=\log\left(\frac{e^{G_{m+1}\left(\mathbf P\right)}}{8\lambda^2}\,\frac{1}{\lambda_j^2}\frac{8}{\left(1+z_1^2+\left(z_2+c\right)^2\right)^2}\right)+d_{j,\lambda}^{\log}+\mathfrak b_jt+e_j,$$
where
$$\left|e_j\left(x\right)\right|\le C\left(\left|x-P_j\right|+\lambda\log\left(2+\left|z\right|\right)\right)\ \text{ in }B_{r_0}\left(P_j\right),\qquad
\left|e_j\left(x\right)\right|\le C\left(t^2+\lambda\log\left(2+\left|z\right|\right)\right)\ \text{ on }\partial\Omega\cap B_{r_0}\left(P_j\right);$$
the second bound holds because the normal components of the gradient terms in \eqref{uplambda-nb} vanish by Lemma~\ref{rbp}, and \(z_2=O\left(\lambda_jz_1^2\right)\) on \(\partial\Omega\). In \eqref{m1}--\eqref{bound} the terms of order \(\lambda\left|\log\lambda\right|\) come only from the constants \(d_{k,\lambda}^{\log}\), and they are equal to \(\widetilde t_{0,\lambda}\left(h_\lambda\right)\) and \(\frac12\widetilde t_{1,\lambda}\left(h_\lambda\right)\) up to \(O\left(\lambda\right)\). Hence, by \eqref{eq:final-scale-wedge} and \eqref{eq:final-common-c},
$$\frac{2\rho}{\int_\Omega e^u}=\frac{8\lambda^2}{e^{G_{m+1}\left(\mathbf P\right)}}\,e^{-\widetilde t_{0,\lambda}\left(h_\lambda\right)}\left(1+O\left(\lambda\right)\right),\qquad
\frac{2\rho'}{\int_{\partial\Omega}e^{\frac u2}}=\frac{4c\lambda}{e^{\frac12G_{m+1}\left(\mathbf P\right)}}\,e^{-\frac12\widetilde t_{1,\lambda}\left(h_\lambda\right)}\left(1+O\left(\lambda\right)\right).$$
Therefore, in \(B_{r_0}\left(P_j\right)\), where \(h_\lambda=d_{j,\lambda}^{\log}\theta_j\),
$$S_1\left(u\right)=\frac{1}{\lambda_j^2}\frac{8}{\left(1+z_1^2+\left(z_2+c\right)^2\right)^2}\left[1-e^{h_\lambda-\widetilde t_{0,\lambda}\left(h_\lambda\right)+\mathfrak b_jt+e_j}\left(1+O\left(\lambda\right)\right)\right]+O\left(\lambda\right),$$
$$S_2\left(u\right)=\frac{1}{\lambda_j}\frac{4c}{\left(1+z_1^2+\left(z_2+c\right)^2\right)}\left[1-e^{\frac12\left(h_\lambda-\widetilde t_{1,\lambda}\left(h_\lambda\right)+\mathfrak b_jt+e_j\right)}\left(1+O\left(\lambda\right)\right)\right]+O\left(\lambda\right),$$
and \(S_1\left(u\right)\), \(S_2\left(u\right)\) are \(O\left(\lambda\right)\) outside \(\bigcup_jB_{r_0}\left(P_j\right)\).

We expand the exponentials to first order. By \eqref{eq:final-phi-est} and the expansions above, \(V_{0,\lambda}\) and \(2V_{1,\lambda}\) differ from the two functions in front of the square brackets by these functions times \(C\left(\left|x-P_j\right|+\lambda^{\frac{1}{1+\sigma}}\left|\log\lambda\right|\right)\). Since \(\left|h_\lambda\right|\le C\lambda\left|\log\lambda\right|\), the terms containing \(h_\lambda\) give the first terms in \eqref{eq:l67c-signed-residual}, up to \(o\left(\lambda\right)\) in \(L^1\). On \(\partial\Omega\) we have \(\lambda_j^2\left(1+z_1^2+\left(z_2+c\right)^2\right)=t^2+\left(1+c^2\right)\lambda_j^2+O\left(\lambda_jt^2\right)\) and \(dS_x=\left(1+O\left(t^2\right)\right)dt\), so that the term containing \(\mathfrak b_jt\) in \(S_2\left(u\right)\) gives \(\mathcal O_{j,\lambda}\), up to \(O\left(\lambda\right)\) in \(L^1\). The term containing \(\mathfrak b_jt\) in \(S_1\left(u\right)\), the terms containing \(e_j\) and the quadratic terms of the expansions are \(O\left(\lambda\right)\) in \(L^1\), by the change of variables \(x=P_j+\lambda_jz\). This proves \eqref{eq:l67c-signed-residual}--\eqref{eq:l67c-odd-density}.

We now estimate the pairing of \(T_{\boldsymbol\eta}\) with the first terms in \eqref{eq:l67c-signed-residual}. Since \(\widetilde t_{0,\lambda}\) and \(\widetilde t_{1,\lambda}\) are the means with weights \(V_{0,\lambda}\) and \(V_{1,\lambda}\),
$$\int_\Omega V_{0,\lambda}\left(h_\lambda-\widetilde t_{0,\lambda}\left(h_\lambda\right)\right)T_{\boldsymbol\eta}=\int_\Omega V_{0,\lambda}h_\lambda\left(T_{\boldsymbol\eta}-\widetilde t_{0,\lambda}\left(T_{\boldsymbol\eta}\right)\right),$$
and the same holds on \(\partial\Omega\) with \(V_{1,\lambda}\) and \(\widetilde t_{1,\lambda}\). Integrating \eqref{6.18} over \(D_{j,\lambda}\), and using that the functions \(\widetilde Z_{i,j}\) and their derivatives are supported in \(D_{j,\lambda}\) and have zero total integral by \eqref{eq:final-centered-mass}, we get
\begin{equation}\label{eq:l67c-mass-flux}
q_{j,\lambda}^{\boldsymbol\eta}=\int_{D_{j,\lambda}}V_{0,\lambda}\left(T_{\boldsymbol\eta}-\widetilde t_{0,\lambda}\left(T_{\boldsymbol\eta}\right)\right)+\int_{\partial\Omega\cap\overline{D_{j,\lambda}}}V_{1,\lambda}\left(T_{\boldsymbol\eta}-\widetilde t_{1,\lambda}\left(T_{\boldsymbol\eta}\right)\right),
\end{equation}
where the boundary integral is absent for \(j\in\mathcal N_i\). Since \(h_\lambda=d_{j,\lambda}^{\log}\) in \(D_{j,\lambda}\), by \eqref{6.21}, \eqref{eq:final-exterior-masses} and \eqref{eq:final-flux-asymptotic},
\begin{equation}\label{eq:l67c-log-pairing}
\int_\Omega V_{0,\lambda}h_\lambda\left(T_{\boldsymbol\eta}-\widetilde t_{0,\lambda}\left(T_{\boldsymbol\eta}\right)\right)+\int_{\partial\Omega}V_{1,\lambda}h_\lambda\left(T_{\boldsymbol\eta}-\widetilde t_{1,\lambda}\left(T_{\boldsymbol\eta}\right)\right)
=\sum_jd_{j,\lambda}^{\log}q_{j,\lambda}^{\boldsymbol\eta}+O\left(\frac{\lambda\left|\log\lambda\right|}{\widetilde R_\lambda}\right)\left|\boldsymbol\eta\right|
=O\left(\lambda\right)\left|\boldsymbol\eta\right|.
\end{equation}

It remains to estimate the pairing of \(T_{\boldsymbol\eta}\) with \(\mathcal O_{j,\lambda}\), \(j\in\mathcal N_b\). We write it as a boundary integral of the normal derivative of a bounded function of order \(\lambda_j\). Define
$$\Xi_{j,\lambda}\left(\mathfrak T_{P_j}\left(t,y\right)\right):=-2c\,\mathfrak b_j\lambda_j\theta_j\left(\mathfrak T_{P_j}\left(t,y\right)\right)\operatorname{Arg}\left(y+\sqrt{1+c^2}\lambda_j+\mathrm{i}t\right),$$
with \(\operatorname{Arg}\in\left(-\pi,\pi\right)\), extended by zero outside \(B_{r_0}\left(P_j\right)\). The function \(\operatorname{Arg}\left(y+\sqrt{1+c^2}\lambda_j+\mathrm it\right)\) is bounded and harmonic in \(\Omega\cap B_{r_0}\left(P_j\right)\), and on \(\partial\Omega\)
$$\partial_\nu\left[\operatorname{Arg}\left(y+\sqrt{1+c^2}\lambda_j+\mathrm{i}t\right)\right]dS_x=\frac{t+f_{P_j}'\left(t\right)\left(f_{P_j}\left(t\right)+\sqrt{1+c^2}\lambda_j\right)}{t^2+\left(f_{P_j}\left(t\right)+\sqrt{1+c^2}\lambda_j\right)^2}\,dt.$$
Since \(f_{P_j}\left(t\right)=O\left(t^2\right)\), \(f_{P_j}'\left(t\right)=O\left(t\right)\), and the derivatives of \(\theta_j\) are supported away from \(P_j\), we get
\begin{equation}\label{eq:l67c-odd-lifting}
\left\|\Xi_{j,\lambda}\right\|_\infty+\left\|\Delta\Xi_{j,\lambda}\right\|_{L^1\left(\Omega\right)}+\left\|\partial_\nu\Xi_{j,\lambda}-\mathcal O_{j,\lambda}\right\|_{L^1\left(\partial\Omega\right)}\le C\lambda_j.
\end{equation}
By \eqref{eq:final-T-weak} with \(g=\Xi_{j,\lambda}\), \eqref{6.20}--\eqref{6.21} and \eqref{eq:final-b-est}, \(\left|J''\left(\mathcal U\right)\left[T_{\boldsymbol\eta},\Xi_{j,\lambda}\right]\right|\le C\lambda_j\left|\boldsymbol\eta\right|\). Integrating by parts in \eqref{eq:final-J-second},
$$\int_{\partial\Omega}T_{\boldsymbol\eta}\,\partial_\nu\Xi_{j,\lambda}=J''\left(\mathcal U\right)\left[T_{\boldsymbol\eta},\Xi_{j,\lambda}\right]+\int_\Omega T_{\boldsymbol\eta}\Delta\Xi_{j,\lambda}+\int_\Omega V_{0,\lambda}\left(T_{\boldsymbol\eta}-\widetilde t_{0,\lambda}\left(T_{\boldsymbol\eta}\right)\right)\Xi_{j,\lambda}+\int_{\partial\Omega}V_{1,\lambda}\left(T_{\boldsymbol\eta}-\widetilde t_{1,\lambda}\left(T_{\boldsymbol\eta}\right)\right)\Xi_{j,\lambda}.$$
Since \(V_{0,\lambda}\) and \(V_{1,\lambda}\) have bounded total mass, \eqref{eq:l67c-odd-lifting} and \eqref{6.21} give
$$\left|\int_{\partial\Omega}\mathcal O_{j,\lambda}T_{\boldsymbol\eta}\right|\le\left|\int_{\partial\Omega}T_{\boldsymbol\eta}\,\partial_\nu\Xi_{j,\lambda}\right|+C\lambda_j\left|\boldsymbol\eta\right|\le C\lambda_j\left|\boldsymbol\eta\right|.$$
Together with \eqref{eq:l67c-residual-pairing}--\eqref{eq:l67c-log-pairing}, this proves \eqref{eq:final-balanced-forcing}.
\end{proof}

\begin{proposition}\label{prop:final-relative-Hessian}
Uniformly for \(\mathbf P\in\Pi_\eta\) and for every \(\boldsymbol\eta,\boldsymbol\xi\in\mathbb R^{m+n}\) with \(\eta_{m+1}=\xi_{m+1}=0\),
\begin{equation}\label{eq:final-relative-Hessian}
D_{\boldsymbol\zeta}^2I\left(\mathbf P,\lambda,0\right)\left[\boldsymbol\eta,\boldsymbol\xi\right]
=\frac{4}{\left|\log\lambda\right|}\boldsymbol\xi^T\mathbb X^0\boldsymbol\eta
+o\left(\frac{1}{\left|\log\lambda\right|}\right)\left|\boldsymbol\eta\right|\left|\boldsymbol\xi\right|.
\end{equation}
Equivalently, the Hessian of \(I\left(\mathbf P,\lambda,\cdot\right)\) at \(\boldsymbol\zeta=0\) with respect to the components \(\zeta_j\), \(j\ne m+1\), is \(\frac{4}{\left|\log\lambda\right|}\mathbb X_{\rm rel}+o\left(\frac{1}{\left|\log\lambda\right|}\right)\).
\end{proposition}
\begin{proof}
All quantities are evaluated at \(\boldsymbol\zeta=0\), and we write \(\mathcal U=\mathcal U_{\mathbf P,\lambda,0}\). By the chain rule,
$$D_{\boldsymbol\zeta}^2I\left(\mathbf P,\lambda,0\right)\left[\boldsymbol\eta,\boldsymbol\xi\right]=J''\left(\mathcal U\right)\left[T_{\boldsymbol\eta},T_{\boldsymbol\xi}\right]+J'\left(\mathcal U\right)\left[D_{\boldsymbol\zeta}^2\mathcal U\left[\boldsymbol\eta,\boldsymbol\xi\right]\right].$$
By \eqref{eq:Jprime} and \eqref{eq:final-projected-physical}, the last term is equal to \(\sum_{i,j}b_{i,j}\left\langle\widetilde Z_{i,j},D_{\boldsymbol\zeta}^2\mathcal U\left[\boldsymbol\eta,\boldsymbol\xi\right]\right\rangle\), and by \eqref{eq:final-b-est} and \eqref{eq:final-zeta-regularity-est} with \(N=2\) it is bounded by \(C\lambda^{\frac{1}{1+\sigma}}\left|\log\lambda\right|^{M_2}\left|\boldsymbol\eta\right|\left|\boldsymbol\xi\right|=o\left(\frac{1}{\left|\log\lambda\right|}\right)\left|\boldsymbol\eta\right|\left|\boldsymbol\xi\right|\). Therefore, by Lemma~\ref{lem:final-annular-matching}, it suffices to prove that
\begin{equation}\label{eq:p68-hessian-flux}
J''\left(\mathcal U\right)\left[T_{\boldsymbol\eta},T_{\boldsymbol\xi}\right]=2\boldsymbol\xi^T\mathbf q_\lambda^{\boldsymbol\eta}+o\left(\frac{1}{\left|\log\lambda\right|}\right)\left|\boldsymbol\eta\right|\left|\boldsymbol\xi\right|.
\end{equation}

The function \(T_{\boldsymbol\xi}\) is not explicit, and we replace it by an explicit function \(Y_{\boldsymbol\xi}\) which is constant near each \(\partial D_{j,\lambda}\cap\Omega\). Let \(\iota_j:=2\) for \(j\in\mathcal N_i\) and \(\iota_j:=1\) for \(j\in\mathcal N_b\) be the index of the dilation, and let
$$\mathcal K_{i,j}:=\psi_i\ \left(i=0,1\right),\quad\mathcal K_{2,j}:=-\psi_2,\qquad j\in\mathcal N_i,\qquad\qquad\mathcal K_{0,j}:=\gamma_0,\quad\mathcal K_{1,j}:=-\gamma_1,\qquad j\in\mathcal N_b,$$
and \(\ell_{i,j}:=2\) if \(i=\iota_j\), \(\ell_{i,j}:=0\) if \(i\ne\iota_j\). Then \(-\Delta\mathcal K_{i,j}=W_j^0\mathcal K_{i,j}\), \(-\partial_{z_2}\mathcal K_{i,j}=W_j^1\mathcal K_{i,j}\) on \(\left\{z_2=0\right\}\) for \(j\in\mathcal N_b\), and the explicit formulas give
\begin{equation}\label{eq:p68-model-decay}
\left|\mathcal K_{i,j}-\ell_{i,j}\right|\le\frac{C}{1+\left|z\right|},\qquad\left|\nabla\mathcal K_{i,j}\right|\le\frac{C}{\left(1+\left|z\right|\right)^2},\qquad\left|\nabla^2\mathcal K_{i,j}\right|\le\frac{C}{\left(1+\left|z\right|\right)^3}.
\end{equation}
Moreover
\begin{equation}\label{eq:p68-zero-mass}
\int_{\mathbb R^2}W_j^0\mathcal K_{i,j}\,dz=0,\quad j\in\mathcal N_i,\qquad\int_{\mathbb R^2_+}W_j^0\mathcal K_{i,j}\,dz=\int_{\mathbb R}W_j^1\mathcal K_{i,j}\,dz_1=0,\quad j\in\mathcal N_b.
\end{equation}
For \(\psi_0\), \(\psi_1\) and \(\gamma_0\) this follows from their symmetries. For \(\psi_2\) and \(\gamma_1\) it follows from the fact that, up to the sign, they are the derivatives at \(\mu=1\) of \(U_0\left(\frac z\mu\right)-2\log\mu\) and \(U_{c_0}\left(\frac z\mu\right)-2\log\mu\), and that \(\int e^{U_0\left(\frac z\mu\right)-2\log\mu}dz\), \(\int e^{U_{c_0}\left(\frac z\mu\right)-2\log\mu}dz\) and \(\int e^{\frac12U_{c_0}\left(\frac z\mu\right)-\log\mu}dz_1\) do not depend on \(\mu\).

Let \(r_0\) and \(\theta_j\) be as in the proof of Lemma~\ref{lem:final-balanced-forcing}, and let \(\chi\in C^\infty\left(\mathbb R\right)\) with \(\chi=1\) in \(\left(-\infty,1\right]\) and \(\chi=0\) in \(\left[2,\infty\right)\). We set
$$\mathcal Y_{i,j}\left(x\right):=\ell_{i,j}\theta_j\left(x\right)+\chi\left(\frac{4\left|x-P_j\right|}{\varepsilon_{j,\lambda}}\right)\left(\mathcal K_{i,j}\left(X_j^{-1}\left(x\right)\right)-\ell_{i,j}\right),$$
where the second term is extended by zero outside \(B_{r_0}\left(P_j\right)\). For \(\lambda\) small, \(\mathcal Y_{i,j}\) vanishes outside \(B_{r_0}\left(P_j\right)\), \(\left\|\mathcal Y_{i,j}\right\|_\infty\le C\), \(\mathcal Y_{i,j}=\mathcal K_{i,j}\circ X_j^{-1}\) on the supports of the functions \(\widetilde Z_{k,j}\), and \(\mathcal Y_{i,j}=\ell_{i,j}\theta_j\) outside \(B_{\frac12\varepsilon_{j,\lambda}}\left(P_j\right)\). In particular \(\mathcal Y_{i,j}=\ell_{i,j}\) and \(\partial_{\nu_j}\mathcal Y_{i,j}=0\) near \(\partial D_{j,\lambda}\cap\Omega\). We claim that
\begin{equation}\label{eq:p68-test-error}
\int_{D_{j,\lambda}}\left|\Delta\mathcal Y_{i,j}+V_{0,\lambda}\mathcal Y_{i,j}\right|+\int_{\partial\Omega\cap\overline{D_{j,\lambda}}}\left|\partial_\nu\mathcal Y_{i,j}-V_{1,\lambda}\mathcal Y_{i,j}\right|+\left|\int_{D_{j,\lambda}}V_{0,\lambda}\mathcal Y_{i,j}\right|+\left|\int_{\partial\Omega\cap\overline{D_{j,\lambda}}}V_{1,\lambda}\mathcal Y_{i,j}\right|=o\left(\frac{1}{\left|\log\lambda\right|}\right),
\end{equation}
where the boundary integrals are absent for \(j\in\mathcal N_i\).

To prove \eqref{eq:p68-test-error} we write \(\widehat{\mathcal Y}_{i,j}:=\mathcal Y_{i,j}\circ X_j\) and \(\widehat\chi:=\chi\left(\frac{4\left|X_j\left(z\right)-P_j\right|}{\varepsilon_{j,\lambda}}\right)\), so that \(\widehat{\mathcal Y}_{i,j}=\ell_{i,j}+\widehat\chi\left(\mathcal K_{i,j}-\ell_{i,j}\right)\) in \(X_j^{-1}\left(D_{j,\lambda}\right)\). The derivatives of \(\widehat\chi\) are supported where \(\frac R8\le\left|z\right|\le R\), with \(R=\widetilde R_\lambda\), and \(\left|\nabla\widehat\chi\right|\le\frac CR\), \(\left|\nabla^2\widehat\chi\right|\le\frac{C}{R^2}\). Since \(\mathcal K_{i,j}\) is in the kernel,
$$-\Delta\widehat{\mathcal Y}_{i,j}-W_j^0\widehat{\mathcal Y}_{i,j}=\ell_{i,j}\left(\widehat\chi-1\right)W_j^0-2\nabla\widehat\chi\cdot\nabla\mathcal K_{i,j}-\left(\mathcal K_{i,j}-\ell_{i,j}\right)\Delta\widehat\chi,$$
$$-\partial_{z_2}\widehat{\mathcal Y}_{i,j}-W_j^1\widehat{\mathcal Y}_{i,j}=\ell_{i,j}\left(\widehat\chi-1\right)W_j^1-\left(\mathcal K_{i,j}-\ell_{i,j}\right)\partial_{z_2}\widehat\chi\quad\text{on }\left\{z_2=0\right\}.$$
By \eqref{eq:p68-model-decay}, the right-hand sides have \(L^1\) norms bounded by \(\frac CR\) on \(X_j^{-1}\left(D_{j,\lambda}\right)\) and on its flat boundary. By \eqref{eq:p68-zero-mass} and \eqref{eq:p68-model-decay}, also \(\left|\int W_j^0\widehat{\mathcal Y}_{i,j}\,dz\right|+\left|\int W_j^1\widehat{\mathcal Y}_{i,j}\,dz_1\right|\le\frac CR\), the integrals being taken on \(X_j^{-1}\left(D_{j,\lambda}\right)\) and on its flat boundary. We now go back to the variable \(x\). Replacing \(W_j^0\), \(W_j^1\) by \(\lambda_j^2V_{0,\lambda}\circ X_j\), \(\lambda_jV_{1,\lambda}\circ X_j\) produces errors of order \(\lambda^{\frac{1}{1+\sigma}}\left|\log\lambda\right|\) in \(L^1\), by \eqref{eq:annular-potentials}. For \(j\in\mathcal N_b\), as in the proof of Lemma~\ref{lem:final-annular-matching}, the Laplacian and the normal derivative in the variable \(z\) differ from \(\Delta_z\) and \(-\partial_{z_2}\) by operators with coefficients bounded by \(C\lambda_j\left(1+\left|z\right|\right)\) and \(C\lambda_j\), and \(dS_x=\lambda_j\left(1+O\left(\lambda_j^2z_1^2\right)\right)dz_1\). Since \(\left|\nabla\widehat{\mathcal Y}_{i,j}\right|\le\frac{C}{\left(1+\left|z\right|\right)^2}\) and \(\left|\nabla^2\widehat{\mathcal Y}_{i,j}\right|\le\frac{C}{\left(1+\left|z\right|\right)^3}\), these terms are bounded by \(\frac{C\lambda_j}{\left(1+\left|z\right|\right)^2}\) in the interior and by \(\frac{C\lambda_j}{1+\left|z_1\right|}\) on the boundary, and their \(L^1\) norms are \(O\left(\lambda\log R\right)\). Hence the left-hand side of \eqref{eq:p68-test-error} is bounded by \(C\left(\frac1R+\lambda^{\frac{1}{1+\sigma}}\left|\log\lambda\right|+\lambda\log R\right)\), which is \(o\left(\frac{1}{\left|\log\lambda\right|}\right)\) since \(R=\log^2\lambda\).

We now choose the coefficients of \(Y_{\boldsymbol\xi}\). Since \(\mathcal Y_{k,s}\) vanishes on the supports of \(\widetilde Z_{i,j}\) for \(s\ne j\), and \(\mathcal Y_{k,j}=\mathcal K_{k,j}\circ X_j^{-1}\) there, the matrix \(\left(\left\langle\widetilde Z_{i,j},\mathcal Y_{k,s}\right\rangle\right)\) is block diagonal, and its blocks are the transposes of the matrices \(M_{\lambda,j}\) in \eqref{eq:local-coefficient-matrices}, with the column corresponding to \(k=\iota_j\) multiplied by \(-1\). As shown in the proof of Proposition~\ref{prop:final-centered-inverse}, the matrices \(M_{\lambda,j}\) are uniformly invertible. Hence there are unique \(\omega_{k,j}=\omega_{k,j,\lambda}^{\boldsymbol\xi}\) such that
$$Y_{\boldsymbol\xi}:=\sum_{k,j}\omega_{k,j}\mathcal Y_{k,j}\qquad\text{satisfies}\qquad\left\langle\widetilde Z_{i,j},T_{\boldsymbol\xi}-Y_{\boldsymbol\xi}\right\rangle=0\quad\text{for every }\left(i,j\right).$$
By Lemma~\ref{lem:final-local-platform}, \(T_{\boldsymbol\xi}\circ X_j=-\xi_j\mathcal J_j+o\left(1\right)\left|\boldsymbol\xi\right|=\xi_j\mathcal K_{\iota_j,j}+o\left(1\right)\left|\boldsymbol\xi\right|\) on the supports of \(\widetilde Z_{i,j}\circ X_j\). Therefore
\begin{equation}\label{eq:p68-coefficients}
\omega_{\iota_j,j}=\xi_j+o\left(1\right)\left|\boldsymbol\xi\right|,\qquad\omega_{k,j}=o\left(1\right)\left|\boldsymbol\xi\right|\quad\left(k\ne\iota_j\right),\qquad\left\|Y_{\boldsymbol\xi}\right\|_\infty\le C\left|\boldsymbol\xi\right|.
\end{equation}

By \eqref{eq:final-T-weak} with \(g=T_{\boldsymbol\xi}-Y_{\boldsymbol\xi}\), the terms containing \(\dot{\mathbf b}^{\boldsymbol\eta}\) vanish, and by \eqref{6.21}, \eqref{eq:final-b-est} and \eqref{eq:p68-coefficients},
\begin{equation}\label{eq:p68-replacement}
\left|J''\left(\mathcal U\right)\left[T_{\boldsymbol\eta},T_{\boldsymbol\xi}\right]-J''\left(\mathcal U\right)\left[T_{\boldsymbol\eta},Y_{\boldsymbol\xi}\right]\right|=\left|\sum_{i,j}b_{i,j}\left\langle D_{\boldsymbol\zeta}\widetilde Z_{i,j}\left[\boldsymbol\eta\right],T_{\boldsymbol\xi}-Y_{\boldsymbol\xi}\right\rangle\right|\le C\lambda^{\frac{1}{1+\sigma}}\left|\boldsymbol\eta\right|\left|\boldsymbol\xi\right|.
\end{equation}
To compute \(J''\left(\mathcal U\right)\left[T_{\boldsymbol\eta},Y_{\boldsymbol\xi}\right]\) we split the integrals in \eqref{eq:final-J-second} into integrals over \(\Omega^{\rm out}\) and over the sets \(D_{j,\lambda}\). In \(\Omega^{\rm out}\) we integrate by parts the term \(\int\nabla T_{\boldsymbol\eta}\cdot\nabla Y_{\boldsymbol\xi}\), putting the derivatives on \(T_{\boldsymbol\eta}\). Since \(\Omega^{\rm out}\) does not meet the supports of \(\widetilde Z_{i,j}\), by \eqref{6.18} the terms with \(V_{0,\lambda}\) and \(V_{1,\lambda}\) cancel, and only the integrals on \(\partial D_{j,\lambda}\cap\Omega\) remain. There \(Y_{\boldsymbol\xi}=2\omega_{\iota_j,j}\), and the outer normal of \(\Omega^{\rm out}\) is \(-\nu_j\), so that, by the definition of \(q_{j,\lambda}^{\boldsymbol\eta}\),
$$\int_{\Omega^{\rm out}}\nabla T_{\boldsymbol\eta}\cdot\nabla Y_{\boldsymbol\xi}-\int_{\Omega^{\rm out}}V_{0,\lambda}\left(T_{\boldsymbol\eta}-\widetilde t_{0,\lambda}\left(T_{\boldsymbol\eta}\right)\right)Y_{\boldsymbol\xi}-\int_{\partial\Omega\cap\partial\Omega^{\rm out}}V_{1,\lambda}\left(T_{\boldsymbol\eta}-\widetilde t_{1,\lambda}\left(T_{\boldsymbol\eta}\right)\right)Y_{\boldsymbol\xi}=2\sum_j\omega_{\iota_j,j}q_{j,\lambda}^{\boldsymbol\eta}.$$
In \(D_{j,\lambda}\) we put the derivatives on \(Y_{\boldsymbol\xi}\). Since \(\partial_{\nu_j}Y_{\boldsymbol\xi}=0\) on \(\partial D_{j,\lambda}\cap\Omega\), we get
$$\int_{D_{j,\lambda}}\nabla T_{\boldsymbol\eta}\cdot\nabla Y_{\boldsymbol\xi}-\int_{D_{j,\lambda}}V_{0,\lambda}\left(T_{\boldsymbol\eta}-\widetilde t_{0,\lambda}\left(T_{\boldsymbol\eta}\right)\right)Y_{\boldsymbol\xi}-\int_{\partial\Omega\cap\overline{D_{j,\lambda}}}V_{1,\lambda}\left(T_{\boldsymbol\eta}-\widetilde t_{1,\lambda}\left(T_{\boldsymbol\eta}\right)\right)Y_{\boldsymbol\xi}$$
$$=\sum_k\omega_{k,j}\left[\int_{D_{j,\lambda}}T_{\boldsymbol\eta}\left(-\Delta\mathcal Y_{k,j}-V_{0,\lambda}\mathcal Y_{k,j}\right)+\int_{\partial\Omega\cap\overline{D_{j,\lambda}}}T_{\boldsymbol\eta}\left(\partial_\nu\mathcal Y_{k,j}-V_{1,\lambda}\mathcal Y_{k,j}\right)\right]$$
$$+\sum_k\omega_{k,j}\left[\widetilde t_{0,\lambda}\left(T_{\boldsymbol\eta}\right)\int_{D_{j,\lambda}}V_{0,\lambda}\mathcal Y_{k,j}+\widetilde t_{1,\lambda}\left(T_{\boldsymbol\eta}\right)\int_{\partial\Omega\cap\overline{D_{j,\lambda}}}V_{1,\lambda}\mathcal Y_{k,j}\right],$$
which is \(o\left(\frac{1}{\left|\log\lambda\right|}\right)\left|\boldsymbol\eta\right|\left|\boldsymbol\xi\right|\) by \eqref{6.21}, \eqref{eq:p68-test-error} and \eqref{eq:p68-coefficients}. Therefore
$$J''\left(\mathcal U\right)\left[T_{\boldsymbol\eta},Y_{\boldsymbol\xi}\right]=2\sum_j\omega_{\iota_j,j}q_{j,\lambda}^{\boldsymbol\eta}+o\left(\frac{1}{\left|\log\lambda\right|}\right)\left|\boldsymbol\eta\right|\left|\boldsymbol\xi\right|.$$
Finally, by \eqref{eq:p68-coefficients} and since \(\left|\mathbf q_\lambda^{\boldsymbol\eta}\right|\le\frac{C\left|\boldsymbol\eta\right|}{\left|\log\lambda\right|}\) by \eqref{eq:final-flux-asymptotic}, we can replace \(\omega_{\iota_j,j}\) by \(\xi_j\). Together with \eqref{eq:p68-replacement}, this proves \eqref{eq:p68-hessian-flux}.

The second statement follows from \eqref{eq:final-relative-Hessian}, since \(\boldsymbol\xi^T\mathbb X^0\boldsymbol\eta=\boldsymbol\xi_{\rm rel}^T\mathbb X_{\rm rel}\boldsymbol\eta_{\rm rel}\) when \(\boldsymbol\eta=E_{m+1}\boldsymbol\eta_{\rm rel}\) and \(\boldsymbol\xi=E_{m+1}\boldsymbol\xi_{\rm rel}\).
\end{proof}

\begin{proof}[Proof of Proposition~\ref{prop:final-relative-equation}]
We regard \(\boldsymbol\zeta\) as a vector of \(\mathbb R^{m+n-1}\), with components \(\zeta_j\), \(j\ne m+1\), and we write
$$\nabla_{\boldsymbol\zeta}I\left(\mathbf P,\lambda,\boldsymbol\zeta\right)=\nabla_{\boldsymbol\zeta}I\left(\mathbf P,\lambda,0\right)+\frac{4}{\left|\log\lambda\right|}\mathbb X_{\rm rel}\boldsymbol\zeta+\mathcal E\left(\boldsymbol\zeta\right).$$
By Lemma~\ref{lem:final-zeta-regularity} and the chain rule, the third derivatives of \(I\) with respect to \(\boldsymbol\zeta\) are bounded by \(C\left|\log\lambda\right|^N\) for \(\left\|\boldsymbol\zeta\right\|\le C\lambda\left|\log\lambda\right|\), for some \(N>0\). Hence, by Taylor's formula and Proposition~\ref{prop:final-relative-Hessian},
$$\left|\mathcal E\left(\boldsymbol\zeta\right)-\mathcal E\left(\widetilde{\boldsymbol\zeta}\right)\right|\le\left[o\left(\frac{1}{\left|\log\lambda\right|}\right)+C\left|\log\lambda\right|^N\left(\left\|\boldsymbol\zeta\right\|+\left\|\widetilde{\boldsymbol\zeta}\right\|\right)\right]\left\|\boldsymbol\zeta-\widetilde{\boldsymbol\zeta}\right\|,\qquad\mathcal E\left(0\right)=0.$$
Since \(\mathbb X_{\rm rel}\) is positive definite, \(\nabla_{\boldsymbol\zeta}I\left(\mathbf P,\lambda,\boldsymbol\zeta\right)=0\) if and only if \(\boldsymbol\zeta\) is a fixed point of
$$\boldsymbol\zeta\longmapsto-\frac{\left|\log\lambda\right|}{4}\mathbb X_{\rm rel}^{-1}\left[\nabla_{\boldsymbol\zeta}I\left(\mathbf P,\lambda,0\right)+\mathcal E\left(\boldsymbol\zeta\right)\right].$$
By Lemma~\ref{lem:final-balanced-forcing}, \(\left|\nabla_{\boldsymbol\zeta}I\left(\mathbf P,\lambda,0\right)\right|\le C\lambda\), so that this map sends \(0\) to a point of norm at most \(C\lambda\left|\log\lambda\right|\), and on a ball of radius \(C\lambda\left|\log\lambda\right|\) its Lipschitz constant is bounded by \(o\left(1\right)+C\lambda\left|\log\lambda\right|^{N+2}=o\left(1\right)\). Hence it is a contraction of a sufficiently large ball of radius \(C\lambda\left|\log\lambda\right|\) into itself. This proves the existence, the uniqueness and \eqref{eq:final-zeta-est}. Since \(I\) is of class \(C^\infty\) by Lemma~\ref{lem:final-zeta-regularity}, and \(D_{\boldsymbol\zeta}^2I\) is invertible at the solution, the implicit function theorem gives the smooth dependence on \(\left(\mathbf P,\lambda\right)\).
\end{proof}

\subsection{The common-scale and location directions, and proof of the main results}

In this subsection we solve the equations for the locations and the common scale, and we prove Theorems~\ref{single} and~\ref{thm1}. Let \(D_\varrho\) be one of the derivatives considered in Lemma~\ref{lem:final-zeta-regularity}, namely \(D_\lambda=\lambda\partial_\lambda\), \(\lambda_j\partial_{P_{j,\ell}}\) for \(j\in\mathcal N_i\), \(\ell=1,2\), and \(\lambda_j\partial_{s_j}\) for \(j\in\mathcal N_b\), taken at fixed \(\boldsymbol\zeta\).

\begin{lemma}\label{lem:final-small-directions}
Uniformly for \(\mathbf P\in\Pi_\eta\) and \(\left\|\boldsymbol\zeta\right\|\le C\lambda\left|\log\lambda\right|\),
\begin{equation}\label{eq:final-small-direction-energy}
\left|D_\varrho\left[I\left(\mathbf P,\lambda,\boldsymbol\zeta\right)-J\left(u_{\mathbf P,\Lambda}\right)\right]\right|\le C\lambda^{\frac{2}{1+\sigma}}\log^2\lambda.
\end{equation}
\end{lemma}
\begin{proof}
Write \(u=u_{\mathbf P,\Lambda}\) and \(\Phi=\Phi_{\mathbf P,\Lambda}\). Since \(I=J\left(u+\Phi\right)\),
$$D_\varrho\left[J\left(u+\Phi\right)-J\left(u\right)\right]=J''\left(u\right)\left[\Phi,D_\varrho u\right]+\int_0^1\left(J''\left(u+t\Phi\right)-J''\left(u\right)\right)\left[\Phi,D_\varrho u\right]dt+J'\left(u+\Phi\right)\left[D_\varrho\Phi\right].$$
Differentiating \eqref{eq:Jprime} with respect to the parameters at fixed test function, we get
$$J''\left(u\right)\left[\Phi,D_\varrho u\right]=\int_\Omega D_\varrho\left(S_1\left(u\right)\right)\Phi+\int_{\partial\Omega}D_\varrho\left(S_2\left(u\right)\right)\Phi.$$
The weighted norms in \eqref{eq:Drho-residual} control the \(L^1\) norms, so that this term is bounded by \(C\lambda^{\frac{1}{1+\sigma}}\left\|\Phi\right\|_\infty\). The second term is bounded by \(C\left\|\Phi\right\|_\infty^2\left\|D_\varrho u\right\|_\infty\le C\left\|\Phi\right\|_\infty^2\). For the last term, by \eqref{eq:Jprime} and \eqref{eq:final-projected-physical}, and differentiating the orthogonality conditions \(\left\langle\widetilde Z_{i,j},\Phi\right\rangle=0\),
$$J'\left(u+\Phi\right)\left[D_\varrho\Phi\right]=\sum_{i,j}b_{i,j}\left\langle\widetilde Z_{i,j},D_\varrho\Phi\right\rangle=-\sum_{i,j}b_{i,j}\left\langle D_\varrho\widetilde Z_{i,j},\Phi\right\rangle,$$
which is bounded by \(C\left|\mathbf b\right|\left\|\Phi\right\|_\infty\). The conclusion follows from \eqref{eq:final-phi-est} and \eqref{eq:final-b-est}.
\end{proof}

We denote by \(J_{\rm exp}\left(\mathbf P,\lambda,\boldsymbol\zeta\right)\) the right-hand side of \eqref{energyapp} without the term \(O\left(\lambda^2\log^2\lambda\right)\), computed at \(\lambda_j=d_j\left(\mathbf P\right)\lambda e^{\zeta_j}\), and we set \(\mathcal R_J:=J\left(u_{\mathbf P,\Lambda}\right)-J_{\rm exp}\). By \eqref{energyapp}, \(\mathcal R_J=O\left(\lambda^2\log^2\lambda\right)\). The derivatives of \(\mathcal R_J\) are estimated by the following interpolation inequality: if \(f\in C^N\left(\left[0,t_0\right]\right)\), \(N\ge3\), and \(0<h\le\frac{t_0}{N}\), then
\begin{equation}\label{eq:interpolation-ineq}
\left|f^{\left(i\right)}\left(0\right)\right|\le C_N\left(\frac{\left\|f\right\|_\infty}{h^i}+h^{N-i}\left\|f^{\left(N\right)}\right\|_\infty\right),\qquad i=1,2,
\end{equation}
with \(C_N\) depending only on \(N\). Indeed, let \(p\) be the polynomial of degree \(N-1\) which interpolates \(f\) at \(0,h,\ldots,\left(N-1\right)h\). By scaling, \(\left|p^{\left(i\right)}\left(0\right)\right|\le\frac{C_N\left\|f\right\|_\infty}{h^i}\). Moreover, \(\left(f-p\right)^{\left(N\right)}=f^{\left(N\right)}\) and, by Rolle's theorem, \(\left(f-p\right)^{\left(i\right)}\) has at least \(N-i\) zeros in \(\left[0,\left(N-1\right)h\right]\). By the error formula for polynomial interpolation at these zeros,
$$\left|\left(f-p\right)^{\left(i\right)}\right|\le\frac{\left(Nh\right)^{N-i}}{\left(N-i\right)!}\left\|f^{\left(N\right)}\right\|_\infty\quad\text{in }\left[0,\left(N-1\right)h\right],$$
and \eqref{eq:interpolation-ineq} follows.

\begin{lemma}\label{lem:final-RJ}
Uniformly for \(\mathbf P\in\Pi_\eta\) and \(\left\|\boldsymbol\zeta\right\|\le C\lambda\left|\log\lambda\right|\),
\begin{equation}\label{rj}
\left|D_\varrho\mathcal R_J\right|+\left|D_\lambda^2\mathcal R_J\right|\le C\lambda^{\frac{2}{1+\sigma}}\log^2\lambda.
\end{equation}
\end{lemma}
\begin{proof}
Fix an integer \(N>\frac{2\left(1+\sigma\right)}{\sigma}\). For \(D_\varrho=D_\lambda\) we set \(\lambda\left(t\right):=\lambda e^t\) and \(\mathbf P\left(t\right):=\mathbf P\). For a derivative with respect to a location coordinate of \(P_j\) we keep \(\lambda\) fixed and we move this coordinate by \(t\lambda_j\). In both cases we set \(\lambda_k\left(t\right):=d_k\left(\mathbf P\left(t\right)\right)\lambda\left(t\right)e^{\zeta_k}\), \(u_t:=u_{\mathbf P\left(t\right),\Lambda\left(t\right)}\) and \(f\left(t\right):=\mathcal R_J\left(\mathbf P\left(t\right),\lambda\left(t\right),\boldsymbol\zeta\right)\), so that \(f'\left(0\right)=D_\varrho\mathcal R_J\) and, for \(D_\varrho=D_\lambda\), \(f''\left(0\right)=D_\lambda^2\mathcal R_J\). For \(\left|t\right|\le t_0\) small, the parameters stay in a slightly larger admissible set, and \eqref{energyapp} gives \(\left\|f\right\|_\infty\le C\lambda^2\log^2\lambda\).

We claim that \(\left\|f^{\left(N\right)}\right\|_\infty\le C_N\left|\log\lambda\right|^N\). The derivatives \(\partial_t^r\) of the densities in \eqref{eq:interior-bubble} and \eqref{single-bubble-model} have bounded \(L^1\) norms. Hence Green's representation formula and the equation of \(\partial_t^ru_t\), tested by \(\partial_t^ru_t\), give
$$\left\|\partial_t^ru_t\right\|_\infty+\left\|\nabla\partial_t^ru_t\right\|_{L^2\left(\Omega\right)}^2\le C_r\left|\log\lambda\right|,\qquad0\le r\le N,$$
where the constant terms of the equations give no contribution since \(u_t\) has zero average. Differentiating \(N\) times the three terms of \eqref{Ju} we get \(\left|\frac{d^N}{dt^N}J\left(u_t\right)\right|\le C_N\left|\log\lambda\right|^N\). Along the path, \(J_{\rm exp}\) is a finite sum of terms containing \(\log\lambda_k\left(t\right)\), \(\lambda_k\left(t\right)\log\lambda_k\left(t\right)\) and \(\lambda_k\left(t\right)\), with coefficients which are smooth functions of \(\mathbf P\left(t\right)\). Since, for \(1\le r\le N\),
$$\left|\frac{d^r}{dt^r}\log\lambda_k\left(t\right)\right|\le C_r,\qquad\left|\frac{d^r}{dt^r}\left(\lambda_k\left(t\right)\log\lambda_k\left(t\right)\right)\right|\le C_r\lambda\left|\log\lambda\right|,$$
also \(\left|\frac{d^N}{dt^N}J_{\rm exp}\right|\le C_N\), and the claim follows.

We apply \eqref{eq:interpolation-ineq} with \(h=\lambda^{\frac2N}\):
$$\left|f'\left(0\right)\right|\le C_N\lambda^{2-\frac2N}\left|\log\lambda\right|^N,\qquad\left|f''\left(0\right)\right|\le C_N\lambda^{2-\frac4N}\left|\log\lambda\right|^N.$$
Since \(2-\frac2N>2-\frac4N>\frac{2}{1+\sigma}\) by the choice of \(N\), this proves \eqref{rj}.
\end{proof}

By \eqref{energyapp} and \eqref{eq:final-relative-scales}, a direct computation gives
\begin{equation}\label{hati}
\begin{aligned}
J_{\rm exp}\left(\mathbf P,\lambda,\boldsymbol\zeta\right)={}&\frac n2g\left(c\right)-16\pi\sum_{j\in\mathcal N_i}\zeta_j-8\pi\sum_{j\in\mathcal N_b}\zeta_j-2\rho\log\mathfrak M_1\left(c,\boldsymbol\zeta\right)-4\rho'\log\mathfrak M_2\left(c,\boldsymbol\zeta\right)\\
&-8\pi m+6\rho\log2+8\rho'\log2-32\pi^2F\left(\mathbf P\right)-2\left[\rho+\rho'-4\pi m-2\pi n\right]G_{m+1}\left(\mathbf P\right)\\
&+4\left[\rho+\rho'-4\pi m-2\pi n\right]\log\lambda+\mathfrak B_{\rm sum}\left(\boldsymbol\zeta\right)\lambda\log\lambda+\mathfrak f\left(\mathbf P,\boldsymbol\zeta\right)\lambda,
\end{aligned}
\end{equation}
where \(A_j\left(\boldsymbol\zeta\right)\) and \(C_j\left(\boldsymbol\zeta\right)\) are defined before Lemma~\ref{lem:final-signed-scaled-residual},
$$\mathfrak B_{\rm sum}\left(\boldsymbol\zeta\right):=8\pi\sum_{j\in\mathcal N_b}\mathfrak B_j\left(\boldsymbol\zeta\right)\kappa\left(P_j\right)d_j\left(\mathbf P\right)e^{\zeta_j},\qquad
\mathfrak B_j\left(\boldsymbol\zeta\right):=\sqrt{1+c^2}-A_j\left(\boldsymbol\zeta\right)\left(\sqrt{1+c^2}-c\right)-C_j\left(\boldsymbol\zeta\right),$$
$$\begin{aligned}
\mathfrak f\left(\mathbf P,\boldsymbol\zeta\right):={}&8\pi\sum_{j\in\mathcal N_b}\mathfrak B_j\left(\boldsymbol\zeta\right)\kappa\left(P_j\right)d_j\left(\mathbf P\right)e^{\zeta_j}\left(\frac{G_j-G_{m+1}}{2}+\zeta_j\right)-8\pi^2\sum_{j\in\mathcal N_b}\mathfrak B_j\left(\boldsymbol\zeta\right)R_b\left(P_j,P_j\right)\kappa\left(P_j\right)d_j\left(\mathbf P\right)e^{\zeta_j}\\
&-8\pi^2\sum_{\substack{j,k\in\mathcal N_b\\j\ne k}}\mathfrak B_k\left(\boldsymbol\zeta\right)G\left(P_j,P_k\right)\kappa\left(P_j\right)d_j\left(\mathbf P\right)e^{\zeta_j}+16\pi\sum_{j\in\mathcal N_b}\frac{c}{\sqrt{1+c^2}}\mathfrak B_j\left(\boldsymbol\zeta\right)\mathcal G\left[\partial\Omega,P_j\right]d_j\left(\mathbf P\right)e^{\zeta_j}\\
&+16\pi\sum_{\substack{j,k\in\mathcal N_b\\j\ne k}}\frac{c}{\sqrt{1+c^2}}\mathfrak B_k\left(\boldsymbol\zeta\right)\mathcal G\left[\partial\Omega,P_j\right]\left(P_k\right)d_j\left(\mathbf P\right)e^{\zeta_j}\\
&+16\pi^2\sum_{j\in\mathcal N_b,\,k\in\mathcal N_i}\sqrt{1+c^2}\left(A_k\left(\boldsymbol\zeta\right)-1\right)G\left(P_j,P_k\right)\kappa\left(P_j\right)d_j\left(\mathbf P\right)e^{\zeta_j}\\
&-32\pi c\sum_{j\in\mathcal N_b,\,k\in\mathcal N_i}\left(A_k\left(\boldsymbol\zeta\right)-1\right)\mathcal G\left[\partial\Omega,P_j\right]\left(P_k\right)d_j\left(\mathbf P\right)e^{\zeta_j}\\
&+\sum_{j\in\mathcal N_b}J_{2,j}\left(c,\boldsymbol\zeta\right)\kappa\left(P_j\right)d_j\left(\mathbf P\right)e^{\zeta_j}-\frac8n\sum_{j\in\mathcal N_b}C_j\left(\boldsymbol\zeta\right)\mathcal G_{e,j}\left[\partial\Omega,\mathbf P\right]d_j\left(\mathbf P\right)e^{\zeta_j},
\end{aligned}$$
and
\begin{equation}\label{j2j}
J_{2,j}\left(c,\boldsymbol\zeta\right):=2\pi\left(g_2\left(c\right)+g_3\left(c\right)\right)-A_j\left(\boldsymbol\zeta\right)g_4\left(c\right)-2C_j\left(\boldsymbol\zeta\right)g_5\left(c\right).
\end{equation}
Indeed, by \eqref{eq:final-relative-scales}, \(\frac{e^{G_k}}{8\lambda_k^2}=\frac{e^{G_{m+1}}}{8\lambda^2}e^{-2\zeta_k}\) and \(\frac{e^{\frac{G_k}{2}}}{4\lambda_k}=\frac{e^{\frac{G_{m+1}}{2}}}{4\lambda}e^{-\zeta_k}\), so that, in \eqref{m1}--\eqref{e2},
$$M_1=\frac{e^{G_{m+1}}}{8\lambda^2}\mathfrak M_1\left(c,\boldsymbol\zeta\right),\qquad M_2=\frac{e^{\frac{G_{m+1}}{2}}}{4\lambda}\mathfrak M_2\left(c,\boldsymbol\zeta\right),\qquad2\rho\frac{e^{G_k}}{8\lambda_k^2M_1}=A_k\left(\boldsymbol\zeta\right),\qquad4\rho'\frac{e^{\frac{G_k}{2}}}{4\lambda_kM_2}=2C_k\left(\boldsymbol\zeta\right).$$
The terms of order zero in \(\lambda\) give all the terms of \eqref{hati} except the last two, by the definitions of \(F\) and \(G_j\), and the terms of order one give the last two, with \(\log\lambda_j=\frac{G_j-G_{m+1}}{2}+\log\lambda+\zeta_j\).

At \(\boldsymbol\zeta=0\), by \eqref{eq:final-scale-wedge} and \eqref{eq:final-common-c}, \(A_k\left(0\right)=\frac{2\rho}{\mathfrak M_1\left(c,0\right)}=1+O\left(\lambda\right)\) and \(C_k\left(0\right)=c\), so that \(\mathfrak B_j\left(0\right)=O\left(\lambda\right)\). Moreover, the definitions of \(g_2,\ldots,g_5\) give the identity
$$2\pi\left(g_2\left(c\right)+g_3\left(c\right)\right)-g_4\left(c\right)-2cg_5\left(c\right)=8\pi\left(\sqrt{1+c^2}-c\right),$$
so that \(J_{2,j}\left(c,0\right)=8\pi\left(\sqrt{1+c^2}-c\right)+O\left(\lambda\right)\). Since \(e^{\frac{G_j}{2}}\mathcal G_{e,j}\left[\partial\Omega,\mathbf P\right]\) does not depend on \(j\), we have \(\mathcal G_{e,j}\left[\partial\Omega,\mathbf P\right]d_j\left(\mathbf P\right)=\mathcal G_{e,m+1}\left[\partial\Omega,\mathbf P\right]\). Hence, since \(c=c_0+O\left(\lambda\right)\), by the definition \eqref{lq} of \(l\),
\begin{equation}\label{eq:final-f-at-zero}
\mathfrak f\left(\mathbf P,0\right)=\sum_{j\in\mathcal N_b}\left(J_{2,j}\left(c,0\right)\kappa\left(P_j\right)-\frac{8c}{n}\mathcal G_{e,j}\left[\partial\Omega,\mathbf P\right]\right)d_j\left(\mathbf P\right)+O\left(\lambda\right)=-4l\left(\mathbf P\right)+O\left(\lambda\right),\qquad\mathfrak B_{\rm sum}\left(0\right)=O\left(\lambda\right).
\end{equation}

Let \(\boldsymbol\zeta\left(\mathbf P,\lambda\right)\) be given by Proposition~\ref{prop:final-relative-equation}, and set \(\widetilde I\left(\mathbf P,\lambda\right):=I\left(\mathbf P,\lambda,\boldsymbol\zeta\left(\mathbf P,\lambda\right)\right)\).

\begin{lemma}\label{lem:final-reduced-equations}
Assume \eqref{eq:final-scale-wedge}. Then, uniformly for \(\mathbf P\in\Pi_\eta\),
\begin{align}
\nabla_{\mathbf P}\widetilde I&=-32\pi^2\nabla F\left(\mathbf P\right)+O\left(\lambda^{\frac{2}{1+\sigma}-1}\log^2\lambda\right),\label{eq:final-location-equation}\\
\frac14D_\lambda\widetilde I&=\rho+\rho'-4\pi m-2\pi n-l\left(\mathbf P\right)\lambda+O\left(\lambda^{\frac{2}{1+\sigma}}\log^2\lambda\right).\label{eq:final-common-equation}
\end{align}
\end{lemma}
\begin{proof}
Since \(\nabla_{\boldsymbol\zeta}I=0\) at \(\boldsymbol\zeta=\boldsymbol\zeta\left(\mathbf P,\lambda\right)\), the chain rule gives \(\nabla_{\mathbf P}\widetilde I=\nabla_{\mathbf P}I\) and \(D_\lambda\widetilde I=D_\lambda I\), the derivatives of \(I\) being taken at fixed \(\boldsymbol\zeta\). By Lemmas~\ref{lem:final-small-directions} and~\ref{lem:final-RJ}, \(D_\varrho I=D_\varrho J_{\rm exp}+O\left(\lambda^{\frac{2}{1+\sigma}}\log^2\lambda\right)\), and we differentiate \eqref{hati}. Since \(\rho+\rho'-4\pi m-2\pi n=O\left(\lambda\right)\) by \eqref{eq:final-scale-wedge}, dividing the location derivatives by \(\lambda_j\) we get \eqref{eq:final-location-equation}, because \(\lambda\left|\log\lambda\right|\le\lambda^{\frac{2}{1+\sigma}-1}\log^2\lambda\). Moreover,
$$\frac14D_\lambda J_{\rm exp}=\rho+\rho'-4\pi m-2\pi n+\frac14\mathfrak B_{\rm sum}\left(\boldsymbol\zeta\right)\left(\lambda\log\lambda+\lambda\right)+\frac14\mathfrak f\left(\mathbf P,\boldsymbol\zeta\right)\lambda.$$
Since \(\left\|\boldsymbol\zeta\left(\mathbf P,\lambda\right)\right\|\le C\lambda\left|\log\lambda\right|\), by \eqref{eq:final-f-at-zero} we have \(\mathfrak B_{\rm sum}\left(\boldsymbol\zeta\right)=O\left(\lambda\left|\log\lambda\right|\right)\) and \(\mathfrak f\left(\mathbf P,\boldsymbol\zeta\right)=-4l\left(\mathbf P\right)+O\left(\lambda\left|\log\lambda\right|\right)\), which gives \eqref{eq:final-common-equation}.
\end{proof}

\begin{lemma}\label{lem:final-common-scale-transversality}
Assume \eqref{eq:final-scale-wedge}. Then, uniformly for \(\mathbf P\in\Pi_\eta\),
$$\frac14D_\lambda^2\widetilde I=-l\left(\mathbf P\right)\lambda+o\left(\lambda\right).$$
\end{lemma}
\begin{proof}
Since \(\nabla_{\boldsymbol\zeta}I\left(\mathbf P,\lambda,\boldsymbol\zeta\left(\mathbf P,\lambda\right)\right)=0\), we have \(D_\lambda\widetilde I=D_\lambda I\) and \(D_\lambda^2\widetilde I=D_\lambda^2I+D_{\boldsymbol\zeta}D_\lambda I\left[D_\lambda\boldsymbol\zeta\right]\), and differentiating this equation gives \(D_{\boldsymbol\zeta}D_\lambda I+D_{\boldsymbol\zeta}^2I\left[D_\lambda\boldsymbol\zeta\right]=0\). Hence
\begin{equation}\label{eq:common-scale-second-chain}
D_\lambda^2\widetilde I=D_\lambda^2J_{\rm exp}+D_\lambda^2\mathcal R_J+D_\lambda^2\left[I-J\left(u_{\mathbf P,\Lambda}\right)\right]-D_{\boldsymbol\zeta}^2I\left[D_\lambda\boldsymbol\zeta,D_\lambda\boldsymbol\zeta\right],
\end{equation}
where the derivatives of \(J_{\rm exp}\), \(\mathcal R_J\) and \(I-J\left(u_{\mathbf P,\Lambda}\right)\) are taken at fixed \(\boldsymbol\zeta=\boldsymbol\zeta\left(\mathbf P,\lambda\right)\). Since \(D_\lambda^2\log\lambda=0\), \(D_\lambda^2\left(\lambda\log\lambda\right)=\lambda\log\lambda+2\lambda\) and \(D_\lambda^2\lambda=\lambda\), by \eqref{hati},
$$\frac14D_\lambda^2J_{\rm exp}=\frac14\mathfrak f\left(\mathbf P,\boldsymbol\zeta\right)\lambda+\frac14\mathfrak B_{\rm sum}\left(\boldsymbol\zeta\right)\left(\lambda\log\lambda+2\lambda\right)=-l\left(\mathbf P\right)\lambda+O\left(\lambda^2\log^2\lambda\right),$$
where, as in the proof of Lemma~\ref{lem:final-reduced-equations}, we used \eqref{eq:final-f-at-zero} and \(\left\|\boldsymbol\zeta\left(\mathbf P,\lambda\right)\right\|\le C\lambda\left|\log\lambda\right|\). By \eqref{rj}, \(D_\lambda^2\mathcal R_J=o\left(\lambda\right)\). It remains to prove that the last two terms in \eqref{eq:common-scale-second-chain} are \(o\left(\lambda\right)\).

Fix an integer \(N>\frac{4}{1-\sigma}\) and \(t_0>0\) small, and let \(\left|t\right|\le t_0\). We set
$$g\left(t\right):=I\left(\mathbf P,\lambda e^t,\boldsymbol\zeta\right)-J\left(u_{\mathbf P,\Lambda\left(t\right)}\right),$$
with \(\boldsymbol\zeta=\boldsymbol\zeta\left(\mathbf P,\lambda\right)\) fixed and \(\Lambda\left(t\right)\) the corresponding scales. Then
$$\left|g\left(t\right)\right|\le C\lambda^{\frac{2}{1+\sigma}}\log^2\lambda,\qquad\left\|g^{\left(N\right)}\right\|_\infty\le C_N\left|\log\lambda\right|^{M_N}.$$
The first bound follows from Taylor's formula, \eqref{eq:Jprime}, \eqref{eq:final-residual-est} and \eqref{eq:final-phi-est}, which give \(\left|g\left(t\right)\right|\le C\lambda^{\frac{1}{1+\sigma}}\left\|\Phi\right\|_\infty+C\left\|\Phi\right\|_\infty^2\) with \(\Phi=\Phi_{\mathbf P,\Lambda\left(t\right)}\), and the second one from Lemma~\ref{lem:final-zeta-regularity} and the bounds on the derivatives of \(u_t\) in the proof of Lemma~\ref{lem:final-RJ}. Hence \eqref{eq:interpolation-ineq} with \(i=2\) and \(h=\lambda^{\frac{2}{N\left(1+\sigma\right)}}\) gives
$$\left|D_\lambda^2\left[I-J\left(u_{\mathbf P,\Lambda}\right)\right]\right|=\left|g''\left(0\right)\right|\le C_N\lambda^{\frac{2}{1+\sigma}\left(1-\frac2N\right)}\left|\log\lambda\right|^{M_N}=o\left(\lambda\right),$$
since \(\frac{2}{1+\sigma}\left(1-\frac2N\right)>1\) by the choice of \(N\).

Now let \(\boldsymbol\zeta\left(t\right):=\boldsymbol\zeta\left(\mathbf P,\lambda e^t\right)\), so that \(D_\lambda\boldsymbol\zeta=\boldsymbol\zeta'\left(0\right)\). Then
$$\sup_{\left|t\right|\le t_0}\left\|\boldsymbol\zeta\left(t\right)\right\|\le C\lambda\left|\log\lambda\right|,\qquad\sup_{\left|t\right|\le t_0}\left|\boldsymbol\zeta^{\left(N\right)}\left(t\right)\right|\le C_N\left|\log\lambda\right|^{M_N}.$$
The first bound is \eqref{eq:final-zeta-est}. The second one follows by differentiating \(N\) times with respect to \(t\) the equation \(\nabla_{\boldsymbol\zeta}I=0\) at \(\left(\mathbf P,\lambda e^t,\boldsymbol\zeta\left(t\right)\right)\), by Lemma~\ref{lem:final-zeta-regularity}, and since \(\left|\left(D_{\boldsymbol\zeta}^2I\right)^{-1}\right|\le C\left|\log\lambda\right|\) by Proposition~\ref{prop:final-relative-Hessian}. Hence \eqref{eq:interpolation-ineq} with \(i=1\) and \(h=\lambda^{\frac1N}\) gives \(\left|D_\lambda\boldsymbol\zeta\right|\le C_N\lambda^{1-\frac1N}\left|\log\lambda\right|^{M_N}\), and, by Proposition~\ref{prop:final-relative-Hessian},
$$\left|D_{\boldsymbol\zeta}^2I\left[D_\lambda\boldsymbol\zeta,D_\lambda\boldsymbol\zeta\right]\right|\le\frac{C}{\left|\log\lambda\right|}\left|D_\lambda\boldsymbol\zeta\right|^2\le C_N\lambda^{2-\frac2N}\left|\log\lambda\right|^{2M_N}=o\left(\lambda\right).$$
\end{proof}

\begin{proposition}\label{prop:final-reduction}
Let \(\mathcal S\subset\mathcal C\) be a \(C^1\)-stable critical set of \(F\) such that \(s\,l>0\) on \(\mathcal S\) for some \(s\in\left\{1,-1\right\}\). Then, for every \(\left(\rho,\rho'\right)\in\Sigma_{\left(\rho,\rho'\right)}\) sufficiently close to \(\left(\rho_0,\rho_0'\right)\) such that \(s\left(\rho+\rho'-4\pi m-2\pi n\right)>0\), there exist \(\mathbf P\in\mathcal C\), \(\lambda>0\) and \(\boldsymbol\zeta\) satisfying \eqref{eq:final-zeta-est} such that \(\nabla_{\mathbf P,\lambda,\boldsymbol\zeta}I=0\), and \(\operatorname{dist}\left(\mathbf P,\mathcal S\right)\to0\) as \(\left(\rho,\rho'\right)\to\left(\rho_0,\rho_0'\right)\). Consequently, all the coefficients \(b_{i,j}\) vanish and \(u_{\mathbf P,\Lambda}+\Phi_{\mathbf P,\Lambda}\) solves \eqref{main1}. Moreover,
\begin{equation}\label{eq:final-common-asymptotic}
\rho+\rho'-4\pi m-2\pi n=l\left(\mathbf P\right)\lambda+O\left(\lambda^{\frac{2}{1+\sigma}}\log^2\lambda\right),
\end{equation}
\begin{equation}\label{eq:final-relative-asymptotic}
\lambda_j=d_j\left(\mathbf P\right)\lambda\left(1+O\left(\lambda\left|\log\lambda\right|\right)\right).
\end{equation}
\end{proposition}
\begin{proof}
Write \(\delta:=\rho+\rho'-4\pi m-2\pi n\), so that \(s\delta=\left|\delta\right|>0\). Since \(\mathcal S\) is a compact subset of the open set \(\mathcal C\), we can fix \(\eta>0\) such that \(\mathcal S\subset\Pi_\eta\), and an open set \(U_0\supset\mathcal S\) such that \(\overline{U_0}\subset\Pi_\eta\) is compact and
$$l_*\le s\,l\left(\mathbf P\right)\le L_*\qquad\text{for every }\mathbf P\in\overline{U_0},$$
for some constants \(0<l_*\le L_*\). This is possible because \(s\,l\) is continuous and positive on \(\mathcal S\). We also fix \(\alpha>0\) so small that \(2\alpha<d_j\left(\mathbf P\right)<\frac{1}{2\alpha}\) for every \(\mathbf P\in\overline{U_0}\) and \(j\in\mathcal N\).

We first solve the equation for the common scale. We set \(\lambda:=\left|\delta\right|\tau\) with \(\tau\in\left[\frac{1}{2L_*},\frac{2}{l_*}\right]\). Then \eqref{eq:final-scale-wedge} holds with \(C_1=\frac{1}{2L_*}\) and \(C_2=\frac{2}{l_*}\), and Proposition~\ref{prop:final-relative-equation} gives \(\boldsymbol\zeta\left(\mathbf P,\lambda\right)\), and hence \(\widetilde I\left(\mathbf P,\lambda\right)\), for \(\mathbf P\in\overline{U_0}\). By \eqref{eq:final-common-equation}, the equation \(\partial_\lambda\widetilde I=0\), multiplied by \(\frac{\lambda}{4\left|\delta\right|}\), reads
$$s\left(1-s\,l\left(\mathbf P\right)\tau\right)+o\left(1\right)=0,$$
and, by Lemma~\ref{lem:final-common-scale-transversality}, the derivative of its left-hand side with respect to \(\tau\) is \(\frac{D_\lambda^2\widetilde I}{4\left|\delta\right|\tau}=-l\left(\mathbf P\right)+o\left(1\right)\). For \(\left(\rho,\rho'\right)\) close to \(\left(\rho_0,\rho_0'\right)\), the left-hand side has the sign of \(s\) at \(\tau=\frac{1}{2L_*}\) and the opposite sign at \(\tau=\frac{2}{l_*}\). Hence there is a unique solution \(\tau\left(\mathbf P\right)\in\left[\frac{1}{2L_*},\frac{2}{l_*}\right]\), which satisfies \(\tau\left(\mathbf P\right)=\frac{1}{s\,l\left(\mathbf P\right)}+o\left(1\right)\) and, by the implicit function theorem, is of class \(C^1\) in \(\overline{U_0}\). We set \(\lambda\left(\mathbf P\right):=\left|\delta\right|\tau\left(\mathbf P\right)\).

We now solve the equation for the locations. Fix \(\mathbf Q_0\in\mathcal S\) and let
$$\widetilde F\left(\mathbf P\right):=F\left(\mathbf Q_0\right)-\frac{1}{32\pi^2}\left[\widetilde I\left(\mathbf P,\lambda\left(\mathbf P\right)\right)-\widetilde I\left(\mathbf Q_0,\lambda\left(\mathbf Q_0\right)\right)\right],\qquad\mathbf P\in\overline{U_0}.$$
We claim that \(\widetilde F\to F\) in \(C^1\left(\overline{U_0}\right)\). Since \(\partial_\lambda\widetilde I=0\) at \(\lambda=\lambda\left(\mathbf P\right)\), the chain rule and \eqref{eq:final-location-equation} give, uniformly in \(\overline{U_0}\),
$$\nabla\widetilde F\left(\mathbf P\right)=-\frac{1}{32\pi^2}\nabla_{\mathbf P}\widetilde I\left(\mathbf P,\lambda\left(\mathbf P\right)\right)=\nabla F\left(\mathbf P\right)+o\left(1\right).$$
Moreover, we evaluate \eqref{hati} at \(\lambda=\lambda\left(\mathbf P\right)\) and \(\boldsymbol\zeta=\boldsymbol\zeta\left(\mathbf P,\lambda\left(\mathbf P\right)\right)\). By \eqref{eq:final-zeta-est}, the terms depending on \(\boldsymbol\zeta\) differ from their values at \(\boldsymbol\zeta=0\) by \(O\left(\lambda\left|\log\lambda\right|\right)\). The terms \(-2\delta G_{m+1}\left(\mathbf P\right)\) and \(4\delta\log\tau\left(\mathbf P\right)\) are \(O\left(\left|\delta\right|\right)\), since \(G_{m+1}\) is bounded on \(\Pi_\eta\) and \(\tau\left(\mathbf P\right)\) is bounded from above and from below, and the last two terms of \eqref{hati} are \(O\left(\lambda\right)\). Together with Lemmas~\ref{lem:final-small-directions} and~\ref{lem:final-RJ}, this gives, uniformly for \(\mathbf P\in\overline{U_0}\),
$$\widetilde I\left(\mathbf P,\lambda\left(\mathbf P\right)\right)=\Theta_{\rho,\rho'}-32\pi^2F\left(\mathbf P\right)+O\left(\left|\delta\right|\left|\log\left|\delta\right|\right|\right),$$
where
$$\Theta_{\rho,\rho'}:=\frac n2g\left(c\right)-2\rho\log\mathfrak M_1\left(c,0\right)-4\rho'\log\mathfrak M_2\left(c,0\right)-8\pi m+6\rho\log2+8\rho'\log2+4\delta\log\left|\delta\right|$$
does not depend on \(\mathbf P\). Therefore \(\sup_{\overline{U_0}}\left|\widetilde F-F\right|=O\left(\left|\delta\right|\left|\log\left|\delta\right|\right|\right)\), which proves the claim.

Now let \(U\subset U_0\) be a neighborhood of \(\mathcal S\), and let \(\varepsilon_U>0\) be given by the \(C^1\)-stability of \(\mathcal S\). For \(\left(\rho,\rho'\right)\) close enough to \(\left(\rho_0,\rho_0'\right)\), we have \(\left\|\widetilde F-F\right\|_{C^1\left(U\right)}<\varepsilon_U\), so that \(\widetilde F\) has a critical point \(\mathbf P\in U\). Then \(\nabla_{\mathbf P}\widetilde I\left(\mathbf P,\lambda\left(\mathbf P\right)\right)=-32\pi^2\nabla\widetilde F\left(\mathbf P\right)=0\). Together with the equations for the relative scales and for the common scale, this gives \(\nabla_{\mathbf P,\lambda,\boldsymbol\zeta}I=0\), and Proposition~\ref{prop:final-tangent-range} gives \(\mathbf b=0\). Applying this argument with \(U=\left\{\mathbf P\in U_0:\operatorname{dist}\left(\mathbf P,\mathcal S\right)<r\right\}\) and letting \(r\to0\), we obtain solutions with \(\operatorname{dist}\left(\mathbf P,\mathcal S\right)\to0\) as \(\left(\rho,\rho'\right)\to\left(\rho_0,\rho_0'\right)\). Finally, \eqref{eq:final-common-asymptotic} follows from \eqref{eq:final-common-equation}, and \eqref{eq:final-relative-asymptotic} from \eqref{eq:final-relative-scales} and \eqref{eq:final-zeta-est}.
\end{proof}

\begin{corollary}\label{cor:gauge-conversion}
Let \(\mathbf P\), \(\Lambda\) and \(\boldsymbol\zeta\) be given by Proposition~\ref{prop:final-reduction}, so that \(W:=u_{\mathbf P,\Lambda}+\Phi_{\mathbf P,\Lambda}\) solves \eqref{main1}, and let \(\lambda=\lambda_{m+1}\). Then
\begin{equation}\label{eq:blowup-normalized-representative}
v:=W+2\log\lambda-G_{m+1}\left(\mathbf P\right)+2\log2
\end{equation}
is a solution of \eqref{main1} which satisfies the asymptotic properties stated in Theorems~\ref{single} and~\ref{thm1}.
\end{corollary}
\begin{proof}
Since \eqref{main1} is invariant under the addition of constants, \(v\) is a solution. Near an interior point \(P_j\), \eqref{uplambda-ni} and \eqref{eq:final-phi-est} give \(W\left(x\right)=-2\log\left(\lambda_j^2+\left|x-P_j\right|^2\right)+G_j\left(\mathbf P\right)+O\left(1\right)\) uniformly in \(B_r\left(P_j\right)\), hence
$$v\left(x\right)=2\log\frac{2\lambda_j}{\lambda_j^2+\left|x-P_j\right|^2}+G_j\left(\mathbf P\right)-G_{m+1}\left(\mathbf P\right)-2\log\frac{\lambda_j}{\lambda}+O\left(1\right)=2\log\frac{2\lambda_j}{\lambda_j^2+\left|x-P_j\right|^2}+O\left(1\right),$$
since \(\log\frac{\lambda_j}{\lambda}=\frac{G_j\left(\mathbf P\right)-G_{m+1}\left(\mathbf P\right)}{2}+\zeta_j\) by \eqref{eq:final-relative-scales}. The same argument, based on \eqref{uplambda-nb} and on the identity \(\lambda_j^2\left(1+z_1^2+\left(z_2+c\right)^2\right)=\lambda_j^2+\left|x-P_j-c\lambda_j\nu\left(P_j\right)\right|^2\) for \(x=P_j+\lambda_jz\), applies near the boundary points. Away from the points \(P_j\), \(W\) is uniformly bounded, while \(2\log\lambda-G_{m+1}\left(\mathbf P\right)+2\log2\to-\infty\).
\end{proof}

\begin{proof}[Proof of Theorems~\ref{single} and~\ref{thm1}]
Let \(\mathcal S\) and \(s\) be as in Theorem~\ref{thm1}. By Proposition~\ref{prop:final-reduction} and Corollary~\ref{cor:gauge-conversion}, for every \(\left(\rho,\rho'\right)\in\Sigma_{\left(\rho,\rho'\right)}\) sufficiently close to \(\left(\rho_0,\rho_0'\right)\) with \(s\left(\rho+\rho'-4\pi m-2\pi n\right)>0\), problem \eqref{main1} has a solution \(v\) with the stated local profiles, and \(\operatorname{dist}\left(\mathbf P,\mathcal S\right)\to0\). The asymptotic relations in Theorem~\ref{thm1} follow from \eqref{eq:final-common-asymptotic} and \eqref{eq:final-relative-asymptotic}. In particular, \(\lambda\to0\), since \(\left|l\right|\) is bounded from below near \(\mathcal S\) and \(\rho+\rho'-4\pi m-2\pi n\to0\). The expansion of \(c\) is \eqref{eq:final-c-formula}. If \(\mathcal S=\left\{\mathbf Q\right\}\), then \(\mathbf P\to\mathbf Q\) and
$$\frac{\lambda_j}{\lambda}=d_j\left(\mathbf P\right)\left(1+O\left(\lambda\left|\log\lambda\right|\right)\right)\to d_j\left(\mathbf Q\right).$$
Finally, Theorem~\ref{single} is the case \(m=0\), \(n=1\), \(\mathcal S=\left\{Q\right\}\), in which \(F\left(P\right)=\frac14R_b\left(P,P\right)\) and \(l=l_0\).
\end{proof}

\begin{proof}[Proof of Theorem~\ref{thm:minimum}]
By Propositions~\ref{prop:coercivity} and~\ref{prop:minimum-stability}, \(F\) is coercive and \(\mathcal K\) is a nonempty compact \(C^1\)-stable critical set of \(F\). Since \(l\) is continuous and does not vanish on \(\mathcal K\), the set \(\mathcal K_s\) is open and closed in \(\mathcal K\). Hence, by Proposition~\ref{prop:minimum-stability}, it is a \(C^1\)-stable critical set of \(F\), on which \(s\,l>0\). Theorem~\ref{thm1} with \(\mathcal S=\mathcal K_s\) gives the solutions, with \(\operatorname{dist}\left(\mathbf P,\mathcal K_s\right)\to0\). Since \(F\) is continuous and \(F=\min_{\mathcal C}F\) on the compact set \(\mathcal K_s\), we also get \(F\left(\mathbf P\right)\to\min_{\mathcal C}F\). Finally, if \(l>0\) (respectively, \(l<0\)) on \(\mathcal K\), then \(\mathcal K_1=\mathcal K\) (respectively, \(\mathcal K_{-1}=\mathcal K\)), and the last statement follows.
\end{proof}

\section{The Leray--Schauder degree}

In this section we prove Theorem~\ref{thm:main}.

For \(v\in\mathcal H\), set
\begin{equation}\label{eq:mu}
\di\mu_v^0=2\rho\frac{e^v}{\int_\Omega e^v\di x}\di x,
\qquad
\di\mu_v^1=2\rho'\frac{e^{\frac{v}{2}}}{\int_{\partial\Omega}e^{\frac{v}{2}}\di s}\di s,
\qquad \mu_v=\mu_v^0+\mu_v^1.
\end{equation}
These are signed measures on \(\om\). The volume and boundary parts are
carried by \(\Omega\) and \(\partial\Omega\), respectively, and are mutually
singular. Hence
\begin{equation}\label{eq:mass}
\mu_v\left(\om\right)=2\left(\rho+\rho'\right),\qquad
\norm{\mu_v}_{\text{TV}}=2\left(\abs\rho+\abs{\rho'}\right).
\end{equation}
\begin{lemma}\label{lem:compactness}
The family \(T_{\rho,\rho'}:\mathcal H\to\mathcal H\) is jointly continuous and compact
on bounded parameter sets. Every solution of
\(v=T_{\rho,\rho'}v+F\), with \(F\in C^\infty\left(\om\right)\cap\mathcal H\), is smooth
on \(\om\).
\end{lemma}

\begin{proof}
The Moser--Trudinger inequalities \cite[(1.8)--(1.9)]{battaglia2020double},
applied to \(\pm pv\) and \(\pm2pv\), and the Poincar\'e and trace inequalities
give
\begin{equation}\label{eq:exponential}
\sup_{\norm v_{\mathcal H}\le R}
\left(\int_\Omega e^{p\left|v\right|}\di x+
\int_{\partial\Omega}e^{p\left|v\right|}\di s\right)<\infty
\qquad\left(R<\infty,\ 0<p<\infty\right).
\end{equation}
On the same ball, Jensen's inequality gives
\[
\int_\Omega e^v\di x\ge\left|\Omega\right|,\qquad
\int_{\partial\Omega}e^{\frac{v}{2}}\di s
\ge\left|\partial\Omega\right|\exp\!\left(
\frac1{2\left|\partial\Omega\right|}\int_{\partial\Omega}v\di s\right)\ge c_R>0.
\]
Equation \eqref{eq:Tweak} therefore defines \(T_{\rho,\rho'}v\) by the
Riesz representation theorem.

Let \(v_j\rightharpoonup v\) in \({\mathcal H}\) and
\(\left(\rho_j,\rho_j'\right)\to\left(\rho,\rho'\right)\). By the compact interior and trace
embeddings, a subsequence converges almost everywhere. Applying
\eqref{eq:exponential} with a larger exponent gives
\(e^{v_j}\to e^v\) in \(L^2\left(\Omega\right)\) and
\(e^{\frac{v_j}{2}}\to e^{\frac{v}{2}}\) in \(L^2\left(\partial\Omega\right)\). The normalized densities
therefore converge in the same spaces. Applying the Poincar\'e and trace
inequalities to the difference of \eqref{eq:Tweak} gives
\(T_{\rho_j,\rho_j'}v_j\to T_{\rho,\rho'}v\) in \({\mathcal H}\).
Applying the argument to every subsequence proves joint continuity and
compactness on bounded parameter sets. Testing \eqref{eq:Tweak} with
\(\varphi-\frac{1}{\left|\Omega\right|}\int_\Omega\varphi\) gives the equivalence between
fixed points and weak solutions of \eqref{main1}.

To prove regularity, let \(v=T_{\rho,\rho'}v+F\). Set \(w=v-F\) and write
\(\di\mu_v^0=a\di x\) and \(\di\mu_v^1=b\di s\). Then
\[
-\Delta w=a-\frac{\int_\Omega a\di x+\int_{\partial\Omega}b\di s}{\left|\Omega\right|},
\qquad \partial_\nu w=b.
\]
The densities belong to every finite \(L^q\). For \(p>2\) sufficiently
close to \(2\), the weak right-hand side is continuous on
\(W^{1,p'}\left(\Omega\right)\), \(p'=\frac{p}{p-1}\), and vanishes on constants.
The weak Neumann estimate \cite[Section~3, Theorem~2]{GM} gives
\(w\in W^{1,p}\), hence \(v\in C^{0,\alpha}\) for \(0<\alpha<1-\frac{2}{p}\).
Since \(v\) is bounded, the chain rule and trace theorem give
\(e^{\frac{v}{2}}\in W^{1,p}\left(\Omega\right)\) and
\(b\in W^{1-\frac{1}{p},p}\left(\partial\Omega\right)\). The \(W^{2,p}\) boundary estimate
\cite{ADN} yields \(v,w\in W^{2,p}\subset C^{1,\alpha}\).
The Neumann Schauder theorem \cite[Theorem~3.1]{Nardi} and uniqueness
of the weak solution allow us to iterate the boundary estimates
\cite{ADN,GT}, giving \(v,w\in C^\infty\left(\om\right)\).
\end{proof}

For the blow-up analysis, consider smooth mean-zero solutions of
\begin{equation}\label{eq:weighted}
\begin{cases}
-\Delta w_j=2\rho_j\displaystyle\frac{K_je^{w_j}}
{\int_\Omega K_je^{w_j}\di x}
-\displaystyle\frac{2\left(\rho_j+\rho_j'\right)}{\left|\Omega\right|},&\text{in }\Omega,\\[2mm]
\partial_\nu w_j=2\rho_j'\displaystyle\frac{h_je^{\frac{w_j}{2}}}
{\int_{\partial\Omega}h_je^{\frac{w_j}{2}}\di s},&\text{on }\partial\Omega,
\end{cases}
\end{equation}
where \(\left(\rho_j,\rho_j'\right)\to\left(\rho_0,\rho_0'\right)\) and the positive smooth
weights converge in \(C^1\) to strictly positive limits. Write
\[
\di\mu_j^0=2\rho_j\frac{K_je^{w_j}}{\int_\Omega K_je^{w_j}\di x}\di x,
\qquad
\di\mu_j^1=2\rho_j'\frac{h_je^{\frac{w_j}{2}}}
{\int_{\partial\Omega}h_je^{\frac{w_j}{2}}\di s}\di s.
\]
We normalize \(w_j\) by subtracting the constant

\[
\log\left[\int_\Omega K_je^{w_j}\di x+
\left(\int_{\partial\Omega}h_je^{\frac{w_j}{2}}\di s\right)^2\right];
\]
after this shift, the expression
in brackets equals \(1\).

By \cite[Theorem~2.1]{battaglia2020double}, the normalized sequence is
either bounded in \(L^\infty\), or blows up at distinct points
\(P_1,\ldots,P_m\in\Omega\) and
\(P_{m+1},\ldots,P_{m+n}\in\partial\Omega\), with \(m+n\ge1\), and
\begin{equation}\label{eq:quantization}
\begin{split}
\mu_{j}^0&\stackrel{*}{\rightharpoonup}
8\pi\sum_{i=1}^m\delta_{P_i}
+\sum_{i=m+1}^{m+n}\beta_i\delta_{P_i},\\
\mu_j^1&\stackrel{*}{\rightharpoonup}
\sum_{i=m+1}^{m+n}\left(4\pi-\beta_i\right)\delta_{P_i}+r\di s,
\end{split}
\end{equation}
where \(\beta_i\in\R\), \(r\in L^1\left(\partial\Omega\right)\), and \(r=0\) if \(n\ge1\).

If \(n=0\), comparison of
the interior masses gives \(\rho_0=4\pi m\), with \(m\ge1\). If \(n\ge1\), then
\begin{equation}\label{eq:total-limit}
\mu_j^0+\mu_j^1\stackrel{*}{\rightharpoonup}
8\pi\sum_{i=1}^m\delta_{P_i}
+4\pi\sum_{i=m+1}^{m+n}\delta_{P_i},
\qquad \rho_0+\rho_0'=4\pi m+2\pi n.
\end{equation}
The total limiting measure is therefore positive, although its two
components may be signed.

The mean-zero solutions of \eqref{eq:weighted} are consequently uniformly
bounded in \({\mathcal H}\) for parameters in a compact subset of
\(\R^2\setminus\Gamma\) and weights in \(C^1\)-precompact families with
strictly positive limits. Blow-up would force the limiting parameter
into \(\Gamma\) and is therefore excluded. The normalized functions are
bounded; subtracting their averages gives a bound for \(w_j\) in
\(L^\infty\). Testing \eqref{eq:weighted} with \(w_j\) gives
\begin{equation}\label{eq:testing}
\norm{w_j}_{\mathcal H}^2
=\int_{\om}w_j\di\left(\mu_j^0+\mu_j^1\right)
\le2\left(\abs{\rho_j}+\abs{\rho_j'}\right)\norm{w_j}_\infty.
\end{equation}
With constant weights, Lemma~\ref{lem:compactness} gives compactness
of the original solution set. The degree is thus defined on every
sufficiently large ball and is independent of the ball by excision.

We next collect some properties of the Neumann Green function \(G\) introduced in Section~1. Recall that \(G\left(x,y\right)\) is defined also for poles \(y\in\partial\Omega\), by continuity away from the diagonal.
\begin{lemma}\label{lem:green-identities}
Let \(X\in C^\infty\left(\om;\R^2\right)\) be tangent to \(\partial\Omega\), i.e., \(X\cdot\nu=0\) on \(\partial\Omega\). Then
\begin{equation}\label{eq:DXG}
\sup_{x\ne y}\left|D_XG\left(x,y\right)\right|\le C_X,
\end{equation}
where

\[
D_XG\left(x,y\right):=X\left(x\right)\cdot\nabla_xG\left(x,y\right)+X\left(y\right)\cdot\nabla_yG\left(x,y\right),
\]
and the derivatives at boundary points are understood as tangential traces.

For
\(\di\mu=a\di x+b\di s\) with smooth real densities, the potential
\(G\mu\left(x\right)=\int_{\om}G\left(x,y\right)\di\mu\left(y\right)\) is smooth on \(\om\) and satisfies
\begin{equation}\label{eq:transport}
\int_{\om}X\left(G\mu\right)\di\mu
=\frac12\iint_{x\ne y}D_XG\left(x,y\right)\di\mu\left(x\right)\di\mu\left(y\right).
\end{equation}
\end{lemma}

\begin{proof}
On compact subsets of the interior, write
\(G\left(x,y\right)=-\frac{\log\left|x-y\right|}{2\pi}+R\left(x,y\right)\).
The first derivatives of \(R\) are bounded near the diagonal. The
singular part contributes
\[
-\frac1{2\pi}\frac{\left(X\left(x\right)-X\left(y\right)\right)\cdot\left(x-y\right)}{\left|x-y\right|^2},
\]
which is bounded by the Lipschitz continuity of \(X\).

Near the boundary, choose an auxiliary smooth conformal chart
\(\Phi:B_{4r}^+\to\om\) mapping the flat edge into \(\partial\Omega\).
Such a chart is obtained from a positive harmonic function vanishing
on a boundary patch and its harmonic conjugate. The Hopf lemma gives
nonsingularity after the patch is reduced. For \(\zeta\in B_r^+\), set
\[
\zeta^*=\left(\zeta_1,-\zeta_2\right),\qquad
S\left(z,\zeta\right)=-\frac1{2\pi}
\left(\log\left|z-\zeta\right|+\log\left|z-\zeta^*\right|\right).
\]
Take a radial cutoff \(\eta=1\) on \(B_{2r}\), supported in \(B_{3r}\),
and extend \(P_\zeta\left(\Phi\left(z\right)\right)={\eta}\left(z\right)S\left(z,\zeta\right)\) by zero. Conformal
invariance of the planar Laplacian, with the corresponding area factor,
gives
\[
-\Delta P_\zeta=\delta_{\Phi\left(\zeta\right)}+f_\zeta,\qquad
\partial_\nu P_\zeta=0,\qquad
f_\zeta\left(\Phi\left(z\right)\right)=-\frac{2\nabla{\eta}\cdot\nabla_zS+S\Delta{\eta}}{\left|\Phi'\left(z\right)\right|^2}.
\]
The cutoff derivatives are supported away from both poles, so \(f_\zeta\)
is uniformly bounded in \(C^{0,\alpha}\) for fixed \(0<\alpha<1\), and
\(\int_\Omega f_\zeta=-1\).

The remainder
\(R_\zeta\left(x\right)=G\left(x,\Phi\left(\zeta\right)\right)-P_\zeta\left(x\right)\) satisfies
\[
-\Delta R_\zeta=-\frac{1}{\left|\Omega\right|}-f_\zeta,\qquad
\partial_\nu R_\zeta=0,\qquad
\int_\Omega R_\zeta=-\int_\Omega P_\zeta.
\]
Integrability of the logarithm gives a uniform bound for the mean.
Subtract from \(R_\zeta\) the smooth Neumann solution with this mean.
The difference \(h\) belongs to \(W^{1,q}\), \(1<q<2\), has zero mean, and
satisfies \(\int\nabla h\cdot\nabla\varphi=0\) for smooth \(\varphi\).
Testing with the solution of \(-\Delta\varphi=f\), \(\partial_\nu\varphi=0\),
for an arbitrary smooth mean-zero \(f\), gives \(\int hf=0\), hence \(h=0\).

The mean-zero Schauder estimate \cite[Theorems~3.1 and 4.1]{Nardi} now gives
\[
\norm{R_\zeta-\overline{R_\zeta}}_{C^{2,\alpha}}
\le C\norm{\frac{1}{\left|\Omega\right|}+f_\zeta}_{C^{0,\alpha}},
\qquad \overline{R_\zeta}=\frac{1}{\left|\Omega\right|}\int_\Omega R_\zeta,
\]
and therefore \(\norm{R_\zeta}_{C^{2,\alpha}\left(\om\right)}\le C\).
The data are continuous in \(\zeta\) with values in \(C^{0,\alpha}\).
Translation continuity of the logarithm in \(L^1\) gives continuity of the
mean. Continuous dependence for the Neumann problem then extends the
remainder to boundary poles in \(C^1\). In \(B_r^+\times B_r^+\),
\(G\left(\Phi\left(z\right),\Phi\left(\zeta\right)\right)-S\left(z,\zeta\right)=R_\zeta\left(\Phi\left(z\right)\right)\) is symmetric.
Exchanging the variables thus bounds both first derivatives, including
their tangential boundary traces.

Set \(V\left(z\right)=D\Phi\left(z\right)^{-1}X\left(\Phi\left(z\right)\right)\). Tangency gives \(V_2\left(\theta,0\right)=0\),
so even reflection of \(V_1\) and odd reflection of \(V_2\) yield a Lipschitz
extension. With \(V^*\left(\zeta\right)=\left(V_1\left(\zeta\right),-V_2\left(\zeta\right)\right)\),

\[
\left|V\left(z\right)-V\left(\zeta\right)\right|\le C\left|z-\zeta\right|,\qquad \left|V\left(z\right)-V^*\left(\zeta\right)\right|\le C\left|z-\zeta^*\right|.
\]
The simultaneous derivative of \(S\) is
\[
-\frac1{2\pi}\left[
\frac{\left(V\left(z\right)-V\left(\zeta\right)\right)\cdot\left(z-\zeta\right)}{\left|z-\zeta\right|^2}
+\frac{\left(V\left(z\right)-V^*\left(\zeta\right)\right)\cdot\left(z-\zeta^*\right)}{\left|z-\zeta^*\right|^2}
\right],
\]
with both terms bounded. The remainder estimates, a finite boundary
cover, and interior regularity away from the diagonal now give
\eqref{eq:DXG}.

For a measure \(\di\mu=a\di x+b\di s\) as in the statement,
\(G\mu\) is the smooth mean-zero solution of
\begin{equation}\label{eq:Green-potential}
-\Delta\left(G\mu\right)=a-\frac{\int_\Omega a\di x+\int_{\partial\Omega}b\di s}{\left|\Omega\right|},
\qquad \partial_\nu\left(G\mu\right)=b.
\end{equation}
Since the data are compatible, this Neumann problem is solvable, and Green's representation formula holds; the constant term gives no contribution, because \(G\) has zero mean, and the potential is continuous up to the boundary because of its logarithmic kernel. Thus, for every
\(\varphi\in H^1\left(\Omega\right)\),
\begin{equation}\label{eq:Green-weak}
\begin{split}
\int_\Omega\nabla\left(G\mu\right)\cdot\nabla\varphi\di x
={}&\int_\Omega a\varphi\di x+\int_{\partial\Omega}b\varphi\di s\\
&-\frac{\int_\Omega a\di x+\int_{\partial\Omega}b\di s}{\left|\Omega\right|}
\int_\Omega\varphi\di x.
\end{split}
\end{equation}
The boundary flux follows from this identity and smoothness of the
potential. Comparison with \eqref{eq:Tweak} gives
\(T_{\rho,\rho'}v=G\mu_v\) for smooth \(v\).

For \eqref{eq:transport}, let \(\Psi_s\) be the flow of a smooth extension
of \(X\). For small \(\left|s\right|\), the flow preserves \(\Omega\) and each boundary
component because the field is tangent to the boundary. Set
\(\mu_s=\left(\Psi_s\right)_\#\mu\) and
\[
\mathcal E\left(s\right)=\frac12\iint G\left(x,y\right)\di\mu_s\left(x\right)\di\mu_s\left(y\right)
=\frac12\iint G\left(\Psi_s\left(x\right),\Psi_s\left(y\right)\right)\di\mu\left(x\right)\di\mu\left(y\right).
\]
The double integrals over \(\om^2\) converge, since the logarithmic singularity is integrable with respect to \(\left|\mu\right|\otimes\left|\mu\right|\), and the diagonal has zero \(\left|\mu\right|\otimes\left|\mu\right|\) measure. Away from the diagonal, the derivative of
the last integrand is \(D_XG\left(\Psi_s\left(x\right),\Psi_s\left(y\right)\right)\). Hence
\eqref{eq:DXG} bounds the difference quotients by \(C_X\).
Dominated convergence gives
\(\mathcal E'\left(0\right)=\frac12\iint_{x\ne y}D_XG\di\mu\di\mu\).
Differentiating the pushforward densities instead, in the uniform
norm, gives \(-\diver\left(aX\right)\) and \(-\diver_{\partial\Omega}\left(bX\right)\).
By symmetry and integrability of \(G\), we obtain
\[
\mathcal E'\left(0\right)
=-\int_\Omega G\mu\,\diver\left(aX\right)\di x
-\int_{\partial\Omega}G\mu\,\diver_{\partial\Omega}\left(bX\right)\di s
=\int_{\om}X\left(G\mu\right)\di\mu.
\]
These integrations by parts are justified by \eqref{eq:Green-potential}.
The volume term has no boundary contribution, and each boundary component
is closed. This proves \eqref{eq:transport}.
\end{proof}

To define the perturbation, write
\(\partial\Omega=C_1\sqcup\cdots\sqcup C_b\), with \(L_a=\left|C_a\right|\).
Use normalized arc length \(\theta=\frac{2\pi s}{L_a}\) and the oriented unit
tangent \(\mathbf t\) on each component. Choose disjoint smooth collars
\(\Phi_a:\mathbb S^1\times\left[0,3d\right)\to\om\) extending this parametrization.
Take smooth cutoffs \(\vartheta\ge0\), equal to \(1\) for \(r\le \frac{d}{3}\) and
supported in \(r<d\), and \(\eta_0=1\) for \(r\le d\), vanishing for \(r\ge2d\).
Define
\(X\left(\Phi_a\left(\theta,r\right)\right)=\eta_0\left(r\right)\partial_\theta\Phi_a\left(\theta,r\right)\)
and extend by zero. Then \(\left.X\right|_{C_a}=\frac{L_a}{2\pi}\mathbf t\), and hence
\begin{equation}\label{eq:X}
X\cdot\nu=0,\qquad \text{div}_{\partial\Omega}X=0, \ \ \text{on}\ \partial\Omega.
\end{equation}

For \(Q\in\mathbb {N}_+\) and \(1\le k\le Q\), set
\(f_{a,k}=\vartheta\left(r\right)\cos\left(k\theta\right)\) and
\(g_{a,k}=\vartheta\left(r\right)\sin\left(k\theta\right)\) in the \(a\)-th collar, extending them
by zero. The cutoffs give \(Xf_{a,k}=-kg_{a,k}\) and \(Xg_{a,k}=kf_{a,k}\).
Let \(\overline f=\frac{1}{\left|\Omega\right|}\int_\Omega f\di x\) denote the spatial average,
define the centered kernel by
\begin{equation}\label{eq:kernel}
\widehat A_Q\left(x,y\right)=\sum_{a=1}^b\sum_{k=1}^Q\frac1k
\left[\left(g_{a,k}\left(x\right)-\overline g_{a,k}\right)f_{a,k}\left(y\right)
-\left(f_{a,k}\left(x\right)-\overline f_{a,k}\right)g_{a,k}\left(y\right)\right].
\end{equation}
Thus \(\int_\Omega\widehat A_Q\left(x,y\right)\di x=0\), and
\(\widehat A_Q\mu\left(x\right):=\int_{\om}\widehat A_Q\left(x,y\right)\di\mu\left(y\right)\) lies in a fixed
subspace of \(C^\infty\left(\om\right)\cap{\mathcal H}\) of dimension at most \(2bQ\).

For \(t\ge0\), put
\begin{equation}\label{eq:perturbed}
T^{t,Q}_{\rho,\rho'}v=T_{\rho,\rho'}v+t\widehat A_Q\mu_v.
\end{equation}
For fixed \(Q\), joint continuity and compactness on bounded parameter
sets follow from the preceding compactness argument and
\eqref{eq:kernel}.

\begin{lemma}\label{lem:moment-estimates}
For every finite real signed measure \(\mu\) on \(\om\),
\begin{equation}\label{eq:moment-squares}
\begin{split}
\iint X_x\widehat A_Q\left(x,y\right)\di\mu\left(x\right)\di\mu\left(y\right)
=\sum_{a=1}^b\sum_{k=1}^Q
\left[\left(\int f_{a,k}\di\mu\right)^2+
\left(\int g_{a,k}\di\mu\right)^2\right]
:=E_Q\left(\mu\right).
\end{split}
\end{equation}
The function \(E_Q\) is weak-star continuous. If \(\mu\) is positive and
supported at at most \(Q\) points, including a boundary atom of mass at
least \(4\pi\), then
\begin{equation}\label{eq:lower}
E_Q\left(\mu\right)\ge\frac{8\pi^2}{Q}.
\end{equation}
Every fixed point \(v=T^{t,Q}_{\rho,\rho'}v\) with
\(\norm{\mu_v}_{TV}\le M\) satisfies
\begin{equation}\label{eq:upper}
0\le tE_Q\left(\mu_v\right)\le
C\left(M\right):=M\norm{\text{div} X}_\infty+\frac{C_X}{2}M^2.
\end{equation}
The constant \(C\left(M\right)\) is independent of \(v,t,Q\).
\end{lemma}

\begin{proof}
Differentiating the kernel gives
\[
X_x\widehat A_Q\left(x,y\right)=\sum_{a=1}^b\sum_{k=1}^Q
\left(f_{a,k}\left(x\right)f_{a,k}\left(y\right)+g_{a,k}\left(x\right)g_{a,k}\left(y\right)\right).
\]
Integrating in both variables gives \eqref{eq:moment-squares}.
Each integral \(\int f_{a,k}\di\mu\) and \(\int g_{a,k}\di\mu\)
is weak-star continuous because \(f_{a,k},g_{a,k}\) are smooth.
The finite sum in \eqref{eq:moment-squares} therefore makes \(E_Q\)
weak-star continuous.

For a positive atomic measure
\(\sigma=\sum_{j=1}^q a_j\delta_{\theta_j}\) on \(\mathbb S^1\), with
\(a_j>0\) and \(1\le q\le Q\), consider the Fej\'er kernel:
\[
F_Q\left(\theta\right)=\frac1{Q+1}\left|\sum_{j=0}^Qe^{ij\theta}\right|^2
=1+2\sum_{k=1}^Q\left(1-\frac{k}{Q+1}\right)\cos\left(k\theta\right)
\]
This kernel is nonnegative and satisfies \(F_Q\left(0\right)=Q+1\). Positivity and
Cauchy--Schwarz give
\begin{align*}
\sigma\left(\mathbb S^1\right)^2+
2\sum_{k=1}^Q\left(1-\frac{k}{Q+1}\right)
\left|\int e^{ik\theta}\di\sigma\right|^2
&=\sum_{i,j=1}^q a_i a_jF_Q\left(\theta_i-\theta_j\right)\\
&\ge\left(Q+1\right)\sum_{j=1}^q a_j^2
\ge\frac{Q+1}{Q}\sigma\left(\mathbb S^1\right)^2.
\end{align*}
Subtracting the zeroth-order term yields
\(\sum_{k=1}^Q\left|\int e^{ik\theta}\di\sigma\right|^2
\ge\frac{\sigma\left(\mathbb S^1\right)^2}{2Q}\).
Let \(\mu\) be a positive measure on \(\om\) with at most \(Q\) atoms, including
one on \(C_a\) of mass at least \(4\pi\). The pushforward of \(\vartheta\mu\)
from that collar under \(\theta\) includes the interior atoms in the collar.
It is a positive measure with at most \(Q\) atoms and mass at least \(4\pi\).
For this pushforward measure,
\(\int e^{ik\theta}\di\sigma
=\int f_{a,k}\di\mu+\mathrm i\int g_{a,k}\di\mu\).
Substitution into \eqref{eq:moment-squares} proves \eqref{eq:lower}.

Let \(v=T^{t,Q}_{\rho,\rho'}v\). Since the finite-rank term is smooth,
Lemma~\ref{lem:compactness} gives smoothness of the solution.
Integration by parts in \(\Omega\) and on its closed boundary components gives
\[
\int_\Omega Xv\di\mu_v^0=-\int_\Omega\text{div} X\di\mu_v^0,
\qquad
\int_{\partial\Omega}Xv\di\mu_v^1
=-2\int_{\partial\Omega}\text{div}_{\partial\Omega}X\di\mu_v^1.
\]
In the second identity, the factor \(2\) comes from
\(X\left(e^{\frac{v}{2}}\right)=\tfrac12e^{\frac{v}{2}}Xv\). Both identities hold for signed measures.
Using \(v=G\mu_v+t\widehat A_Q\mu_v\), Lemma~\ref{lem:green-identities} and
\eqref{eq:moment-squares}, we obtain
\begin{equation}\label{eq:moment-identity}
\begin{split}
tE_Q\left(\mu_v\right)={}&-\int_\Omega\text{div} X\di\mu_v^0
-2\int_{\partial\Omega}\text{div}_{\partial\Omega}X\di\mu_v^1\\
&-\frac12\iint_{x\ne y}D_XG\left(x,y\right)\di\mu_v\left(x\right)\di\mu_v\left(y\right).
\end{split}
\end{equation}
By \eqref{eq:DXG} and \eqref{eq:X}, we obtain \eqref{eq:upper}.
The constant is independent of \(v,t,Q\) because \(X\) was fixed before \(Q\).
\end{proof}

\begin{proposition}\label{prop:uniform-bounds}
Let \(\mathcal K\subset\R^2\) be compact. If \(\mathcal K\cap\Gamma=\varnothing\),
then, for every fixed \(Q\in \mathbb N_+\), the fixed points of
\(T^{t,Q}_{\rho,\rho'}\) are uniformly bounded in \({\mathcal H}\) for
\(\left(\rho,\rho'\right)\in\mathcal K\) and \(t\) in a bounded interval of \(\left[0,\infty\right)\).

More generally, suppose that
\begin{equation}\label{eq:separation}
\inf_{\left(\rho,\rho'\right)\in\mathcal K}\text{dist}\left(\rho,4\pi \mathbb N_+\right)>0.
\end{equation}
Then there exist \(Q\in \mathbb N_+\) and \(t_*>0\), depending only on
\(\mathcal K\) and \(\Omega\), such that the fixed points of
\(T^{t_*,Q}_{\rho,\rho'}\) are uniformly bounded in \({\mathcal H}\) for
\(\left(\rho,\rho'\right)\in\mathcal K\).
\end{proposition}

\begin{proof}
For a fixed point of \eqref{eq:perturbed}, set

\[
F_v=t\widehat A_Q\mu_v,\quad w=v-F_v,\quad K_v=e^{F_v},\quad h_v=\left.e^{\frac{F_v}{2}}\right|_{\partial\Omega}.
\]
Both \(F_v,w\) have zero average. The function \(w=T_{\rho,\rho'}v\) solves
\eqref{eq:weighted} with weights \(K_v,h_v\) and unchanged source measures
\(\mu_v^0,\mu_v^1\). For every nonnegative integer \(j\),
\begin{equation}\label{eq:F-bound}
\norm{F_v}_{C^j\left(\om\right)}
\le t\norm{\mu_v}_{TV}
\sup_{y\in\om}\norm{\widehat A_Q\left(\cdot,y\right)}_{C^j\left(\om\right)}.
\end{equation}
For fixed \(Q\) and bounded \(t,\rho,\rho'\), the finite-dimensional
coefficients are bounded independently of the solution. Passing to a
subsequence, the coefficients converge. Hence \(F_v\) converges in every
\(C^j\) norm, and the weights converge in \(C^1\) to strictly positive limits.
The weighted estimate obtained from \eqref{eq:testing} bounds \(w\) and
then \(v=w+F_v\) in \({\mathcal H}\), uniformly for parameter pairs in a compact
subset of \(\R^2\setminus\Gamma\) and \(t\) in a bounded interval.

For the second assertion, assume \eqref{eq:separation} and choose
successively
\begin{equation}\label{eq:choices}
\begin{gathered}
M=\max\left\{1,2\sup_{\left(\rho,\rho'\right)\in\mathcal K}
\left(\abs\rho+\abs{\rho'}\right)\right\},\qquad
Q=\max\left\{1,\left\lceil\frac{M}{4\pi}\right\rceil\right\},\\
t_*>\frac{Q\,C\left(M\right)}{8\pi^2},
\end{gathered}
\end{equation}
and keep \(Q,t_*\) fixed. Suppose that fixed points
\(v_j=T^{t_*,Q}_{\rho_j,\rho_j'}v_j\), with parameters in \(\mathcal K\),
satisfy \(\norm{v_j}_{\mathcal H}\to\infty\). Pass to a subsequence such that
\(\left(\rho_j,\rho_j'\right)\to\left(\rho_0,\rho_0'\right)\in\mathcal K\) and, by
\eqref{eq:F-bound}, the weights converge in \(C^1\) to positive limits.
Apply the weighted alternative to \(w_j=v_j-F_{v_j}\).
If the normalized sequence were bounded, \eqref{eq:testing} would bound
\(w_j\), and \eqref{eq:F-bound} would then bound \(v_j\). Thus blow-up must
occur. Pure interior blow-up gives \(\rho_0=4\pi m\), contrary to
\eqref{eq:separation}.

If there is a boundary blow-up point,
\eqref{eq:total-limit} and equality of the source measures give
\[
\mu_{v_j}\stackrel{*}{\rightharpoonup}\mu_0
=8\pi\sum_{i=1}^m\delta_{P_i}
+4\pi\sum_{i=m+1}^{m+n}\delta_{P_i},\qquad n\ge1.
\]
The limiting measure is positive and has mass at most \(M\) by
\eqref{eq:mass} and weak-star convergence. Since every atom has mass at
least \(4\pi\), there are at most \(Q\) atoms. Lemma~\ref{lem:moment-estimates}
and weak-star continuity of \(E_Q\) give
\[
t_*\frac{8\pi^2}{Q}
\le t_*E_Q\left(\mu_0\right)
=\lim_{j\to\infty}t_*E_Q\left(\mu_{v_j}\right)\le C\left(M\right),
\]
which contradicts \eqref{eq:choices}. The fixed points at \(t=t_*\) are
therefore uniformly bounded for \(\left(\rho,\rho'\right)\in\mathcal K\).
\end{proof}

We are now ready to prove Theorem~\ref{thm:main}.

\begin{proof}[Proof of Theorem~\ref{thm:main}]
Fix \(\left(\rho,\rho'\right)\notin\Gamma\) and let \(N\) be as in the statement. Choose
\[
r_*=\begin{cases}
    0,\quad &\rho<4\pi,\\
    4\pi N+\pi,&4\pi N<\rho<4\pi\left(N+1\right),\quad N\ge 1.
\end{cases}
\] 
Note that \(\left(r_*,0\right)\notin\Gamma\).
The compact segment

\[
\mathcal K=\left\{\left(\left(1-\tau\right)\rho+\tau r_*,\left(1-\tau\right)\rho'\right):0\le\tau\le1\right\}
\]
satisfies \eqref{eq:separation}. Choose \(Q,t_*\) for this segment by the
second part of Proposition~\ref{prop:uniform-bounds}. In 
\eqref{eq:perturbed}, consider the following three parameter paths
\begin{equation}\label{eq:paths}
\begin{aligned}
\gamma_1\left(\tau\right)&=\left(\rho,\rho',\tau t_*\right),\\
\gamma_2\left(\tau\right)&=\left(\left(1-\tau\right)\rho+\tau r_*,\left(1-\tau\right)\rho',t_*\right),\\
\gamma_3\left(\tau\right)&=\left(r_*,0,\left(1-\tau\right)t_*\right),\qquad 0\le\tau\le1.
\end{aligned}
\end{equation}
The first part of Proposition~\ref{prop:uniform-bounds} bounds the fixed
points along \(\gamma_1,\gamma_3\), whose parameter pairs are fixed outside
\(\Gamma\). The second part bounds them along \(\gamma_2\), including
crossings of the lines \(\rho+\rho'\in2\pi \mathbb N_+\).
Take \(R\) larger than a common bound for their norms. Each family is
jointly continuous and compact on \(\left[0,1\right]\times\overline{B_R^{\mathcal H}}\),
and \(\text{Id}-T^{t,Q}_{\rho,\rho'}\) has no zero on \(\partial B_R^{\mathcal H}\).
By homotopy invariance \cite{Deimling},
\begin{equation}\label{eq:degree-chain}
\begin{split}
d_\Omega\left(\rho,\rho'\right)
&=\deg_{LS}\left(\text{Id}-T^{t_*,Q}_{\rho,\rho'},B_R^{\mathcal H},0\right)\\
&=\deg_{LS}\left(\text{Id}-T^{t_*,Q}_{r_*,0},B_R^{\mathcal H},0\right)
=d_\Omega\left(r_*,0\right).
\end{split}
\end{equation}
Here \(T^{0,Q}_{\rho,\rho'}=T_{\rho,\rho'}\).

If \(N=0\), then \(T_{0,0}=0\), so the last degree is \(1\). For \(N\ge1\),
rescale the Euclidean metric to \(g=\frac{g_{\mathrm E}}{\left|\Omega\right|}\).
Then \(\left|\Omega\right|_g=1\), \(\Delta_g=\left|\Omega\right|\Delta\), and
\(dV_g=\frac{1}{\left|\Omega\right|}\di x\). At \(\left(r_*,0\right)\), the equation becomes
\[
-\Delta_g v=2r_*\left(\frac{e^v}{\int_\Omega e^v dV_g}-1\right),
\qquad \partial_{\nu_g}v=0.
\]
The zero-average condition is unchanged, and
\[
\int_\Omega\left\langle \nabla_g v,\nabla_g\varphi\right\rangle _g dV_g
=\int_\Omega\nabla v\cdot\nabla\varphi\di x.
\]
Hence \({\mathcal H}\) and the weak operator \(\text{Id}-T_{r_*,0}\) are unchanged. Since
\(2r_*=8\pi N+2\pi\in\left(4\pi\left(2N\right),4\pi\left(2N+1\right)\right)\),
\cite[Theorem~1.1]{AHW}
gives
\[
d_\Omega\left(r_*,0\right)=\frac1{N!}\prod_{j=1}^N\left(j-\chi\left(\Omega\right)\right).
\]
Combining this equality with \eqref{eq:degree-chain} proves \eqref{eq:degree}.
\end{proof}

If \(\partial\Omega\) has \(b\) connected components, then \(\chi\left(\Omega\right)=2-b\). Hence, for \(b\ge2\),
\[
\begin{aligned}
d_\Omega\left(\rho,\rho'\right)
=
\binom{N+b-2}{N}.
\end{aligned}
\]
If \(b=1\), then \(\chi\left(\Omega\right)=1\). Hence the degree is \(1\) for
\(N=0\), equivalently \(\rho<4\pi\), while for \(N\ge1\) the product
contains the zero factor \(1-\chi\left(\Omega\right)=0\), and therefore the
degree is \(0\).

To compute the jump across \(\rho=4\pi N\), \(N\ge1\),
put \(\chi=\chi\left(\Omega\right)\) and subtract the products for \(N\) and \(N-1\):
\[
\frac1{N!}\prod_{j=1}^N\left(j-\chi\right)
-\frac1{\left(N-1\right)!}\prod_{j=1}^{N-1}\left(j-\chi\right)
=-\frac{\chi}{N!}\prod_{j=1}^{N-1}\left(j-\chi\right)
=\left(-1\right)^N\binom{\chi}{N}.
\]

Finally, we show that on the critical set \(\Gamma\) the solution set may be unbounded. Let \(\Omega=\mathbb D\) be the unit disk, let
\(\left(\rho,\rho'\right)=\left(0,2\pi k\right)\in\Gamma\) with \(k\in \mathbb N_+\), and set
\[
v_{a,k}\left(z\right):=k\left(\left|z\right|^2-\frac12\right)-4\log\left|1-az^k\right|,
\qquad 0\le a<1.
\]
Then \(\int_{\mathbb D}v_{a,k}=0\), \(-\Delta v_{a,k}=-4k=-\frac{2\left(\rho+\rho'\right)}{\left|\mathbb D\right|}\) in \(\mathbb D\) (the logarithmic term being harmonic), and on \(\partial\mathbb D\)
\[
\partial_\nu v_{a,k}=2k\,\frac{1-a^2}{\left|1-az^k\right|^2}=4\pi k\,\frac{e^{\frac{v_{a,k}}{2}}}{\int_{\partial\mathbb D}e^{\frac{v_{a,k}}{2}}\di s},
\]
since \(\int_{\partial\mathbb D}\frac{1}{\left|1-az^k\right|^{2}}\di s=\frac{2\pi}{1-a^2}\). Thus \(v_{a,k}\) solves \eqref{main1}.
The Fourier expansion
\[
-4\log\left|1-az^k\right|=4\sum_{j\ge1}\frac{a^j}{j}r^{kj}\cos\left(kj\theta\right)
\]
gives energy \(-16\pi k\log\left(1-a^2\right)\) for the logarithmic term.
Angular integration removes the cross term with the radial polynomial,
whose energy is \(2\pi k^2\). Hence
\(\norm{v_{a,k}}_{\mathcal H}^2=2\pi k^2-16\pi k\log\left(1-a^2\right).\)
As \(a\) varies in \(\left[0,1\right)\), every sphere of radius at least
\(\sqrt{2\pi}\,k\) contains a solution. No ball contains the full solution
set, so a degree of the type in Theorem~\ref{thm:main} is unavailable
at these critical parameters.

\appendix
\section{The first-order correction of the boundary bubble}

In this appendix we compute the function \(E\) appearing in \eqref{ez}.
\begin{lemma}\label{lem:E-explicit}
The function \(E\left(z\right)\) defined in \eqref{ez} is harmonic in \(\mathbb R^2_+\), satisfies
\[
\frac{\partial E}{\partial z_2} =-\frac{2\kappa\left(P\right)z_1^2}{z_1^2+c^2+1}\qquad \text{on } \partial \mathbb{R}^2_+,
\]
and is given explicitly by
\[
    E\left(z\right)=\kappa\left(P\right)\left[-2z_2
+\sqrt{1+c^2}\log\frac{z_1^2+\left(z_2+\sqrt{1+c^2}\right)^2}{1+c^2}\right]=E_{ren}\left(z\right)-2\kappa\left(P\right)z_2.
\]
\end{lemma}
\begin{proof}
Put \(a=\sqrt{1+c^2}\) and \(\widetilde z=\left(z_1,-z_2\right)\).
The local boundary is \(\xi_2=\frac{\lambda\kappa\left(P\right)\xi_1^2}{2}+O\left(\lambda^2\left|\xi_1\right|^3\right)\) and, by \eqref{eq:reflection-expansion}, the rescaled reflected point satisfies
\[
z'=\widetilde z+\lambda V\left(z\right)+O\left(\lambda^2\left|z\right|^3\right),\qquad
V\left(z\right)=\kappa\left(P\right)\left(2z_1z_2,z_1^2-z_2^2\right).
\]
With \(F_0,F_1\) as in the proof of Proposition~\ref{prop:single-bubble}, differentiation of
\eqref{ez} gives
\begin{align*}
E\left(z\right)={}&\int_{\mathbb R^2_+}\left.\partial_\lambda G_{ren}\left(z,\xi\right)\right|_{\lambda=0}F_0\left(\xi\right)\,d\xi
 +\int_{\mathbb R}\left.\partial_\lambda G_{ren}\left(z,\left(s,0\right)\right)\right|_{\lambda=0}F_1\left(s,0\right)\,ds\\
&-4a^2\kappa\left(P\right)\int_{\mathbb R}G_0\left(z,\left(s,0\right)\right)\frac{s^2}{\left(s^2+a^2\right)^2}\,ds,\\
\left.\partial_\lambda G_{ren}\left(z,\xi\right)\right|_{\lambda=0}
&=-\frac1{2\pi}\frac{\widetilde z-\xi}{\left|\widetilde z-\xi\right|^2}\cdot V\left(z\right).
\end{align*}
Here \(G_0\) is the flat renormalized kernel, whose boundary value is

\[
G_0\left(z,\left(s,0\right)\right)=\frac{1}{2\pi}\log\frac{1}{\left(z_1-s\right)^2+z_2^2}+\frac{\log\left|s\right|}{\pi},
\]
and
the last integral combines the variations of the volume domain and of the
boundary source. Thus
\[
E\left(z\right)=V\left(z\right)\cdot\nabla Q_0\left(\widetilde z\right)+a^2\kappa\left(P\right)w\left(z\right),
\]
where, for \(t_2<0\),
\begin{align*}
Q_0\left(t\right)&:=\int_{\mathbb R^2_+}\frac1{2\pi}\log\frac1{\left|t-\xi\right|}F_0\left(\xi\right)\,d\xi
 +\int_{\mathbb R}\frac1{2\pi}\log\frac1{\left|t-\left(s,0\right)\right|}F_1\left(s,0\right)\,ds\\
&=-\frac1\pi\int_{\mathbb R}
 \frac{-t_2}{\left(t_1-s\right)^2+t_2^2}\log\left(s^2+a^2\right)\,ds
 =-\log\left(t_1^2+\left(t_2-a\right)^2\right).
\end{align*}
The second equality follows by integration by parts, using
\(\Delta\left[2\log\left(1+\xi_1^2+\left(\xi_2+c\right)^2\right)\right]=F_0\) and
\(\partial_\nu\left[2\log\left(1+\xi_1^2+\left(\xi_2+c\right)^2\right)\right]=-F_1\).
For \(D_a:=z_1^2+\left(z_2+a\right)^2\), the logarithmic kernel integral is
\[
I\left(a\right):=\int_{\mathbb R}\frac{G_0\left(z,\left(s,0\right)\right)}{s^2+a^2}\,ds
 =\frac{\log a}{a}-\frac{\log D_a}{2a}.
\]
Since \(\frac{s^2}{\left(s^2+a^2\right)^2}=\frac{1}{s^2+a^2}
 +\left(\frac{a}{2}\right)\partial_a\frac{1}{s^2+a^2}\), we get
\begin{align*}
w\left(z\right)&=-4I\left(a\right)-2aI'\left(a\right)
 =\frac{\log D_a}{a}+\frac{2\left(z_2+a\right)}{D_a}-\frac{2\left(1+\log a\right)}a,\\
V\left(z\right)\cdot\nabla Q_0\left(\widetilde z\right)
 &=\frac{2\kappa\left(P\right)\left\{a\left(z_1^2-z_2^2\right)-z_2\left|z\right|^2\right\}}{D_a}.
\end{align*}
Substituting and simplifying the rational terms, we obtain
\[
E\left(z\right)=\kappa\left(P\right)\left[-2z_2+a\log\frac{D_a}{a^2}\right].
\]
The logarithm has its singularity at \(\left(0,-a\right)\notin\overline{\mathbb R^2_+}\), so \(E\) is harmonic in \(\mathbb R^2_+\);
a direct differentiation on \(\left\{z_2=0\right\}\) gives
\(\partial_{z_2}E=-\frac{2\kappa\left(P\right)z_1^2}{z_1^2+a^2}\), as stated.
\end{proof}

\section*{Declaration on the use of artificial intelligence}
During the preparation of this work, the authors used Claude, a large language model developed by Anthropic, to assist in the revision of the manuscript. The tool was used to improve the language, the presentation and the notation, to check the consistency of the references and of the bibliography, and to verify several computations, including a numerical check of the expansions of Section~3 on the unit disk. It was also used to draft some proofs and explanatory passages, in particular the proofs of Lemma~\ref{lem:smooth-reflection}, Lemma~\ref{lem:bubble-integrals}, Corollary~\ref{cor:degree} and of the expansion \eqref{uplambda-bd}, and Section~7, and parts of the proofs of Lemma~\ref{lem:final-annular-matching}, Lemma~\ref{lem:final-balanced-forcing} and Proposition~\ref{prop:final-relative-Hessian}. All the material produced with the help of this tool has been checked by the authors, who take full responsibility for the content of this publication.

\section*{Acknowledgments}
We would like to thank Professor Pierpaolo Esposito for many useful discussions with the first two authors on the topics of this paper. The first author is supported by the INdAM-GNAMPA project ``Punti critici e concentrazioni di soluzioni di PDEs'', CUP E53C25002010001. The third author is supported
by the National Key R\&D Program of China (2022YFA1006800), the National Natural Science Foundation
of China (Grant No. 12471205), the Science and Technology Innovation Program of Hunan Province
(2025RC1005), the Hunan Basic Science Research Center for Mathematical Analysis (2024JC2002), and
the Key Project of the Hunan Provincial Education Department (24A0004).
The fourth author is supported by the China Scholarship Council (CSC), the Hunan Provincial Innovation Foundation For Postgraduate(CX20250118).

\section*{Conflict of interest}
The authors declare that they have no conflict of interest.

\bibliographystyle{plain}
\bibliography{ref}

\end{document}